\documentclass[11pt,a4paper,reqno]{amsart}
\usepackage[hmargin=26mm,vmargin=24mm]{geometry}
\usepackage[T1]{fontenc}
\usepackage{lmodern}
\usepackage{amssymb}
\usepackage[hidelinks]{hyperref}
\newtheorem{theorem}{Theorem}[section]
\newtheorem{lemma}[theorem]{Lemma}
\newtheorem{prop}[theorem]{Proposition}
\newtheorem{cor}[theorem]{Corollary}
\theoremstyle{remark}
\newtheorem*{remark}{Remark}
\numberwithin{equation}{section}
\newcommand{\D}{\mathbb D}
\newcommand{\T}{\mathbb T}
\newcommand{\Hp}{\mathbb H}
\newcommand{\R}{\mathbb R}
\newcommand{\Max}{{\mathfrak M(H^\infty)}}
\newcommand{\eps}{\varepsilon}
\newcommand{\ii}{\mathrm i}
\newcommand{\dd}{\,d}
\newcommand{\Fix}{\operatorname{Fix}}
\newcommand{\Hol}{\operatorname{Hol}}
\newcommand{\id}{\operatorname{id}}
\newcommand{\dist}{\operatorname{dist}}

\title[Spectra of Composition Operators]{The Spectrum and Essential Spectrum\\
of Composition Operators on $H^2(\D)$}

\author{Ren-Yu Chen}
\address[Ren-Yu Chen]{School of Mathematics, Tianjin University,
Tianjin 300350, P.R. China}
\email{\href{mailto:chenry@tju.edu.cn}{chenry@tju.edu.cn}}

\author{Yong-Xin Gao}
\address[Yong-Xin Gao]{School of Mathematical Sciences and LPMC,
Nankai University, Tianjin 300071, P.R. China}
\email{\href{mailto:ygao@nankai.edu.cn}{ygao@nankai.edu.cn}}

\date{}

\begin{document}

\begin{abstract}
We determine the spectrum and the Fredholm essential spectrum of the
composition operator $C_\varphi$ on the Hardy space $H^2(\D)$ for every
holomorphic nonautomorphism $\varphi$ of the unit disk. We use the map $\Phi$
induced by $\varphi$ on the maximal ideal space of $H^\infty$.
At nonfixed characters, the growth of localized Hardy norms determines
a radius $r_\Phi$ such that both spectra contain $r_\Phi\overline\D$.
To obtain the spectrum, we adjoin to this disk all limits of
$I(\varphi(z))/I(z)$ as $z$ approaches a fixed character of $\Phi$
and $I$ varies over a suitable class of inner functions. For elliptic
and hyperbolic symbols, the essential spectrum is $r_\Phi\overline\D$.
For parabolic symbols, we obtain the essential spectrum by adjoining
to this disk only those limits for which $z$ approaches the
Denjoy--Wolff point tangentially.
\end{abstract}

\maketitle

\section{Introduction}

Let $\D$ be the unit disk of $\mathbb C$ and $\T=\partial\D$.
For a domain $\Omega$, write $\Hol(\Omega)$ for the set of
holomorphic functions $\Omega\to\mathbb C$ and $\Hol(\Omega,\Omega)$
for the set of holomorphic self-maps of $\Omega$.
The Hardy space $H^2=H^2(\D)$ consists of the functions $f\in\Hol(\D)$ with
\begin{equation}\label{1}
 \|f\|_2^2=\sup_{0<r<1}\frac{1}{2\pi}
             \int_0^{2\pi}|f(re^{\ii t})|^2\,\dd t<\infty .
\end{equation}
Each $\varphi\in\Hol(\D,\D)$ defines
the composition operator $C_\varphi f=f\circ\varphi$. By Littlewood's
subordination theorem \cite{littlewood-subordination}, $C_\varphi$ is
a bounded linear operator on $H^2$ (see also \cite[Theorem~1]{ryff-subordinate}
and \cite[p.~1]{bourdon-shapiro-cyclic}).

For a bounded operator $T$ on $H^2$, define its spectrum and Fredholm
essential spectrum by
\[
 \begin{aligned}
 \sigma(T)&=\{\lambda\in\mathbb C:\lambda\id_{H^2}-T
                          \text{ has no bounded inverse}\},\\
 \sigma_{\mathrm e}(T)&=\{\lambda\in\mathbb C:\lambda\id_{H^2}-T
                          \text{ is not Fredholm}\}.
 \end{aligned}
\]
A Fredholm operator has closed range and finite-dimensional kernel
and cokernel. By Atkinson's theorem, $\sigma_{\mathrm e}(T)$ is the
spectrum of the coset of $T$ in the Calkin algebra, the quotient of
the bounded operators by the compact operators \cite[Section~2]{gul}.
The corresponding spectral radii are
\[
 \rho(T)=\max_{\lambda\in\sigma(T)}|\lambda|,
 \qquad
 \rho_{\mathrm e}(T)=\max_{\lambda\in\sigma_{\mathrm e}(T)}|\lambda|.
\]

Write $\varphi_n$ for the $n$th iterate, with $\varphi_0=\id$.
Let $\tau$ denote the Denjoy--Wolff point of $\varphi$. For an
elliptic automorphism we take $\tau$ to be its interior fixed point,
choosing $\tau=0$ for the identity. Put $d_\varphi=\varphi'(\tau)$,
with the angular derivative understood when $\tau\in\T$.
The symbol is \emph{elliptic} when $\tau\in\D$. When $\tau\in\T$,
the iterates converge to $\tau$ locally uniformly. In this boundary
case, the symbol is \emph{hyperbolic} if $0<d_\varphi<1$ and
\emph{parabolic} if
$d_\varphi=1$ \cite[Section~1]{step}.

Cowen's formula \cite[Theorem~2.1]{cowen-spectrum} gives
\begin{equation}\label{2}
 \rho(C_\varphi)=
 \begin{cases}
  1, & \tau\in\D,\\
  d_\varphi^{-1/2}, & \tau\in\T.
 \end{cases}
\end{equation}
For nonconstant $\varphi$, the first case below follows from Shapiro's
essential norm formula \cite[Theorem~2.3]{shapiro-essential} and the
essential spectral radius formula \cite[pp.~301--302]{bourdon-shapiro}.
Bourdon and Shapiro \cite[Lemma~5.2, p.~320]{bourdon-shapiro} give the second.
\begin{equation}\label{3}
 \rho_{\mathrm e}(C_\varphi)=
 \begin{cases}
  \displaystyle\lim_{n\to\infty}
    \left(\limsup_{|w|\to1^-}\frac{N_{\varphi_n}(w)}{1-|w|}\right)^{1/(2n)},
       & \tau\in\D,\\[4pt]
  d_\varphi^{-1/2}, & \tau\in\T,
 \end{cases}
\end{equation}
where $N_{\varphi_n}$ is the Nevanlinna counting function of
$\varphi_n$, defined in \eqref{44}. If $\varphi\equiv\tau$
is constant, then $C_\varphi f=f(\tau)1$ has rank one and
$\rho_{\rm e}(C_\varphi)=0$.

For elliptic symbols set
$\mathcal P_{d_\varphi}=\overline{\{d_\varphi^j:j\ge0\}}$, with
$d_\varphi^0=1$. For automorphisms, Nordgren's spectral formulas
\cite[Theorems~4--6 and Remark~(2)]{nordgren} also give the essential
spectrum (see also \cite{hyvarinen-nieminen} for weighted operators).
\[
 \sigma(C_\varphi)=\sigma_{\mathrm e}(C_\varphi)=
 \begin{cases}
  \mathcal P_{d_\varphi}, & \varphi\text{ elliptic},\\
  \{\lambda:d_\varphi^{1/2}\le|\lambda|\le d_\varphi^{-1/2}\},
     & \varphi\text{ hyperbolic or parabolic}.
 \end{cases}
\]
In the elliptic case, conjugation to a rotation gives a diagonal
operator with entries $d_\varphi^j$. Each entry either recurs
infinitely often or is an accumulation point. In the other two cases
the equality of the spectra follows from Cowen's infinite-multiplicity
results recalled below. A parabolic automorphism has positive step
because it preserves the pseudohyperbolic distance.

For elliptic nonautomorphisms, Cowen conjectured that the essential
spectrum is the disk $\rho_{\mathrm e}(C_\varphi)\overline\D$
\cite[Section~7, Conjecture~1, p.~104]{cowen-spectrum} and later announced this formula
in joint work with Gallardo-Guti\'errez \cite{cowen-cms}.
Bourdon and Shapiro asked whether the spectrum is always
$\rho_{\mathrm e}(C_\varphi)\overline\D\cup\mathcal P_{d_\varphi}$
\cite[Section~6, p.~323]{bourdon-shapiro}.
For $\varphi(0)=0$ and $0<|\varphi'(0)|<1$,
Gallardo-Guti\'errez and Lindstr\"om
\cite[Theorem~4.3]{gallardo-lindstrom} state that the essential spectrum
on $H^2(\D)$ is connected and coincides with the Weyl spectrum, with
$\sigma(C_\varphi)=\sigma_{\rm e}(C_\varphi)\cup\mathcal P_{d_\varphi}$.

For hyperbolic nonautomorphisms, Cowen
\cite[Theorem~4.5, p.~95]{cowen-spectrum} proved that every $\lambda$ with
$d_\varphi^{1/2}<|\lambda|<d_\varphi^{-1/2}$ is an eigenvalue of infinite
multiplicity. By closedness, the essential spectrum contains the closed
annulus. For parabolic nonautomorphisms of positive step, Cowen proved
that every point of $\T$ is an eigenvalue of infinite multiplicity
and conjectured that the essential spectrum is $\overline\D$
\cite[Theorem~4.10, p.~99, and Conjecture~2, p.~104]{cowen-spectrum}.
Bourdon asked whether the two spectra always coincide for symbols with
a boundary Denjoy--Wolff point \cite[Question~(Q1)]{bourdon-elf}.

The maximal ideal space $\Max$ of $H^\infty$, the algebra of bounded
holomorphic functions on $\D$, consists of its nonzero multiplicative
linear functionals, or \emph{characters}. It is compact Hausdorff
in the Gelfand topology of pointwise convergence on $H^\infty$
\cite[Chapter~V, Section~1]{garnett}. Identifying $z\in\D$ with
$\delta_z(f)=f(z)$, we extend $\varphi$ continuously to $\Max$ by
\[
 \Phi(m)(f)=m(f\circ\varphi),\qquad m\in\Max,\quad f\in H^\infty.
\]
This map satisfies $\Phi(\delta_z)=\delta_{\varphi(z)}$. Write
$\Fix(T)$ for the fixed-point set of a self-map $T$. For elliptic and hyperbolic
nonautomorphisms,
\[
 \Fix(\Phi)=
 \begin{cases}
  \{\delta_\tau\}, & \varphi\text{ is elliptic},\\
  \varnothing, & \varphi\text{ is hyperbolic}.
 \end{cases}
\]
These formulas are proved in Proposition~\ref{102}
and Theorem~\ref{106}, respectively.
In the parabolic case, Proposition~\ref{152}
shows that $m$ is fixed exactly when the pseudohyperbolic distance
between $z$ and $\varphi(z)$ tends to zero as $\delta_z\to m$.

Let $\kappa_\Phi(m)$ be the local Hardy rate of $\Phi$ at $m$,
defined by \eqref{16} in terms of the exponential
growth of localized Hardy norms on neighborhoods of $m$.
For a nonautomorphism, put
\begin{equation}\label{4}
 r_\Phi=\sup_{\Phi(m)\ne m}\kappa_\Phi(m).
\end{equation}

For $a\in\overline\D$, let $\mathcal I_a$ consist of the inner
functions that extend holomorphically without zeros near each point
of $\overline\D\setminus\{a\}$. For a nonautomorphism $\varphi$ with
Denjoy--Wolff point $\tau$, define
\begin{equation}\label{5}
 \Sigma_\Phi=
 \left\{\lim_\nu\frac{I_\nu(\varphi(z_\nu))}{I_\nu(z_\nu)}:
 I_\nu\in\mathcal I_\tau,\quad \delta_{z_\nu}\to m\in\Fix(\Phi),
 \quad \delta_{z_\nu}\ne m\right\}.
\end{equation}
We take all existing limits over nets $(z_\nu,I_\nu)$ in
$\D\times\mathcal I_\tau$. By the description of $\Fix(\Phi)$ above,
the condition $\delta_{z_\nu}\ne m$ is equivalent to $z_\nu\ne\tau$.

Using the principal logarithm, put $g_\tau(z)=(1-\overline\tau z)^{\ii}$
and define
\[
 E_{\Phi,\pm}=\{m\in\Fix(\Phi):|\widehat g_\tau(m)|=e^{\pm\pi/2}\}.
\]
Write $\Sigma_\Phi^{\rm e}$ for the set in \eqref{5} with
$m$ restricted to $E_{\Phi,+}\cup E_{\Phi,-}$.

\begin{theorem}\label{6}
Let $\varphi\in\Hol(\D,\D)$ be nonautomorphic. On $H^2(\D)$,
\[
 \sigma(C_\varphi)=r_\Phi\overline\D\cup\Sigma_\Phi,\qquad
 \sigma_{\rm e}(C_\varphi)=r_\Phi\overline\D\cup\Sigma_\Phi^{\rm e}.
\]
For elliptic and hyperbolic symbols, $\Sigma_\Phi^{\rm e}=\varnothing$ and
\[
 \begin{aligned}
  r_\Phi&=\rho_{\rm e}(C_\varphi), &\Sigma_\Phi&=\mathcal P_{d_\varphi}
      &&(\varphi\text{ elliptic}),\\
  r_\Phi&=d_\varphi^{-1/2}, &\Sigma_\Phi&=\varnothing
      &&(\varphi\text{ hyperbolic}).
 \end{aligned}
\]
\end{theorem}

Let $\varphi$ be a parabolic nonautomorphism with Denjoy--Wolff point
$\tau$. By Lemma~\ref{31}, the function
\[
 z\longmapsto\arg\!\left(\frac{\tau+\varphi(z)}{\tau-\varphi(z)}
  -\frac{\tau+z}{\tau-z}\right),\qquad z\in\D,
\]
extends continuously to $\vartheta_\varphi:\Max\to[-\pi/2,\pi/2]$.
With $\tan(\pm\pi/2)=\pm\infty$, define
\begin{equation}\label{7}
 J_\Phi:=\{\tan\vartheta_\varphi(m):m\in\Fix(\Phi)\},\qquad
 J_{\Phi,\pm}:=\{\tan\vartheta_\varphi(m):m\in E_{\Phi,\pm}\}.
\end{equation}
For $c\in\R$ and $J\subseteq\R$, put
\begin{equation}\label{8}
 \Gamma_c:=\{0\}\cup\{e^{-t(1+\ii c)}:t\ge0\},\qquad
 \Gamma_J:=\bigcup_{c\in J}\Gamma_c.
\end{equation}

\begin{cor}\label{9}
For every nonautomorphism $\varphi\in\Hol(\D,\D)$,
\[
 \sigma_{\rm e}(C_\varphi)=\overline\D
 \ \Longleftrightarrow\ \sigma(C_\varphi)=\overline\D
 \ \Longleftrightarrow\ r_\Phi=1.
\]
Suppose now that $\varphi$ is parabolic and $r_\Phi<1$. Then $\varphi$
has zero hyperbolic step and the three sets in
\eqref{7} are nonempty compact real intervals satisfying
\begin{equation}\label{10}
 J_\Phi=\operatorname{conv}\bigl(J_{\Phi,-}\cup J_{\Phi,+}\bigr).
\end{equation}
In this case,
\begin{equation}\label{11}
 \Sigma_\Phi=\Gamma_{J_\Phi},\qquad
 \Sigma_\Phi^{\rm e}=\Gamma_{J_{\Phi,-}}\cup\Gamma_{J_{\Phi,+}}.
\end{equation}
Moreover,
\[
 \sigma(C_\varphi)=\sigma_{\rm e}(C_\varphi)
 \quad\Longleftrightarrow\quad \Sigma_\Phi=\Sigma_\Phi^{\rm e}
 \quad\Longleftrightarrow\quad
 J_{\Phi,-}\cap J_{\Phi,+}\ne\varnothing.
\]
\end{cor}

Sections~\ref{12}--\ref{36} develop
the local norm estimates and Fredholm tests. Section~\ref{87}
treats elliptic and hyperbolic symbols. For parabolic symbols,
Section~\ref{108} relates fixed characters to slopes and computes
$r_\Phi$ from inverse fibers at zero step. Sections~\ref{193}
and~\ref{305} treat bounded slopes via the Abel model,
and Section~\ref{389} treats unbounded slopes.
Section~\ref{478} assembles the proofs of
Theorem~\ref{6} and Corollary~\ref{9}.

\section{Preliminaries}\label{12}

For $f\in H^\infty$ and a character $m\in\Max$, write $\widehat f(m)=m(f)$.
Put $\pi=\widehat{\id}$, where $\id(z)=z$. For every $a\in\D$,
$\pi^{-1}(a)=\{\delta_a\}$ \cite[Chapter~V, Section~1, Example~5]{garnett}.
By Carleson's corona theorem \cite{carleson}, the evaluation characters
$\{\delta_z:z\in\D\}$ are dense in $\Max$. For a net $(z_\nu)$ in $\D$,
we write $z_\nu\to m$ when $\delta_{z_\nu}\to m$ in the Gelfand topology.

Write $\Phi^n$ for the $n$th iterate of $\Phi$, with $\Phi^0=\id_{\Max}$,
and put $\alpha_n=\varphi_n(0)$. By induction,
\[
 \Phi^n(m)(f)=m(f\circ\varphi_n),\qquad
 \Phi^n(\delta_z)=\delta_{\varphi_n(z)}\qquad(n\ge0).
\]

\subsection{Boundary measures and local Hardy rates}\label{13}

The Shilov boundary $\Gamma$ of $H^\infty$ is the smallest closed subset
of $\Max$ on which every $\widehat f$ attains its supremum norm.
Write $\mu_{\T}$ for normalized arc length on $\T$, so
$\dd\mu_{\T}(e^{\ii\theta})=\dd\theta/(2\pi)$, and write $f^*$
for the boundary function of $f\in H^2$. Under the embedding
$f\mapsto f^*$ of $H^\infty$ into $L^\infty(\T,\mu_{\T})$,
restriction of characters identifies the maximal ideal space of
$L^\infty(\T,\mu_{\T})$ with $\Gamma$
\cite[Chapter~V, Theorem~1.7]{garnett}. Explicitly, for a character
$\xi$ of $L^\infty(\T,\mu_\T)$, the corresponding $m\in\Gamma$ satisfies
\[
 m(f)=\xi(f^*)\qquad(f\in H^\infty),\qquad
 \widehat{f^*}(\xi)=\widehat f(m).
\]

The Gelfand transform is an isometric isomorphism from
$L^\infty(\T,\mu_\T)$ onto $C(\Gamma)$
\cite[Chapter~V, Section~1, Example~3]{garnett}.
By the Riesz representation theorem (cf.~\cite[Chapter~V, p.~194]{garnett}),
integration against $\mu_\T$ corresponds to a unique regular Borel
probability measure $\mu_\Gamma$ on $\Gamma$ satisfying
\[
 \int_\Gamma\widehat g\,\dd\mu_\Gamma=\int_\T g\,\dd \mu_{\T}
 \qquad(g\in L^\infty(\T,\mu_{\T})).
\]

In particular, $\|f\|_2^2=\int_\Gamma|\widehat f|^2\,\dd\mu_\Gamma$
for $f\in H^\infty$. For $n\ge0$, define the pushforward measure on
$\Max$ by
\[
 \mu_n^\Phi(E)=\mu_\Gamma(\Gamma\cap(\Phi^n)^{-1}(E))
 \qquad(E\subseteq\Max\ \text{Borel}).
\]
For $f_1,\ldots,f_k\in H^\infty$, let $B$ be a bounded complex-valued
Borel function on $\prod_{j=1}^k\{w\in\mathbb C:|w|\le\|f_j\|_\infty\}$.
The boundary identification takes $(f_j\circ\varphi_n)^*$ to
$(\widehat f_j\circ\Phi^n)|_\Gamma$. Continuous functions of these
tuples have the same integrals under $\mu_\T$ and $\mu_\Gamma$,
so the tuples have the same joint distribution. By the definition
of $\mu_n^\Phi$, we obtain
\begin{equation}\label{14}
 \int_{\Max} B(\widehat f_1,\ldots,\widehat f_k)\,\dd\mu_n^\Phi
 =\int_\T B\big((f_1\circ\varphi_n)^*,\ldots,(f_k\circ\varphi_n)^*\big)
       \,\dd\mu_\T .
\end{equation}

Taking $B(w)=|w|^2$ and $f\in H^\infty$ gives
\begin{equation}\label{15}
 \int_{\Max}|\widehat f|^2\,\dd\mu_n^\Phi
 =\int_\Gamma|\widehat f\circ\Phi^n|^2\,\dd\mu_\Gamma
 =\|C_\varphi^n f\|_2^2.
\end{equation}

For every Borel set $E\subseteq\Max$ and $f\in H^\infty$,
\eqref{15} gives
\[
 \|\widehat f|_E\|_{L^2(\mu_n^\Phi|_E)}^2
 =\int_E|\widehat f|^2\,\dd\mu_n^\Phi
 \le\|C_\varphi^n f\|_2^2\le\|C_\varphi^n\|^2\|f\|_2^2.
\]
By polynomial density in $H^2$ \cite[Chapter~II, Section~3, p.~56]{garnett},
$f\mapsto\widehat f|_E$ extends uniquely to a bounded operator
$\mathfrak L_{n,E}^\Phi:H^2\to L^2(\mu_n^\Phi|_E)$ with
$\|\mathfrak L_{n,E}^\Phi\|\le\|C_\varphi^n\|$.

The exponential rate on $E$ and the resulting local Hardy rate at
$m$ are
\begin{equation}\label{16}
 \mathcal A_\Phi(E)=\limsup_{n\to\infty}\|\mathfrak L_{n,E}^\Phi\|^{1/n},\qquad
 \kappa_\Phi(m)=\inf_{\substack{U\ni m\\ U\ \mathrm{open}}}\mathcal A_\Phi(U),
\end{equation}
where $U$ ranges over open Gelfand neighborhoods of $m$.

\subsection{Disk and half-plane coordinates}\label{17}

For $p\in\D$, the map
\[
 \psi_p(z)=\frac{p-z}{1-\bar pz}
\]
is an involution in $\operatorname{Aut}(\D)$ interchanging $0$ and $p$.
For $\tau\in\T$, the Cayley map from $\D$ onto
$\Hp=\{w\in\mathbb C:\Re w>0\}$ and its inverse are
\begin{equation}\label{18}
 \chi_\tau(z)=\frac{\tau+z}{\tau-z},\qquad
 \chi_\tau^{-1}(w)=\tau\frac{w-1}{w+1}.
\end{equation}
The corresponding symbol of \(\varphi\) on $\Hp$ is
\begin{equation}\label{19}
 F_\tau=\chi_\tau\circ\varphi\circ\chi_\tau^{-1}.
\end{equation}

The half-plane Hardy space $H^2(\Hp)$ \cite[Chapter~11]{duren-hardy}
consists of the functions $g\in\Hol(\Hp)$ for which
\begin{equation}\label{20}
 \|g\|_{H^2(\Hp)}^2
 =\sup_{x>0}\frac{1}{2\pi}\int_{\R}|g(x+\ii y)|^2\,\dd y<\infty .
\end{equation}
Our squared norm is half that in \cite[p.~490]{elliott-jury}.
This normalization leaves operator norms on $H^2(\Hp)$ unchanged.
For $\tau\in\T$, define
\begin{equation}\label{21}
 U_\tau:H^2(\D)\longrightarrow H^2(\Hp),\qquad
 (U_\tau f)(w)=\frac{\sqrt2}{1+w}\,f(\chi_\tau^{-1}(w))
 \qquad(w\in\Hp).
\end{equation}
Apply the unitary map in \cite[(1.3)]{liang-partington} to
$z\mapsto f(-\tau z)$. Since $-\tau(1-w)/(1+w)=\chi_\tau^{-1}(w)$
and \eqref{20} divides their norm by
$\sqrt{2\pi}$, the factor $1/\sqrt\pi$ becomes $\sqrt2$.
Thus $U_\tau$ is unitary.
Substitution gives the conjugate weighted composition operator
\begin{equation}\label{22}
 S_\tau=U_\tau C_\varphi U_\tau^{-1},\qquad
 (S_\tau g)(w)=\frac{1+F_\tau(w)}{1+w}\,g(F_\tau(w))
 \qquad(w\in\Hp).
\end{equation}

The reproducing kernels on $\D$ and $\Hp$, respectively, are
\begin{equation}\label{23}
 k_z(v)=\frac{1}{1-\bar z v},\qquad K_w(u)=\frac{1}{u+\bar w}.
\end{equation}
For $w\in\Hp$, \eqref{23} gives
$\|K_w\|_{H^2(\Hp)}^2=K_w(w)=1/(2\Re w)$. Hence for $H\in H^2(\Hp)$,
\begin{equation}\label{24}
 |H(w)|=|\langle H,K_w\rangle_{H^2(\Hp)}|
 \le\|H\|_{H^2(\Hp)}\|K_w\|_{H^2(\Hp)}
 =\frac{\|H\|_{H^2(\Hp)}}{\sqrt{2\Re w}} .
\end{equation}
For $\tau\in\T$ and $G\in H^2(\D)$, applying
\eqref{24} to $U_\tau G$ and using
\eqref{21} gives
\begin{equation}\label{25}
 |G(\chi_\tau^{-1}(w))|
 =\frac{|1+w|}{\sqrt2}|(U_\tau G)(w)|
 \le\frac{|1+w|}{2\sqrt{\Re w}}\|G\|_2 .
\end{equation}
In particular, $|G(\chi_\tau^{-1}(w))|\lesssim_\ell\sqrt{\Re w}\,\|G\|_2$
when $\Re w\ge1$ and $|\Im w|\le\ell\Re w$.

The reproducing property gives $C_\varphi^*k_z=k_{\varphi(z)}$.
For $\psi\in\Hol(\Hp,\Hp)$ with $C_\psi$ bounded on $H^2(\Hp)$,
the same argument gives $C_\psi^*K_w=K_{\psi(w)}$
\cite[(2.2), p.~490]{elliott-jury}. Write $e_z$ and $e_w$ for the
normalized kernels on $\D$ and $\Hp$, respectively.

\subsection{Pseudohyperbolic distance and limiting quotients}\label{26}

On $\D$, the pseudohyperbolic distance is
\begin{equation}\label{27}
 d_{\mathrm{ph}}(z,\zeta)=\left|\frac{z-\zeta}{1-\bar\zeta z}\right|,
 \qquad z,\zeta\in\D.
\end{equation}
On $\Hp$, the pseudohyperbolic distance is defined by
\begin{equation}\label{28}
 d_{\mathrm{ph}}(w,v)
 :=d_{\mathrm{ph}}\bigl({\chi}_{\tau}^{-1}(w),{\chi}_{\tau}^{-1}(v)\bigr)
 =\left|\frac{w-v}{w+\bar{v}}\right|,\text{      }w,v\in \Hp.
\end{equation}
We normalize the hyperbolic distance by
\[
 d_{\mathrm h}=\log\frac{1+d_{\mathrm{ph}}}{1-d_{\mathrm{ph}}},
 \qquad d_{\mathrm{ph}}=\tanh\!\left(\frac{d_{\mathrm h}}2\right).
\]
For $u,z,v\in\D$, the triangle inequality for $d_{\mathrm h}$,
the monotonicity of $\tanh$ and its addition formula give
\begin{equation}\label{29}
 \begin{aligned}
 d_{\mathrm{ph}}(u,v)
 &\le\tanh\!\left(\frac{d_{\mathrm h}(u,z)+d_{\mathrm h}(z,v)}2\right)=\frac{d_{\mathrm{ph}}(u,z)+d_{\mathrm{ph}}(z,v)}
         {1+d_{\mathrm{ph}}(u,z)d_{\mathrm{ph}}(z,v)}
 \le d_{\mathrm{ph}}(u,z)+d_{\mathrm{ph}}(z,v).
 \end{aligned}
\end{equation}
For $v,w\in\Hp$, \eqref{28}
and the triangle inequality give
\[
 d_{\mathrm{ph}}(|v|,|w|)
 =\frac{\bigl||v|-|w|\bigr|}{|v|+|w|}
 \le\frac{|v-w|}{|v+\bar w|}
 =d_{\mathrm{ph}}(v,w).
\]
Consequently,
\begin{equation}\label{30}
 \bigl|\log|v|-\log|w|\bigr|
 =d_{\mathrm h}(|v|,|w|)\le d_{\mathrm h}(v,w)
 \qquad(v,w\in\Hp).
\end{equation}

The Schwarz--Pick lemma gives contraction in both distances under
a holomorphic self-map \cite[Sections~1.2--1.3]{bracci-contreras-diaz}.

By \cite[Definition~1.2 and the preceding discussion]{step}, for every
parabolic symbol $\varphi$ and every $z\in\D$ there exists
$\ell_\varphi(z)\ge0$ such that
\[
 d_{\mathrm{ph}}(\varphi_n(z),\varphi_{n+1}(z))
 \downarrow \ell_\varphi(z)\qquad (n\to\infty).
\]
If $\ell_\varphi(z)=0$ for some $z\in\D$, then $\ell_\varphi\equiv0$
on $\D$. In this case we say that $\varphi$ has \emph{zero hyperbolic step}.
Otherwise $\ell_\varphi(z)>0$ for every $z\in\D$, and we say that
$\varphi$ has \emph{positive hyperbolic step}.

\begin{lemma}\label{31}
Let $\varphi$ be a parabolic nonautomorphism with Denjoy--Wolff point
$\tau\in\T$ and define the disk increment by
\begin{equation}\label{32}
 \Delta_\varphi(z):=\chi_\tau(\varphi(z))-\chi_\tau(z),\qquad z\in\D.
\end{equation}
Then $\Re\Delta_\varphi>0$ on $\D$, and $\arg\Delta_\varphi$ has a
unique continuous extension $\vartheta_\varphi:\Max\to[-\pi/2,\pi/2]$
given by
\begin{equation}\label{33}
 \vartheta_\varphi(m)=-\log|m(\Delta_\varphi^{\ii})|,\qquad m\in\Max.
\end{equation}
\end{lemma}

\begin{proof}
Since $d_\varphi=1$, Julia's inequality
\cite[Section~1.4]{bracci-contreras-diaz} gives
\[
 \Re\Delta_\varphi(z)\ge(d_\varphi^{-1}-1)\Re\chi_\tau(z)=0 .
\]
Equality at one point would force $\Delta_\varphi$ to be a purely
imaginary constant by the minimum principle. Then
$\chi_\tau\circ\varphi\circ\chi_\tau^{-1}$ would be a vertical translation,
contrary to the hypothesis. Thus $\Re\Delta_\varphi>0$.

Using the principal logarithm on $\Hp$, we have
\[
 \Delta_\varphi^{\pm\ii}=\exp(\pm\ii\log\Delta_\varphi),
 \qquad |\Delta_\varphi^{\pm\ii}|=e^{\mp\arg\Delta_\varphi}\le e^{\pi/2}.
\]
These functions are inverses in $H^\infty$, so
$m(\Delta_\varphi^{\ii})\ne0$ for every $m\in\Max$.
Thus \eqref{33} defines a continuous function
on $\Max$, and
\[
 \vartheta_\varphi(\delta_z)
 =-\log|\Delta_\varphi(z)^{\ii}|
 =\arg\Delta_\varphi(z)\in(-\pi/2,\pi/2)\qquad(z\in\D).
\]
Density of the evaluations gives both uniqueness and
$\vartheta_\varphi(\Max)\subseteq[-\pi/2,\pi/2]$.
\end{proof}

\begin{lemma}\label{34}
For $p\in\D$ and $\tau\in\T$,
\[
 \mathcal I_p=\{c\psi_p^j:|c|=1,\ j=0,1,2,\ldots\},\qquad
 \mathcal I_\tau=\{ce^{-s\chi_\tau}:|c|=1,\ s\ge0\}.
\]
\end{lemma}

\begin{proof}
Let $a\in\overline\D$ and $I\in\mathcal I_a$. By the canonical
factorization \cite[Chapter~II, p.~70, (5.8), and p.~72]{garnett},
\[
 I(z)=cB(z)\exp\!\left(-\int_\T\chi_\xi(z)\,\dd\nu(\xi)\right),
 \qquad z\in\D,
\]
where $c\in\T$ is a constant, $B$ is the Blaschke product formed
from the zeros of $I$ in $\D$, counted with multiplicity, and $\nu$
is a finite positive Borel measure on $\T$ singular with respect
to $\mu_\T$. Here $\chi_\xi$ is the Cayley map in
\eqref{18} with $\tau=\xi$.

For $a=p\in\D$, the only possible zero is $p$, so we may take
$B=\psi_p^j$ with $j=\operatorname{ord}_p I$. For $a=\tau\in\T$,
we have $B=1$. In both cases $B$ is holomorphic and zero-free near
$\T$, so $I/(cB)$ extends across $\T\setminus\{a\}$. Hence
$\operatorname{supp}\nu\subseteq\T\cap\{a\}$
\cite[Chapter~II, p.~73, Theorem~6.2]{garnett}.
Thus $\nu=0$ in the first case. In the second, $\nu$ is concentrated
at $\tau$ and the exponential factor is $e^{-s\chi_\tau}$ with
$s=\nu(\{\tau\})$. Conversely, both displayed families satisfy the
defining conditions.
\end{proof}

If $\tau\in\D$, substituting $I=c\psi_\tau^j$ gives
\begin{equation}\label{35}
 \frac{I\circ\varphi}{I}
 =\left(\frac{\psi_\tau\circ\varphi}{\psi_\tau}\right)^j .
\end{equation}
The quotient in parentheses extends holomorphically to $\tau$
with value $d_\varphi=\varphi'(\tau)$. Since
$\psi_\tau\circ\varphi\circ\psi_\tau$ fixes $0$, Schwarz's lemma
gives $|\psi_\tau\circ\varphi|\le|\psi_\tau|$. Hence the quotient
has norm at most one.

\section{Common lemmas}\label{36}

Throughout this section, let $\varphi\in\Hol(\D,\D)$ and write
$\Phi$ for its induced map on $\Max$.

\subsection{Local Hardy rates and similarity}

\begin{lemma}\label{37}
We have
\begin{equation}\label{38}
 \|\mathfrak L_{n,\Max}^\Phi\|=\|C_\varphi^n\|,\qquad
 \mathcal A_\Phi(\Max)=\max_{m\in\Max}\kappa_\Phi(m)=\rho(C_\varphi).
\end{equation}
The function $\kappa_\Phi$ is upper semicontinuous and every nonempty
compact set $E\subseteq\Max$ satisfies
\begin{equation}\label{39}
 \mathcal A_\Phi(E)\le\max_{m\in E}\kappa_\Phi(m).
\end{equation}
If $\varphi$ is a nonautomorphism, then $r_\Phi\le\rho(C_\varphi)$.
\end{lemma}

\begin{proof}
By density, \eqref{15} gives
$\|\mathfrak L_{n,\Max}^\Phi f\|=\|C_\varphi^n f\|_2$ for $f\in H^2$.
Thus $\|\mathfrak L_{n,\Max}^\Phi\|=\|C_\varphi^n\|$ and
$\mathcal A_\Phi(\Max)=\rho(C_\varphi)$ by the spectral radius formula.

By \eqref{16},
\[
 \{m:\kappa_\Phi(m)<t\}
 =\bigcup\{U:U\text{ open},\ \mathcal A_\Phi(U)<t\},
\]
so $\kappa_\Phi$ is upper semicontinuous. For $t>\max_E\kappa_\Phi$,
compactness gives a finite cover of $E$ by open sets $U_1,\ldots,U_\ell$
with $\mathcal A_\Phi(U_j)<t$. Integrating $|\widehat f|^2$ over this
cover and using density gives
\[
 \|\mathfrak L_{n,E}^\Phi\|^2\le\sum_{j=1}^\ell\|\mathfrak L_{n,U_j}^\Phi\|^2
 \le\ell\max_j\|\mathfrak L_{n,U_j}^\Phi\|^2 .
\]
Thus $\mathcal A_\Phi(E)\le\max_j\mathcal A_\Phi(U_j)<t$.
Letting $t\downarrow\max_E\kappa_\Phi$ proves \eqref{39}.

Now \eqref{39} with $E=\Max$ and \eqref{16}
with $U=\Max$ give
\[
 \mathcal A_\Phi(\Max)\le\max_{\Max}\kappa_\Phi
 \le\mathcal A_\Phi(\Max)=\rho(C_\varphi).
\]
For nonautomorphisms, $r_\Phi\le\rho(C_\varphi)$ follows from
\eqref{4}.
\end{proof}

We call two holomorphic self-maps $\varphi$ and $\widetilde\varphi$
of $\D$ \emph{similar}, and write $\varphi\sim\widetilde\varphi$, if
\begin{equation}\label{40}
 \widetilde\varphi=\psi\circ\varphi\circ\psi^{-1}
 \qquad\text{for some }\psi\in\operatorname{Aut}(\D).
\end{equation}

\begin{lemma}\label{41}
Let $\varphi$ and $\widetilde\varphi$ be similar nonautomorphisms
with induced maps $\Phi$ and $\widetilde\Phi$ on $\Max$. Then
\[
 \begin{gathered}
  \sigma(C_{\widetilde\varphi})=\sigma(C_\varphi),\qquad
  \sigma_{\rm e}(C_{\widetilde\varphi})=\sigma_{\rm e}(C_\varphi),\\
  d_{\widetilde\varphi}=d_\varphi,\qquad r_{\widetilde\Phi}=r_\Phi,\qquad
  \Sigma_{\widetilde\Phi}=\Sigma_\Phi,\qquad
  \Sigma_{\widetilde\Phi}^{\rm e}=\Sigma_\Phi^{\rm e}.
 \end{gathered}
\]
If $\varphi$ is parabolic, so is $\widetilde\varphi$, and for $\psi$
as in \eqref{40},
\[
 \ell_{\widetilde\varphi}\circ\psi=\ell_\varphi,\qquad
 J_{\widetilde\Phi}=J_\Phi,\qquad J_{\widetilde\Phi,\pm}=J_{\Phi,\pm}.
\]
\end{lemma}

\begin{proof}
Let $\psi$ be as in \eqref{40} and write
$\widetilde\tau=\psi(\tau)$ for the Denjoy--Wolff point of
$\widetilde\varphi$. Both spectra are invariant under the similarity
$C_{\widetilde\varphi}=C_\psi^{-1}C_\varphi C_\psi$
(cf.~\cite[p.~282, (9)]{matache-spectra} and the Calkin algebra
characterization in \cite[Section~2]{gul}).
The equality $d_{\widetilde\varphi}=d_\varphi$ follows from the chain
rule for $\tau\in\D$ and from Cowen's formula
\eqref{2} for $\tau\in\T$.
In the parabolic case, the step limit in \cite[p.~512]{step} and
M\"obius invariance of $d_{\mathrm{ph}}$
\cite[Sections~1.2--1.3]{bracci-contreras-diaz} give
$\ell_{\widetilde\varphi}(\psi(z))=\ell_\varphi(z)$ for every $z\in\D$.

The map $\Psi_\psi(m)(f)=m(f\circ\psi)$ is a homeomorphism of $\Max$
with inverse $\Psi_{\psi^{-1}}$, and
\[
 \Psi_\psi(\delta_z)=\delta_{\psi(z)},\qquad
 \widetilde\Phi\circ\Psi_\psi=\Psi_\psi\circ\Phi,\qquad
 \Psi_\psi(\Fix(\Phi))=\Fix(\widetilde\Phi).
\]
Since $\psi|_\T$ is a smooth diffeomorphism and
$(f\circ\psi)^*=f^*\circ\psi$ for $f\in H^\infty$, the automorphism
$g\mapsto g\circ\psi$ of $L^\infty(\T,\mu_\T)$ induces
$\Psi_\psi|_\Gamma$ on $\Gamma$. For $0\le g\in L^\infty(\T,\mu_\T)$,
\[
 \int_\Gamma \widehat g\circ\Psi_\psi\,\dd\mu_\Gamma
 =\int_\T g\circ\psi\,\dd\mu_\T
 =\int_\T g\,|(\psi^{-1})'|\,\dd\mu_\T
 \asymp\int_\Gamma\widehat g\,\dd\mu_\Gamma .
\]
Here $|(\psi^{-1})'|$ is bounded above and below by positive constants
on $\T$. As $\widehat g$ ranges over all nonnegative functions in
$C(\Gamma)$, we obtain $(\Psi_\psi|_\Gamma)_*\mu_\Gamma\asymp\mu_\Gamma$.
Pushing forward by $\widetilde\Phi^n$ and using
$\widetilde\Phi^n\circ\Psi_\psi=\Psi_\psi\circ\Phi^n$ gives
\[
 \mu_n^{\widetilde\Phi}\asymp(\Psi_\psi)_*\mu_n^\Phi,\qquad
 \|\mathfrak L_{n,\Psi_\psi(E)}^{\widetilde\Phi}f\|^2
 \asymp\int_E|\widehat{f\circ\psi}|^2\,\dd\mu_n^\Phi
 =\|\mathfrak L_{n,E}^\Phi C_\psi f\|^2\quad(f\in H^\infty).
\]
The constants are uniform in $n$ and $E$. By density and bounded
invertibility of $C_\psi$,
\[
 \|\mathfrak L_{n,\Psi_\psi(E)}^{\widetilde\Phi}\|
 \asymp\|\mathfrak L_{n,E}^\Phi C_\psi\|\asymp\|\mathfrak L_{n,E}^\Phi\|.
\]
Taking $n$th roots and upper limits, then using that $\Psi_\psi$
is a homeomorphism in \eqref{16}, gives
\[
 \mathcal A_{\widetilde\Phi}(\Psi_\psi(E))=\mathcal A_\Phi(E),\qquad
 \kappa_{\widetilde\Phi}\circ\Psi_\psi=\kappa_\Phi .
\]
Hence $r_{\widetilde\Phi}=r_\Phi$ by \eqref{4}.

We next show that $\Psi_\psi(E_{\Phi,\pm})=E_{\widetilde\Phi,\pm}$.
If $\tau\in\D$, then $e^{-\pi/2}<|\widehat g_\tau|<e^{\pi/2}$ on
$\Max$, and likewise for $\widetilde\tau$, so all four sets are empty.

Suppose $\tau\in\T$. For any net $z_\nu\to m\in\Fix(\Phi)$,
put $w_\nu=\chi_\tau(z_\nu)$. By \eqref{18},
$1-\bar\tau z_\nu=2/(1+w_\nu)$, so
$\log|g_\tau(z_\nu)|=\arg(1+w_\nu)$. Continuity of $\widehat g_\tau$ gives
\begin{equation}\label{42}
 m\in E_{\Phi,\pm}
 \quad\Longleftrightarrow\quad
 \frac{\pm\Im w_\nu}{1+\Re w_\nu}\longrightarrow+\infty .
\end{equation}
The M\"obius automorphism $\chi_{\widetilde\tau}\circ\psi\circ\chi_\tau^{-1}$
of $\Hp$ fixes $\infty$, so
\begin{equation}\label{43}
 \chi_{\widetilde\tau}\circ\psi=a\chi_\tau+\ii b,
 \qquad a>0,\quad b\in\R .
\end{equation}
Since $1+a\Re w_\nu\asymp1+\Re w_\nu$ and
$\psi(z_\nu)\to\Psi_\psi(m)$, \eqref{42} gives
\[
 m\in E_{\Phi,\pm}
 \quad\Longleftrightarrow\quad
 \frac{\pm(a\Im w_\nu+b)}{1+a\Re w_\nu}\longrightarrow+\infty
 \quad\Longleftrightarrow\quad
 \Psi_\psi(m)\in E_{\widetilde\Phi,\pm}.
\]

In both cases the map $I\mapsto\widetilde I=I\circ\psi^{-1}$
is a bijection from $\mathcal I_\tau$ onto $\mathcal I_{\widetilde\tau}$, and
\[
 \frac{\widetilde I(\widetilde\varphi(\psi(z)))}{\widetilde I(\psi(z))}
 =\frac{I(\varphi(z))}{I(z)}\qquad(z\ne\tau).
\]
Thus the change of variables $(z_\nu,I_\nu)\mapsto
(\psi(z_\nu),I_\nu\circ\psi^{-1})$ in \eqref{5} gives
$\Sigma_{\widetilde\Phi}=\Sigma_\Phi$ and
$\Sigma_{\widetilde\Phi}^{\rm e}=\Sigma_\Phi^{\rm e}$.

For parabolic symbols, \eqref{32} and
\eqref{43} give $\Delta_{\widetilde\varphi}\circ\psi
=a\Delta_\varphi$. Since $a>0$, the arguments agree on $\D$.
By Lemma~\ref{31} and density,
$\vartheta_{\widetilde\varphi}\circ\Psi_\psi=\vartheta_\varphi$ on
$\Max$. Now use \eqref{7}.
\end{proof}

\begin{remark}
By Lemma~\ref{41}, we may assume $\tau=0$ in the
elliptic case and $\tau=1$ in the hyperbolic and parabolic cases.
\end{remark}

\subsection{Inverse fibers and Fredholmness}

For nonconstant $\phi\in\Hol(\D,\D)$, the Nevanlinna counting function is
\begin{equation}\label{44}
 N_\phi(z)=\sum_{\phi(v)=z}\log\frac{1}{|v|},
 \qquad z\in\D .
\end{equation}
Preimages are counted with multiplicity. An empty sum is zero,
and $N_\phi(\phi(0))=+\infty$.

For $a\in\D$, the involution $\psi_a$ takes the preimages of $z$
under $\phi$ to those under $\phi\circ\psi_a$, preserving multiplicities.
Since $|\psi_a(v)|=d_{\mathrm{ph}}(a,v)$, Littlewood's inequality for
$\phi\circ\psi_a$ \cite[Section~2.6, equation~(8)]{shapiro-inner} gives
\begin{equation}\label{45}
 \sum_{\phi(v)=z}\log\frac1{d_{\mathrm{ph}}(a,v)}
 \le\log\frac1{d_{\mathrm{ph}}(\phi(a),z)}
 \qquad(a\in\D,\ z\ne\phi(a)).
\end{equation}

For $z\in\D$ and $0<r<1$ with
\[
 \psi_z(\{|\zeta|\le r\})
 =\{v\in\D:d_{\mathrm{ph}}(z,v)\le r\}
 \subset\D\setminus\{\phi(0)\},
\]
the subharmonic approximation in
\cite[proof of Theorem~4.6, p.~391]{shapiro-essential}
and monotone convergence give
\begin{equation}\label{46}
 N_\phi(z)=(N_\phi\circ\psi_z)(0)
 \le \int_\T N_\phi(\psi_z(r\xi))\,\dd\mu_\T(\xi).
\end{equation}

For nonconstant $\phi\in\Hol(\D,\D)$ and $u\in\D$,
the zeros of $\phi-u$ satisfy the Blaschke condition because
$\phi-u\in H^\infty$ and $\phi-u\not\equiv0$. Their Blaschke product is
\cite[Chapter~II, Theorems~2.1 and~2.2]{garnett}
\begin{equation}\label{47}
 B_{\phi,u}(z)=z^{\operatorname{ord}_0(\phi-u)}
  \prod_{\substack{\phi(v)=u\\v\ne0}}\frac{\bar v}{|v|}\,\psi_v(z).
\end{equation}
The product counts the nonzero preimages with multiplicity.
The order at zero is $0$ if $\phi(0)\ne u$, and an empty product is $1$.
Since $B_{\phi,u}$ in \eqref{47} is inner,
$\|B_{\phi,u}f\|_2=\|f\|_2$ for every $f\in H^2$. Hence
$B_{\phi,u}H^2$ is closed
\cite[Section~1, discussion of Beurling's theorem]{liang-partington}.

\begin{lemma}\label{48}
Let $\phi\in\Hol(\D,\D)$ be nonconstant. For $u\in\D$, let
$P_{B_{\phi,u}}$ denote the orthogonal projection of $H^2$ onto
$(B_{\phi,u}H^2)^\perp$.
Then, for $f\in H^2$,
\begin{equation}\label{49}
 P_{B_{\phi,u}} C_\phi f=f(u)\,P_{B_{\phi,u}}1 .
\end{equation}
Moreover, $P_{B_{\phi,u}}1=1-\overline{B_{\phi,u}(0)}B_{\phi,u}$ and
\[
 \begin{aligned}
 \qquad \|P_{B_{\phi,u}}1\|_\infty&\le2,\ \ 
 \|P_{B_{\phi,u}}1\|_2^2&=1-{e}^{-2{N}_{\phi}(u)},\ \ 
  \|{P}_{{B}_{\phi,u}} {C}_{\phi}{\|}^{2}
 =\frac{\|{P}_{{B}_{\phi,u}}1{\|}_{2}^{2}}{1-|u{|}^{2}}.
 \end{aligned}
\]
\end{lemma}

\begin{proof}
For $f\in H^2$, let $g$ be the holomorphic extension of
$(f(w)-f(u))/(w-u)$ at $u$. Since $C_\phi$ is bounded,
\begin{equation}\label{50}
 G:=C_\phi f-f(u)=(\phi-u)(g\circ\phi)\in H^2.
\end{equation}
If $G\not\equiv0$, \eqref{50} shows that each zero of
$\phi-u$ is a zero of $G$ of at least the same multiplicity. Thus
$B_{\phi,u}$ divides the Blaschke factor of $G$. By F.~Riesz's theorem
\cite[Chapter~II, Theorem~2.3]{garnett}, removing that factor and
multiplying back the complementary subproduct gives $G/B_{\phi,u}\in H^2$.
Thus $P_{B_{\phi,u}}G=0$, also trivially when $G=0$. This proves \eqref{49}.

For $h\in H^2$, the reproducing property of $k_0=1$ in
\eqref{23} and the isometry $f\mapsto B_{\phi,u}f$ give
\[
 \langle B_{\phi,u}h,1-\overline{B_{\phi,u}(0)}B_{\phi,u}\rangle
 =B_{\phi,u}(0)h(0)-B_{\phi,u}(0)h(0)=0 .
\]
Hence $P_{B_{\phi,u}}1=1-\overline{B_{\phi,u}(0)}B_{\phi,u}$.
By orthogonality and \eqref{47},
\[
 \begin{aligned}
 \|P_{B_{\phi,u}}1\|_2^2
 &=\langle P_{B_{\phi,u}}1,1\rangle=1-|B_{\phi,u}(0)|^2=1-\prod_{\phi(v)=u}|v|^2=1-e^{-2N_\phi(u)}.
 \end{aligned}
\]
Since $\|B_{\phi,u}\|_\infty=1$, we have $\|P_{B_{\phi,u}}1\|_\infty\le2$.
The identity $P_{B_{\phi,u}} C_\phi f=\langle f,k_u\rangle\,P_{B_{\phi,u}}1$
and \eqref{23} give
\[
 \|P_{B_{\phi,u}} C_\phi\|=\|k_u\|_2\|P_{B_{\phi,u}}1\|_2
 =\frac{\|P_{B_{\phi,u}}1\|_2}{\sqrt{1-|u|^2}}.
\]
\end{proof}

\begin{lemma}\label{51}
Let $\phi\in\Hol(\D,\D)$ be nonconstant, let $u\in\D$, and let
$0<h<\min\{1/4,d_{\mathrm{ph}}(u,\phi(0))\}$. For every integer $k\ge1$,
there exist $u_1,\ldots,u_k\in\D$ such that
\begin{equation}\label{52}
 d_{\mathrm{ph}}(u,u_j)<h\quad(1\le j\le k),\qquad
 d_{\mathrm{ph}}(u_j,u_\ell)\ge\frac{h}{(k+1)(1+h^2)}
 \quad(j\ne\ell)
\end{equation}
and
\begin{equation}\label{53}
 \frac{1-e^{-2N_\phi(u)}}{1-|u|^2}
 \le\frac{1+h}{1-h}\min_{1\le j\le k}\|P_{B_{\phi,u_j}}C_\phi\|^2.
\end{equation}
\end{lemma}

\begin{proof}
Set $r_j=jh/(k+1)$ for $1\le j\le k$. Since
$r_j<d_{\mathrm{ph}}(u,\phi(0))$, \eqref{46} gives
\[
 N_\phi(u)\le\int_\T N_\phi(\psi_u(r_j\xi))\,\dd\mu_\T(\xi).
\]
Choose $\xi_j\in\T$ so that $u_j=\psi_u(r_j\xi_j)$ satisfies
$N_\phi(u_j)\ge N_\phi(u)$. By M\"obius invariance,
$d_{\mathrm{ph}}(u,u_j)=r_j<h$ and, for $j\ne\ell$,
\[
 d_{\mathrm{ph}}(u_j,u_\ell)
 =\frac{|r_j\xi_j-r_\ell\xi_\ell|}{|1-r_j r_\ell\xi_j\overline{\xi_\ell}|}
 \ge\frac{|r_j-r_\ell|}{1+r_j r_\ell}
 \ge\frac{h}{(k+1)(1+h^2)}.
\]
Since
\[
 \frac{1-|u_j|^2}{1-|u|^2}
 =\frac{1-r_j^2}{|1-\bar u r_j\xi_j|^2}\le\frac{1+h}{1-h},
\]
Lemma~\ref{48} gives
\[
 \frac{1-e^{-2N_\phi(u)}}{1-|u|^2}
 \le\frac{1-|u_j|^2}{1-|u|^2}\|P_{B_{\phi,u_j}}C_\phi\|^2
 \le\frac{1+h}{1-h}\|P_{B_{\phi,u_j}}C_\phi\|^2
\]
for each $j$.
\end{proof}

\begin{lemma}\label{54}
Let $\phi\in\Hol(\D,\D)$ be nonconstant and let $\phi_n$ denote its
$n$th iterate for $n\ge1$. For $u\in\phi_n(\D)$ and $\lambda\in\mathbb C$, set
\[
 h=\frac{\sqrt{1-|u|^2}}{\|P_{B_{\phi_n,u}}1\|_2^2}\,P_{B_{\phi_n,u}}1,\qquad
 g=\sum_{j=0}^n\bar\lambda^{\,n-j}(C_\phi^*)^j h.
\]
Then $(C_\phi^*)^n h=e_u$, $\|h\|_2=\|P_{B_{\phi_n,u}} C_\phi^n\|^{-1}$, and
\begin{equation}\label{55}
 (C_\phi^*-\bar\lambda\id_{H^2})g=C_\phi^* e_u-\bar\lambda^{\,n+1}h.
\end{equation}
If $f\in H^2$ and $P_{B_{\phi_n,u}} C_\phi^j f=0$ for $0\le j<n$, then
\begin{equation}\label{56}
 \langle f,g\rangle=\langle f,e_u\rangle=\sqrt{1-|u|^2}\,f(u).
\end{equation}
\end{lemma}

\begin{proof}
Lemma~\ref{48} gives $P_{B_{\phi_n,u}}1\ne0$ and the formula
for $\|h\|_2$. For $f\in H^2$, \eqref{49} and
\eqref{23} give
\[
 \langle f,(C_\phi^*)^n h\rangle
 =\langle P_{B_{\phi_n,u}} C_\phi^n f,h\rangle
 =\sqrt{1-|u|^2}\,f(u)=\langle f,e_u\rangle .
\]
The terms with $1\le j\le n$ cancel in
$(C_\phi^*-\bar\lambda\id_{H^2})g$, giving \eqref{55}.
In $\langle f,g\rangle$, the terms with $j<n$ vanish because
$h\perp B_{\phi_n,u}H^2$ and $P_{B_{\phi_n,u}} C_\phi^j f=0$.
The term with $j=n$ gives
\eqref{56}.
\end{proof}

For a bounded operator $A$ on a Hilbert space $\mathcal H$ and a closed
$A$-invariant subspace $\mathcal E$, let
\[
 \widetilde{A}_{\mathcal E}\colon\mathcal H/\mathcal E\longrightarrow\mathcal H/\mathcal E,\qquad
 \widetilde{A}_{\mathcal E}[f]=[Af],\qquad [f]=f+\mathcal E\quad(f\in\mathcal H).
\]
This quotient operator is well defined since $A\mathcal E\subseteq\mathcal E$.

\begin{lemma}\label{57}
Let $A$ be a bounded operator on $\mathcal H$ with closed range of finite
codimension. There exists a constant $C_A>0$ such that every closed
$A$-invariant subspace $\mathcal E$ with
$\dim\ker\widetilde{A}_{\mathcal E}<\infty$ contains a closed subspace
$\mathcal E_0$ satisfying
\[
 \begin{gathered}
 \operatorname{codim}_{\mathcal E}\mathcal E_0
 \le\operatorname{codim}_{\mathcal H}\operatorname{Ran}A
    +\dim\ker\widetilde{A}_{\mathcal E},\\
 \forall f\in\mathcal E_0\quad\exists\,g\in\mathcal E
 \quad\text{such that}\quad Ag=f,\qquad \|g\|\le C_A\|f\|.
 \end{gathered}
\]
\end{lemma}

\begin{proof}
Since $\operatorname{Ran}A$ is closed, the restriction of $A$ to
$(\ker A)^\perp$ has a bounded inverse $R$ on $\operatorname{Ran}A$.
For $f\in \mathcal E\cap\operatorname{Ran}A$,
\[
 \widetilde{A}_{\mathcal E}[Rf]=[ARf]=[f]=0,\qquad
 \|[Rf]\|_{\mathcal H/\mathcal E}\le\|Rf\|\le\|R\|\,\|f\|.
\]
Thus $f\mapsto[Rf]$ is a bounded linear map into
$\ker\widetilde{A}_{\mathcal E}$. Its kernel
$\mathcal E_0=\{f\in \mathcal E\cap\operatorname{Ran}A:Rf\in \mathcal E\}$ is closed and
has codimension at most $\dim\ker\widetilde{A}_{\mathcal E}$ in $\mathcal E\cap\operatorname{Ran}A$.
The quotient map $\mathcal E\to\mathcal H/\operatorname{Ran}A$ has
kernel $\mathcal E\cap\operatorname{Ran}A$, so
\[
 \begin{aligned}
 \operatorname{codim}_{\mathcal E} \mathcal E_0
 &=\operatorname{codim}_{\mathcal E}(\mathcal E\cap\operatorname{Ran}A)
   +\operatorname{codim}_{\mathcal E\cap\operatorname{Ran}A}\mathcal E_0\\
 &\le\operatorname{codim}_{\mathcal H}\operatorname{Ran}A+\dim\ker\widetilde{A}_{\mathcal E}.
 \end{aligned}
\]
For $f\in \mathcal E_0$, take $g=Rf\in \mathcal E$. Then $Ag=f$ and
$\|g\|\le\|R\|\|f\|$, so one can take $C_A=\max\{1,\|R\|\}$.
\end{proof}

Let $\mathcal E$ be a closed subspace of $H^2$ and let
$\phi\in\Hol(\D,\D)$ be nonconstant. For $n\ge1$, write $\phi_n$ for
the $n$th iterate of $\phi$.
Given $k\ge1$ and distinct $u_1,\ldots,u_k\in\D$, define for $1\le i\le k$
\[
 Z_{n,i}^{\mathcal E}=\left\{f\in\mathcal E:
 \begin{aligned}
 f(u_\ell)&=0 &&(1\le\ell\le k,\ \ell\ne i),\\
 P_{B_{\phi_n,u_\ell}}C_\phi^j f&=0 &&(1\le\ell\le k,\ 0\le j<n)
 \end{aligned}
 \right\}.
\]
Each $Z_{n,i}^{\mathcal E}$ is closed since point evaluations and the
operators $P_{B_{\phi_n,u_\ell}}C_\phi^j$ are bounded.
Let $P_{\mathcal E}$ and $P_{Z_{n,i}^{\mathcal E}}$ denote the orthogonal
projections of $H^2$ onto $\mathcal E$ and $Z_{n,i}^{\mathcal E}$,
respectively. Write $\|\cdot\|$ for the operator norm on $H^2$.
For $C>0$, set
\begin{equation}\label{58}
 b_{n,i}^{\mathcal E}(C)=\|P_{B_{\phi_n,u_i}}C_\phi^n\|
 \left(\|P_{Z_{n,i}^{\mathcal E}}e_{u_i}\|_2-C\|P_{\mathcal E} C_\phi^*e_{u_i}\|_2\right).
\end{equation}
We suppress the dependence on $u_1,\ldots,u_k$ in the notation.

\begin{lemma}\label{59}
Let $\phi\in\Hol(\D,\D)$ be nonconstant and let $\lambda\in\mathbb C$.
Suppose $A=\lambda\id_{H^2}-C_\phi$ has closed range of finite codimension
and $\mathfrak E$ is a family of closed $A$-invariant subspaces of $H^2$
such that
\[
 \sup_{\mathcal E\in\mathfrak E}\dim\ker\widetilde{A}_{\mathcal E}<\infty .
\]
With $C_A$ as in Lemma~\ref{57}, there exists an
integer $k\ge1$ such that
for every $n\ge1$, every $\mathcal E\in\mathfrak E$, and all distinct
$u_1,\ldots,u_k\in\D$, the quantities in \eqref{58}
satisfy
\begin{equation}\label{60}
 \min_{1\le i\le k}b_{n,i}^{\mathcal E}(kC_A)\le kC_A|\lambda|^{n+1}.
\end{equation}
\end{lemma}

\begin{proof}
Set
\(
 k=1+\operatorname{codim}\operatorname{Ran}A
       +\sup_{\mathcal E\in\mathfrak E}\dim\ker\widetilde{A}_{\mathcal E}.
\)
For each $\mathcal E\in\mathfrak E$, Lemma~\ref{57} gives
a subspace $\mathcal E_0\subseteq \mathcal E$
of codimension $<k$ in $\mathcal E$ on which $AG=h$ has solutions $G\in \mathcal E$
with $\|G\|_2\le C_A\|h\|_2$, uniformly in $\mathcal E\in\mathfrak E$.
Put $T_{\mathcal E}=C_\phi|_{\mathcal E}$. For $h\in\mathcal E_0$,
pairing $AG=h$ with $h$ gives
\[
 \|h\|_2^2
 =\langle AG,h\rangle
 =\langle G,(\bar\lambda\id_{\mathcal E}-T_{\mathcal E}^*)h\rangle
 \le C_A\|h\|_2\,\|(T_{\mathcal E}^*-\bar\lambda\id_{\mathcal E})h\|_2 .
\]
Dividing by $C_A\|h\|_2$ for $h\ne0$ gives
\begin{equation}\label{61}
 C_A^{-1}\|h\|_2\le\|(T_{\mathcal E}^*-\bar\lambda\id_{\mathcal E})h\|_2
 \qquad(h\in\mathcal E_0).
\end{equation}

Fix $n\ge1$, $\mathcal E\in\mathfrak E$, and distinct $u_1,\ldots,u_k\in\D$.
We may assume $b_{n,i}^{\mathcal E}(kC_A)>0$ for all $i$, since
otherwise \eqref{60} is immediate. In particular,
$u_i\in\phi_n(\D)$, as an empty fiber would give $B_{\phi_n,u_i}=1$
and $P_{B_{\phi_n,u_i}}=0$.
Let $h_i,g_i$ be as in
Lemma~\ref{54} with $u=u_i$ and put $\Xi_i=P_{\mathcal E} g_i$.
Invariance gives $T_{\mathcal E}^*P_{\mathcal E}=P_{\mathcal E}C_\phi^*$
by testing against vectors in $\mathcal E$. Thus \eqref{55} gives
\begin{equation}\label{62}
 (T_{\mathcal E}^*-\bar\lambda\id_{\mathcal E})\Xi_i=P_{\mathcal E} C_\phi^*e_{u_i} -\bar\lambda^{\,n+1}P_{\mathcal E} h_i.
\end{equation}
For $f\in Z_{n,j}^{\mathcal E}$, we have $P_{\mathcal E}f=f$ and
$P_{B_{\phi_n,u_i}}C_\phi^r f=0$ for $0\le r<n$ and every $i$.
Since $f(u_i)=0$ for $i\ne j$, \eqref{56} gives
\[
 \begin{aligned}
 \langle f,\Xi_i\rangle
 &=\langle {P}_{\mathcal E}f,{g}_{i}\rangle
  =\langle f,{g}_{i}\rangle
  =\sqrt{1-|{u}_{i}{|}^{2}}\,f({u}_{i}) ={\delta}_{ij}\langle f,{e}_{{u}_{j}}\rangle .
 \end{aligned}
\]
Thus $\Xi_i-\delta_{ij}e_{u_j}\in(Z_{n,j}^{\mathcal E})^\perp$, so
\[
 P_{Z_{n,j}^{\mathcal E}}\Xi_i=\delta_{ij}P_{Z_{n,j}^{\mathcal E}}e_{u_j}.
\]
Set $S=\operatorname{span}\{\Xi_1,\ldots,\Xi_k\}\subseteq\mathcal E$. Since $b_{n,j}^{\mathcal E}(kC_A)>0$, \eqref{58}
gives $\|P_{Z_{n,j}^{\mathcal E}}e_{u_j}\|_2>0$ for every $j$.
Hence $\Xi_1,\ldots,\Xi_k$
are linearly independent and $\dim S=k$. Thus
\[
 \dim(S\cap\mathcal E_0)
 \ge k-\operatorname{codim}_{\mathcal E}\mathcal E_0>0 .
\]
Take $0\ne h=\sum_{i=1}^k t_i\Xi_i\in S\cap\mathcal E_0$.
For $1\le i\le k$, orthogonal projection onto $Z_{n,i}^{\mathcal E}$ gives
\begin{equation}\label{63}
 \begin{aligned}
 P_{Z_{n,i}^{\mathcal E}}h
 =\sum_{j=1}^k t_j P_{Z_{n,i}^{\mathcal E}}\Xi_j
  =t_i P_{Z_{n,i}^{\mathcal E}}e_{u_i},\ \ 
 |t_i|
 =\frac{\|P_{Z_{n,i}^{\mathcal E}}h\|_2}
        {\|P_{Z_{n,i}^{\mathcal E}}e_{u_i}\|_2}
 \le\frac{\|h\|_2}{\|P_{Z_{n,i}^{\mathcal E}}e_{u_i}\|_2}.
 \end{aligned}
\end{equation}
By \eqref{61}, \eqref{62}
and \eqref{63},
\[
 \begin{aligned}
 C_A^{-1}\|h\|_2
 &\le\|(T_{\mathcal E}^*-\bar\lambda\id_{\mathcal E})h\|_2
 \le\sum_{i=1}^k |t_i|\,
 \|P_{\mathcal E}C_\phi^*e_{u_i}-\bar\lambda^{\,n+1}P_{\mathcal E}h_i\|_2\\
 &\le k\|h\|_2\max_{1\le i\le k}
 \frac{\|P_{\mathcal E}C_\phi^*e_{u_i}-\bar\lambda^{\,n+1}P_{\mathcal E}h_i\|_2}
      {\|P_{Z_{n,i}^{\mathcal E}}e_{u_i}\|_2}.
 \end{aligned}
\]
Choose $i$ attaining this maximum and cancel $\|h\|_2>0$.
The triangle inequality and $\|h_i\|_2=\|P_{B_{\phi_n,u_i}}C_\phi^n\|^{-1}$
from Lemma~\ref{54} give
\[
 \|P_{Z_{n,i}^{\mathcal E}}e_{u_i}\|_2
 \le kC_A\left(\|P_{\mathcal E}C_\phi^*e_{u_i}\|_2+
             \frac{|\lambda|^{n+1}}{\|P_{B_{\phi_n,u_i}}C_\phi^n\|}\right).
\]
By \eqref{58} with $C=kC_A$,
\[
 \begin{aligned}
 \min_{1\le j\le k}b_{n,j}^{\mathcal E}(kC_A)
 &\le b_{n,i}^{\mathcal E}(kC_A)=\|P_{B_{\phi_n,u_i}}C_\phi^n\|
   \left(\|P_{Z_{n,i}^{\mathcal E}}e_{u_i}\|_2
         -kC_A\|P_{\mathcal E}C_\phi^*e_{u_i}\|_2\right)\le kC_A|\lambda|^{n+1}.
 \end{aligned}
\]
\end{proof}

For $b\in H^\infty$, let $M_b$ be the bounded operator on $H^2$ given by
$M_b f=bf$. Let $I$ be inner, so $M_I$ is an isometry with range $IH^2$.
If $I\circ\varphi=Ia$ for some $a\in H^\infty$, then
\begin{equation}\label{64}
 C_\varphi M_I=M_I M_a C_\varphi .
\end{equation}
Thus $IH^2$ is invariant under $C_\varphi$, and $M_I:H^2\to IH^2$
identifies $M_aC_\varphi$ with $C_\varphi|_{IH^2}$.

\begin{lemma}\label{65}
Let $\varphi\in\Hol(\D,\D)$ be nonconstant, let $I$ be inner, and set
$\mathcal E=IH^2$. For integers $n,k\ge1$ and distinct points
$u_1,\ldots,u_k\in\D$, take $\phi=\varphi$ in the definition of
$Z_{n,i}^{\mathcal E}$ preceding Lemma~\ref{59}.
Then for each $1\le i\le k$,
\begin{equation}\label{66}
 \|P_{Z_{n,i}^{\mathcal E}}e_{u_i}\|_2
 \ge |I(u_i)|\prod_{\ell\ne i}d_{\mathrm{ph}}(u_i,u_\ell)
          \prod_{j=1}^n\prod_{\ell=1}^k d_{\mathrm{ph}}(\varphi_j(u_i),u_\ell)
\end{equation}
and
\begin{equation}\label{67}
 \|P_{IH^2}C_\varphi^*e_{u_i}\|_2
 = |I(\varphi(u_i))|\,\|C_\varphi^*e_{u_i}\|_2
 \le\|C_\varphi\|\,|I(\varphi(u_i))|.
\end{equation}
\end{lemma}

\begin{proof}
To prove \eqref{66}, take
\[
 f=I e_{u_i}\prod_{\ell\ne i}\psi_{u_\ell}
  \prod_{r=1}^n\prod_{\ell=1}^k(\psi_{u_\ell}\circ\varphi_r).
\]
Then $f\in IH^2\cap H^\infty$, $\|f\|_2\le1$, and $f(u_\ell)=0$ for $\ell\ne i$.
For $0\le j<n$, the factor $\psi_{u_\ell}\circ\varphi_{n-j}$ gives
\[
 C_\varphi^j f\in(\psi_{u_\ell}\circ\varphi_n)H^\infty
 \subseteq B_{\varphi_n,u_\ell}H^2=\ker P_{B_{\varphi_n,u_\ell}} .
\]
Here the inclusion follows from \eqref{49} and
$\psi_{u_\ell}(u_\ell)=0$. Thus $f\in Z_{n,i}^{\mathcal E}$, and
\[
 \|P_{Z_{n,i}^{\mathcal E}}e_{u_i}\|_2
 \ge|\langle f,e_{u_i}\rangle|=\sqrt{1-|u_i|^2}\,|f(u_i)|.
\]
Evaluating the product gives \eqref{66}.

By \eqref{23},
$M_I^* C_\varphi^*e_{u_i}=\overline{I(\varphi(u_i))}\,C_\varphi^*e_{u_i}$.
Since $P_{IH^2}=M_IM_I^*$ and $M_I$ is isometric, taking norms gives
\eqref{67}.
\end{proof}

\subsection{Estimates at fixed characters}

For $\Omega\in\{\D,\Hp\}$, write $\mathfrak M(H^\infty(\Omega))$
for the maximal ideal space of $H^\infty(\Omega)$. Each
$\phi\in\Hol(\Omega,\Omega)$ induces the self-map $\Psi_\phi$ of
$\mathfrak M(H^\infty(\Omega))$ given by $\Psi_\phi(m)(f)=m(f\circ\phi)$.
For either domain, $z\to m$ means that $f(z)\to m(f)$ for every
$f\in H^\infty(\Omega)$.

\begin{lemma}\label{68}
Let $\Omega\in\{\D,\Hp\}$, $\phi\in\Hol(\Omega,\Omega)$, and
$m\in\Fix(\Psi_\phi)$.
If $f\in\Hol(\Omega)$ and $\Re f>0$, then
\[
 \frac{f(\phi(z))}{f(z)}\longrightarrow1\qquad(z\to m).
\]
Every bounded harmonic function $g$ on $\Omega$ also satisfies
$g(\phi(z))-g(z)\to0$ as $z\to m$.
\end{lemma}

\begin{proof}
Let $(z_\alpha)$ be a net in $\Omega$ with $z_\alpha\to m$. Consider any
subnet, again denoted by $(z_\alpha)$, along which
$f(\phi(z_\alpha))/f(z_\alpha)\to d$ in the Riemann sphere.
Write $\Delta=\log(f\circ\phi)-\log f$ using the principal logarithm.
For real $s$, $e^{\ii s\log f}$ and its reciprocal are bounded because
$|\arg f|<\pi/2$. Fixedness gives
\[
 e^{\ii s\Delta(z_\alpha)}
 \longrightarrow\frac{m((e^{\ii s\log f})\circ\phi)}{m(e^{\ii s\log f})}=1 .
\]
Taking moduli at $s=1$ yields $\Im\Delta(z_\alpha)\to0$.
If $0<|d|<\infty$, then $\Re\Delta(z_\alpha)\to\log|d|$, so
$e^{\ii s\log|d|}=1$ for every $s$. Hence $\Delta(z_\alpha)\to0$ and $d=1$.

Suppose now that $d=\infty$. Fix $z_*\in\Omega$, and write $\phi_0=\id$
and $\phi_{j+1}=\phi\circ\phi_j$. By Schwarz--Pick,
\[
 d_{\mathrm h}(z_*,\phi_j(z_*))
 \le\sum_{\ell=0}^{j-1}d_{\mathrm h}(\phi_\ell(z_*),\phi_{\ell+1}(z_*))
 \le j\,d_{\mathrm h}(z_*,\phi(z_*)).
\]
For $z\in\Omega$, we apply
\eqref{30} with $v=f(z)$ and $w=f(\phi_j(z))$.
Schwarz--Pick and the triangle inequality then give
\begin{equation}\label{69}
 \begin{aligned}
  \big|\log|f(\phi_j(z))|-\log|f(z)|\big|
  &\le d_{\mathrm h}(f(z),f(\phi_j(z)))\le d_{\mathrm h}(z,\phi_j(z))\\
  &\le d_{\mathrm h}(z,z_*)+d_{\mathrm h}(z_*,\phi_j(z_*))
       +d_{\mathrm h}(\phi_j(z_*),\phi_j(z))\\
  &\le 2d_{\mathrm h}(z,z_*)+j\,d_{\mathrm h}(z_*,\phi(z_*)) .
 \end{aligned}
\end{equation}
Choose $0<t<e^{-d_{\mathrm h}(z_*,\phi(z_*))}$. By
\eqref{69},
\[
 t^j|f(\phi_j(z))|^{1/2}
 \le |f(z)|^{1/2}e^{d_{\mathrm h}(z,z_*)}
      \bigl(t e^{d_{\mathrm h}(z_*,\phi(z_*))/2}\bigr)^j.
\]
Thus the following series of principal square roots converges locally
uniformly on $\Omega$ and defines a holomorphic function
\[
 L(z)=\sum_{j=0}^\infty t^j\sqrt{f(\phi_j(z))}.
\]
Each square root has argument in $(-\pi/4,\pi/4)$. Keeping the term
$j=1$ in the real part and shifting the index in $tL\circ\phi$ give
\[
 \Re L\ge t\Re\sqrt{f\circ\phi}\ge t|f\circ\phi|^{1/2}/\sqrt2,\qquad
 tL\circ\phi=\sum_{j=1}^\infty t^j\sqrt{f\circ\phi_j}=L-\sqrt f .
\]
Since $d=\infty$, we obtain
\[
 \left|\frac{\sqrt{f(z_\alpha)}}{L(z_\alpha)}\right|
 \le\frac{\sqrt2}{t}\left|\frac{f(z_\alpha)}{f(\phi(z_\alpha))}\right|^{1/2}\to0,
 \qquad \frac{L(\phi(z_\alpha))}{L(z_\alpha)}\to1/t>1.
\]
This contradicts the finite nonzero case applied to $L$. Replacing
$f$ by $1/f$ excludes $d=0$. Compactness of the sphere now gives
the asserted limit along the original net.

For real bounded harmonic $g$, choose $J\in\Hol(\Omega)$ with $\Re J=g$.
Since $e^{\pm J}$ are bounded, fixedness again gives
\[
 g(\phi(z))-g(z)=\log\left|\frac{e^{J(\phi(z))}}{e^{J(z)}}\right|
 \longrightarrow\log\left|\frac{m(e^J\circ\phi)}{m(e^J)}\right|=0 .
\]
For complex $g$, apply this argument to $\Re g$ and $\Im g$.
\end{proof}

For a disk or half-plane $\Omega$, write $s_{\partial\Omega}$ for
arc length measure on $\partial\Omega$. For bounded harmonic $g$
on $\Omega$, its nontangential boundary values $g^*$ exist
$s_{\partial\Omega}$-almost everywhere \cite[Chapters~I--II]{garnett}.
The harmonic measure $\eta_a^\Omega$ at $a\in\Omega$ is the
probability measure on $\partial\Omega$ in the Poisson formula
$g(a)=\int_{\partial\Omega}g^*\,\dd\eta_a^\Omega$. It is given by
\begin{equation}\label{70}
 \dd\eta_a^\Omega(\xi)=
 \begin{cases}
  \displaystyle\frac{R^2-|a-b|^2}{2\pi R|\xi-a|^2}\,
       \dd s_{\partial\Omega}(\xi),
       & \Omega=\{z:|z-b|<R\},\\[6pt]
  \displaystyle\frac{\dist(a,\partial\Omega)}{\pi|\xi-a|^2}\,
       \dd s_{\partial\Omega}(\xi),
       & \Omega\text{ is a half-plane}.
 \end{cases}
\end{equation}
For $\Omega=\D$, taking $b=0$, $R=1$ and
$\dd s_{\partial\D}=2\pi\,\dd\mu_\T$ gives
\[
 \dd\eta_a^\D(\xi)=\frac{1-|a|^2}{|\xi-a|^2}\,\dd\mu_\T(\xi)
 \qquad(a\in\D,\ \xi\in\T).
\]

Let $f\in\Hol(\Omega)$ with $\Re f>0$. Its nontangential boundary
values $f^*$ exist and are finite and nonzero almost everywhere
(see \cite[Chapter~II, Theorem~5.3]{garnett}). They satisfy $\Re f^*\ge0$.

For $c>0$, we have
\[
 |f+c|^2=|f|^2+2c\Re f+c^2\ge |f|^2+c^2,
 \qquad \left|\frac{f}{f+c}\right|\le1 .
\]
Since $\Re f^*\ge0$, almost everywhere on $\partial\Omega$ we have
\[
 \Re\frac{f^*}{f^*+c}
 =\frac{|f^*|^2+c\Re f^*}{|f^*+c|^2}
 =\frac12+\frac{|f^*|^2-c^2}{2|f^*+c|^2}
 \ge\frac12\mathbf1_{\{|f^*|\ge c\}} .
\]
The Poisson formula for the bounded harmonic function $\Re(f/(f+c))$ gives
\[
 \tfrac12\eta_a^\Omega\{|f^*|\ge c\}
 \le\int_{\partial\Omega}\Re\frac{f^*}{f^*+c}\,\dd\eta_a^\Omega
 =\Re\frac{f(a)}{f(a)+c}\le\frac{|f(a)|}{c}.
\]
Taking $c=C|f(a)|$ for $C>1$ and then applying the same estimate
to $1/f$ yields
\begin{equation}\label{71}
 \eta_a^\Omega\{|f^*|\ge C|f(a)|\}\le 2/C,\qquad
 \eta_a^\Omega\{|f^*|\le |f(a)|/C\}\le 2/C .
\end{equation}

\begin{lemma}\label{72}
Let $\phi\in\Hol(\D,\D)$ and suppose that
$\phi-\id=I\prod_{\ell=1}^k f_\ell$,
where $k\ge1$, $I$ is inner, and each $f_\ell\in\Hol(\D)$ satisfies
$\Re f_\ell>0$. If $m\in\Fix(\Psi_\phi)$ and $|\widehat I(m)|=1$,
then $d_{\mathrm{ph}}(z,\phi(z))\to0$ as $z\to m$.
\end{lemma}

\begin{proof}
Using the principal logarithm, set
\[
 f=\exp\left(\frac1k\sum_{\ell=1}^k\log f_\ell\right),\qquad
 G=\phi-\id=I\,f^k .
\]
Since $\Re f_\ell>0$ for every $\ell$,
\[
 -\frac{\pi}{2}<\frac1k\sum_{\ell=1}^k\arg f_\ell(z)<\frac{\pi}{2}
 \quad\Longrightarrow\quad \Re f(z)>0\qquad(z\in\D).
\]
If the limit fails, there is a net $(z_\alpha)$ in $\D$ with
$z_\alpha\to m$ and $d_{\mathrm{ph}}(z_\alpha,\phi(z_\alpha))\ge\delta>0$
for every $\alpha$. Since $\Psi_\phi(m)=m$, we have $\phi(z_\alpha)\to m$
and $|G(z_\alpha)|\to|\widehat G(m)|=0$.
Lemma~\ref{68} applied to $f$, together with
$I(z_\alpha),I(\phi(z_\alpha))\to\widehat I(m)\ne0$, gives
\[
 \frac{|G(\phi(z_\alpha))|}{|G(z_\alpha)|}\longrightarrow1 .
\]

Since $d_{\mathrm{ph}}(z_\alpha,\phi(z_\alpha))\ge\delta$,
\eqref{27} gives
\[
 \begin{aligned}
 \max\{1-|z_\alpha|,1-|\phi(z_\alpha)|\}
 &\le |1-\overline{\phi(z_\alpha)}z_\alpha|=\frac{|G(z_\alpha)|}{d_{\mathrm{ph}}(z_\alpha,\phi(z_\alpha))}
 \le\frac{|G(z_\alpha)|}{\delta}.
 \end{aligned}
\]
Thus $|z_\alpha|\to1$. If positive integers $N_\alpha$ satisfy
$N_\alpha|G(z_\alpha)|\to1/2$, then eventually
\[
 \begin{aligned}
 |z_\alpha|^{N_\alpha}
 &\ge e^{-2N_\alpha(1-|z_\alpha|)}
 \ge e^{-2N_\alpha|G(z_\alpha)|/\delta}\ge e^{-2/\delta},\\
 \left|N_\alpha\log\frac{\phi(z_\alpha)}{z_\alpha}\right|
 &=\frac{N_\alpha|G(z_\alpha)|}{|z_\alpha|}(1+o(1))\longrightarrow\tfrac12 .
 \end{aligned}
\]
Here the logarithm is taken near $1$. Since $e^\zeta-1$ is bounded
away from zero on $1/4\le|\zeta|\le3/4$, we obtain
\begin{equation}\label{73}
 |\phi(z_\alpha)^{N_\alpha}-z_\alpha^{N_\alpha}|
 =|z_\alpha|^{N_\alpha}\big|e^{N_\alpha\log(\phi(z_\alpha)/z_\alpha)}-1\big|
 \ge c_\delta>0
\end{equation}
eventually, with $c_\delta$ independent of the choice of $N_\alpha$.

Choose $C>1$ with $16/C<c_\delta$. For either
$w_\alpha=z_\alpha$ or $w_\alpha=\phi(z_\alpha)$, we have $|I(w_\alpha)|\to1$.
Thus $|G^*|=|f^*|^k$ almost everywhere and eventually
$|G(w_\alpha)|\le |f(w_\alpha)|^k\le 2|G(w_\alpha)|$. By \eqref{71},
\begin{equation}\label{74}
 \begin{aligned}
 &\eta_{w_\alpha}^{\D}\left\{|G^*|\notin
 \left[\frac{|G(w_\alpha)|}{2C^k},\,2C^k|G(w_\alpha)|\right]\right\}\le{\eta}_{{w}_{\alpha}}^{\D}\left\{|{f}^{*}|\notin
 [|f({w}_{\alpha})|/C,C|f({w}_{\alpha})|]\right\}\le4/C .
 \end{aligned}
\end{equation}

Lemma~\ref{68} applies to a fixed bounded harmonic function.
Since $N_\alpha$ varies with $\alpha$, we construct a single such function
$g$ approximating $z^{N_\alpha}$ at both $z_\alpha$ and $\phi(z_\alpha)$.
Choose $r>16C^{2k}$.
By compactness of $\R/\mathbb Z$, pass to a subnet, still indexed
by $\alpha$, with $\log_r|G(z_\alpha)|\to\theta$ modulo $1$ for some
$\theta\in[0,1)$.
For $u>0$, set
\[
 s(u)=r^{\theta+j}\quad\text{if}\quad
 r^{\theta+j-1/2}\le u<r^{\theta+j+1/2},\qquad j\in\mathbb Z .
\]
Since $j$ is a nearest integer to $\log_r u-\theta$,
\[
 \left|\log_r\frac{|G(z_\alpha)|}{s(|G(z_\alpha)|)}\right|
 =\operatorname{dist}\bigl(\log_r|G(z_\alpha)|-\theta,\mathbb Z\bigr)
 \longrightarrow0 .
\]
Consequently,
\[
 \frac{|G(w_\alpha)|}{s(|G(z_\alpha)|)}
 =\frac{|G(w_\alpha)|}{|G(z_\alpha)|}
  \frac{|G(z_\alpha)|}{s(|G(z_\alpha)|)}\longrightarrow1 .
\]
For $w_\alpha\in\{z_\alpha,\phi(z_\alpha)\}$ and all sufficiently large
$\alpha$, we have $\tfrac12\le |G(w_\alpha)|/s(|G(z_\alpha)|)\le2$. Thus
\[
\begin{aligned}
 u\in\left[\frac{|G(w_\alpha)|}{2C^k},\,2C^k|G(w_\alpha)|\right]
 &\ \Longrightarrow\ r^{-1/2}<\frac1{4C^k}\le\frac{u}{s(|G(z_\alpha)|)}
      \le4C^k<r^{1/2}\\
 &\ \Longrightarrow\ s(u)=s(|G(z_\alpha)|).
\end{aligned}
\]

Define $g_0\colon\T\to\T$ by
\[
 g_0(\xi)=
 \begin{cases}
  \xi^{\lfloor 1/(2s(|G^*(\xi)|))\rfloor},
    &\text{if }G^*(\xi)\text{ exists and is nonzero},\\
  1,&\text{otherwise}.
 \end{cases}
\]
Since $g_0$ is measurable and $|g_0|=1$, its Poisson integral
\[
 g(w)=\int_\T g_0(\xi)\,\dd\eta_w^\D(\xi)
     =\int_\T \frac{1-|w|^2}{|\xi-w|^2}\,g_0(\xi)\,\dd\mu_\T(\xi)
 \qquad(w\in\D)
\]
is harmonic on $\D$ and satisfies $|g|\le1$. Put
$N_\alpha=\lfloor1/(2s(|G(z_\alpha)|))\rfloor$. Then
\[
 N_\alpha|G(z_\alpha)|
 =\frac{|G(z_\alpha)|}{2s(|G(z_\alpha)|)}+O(|G(z_\alpha)|)\longrightarrow\tfrac12 .
\]
For $w_\alpha\in\{z_\alpha,\phi(z_\alpha)\}$ and all sufficiently large
$\alpha$,
\[
 |G^*(\xi)|\in
 \left[\frac{|G(w_\alpha)|}{2C^k},\,2C^k|G(w_\alpha)|\right]
 \quad\Longrightarrow\quad g_0(\xi)=\xi^{N_\alpha}.
\]
By the Poisson formula for $w\mapsto w^{N_\alpha}$,
$|g_0(\xi)-\xi^{N_\alpha}|\le2$ and \eqref{74},
\begin{equation}\label{75}
 \begin{aligned}
 |g(w_\alpha)-w_\alpha^{N_\alpha}|
 &=\left|\int_{\T}\bigl({g}_{0}(\xi)-{\xi}^{{N}_{\alpha}}\bigr)\dd{\eta}_{{w}_{\alpha}}^{\D}(\xi)\right|\le\int_{\T} |{g}_{0}(\xi)-{\xi}^{{N}_{\alpha}}|\,\dd{\eta}_{{w}_{\alpha}}^{\D}(\xi)
 \le 2\cdot\frac{4}{C}=\frac{8}{C} .
 \end{aligned}
\end{equation}
The triangle inequality, \eqref{75} and
\eqref{73} give
\[
 \begin{aligned}
 |g(\phi(z_\alpha))-g(z_\alpha)|
 &\ge |\phi(z_\alpha)^{N_\alpha}-z_\alpha^{N_\alpha}|\quad -|g(\phi(z_\alpha))-\phi(z_\alpha)^{N_\alpha}|
        -|g(z_\alpha)-z_\alpha^{N_\alpha}|\\
 &\ge |\phi(z_\alpha)^{N_\alpha}-z_\alpha^{N_\alpha}|
   -\frac8C-\frac8C\ge c_\delta-\frac{16}{C}>0 .
 \end{aligned}
\]
This contradicts $g(\phi(z_\alpha))-g(z_\alpha)\to0$ by Lemma~\ref{68}.
\end{proof}

\subsection{Abel multipliers and Fredholmness}

\begin{lemma}\label{76}
Let $\varphi\in\Hol(\D,\D)$ be a nonautomorphism and let $h\in\Hol(\D)$
satisfy $h\circ\varphi=h+1$. For $t\in\R$ with $b_t=e^{\ii th}\in H^\infty$,
we have
\begin{equation}\label{77}
 C_\varphi M_{b_t}=e^{\ii t}M_{b_t}C_\varphi .
\end{equation}
If $e^{\ii t}\ne1$, then $\widehat b_t$ vanishes on $\Fix(\Phi)$.
\end{lemma}

\begin{proof}
Since $b_t\circ\varphi=e^{\ii t}b_t$, \eqref{77} follows.
For $m\in\Fix(\Phi)$,
\[
 m(b_t)=\Phi(m)(b_t)=m(b_t\circ\varphi)=e^{\ii t}m(b_t).
\]
Thus $e^{\ii t}\ne1$ implies $\widehat b_t(m)=m(b_t)=0$.
\end{proof}

\begin{cor}\label{78}
Let $\varphi,h,t,b_t$ be as in Lemma~\ref{76}
and assume that $e^{\ii t}\ne1$.
\begin{enumerate}
\item[(i)] If $1/b_t\in H^\infty$, then $\Fix(\Phi)=\varnothing$.
\item[(ii)] If $\rho(C_\varphi)=1$, then $r_\Phi=1$.
\end{enumerate}
\end{cor}

\begin{proof}
By Lemma~\ref{76}, $m(b_t)=0$ for every $m\in\Fix(\Phi)$.

(i) If $1/b_t\in H^\infty$, then any $m\in\Fix(\Phi)$ would satisfy
\[
 1=m(1)=m(b_t)m(1/b_t)=0,
\]
a contradiction. Hence $\Fix(\Phi)=\varnothing$.

(ii) Suppose $\rho(C_\varphi)=1$. For $0<r<\|b_t\|_2$, the set
\[
 K=\{m\in\Max:|\widehat b_t(m)|\ge r\}
\]
is compact and disjoint from $\Fix(\Phi)$.
Since $C_\varphi^n b_t=e^{\ii nt}b_t$ and $\mu_n^\Phi$ is a probability
measure, \eqref{15} gives
\[
 \|\mathfrak L_{n,K}^\Phi b_t\|^2
 =\|C_\varphi^n b_t\|_2^2-\int_{\Max\setminus K}|\widehat b_t|^2\,\dd\mu_n^\Phi
 \ge\|b_t\|_2^2-r^2>0 .
\]
Thus $\|\mathfrak L_{n,K}^\Phi\|\ge(\|b_t\|_2^2-r^2)^{1/2}/\|b_t\|_2$ for every $n$.
By \eqref{16}, $\mathcal A_\Phi(K)\ge1$.
Since $K\subseteq\Max\setminus\Fix(\Phi)$, Lemma~\ref{37}
and \eqref{4} give
\[
 1\le\mathcal A_\Phi(K)\le\max_{m\in K}\kappa_\Phi(m)
 \le r_\Phi\le\rho(C_\varphi)=1 .
\]
\end{proof}

\begin{lemma}\label{79}
Let $\varphi\in\Hol(\D,\D)$ be a nonautomorphism. Suppose that
$h\in\Hol(\D)$ and $\varepsilon\in\{-1,1\}$ satisfy
$h\circ\varphi=h+\varepsilon$ and $\Im h>0$. Then
\[
 \sigma_{\rm e}(C_\varphi)=\sigma(C_\varphi)
 =\rho(C_\varphi)\overline{\D}.
\]
\end{lemma}

\begin{proof}
Fix $0<|\lambda|<\rho(C_\varphi)$ and suppose that
$A=\lambda\id_{H^2}-C_\varphi$ is Fredholm.
For $t\ge0$, put $b_t=e^{\ii th}$. Since $\Im h>0$ and
$b_{s+t}=b_sb_t$, the multipliers $M_{b_t}$ form a semigroup of contractions.
For $f\in H^2$, pointwise convergence and density of the span of the
reproducing kernels give $b_t f\rightharpoonup f$ as $t\downarrow0$.
Thus
\[
 \|b_t f-f\|_2^2\le2\Re\langle f-b_t f,f\rangle\longrightarrow0 .
\]
Strong continuity follows from
$\|b_t f-b_s f\|_2=\|b_s(b_{t-s}f-f)\|_2\le\|b_{t-s}f-f\|_2$ for $t\ge s$.

Applying Lemma~\ref{76} to $\varepsilon h$ at $\varepsilon t$
gives $C_\varphi M_{b_t}=e^{\ii\varepsilon t}M_{b_t}C_\varphi$
by \eqref{77}.
In particular, $b_{2\pi}\circ\varphi=b_{2\pi}$, so
$AM_{b_{2\pi}}=M_{b_{2\pi}}A$. Hence $M_{b_{2\pi}}$ preserves both
$\operatorname{Ran}A$ and $\ker A$. A nonzero $f\in\ker A$ would yield
the linearly independent family $(b_{2\pi}^j f)_{j\ge0}$ in $\ker A$,
since $b_{2\pi}$ is nonconstant. Thus $A$ is injective, and its closed
range gives a bounded inverse $A^{-1}\colon\operatorname{Ran}A\to H^2$.
Let $P$ be the characteristic polynomial of $[f]\mapsto[b_{2\pi}f]$ on
the finite-dimensional quotient $H^2/\operatorname{Ran}A$, with $P=1$
if the quotient is zero.
The Cayley--Hamilton theorem gives $[P(b_{2\pi})f]=0$ for every $f\in H^2$,
that is, $P(b_{2\pi})H^2\subseteq\operatorname{Ran}A$.
Since $b_{2\pi}$ is nonconstant and $P\not\equiv0$, we have
\[
 q:=b_{2\pi}P(b_{2\pi})\not\equiv0,\qquad q\circ\varphi=q .
\]
For $0\le t\le2\pi$, we have $e^{\ii\varepsilon(2\pi-t)}=e^{-\ii\varepsilon t}$, so
\begin{equation}\label{80}
 \begin{aligned}
 (\lambda\id_{H^2}-e^{-\ii\varepsilon t}C_\varphi)M_{b_t}
 &=M_{b_t}A,\\
 M_{b_{2\pi-t}}(\lambda\id_{H^2}-e^{-\ii\varepsilon t}C_\varphi)
 &=A M_{b_{2\pi-t}} .
 \end{aligned}
\end{equation}
The second identity in \eqref{80} gives injectivity of
$\lambda\id_{H^2}-e^{-\ii\varepsilon t}C_\varphi$ since both $A$ and
$M_{b_{2\pi-t}}$ are injective.

For $f\in H^2$ and $0\le t\le2\pi$, put
$G_f(t)=b_t A^{-1}(P(b_{2\pi})b_{2\pi-t}f)$.
This is well defined since $P(b_{2\pi})H^2\subseteq\operatorname{Ran}A$.
The first identity in \eqref{80} gives
\begin{equation}\label{81}
 (\lambda\id_{H^2}-e^{-\ii\varepsilon t}C_\varphi)G_f(t)
 =b_tb_{2\pi-t}P(b_{2\pi})f=qf .
\end{equation}
Strong continuity and contractivity of $(M_{b_t})_{t\ge0}$ give
$G_f\in C([0,2\pi],H^2)$ and
\[
 \sup_{0\le t\le2\pi}\|G_f(t)\|_2
 \le \|A^{-1}\|\,\|P(b_{2\pi})\|_\infty\|f\|_2 .
\]

In $L^2([0,2\pi],H^2)$, write
$G_f(t)=\sum_{j\in\mathbb Z}u_j e^{-\ii j\varepsilon t}$.
Comparing Fourier coefficients in \eqref{81} gives
\begin{equation}\label{82}
 \lambda u_j-C_\varphi u_{j-1}
 =\begin{cases}
   qf,& j=0,\\
   0,& j\ne0
  \end{cases}
 \qquad(j\in\mathbb Z).
\end{equation}
Parseval's identity gives
\begin{equation}\label{83}
 \sum_{j\in\mathbb Z}\|u_j\|_2^2
 =\frac1{2\pi}\int_0^{2\pi}\|G_f(t)\|_2^2\,\dd t\lesssim\|f\|_2^2 .
\end{equation}

For uniqueness, let $(v_j)\in\ell^2(\mathbb Z,H^2)$ solve the homogeneous
recurrence $\lambda v_j=C_\varphi v_{j-1}$ for every $j\in\mathbb Z$.
By Riesz--Fischer, $V(t)=\sum_jv_j e^{-\ii j\varepsilon t}$ converges
in $L^2([0,2\pi],H^2)$, and
\[
 (\lambda\id_{H^2}-e^{-\ii\varepsilon t}C_\varphi)V(t)
 =\sum_{j\in\mathbb Z}(\lambda v_j-C_\varphi v_{j-1})
    e^{-\ii j\varepsilon t}=0 .
\]
Injectivity in \eqref{80} gives $V=0$ a.e., hence $v_j=0$
for every $j$.

Writing $u_j=u_j(f)$, define $Lf=-u_{-1}(f)$. By \eqref{83}, $L$ is bounded.
Since $M_{b_{2\pi}}$ is bounded and commutes with $C_\varphi$, the sequence
$(b_{2\pi}u_j(f))_j$ solves \eqref{82} for $b_{2\pi}f$
in $\ell^2(\mathbb Z,H^2)$. Uniqueness gives
\[
 u_j(b_{2\pi}f)=b_{2\pi}u_j(f)\quad(j\in\mathbb Z),
 \qquad LM_{b_{2\pi}}=M_{b_{2\pi}}L .
\]

We claim that
\begin{equation}\label{84}
 \ker L=\left\{f\in H^2:
 \sum_{n\ge0}|\lambda|^{-2n}\|q C_\varphi^n f\|_2^2<\infty\right\}.
\end{equation}
If $Lf=0$, then $u_{-1}=0$. By \eqref{82}
and $q\circ\varphi=q$,
\begin{equation}\label{85}
 \lambda u_0=qf,\qquad
 u_n=\lambda^{-n}C_\varphi^n u_0
     =\lambda^{-n-1}q C_\varphi^n f\qquad(n\ge0).
\end{equation}
Hence \eqref{83} gives
\[
 \sum_{n\ge0}|\lambda|^{-2n}\|q C_\varphi^n f\|_2^2
 =|\lambda|^2\sum_{n\ge0}\|u_n\|_2^2<\infty .
\]
Conversely, if the series in \eqref{84} converges, set
\[
 \widetilde u_j=
 \begin{cases}
  0,&j<0,\\
  \lambda^{-j-1}q C_\varphi^j f,&j\ge0 .
 \end{cases}
\]
Then $(\widetilde u_j)\in\ell^2(\mathbb Z,H^2)$ and, since $q\circ\varphi=q$,
\[
 \lambda\widetilde u_0-C_\varphi\widetilde u_{-1}=qf,\qquad
 \lambda\widetilde u_j=C_\varphi\widetilde u_{j-1}\quad(j\ne0).
\]
Uniqueness in \eqref{82} gives
$u_j=\widetilde u_j$ for all $j$, so $Lf=-\widetilde u_{-1}=0$.

If $L=0$, then \eqref{85} and
\eqref{83} give $\|M_q C_\varphi^n\|\lesssim|\lambda|^{n+1}$.
The Abel equation excludes interior fixed points, so $\tau\in\T$.
Fix $w\in\D$ with $q(w)\ne0$. Iterating Julia's inequality
\cite[Section~1.4]{bracci-contreras-diaz} and using \eqref{18} gives
\[
 d_\varphi^{-n}\Re\chi_\tau(w)\le\Re\chi_\tau(\varphi_n(w))
 =\frac{1-|\varphi_n(w)|^2}{|\tau-\varphi_n(w)|^2}
 \le\frac4{1-|\varphi_n(w)|^2}.
\]
Thus \eqref{23} and \eqref{2} give
\[
 {\left|\lambda\right|}^{n+1}{\gtrsim}\|M_{q} C_{\varphi}^{n}\|
 \ge\frac{\|(M_{q} C_{\varphi}^{n}{)}^{*}k_{w}{\|}_{2}}{\|k_{w}{\|}_{2}}
 =|q(w)|\sqrt{\frac{1-|w{|}^{2}}{1-|{\varphi}_{n}(w){|}^{2}}}
 {\gtrsim}_{w} d_{\varphi}^{-n/2}=\rho(C_{\varphi}{)}^{n} ,
\]
contrary to $|\lambda|<\rho(C_\varphi)$. Hence $L\ne0$.

The closed subspace $\ker L$ is shift invariant by \eqref{84},
since $\|q C_\varphi^n(zf)\|_2=\|\varphi_n q C_\varphi^n f\|_2
\le\|q C_\varphi^n f\|_2$.

Suppose $\ker L\ne\{0\}$. By Beurling's theorem \cite{beurling}, the
closed shift-invariant subspace $\ker L$ equals $IH^2$ for some inner $I$.
Since $L\ne0$, choose $g\in H^2$ and $w\in\D$ with $(Lg)(w)\ne0$.
The closure of the sum below is also shift invariant. Since $L$ commutes
with $M_{b_{2\pi}}$, the continuous functional $f\mapsto(Lf)(w)$ vanishes
on the sum. Beurling's theorem therefore gives an inner $J$ with
\[
 JH^2=\overline{\ker L+(b_{2\pi}-b_{2\pi}(w))H^2}
 \subseteq\{f\in H^2:(Lf)(w)=0\}\subsetneq H^2 .
\]
Since $I,b_{2\pi}-b_{2\pi}(w)\in JH^2$, write
$I=Jf_1$ and $b_{2\pi}-b_{2\pi}(w)=Jf_2$ with $f_1,f_2\in H^2$. Then
\[
 (b_{2\pi}-b_{2\pi}(w))Lf_1
 =L\bigl((b_{2\pi}-b_{2\pi}(w))f_1\bigr)
 =L(If_2)=0 .
\]
Since $b_{2\pi}$ is nonconstant, $Lf_1=0$. Thus $f_1=Ig_1$ for some
$g_1\in H^2$, and $I=JIg_1$ gives $1=Jg_1$.
The shift-invariant space $JH^2$ then contains every polynomial,
contradicting $JH^2\subsetneq H^2$ by density. Hence $L$ is injective.

For each $f\in H^2$, \eqref{82} gives
$u_n=\lambda^{-n}C_\varphi^nu_0$ for $n\ge0$. Since
\[
 \sum_{n\ge0}|\lambda|^{-2n}\|q C_\varphi^n u_0\|_2^2
 =\sum_{n\ge0}\|qu_n\|_2^2
 \le\|q\|_\infty^2\sum_{n\ge0}\|u_n\|_2^2<\infty ,
\]
\eqref{84} gives $u_0\in\ker L=\{0\}$.
Taking $j=0$ in \eqref{82} now yields
\begin{equation}\label{86}
 C_\varphi Lf=-C_\varphi u_{-1}=qf\qquad(f\in H^2).
\end{equation}
Recall that $\id$ is the coordinate function $\id(z)=z$ on $\D$.
We write $\id^n(z)=z^n$ for its pointwise powers.
Taking $f=\id$ and $f=\id^n$ in \eqref{86}
and using $q\circ\varphi=q$ gives
\[
 \bigl[L(\id)(\varphi(z))\bigr]^n
 =q(z)^n z^n
 =q(\varphi(z))^{n-1}L(\id^n)(\varphi(z))
 \qquad(z\in\D,\ n\ge1).
\]
Since $\varphi$ is nonconstant, $\varphi(\D)$ is open.
The identity theorem therefore gives
\[
 \bigl[L(\id)\bigr]^n=q^{n-1}L(\id^n)\qquad(n\ge1).
\]
Define the meromorphic function $u=L(\id)/q$.
For $q(z)\ne0$, \eqref{86} and
\eqref{23} give
\[
 u(\varphi(z))=\frac{q(z)z}{q(z)}=z,\qquad
 |u(z)|^n=\frac{|L(\id^n)(z)|}{|q(z)|}
 \le\frac{\|L\|}{|q(z)|\sqrt{1-|z|^2}} .
\]
Taking $n$th roots gives $|u(z)|\le1$. Thus $u$ extends holomorphically
across the zeros of $q$ and $u\circ\varphi=\id$ on $\D$ by continuity.
Since $u$ is nonconstant, the maximum principle gives $u(\D)\subseteq\D$.
For $z,w\in\D$, Schwarz--Pick applied to $u$ and $\varphi$ gives
\[
 d_{\mathrm{ph}}(z,w)
 =d_{\mathrm{ph}}(u(\varphi(z)),u(\varphi(w)))
 \le d_{\mathrm{ph}}(\varphi(z),\varphi(w))\le d_{\mathrm{ph}}(z,w).
\]
Equality for distinct points forces $\varphi$ to be an automorphism,
a contradiction. Thus every $0<|\lambda|<\rho(C_\varphi)$ belongs to
$\sigma_{\rm e}(C_\varphi)$. Closedness now gives
\[
 \rho(C_\varphi)\overline\D\subseteq\sigma_{\rm e}(C_\varphi)
 \subseteq\sigma(C_\varphi)\subseteq\rho(C_\varphi)\overline\D .
\]
\end{proof}

\section{Elliptic and hyperbolic nonautomorphisms}\label{87}

\subsection{The elliptic case}\label{88}

\begin{lemma}\label{89}
Let $\varphi\in\Hol(\D,\D)$ fix $0$. For $j\ge1$, the subspace $z^jH^2$
is invariant under $C_\varphi$. If $T_j=C_\varphi|_{z^jH^2}$, then
$\rho(T_j)\downarrow\rho_{\mathrm e}(C_\varphi)$ as $j\to\infty$.
\end{lemma}

\begin{proof}
By Schwarz's lemma, $\varphi(z)/z$ extends to a bounded holomorphic
function, so $C_\varphi(z^j f)=z^j(\varphi/z)^j C_\varphi f\in z^jH^2$.
Let $Q_j$ project \({H}^{2}\) orthogonally onto $z^jH^2$. Since $\id_{H^2}-Q_j$
has rank $j$, for any compact operator $K$ we have
\[
 \|C_{\varphi}^{n}{\|}_{\rm e}=\|C_{\varphi}^{n}Q_{j}{\|}_{\rm e}
 \le\|C_{\varphi}^{n}Q_{j}\|=\left\|\left({C}_{\varphi}^{n}-K\right){Q}_{j}+K{Q}_{j}\right\|
 \le\|C_{\varphi}^{n}-K\|+\|KQ_{j}\|.
\]
Since $Q_j$ is the orthogonal projection onto $z^jH^2$,
$\|C_\varphi^n Q_j\|=\|C_\varphi^n|_{z^jH^2}\|=\|T_j^n\|$.
The projections $Q_j$ converge strongly to zero by square summability
of the Taylor coefficients. Hence $\|KQ_j\|=\|Q_jK^*\|\to0$ by
compactness. Taking the infimum over $K$ after passing to the limit
gives $\|T_j^n\|\downarrow\|C_\varphi^n\|_{\rm e}$, with monotonicity
from $z^{j+1}H^2\subseteq z^jH^2$. The spectral radius formulas for
$T_j$ and the Calkin algebra give
\begin{equation}\label{90}
 \lim_{j\to\infty}\rho(T_j)
 =\inf_{j,n\ge1}\|T_j^n\|^{1/n}
 =\inf_{n\ge1}\|C_\varphi^n\|_{\rm e}^{1/n}=\rho_{\mathrm e}(C_\varphi) .
\end{equation}
\end{proof}

\begin{lemma}\label{91}
If $\varphi(0)=0$ and $E_r=\{m\in\Max:|\pi(m)|\ge r\}$, then
\begin{equation}\label{92}
 \mathcal A_\Phi(E_r)=\rho_{\mathrm e}(C_\varphi)
 \qquad(0<r<1).
\end{equation}
\end{lemma}

\begin{proof}
For $g\in H^\infty$ and $j\ge1$, split the integral in
\eqref{15} over $E_r$ and its complement to obtain
\[
 \begin{aligned}
 r^{2j}\|\mathfrak L_{n,E_r}^\Phi g\|^2
 &\le\|C_\varphi^n(z^jg)\|_2^2
 =\int_\Max|\pi|^{2j}|\widehat g|^2\,\dd\mu_n^\Phi\le\|\mathfrak L_{n,E_r}^\Phi g\|^2+r^{2j}\|C_\varphi^n g\|_2^2 .
 \end{aligned}
\]
By density of \({H}^{\infty}\) in \({H}^{2}\) and the isometry $g\mapsto z^jg$ onto $z^jH^2$,
\[
 r^{2j}\|\mathfrak L_{n,E_r}^\Phi\|^2\le\|T_j^n\|^2
 \le\|\mathfrak L_{n,E_r}^\Phi\|^2+r^{2j}\|C_\varphi^n\|^2.
\]
For fixed $n$, let $j\to\infty$ in the right inequality and use
Lemma~\ref{89}. Retaining the left inequality
for each $j$, we obtain
\[
 \|C_\varphi^n\|_{\rm e}\le\|\mathfrak L_{n,E_r}^\Phi\|
 \le r^{-j}\|T_j^n\|\qquad(j\ge1).
\]
Taking $n$th roots and upper limits with $j$ fixed gives
\[
 \rho_{\rm e}(C_\varphi)\le\mathcal A_\Phi(E_r)\le\rho(T_j)
\]
by the spectral radius formulas and \eqref{16}.
Now let $j\to\infty$ in \eqref{90}.
\end{proof}

\begin{lemma}\label{93}
Let $\varphi\in\Hol(\D,\D)$ be a nonautomorphism fixing $0$. Then
\begin{equation}\label{94}
 |\varphi(z)|\le |z|\,\frac{|d_\varphi|+|z|}{1+|d_\varphi|\,|z|}
 \qquad(z\in\D).
\end{equation}
With $\eta=\tfrac13\log\frac{3}{2+|d_\varphi|}>0$, we have
\begin{equation}\label{95}
 1-|\varphi_j(z)|\ge\min\{\tfrac12,e^{3j\eta}(1-|z|)\}
 \qquad(z\in\D,\ j\ge1).
\end{equation}
\end{lemma}

\begin{proof}
By Schwarz's lemma, $|d_\varphi|<1$. Applying Schwarz--Pick to
$\varphi(z)/z$, with value $d_\varphi$ at $0$, gives
\eqref{94} \cite[Lemma~2, (6)]{osserman-schwarz}.

The function $t\mapsto(1+t)/(1+|d_\varphi|t)$ is increasing on $[0,1]$
and takes the value $3/(2+|d_\varphi|)=e^{3\eta}$ at $t=1/2$.
Thus, for $t=|z|$, \eqref{94} gives
\[
 \begin{aligned}
 1-|\varphi(z)|
 &\ge 1-t\,\frac{|d_\varphi|+t}{1+|d_\varphi|t}
 =(1-t)\frac{1+t}{1+|d_\varphi|t}\ge\begin{cases}
  1/2,&0\le t<1/2,\\
  e^{3\eta}(1-t),&1/2\le t<1.
 \end{cases}
 \end{aligned}
\]
This proves \eqref{95} for $j=1$.
Suppose \eqref{95} holds for some $j\ge1$.
Applying the case $j=1$ at $\varphi_j(z)$ and then the induction
hypothesis gives
\[
 \begin{aligned}
 1-|\varphi_{j+1}(z)|
 &\ge\min\left\{\tfrac12,e^{3\eta}(1-|\varphi_j(z)|)\right\}\ge\min\left\{\tfrac12,\tfrac{e^{3\eta}}2,e^{3(j+1)\eta}(1-|z|)\right\}\\
 &=\min\left\{\tfrac12,e^{3(j+1)\eta}(1-|z|)\right\},
 \end{aligned}
\]
since $e^{3\eta}>1$. The proof is complete.
\end{proof}

\begin{lemma}\label{96}
Let $\varphi\in\Hol(\D,\D)$ be a nonconstant nonautomorphism fixing $0$.
If $\lambda\notin\mathcal P_{d_\varphi}$ and $\lambda\id_{H^2}-C_\varphi$
is Fredholm, then $\rho_{\mathrm e}(C_\varphi)\le|\lambda|$.
\end{lemma}

\begin{proof}
Put $A=\lambda\id_{H^2}-C_\varphi$ and set
\[
 \mathcal E_s=z^sH^2\quad(s=1,2,\ldots),\qquad
 \mathfrak E=\{\mathcal E_s:s=1,2,\ldots\}.
\]
Each $\mathcal E_s$ is closed since $z^s$ is inner and
$A$-invariant since $\varphi(0)=0$.
In the basis $[1],[z],\ldots,[z^{s-1}]$ of $H^2/\mathcal E_s$,
the quotient operator $\widetilde A_{\mathcal E_s}$ is triangular since
\[
 A(z^j)=\lambda z^j-\varphi(z)^j
 =(\lambda-d_\varphi^j)z^j+O(z^{j+1})\qquad(0\le j<s).
\]
All diagonal entries are nonzero by $\lambda\notin\mathcal P_{d_\varphi}$.
Thus $\ker\widetilde A_{\mathcal E_s}=\{0\}$ for every $s$. Since $A$
is Fredholm, Lemma~\ref{59} applies to $\mathfrak E$ with
$k=1+\operatorname{codim}_{H^2}\operatorname{Ran}A$ and $C_A$ as in
Lemma~\ref{57}, both independent of $s,n,u$.

Let $\eta$ be as in Lemma~\ref{93}.
Fix $0<h<1/4$ with $\log((1+h)/(1-h))<\eta$.
Let $n\ge1$ and $u\in\D$ satisfy $0<1-|u|<\tfrac12 e^{-(3n+1)\eta}$.
Since $d_{\mathrm{ph}}(u,\varphi_n(0))=|u|>1/2>h$, Lemma~\ref{51}
with $\phi=\varphi_n$ gives distinct points $u_1,\ldots,u_k$ satisfying
\eqref{52} and \eqref{53}.

Since both $\log(1+|z|)$ and $-\log(1-|z|)$ increase with $|z|$
and their sum is $d_{\mathrm h}(0,z)$,
the triangle inequality gives
\begin{equation}\label{97}
 \left|\log\frac{1-|v|}{1-|w|}\right|
 \le |d_{\mathrm h}(0,v)-d_{\mathrm h}(0,w)|\le d_{\mathrm h}(v,w).
\end{equation}
Combining \eqref{97} with
$d_{\mathrm h}(u_i,u)<\log((1+h)/(1-h))<\eta$ gives
\begin{equation}\label{98}
 e^{-\eta}(1-|u|)\le1-|u_i|\le e^\eta(1-|u|)
 <\tfrac12 e^{-3n\eta}.
\end{equation}
For $1\le j\le n$, we have $e^{3j\eta}(1-|u_i|)<1/2$. Hence
\eqref{95}, \eqref{98} and
\eqref{97} give
\[
 d_{\mathrm h}(\varphi_j(u_i),u_\ell)
 \ge\log\left(\frac{1-|\varphi_j(u_i)|}{1-|u_i|}
              \frac{1-|u_i|}{1-|u_\ell|}\right)
 \ge (3j-2)\eta\ge j\eta .
\]
Thus $d_{\mathrm{ph}}(\varphi_j(u_i),u_\ell)\ge\tanh(j\eta/2)$.
Together with \eqref{52}, this gives, for each $i$,
\begin{equation}\label{99}
 \begin{aligned}
 &\prod_{\ell\ne i}d_{\mathrm{ph}}(u_i,u_\ell)
  \prod_{j=1}^n\prod_{\ell=1}^k d_{\mathrm{ph}}(\varphi_j(u_i),u_\ell)\\
 &\ge{\left(\frac{h}{(k+1)(1+{h}^{2})}\right)}^{k-1}
    \prod_{j=1}^{\infty}\tanh(j\eta/2{)}^{k}=:{c}_{k}>0,
 \end{aligned}
\end{equation}
since $1-\tanh(j\eta/2)\le2e^{-j\eta}$. The constant
$c_k$ is independent of $n$ and $u$.

Choose $M>0$ independently of
$n$ and $u$ so that
$kC_A\|C_\varphi\|e^{-(e^{3\eta}-1)e^{-\eta}M}\le c_k/2$, and set
\[
 s=\left\lceil\frac{M}{1-|u|}\right\rceil .
\]
Since $M\le s(1-|u|)<M+1$, \eqref{98} gives
\[
 e^{-\eta}M\le s(1-|u_i|)\le e^\eta(M+1).
\]
Since $|u_i|>1/2$, we have
$-\log|u_i|=\int_{|u_i|}^1\dd t/t\le2(1-|u_i|)$. Hence
\[
 |u_i|^s\ge e^{-2s(1-|u_i|)}\ge e^{-2e^\eta(M+1)}.
\]
By \eqref{95} with $j=1$,
$|u_i|-|\varphi(u_i)|\ge(e^{3\eta}-1)(1-|u_i|)>0$.
Using $1-t\le e^{-t}$ and $|u_i|<1$, we get
\[
 \left|\frac{\varphi(u_i)}{u_i}\right|^s
 \le\exp\left(-s\frac{|u_i|-|\varphi(u_i)|}{|u_i|}\right)
 \le e^{-(e^{3\eta}-1)e^{-\eta}M}.
\]
With $I(z)=z^s$, \eqref{66},
\eqref{67}, \eqref{99}
and the choice of $M$ yield
\[
 \begin{aligned}
 &\|P_{Z_{n,i}^{\mathcal E_s}}e_{u_i}\|_2
 -kC_A\|P_{\mathcal E_s}C_\varphi^*e_{u_i}\|_2\\
 &\quad\ge |u_i|^s\left(c_k-kC_A\|C_\varphi\|
                   \left|\frac{\varphi(u_i)}{u_i}\right|^s\right)
 \ge\tfrac12 c_k e^{-2e^\eta(M+1)}>0 .
 \end{aligned}
\]
For these points and $\mathcal E_s$, \eqref{58}
and \eqref{60} now give
\[
 \min_{1\le i\le k}\|P_{B_{\varphi_n,u_i}}C_\varphi^n\|
 \lesssim \min_{1\le i\le k} b_{n,i}^{\mathcal E_s}(kC_A)
 \le kC_A|\lambda|^{n+1}.
\]
By \eqref{45} at $a=0$, $N_{\varphi_n}(u)\le\log(1/|u|)<\log 2$.
For $0\le t\le\log 2$,
\[
 1-e^{-2t}=\int_0^{2t}e^{-v}\,\dd v\ge 2t e^{-2t}\ge t/2 .
\]
Taking $t=N_{\varphi_n}(u)$ and using $1-|u|^2\le2(1-|u|)$,
we obtain from \eqref{53}
\[
 \begin{aligned}
 \frac{N_{\varphi_n}(u)}{1-|u|}
 &\lesssim\frac{1-e^{-2N_{\varphi_n}(u)}}{1-|u|^2}\lesssim\min_{1\le i\le k}\|P_{B_{\varphi_n,u_i}}C_\varphi^n\|^2
 \lesssim|\lambda|^{2n+2}.
 \end{aligned}
\]
The implicit constants are independent of $n$ and $u$.
Taking the upper limit as $|u|\to1$ for each fixed $n$ and using
\eqref{3} gives
\[
 \rho_{\mathrm e}(C_\varphi)
 \le\lim_{n\to\infty}\bigl(C|\lambda|^{2n+2}\bigr)^{1/(2n)}
 =|\lambda|.
\]
\end{proof}

\begin{theorem}\label{100}
Let $\varphi$ be a nonautomorphism fixing $\tau\in\D$. Then
\[
 \sigma_{\mathrm e}(C_\varphi)=\rho_{\mathrm e}(C_\varphi)\overline\D,
 \qquad
 \sigma(C_\varphi)=\rho_{\mathrm e}(C_\varphi)\overline\D\cup\mathcal P_{d_\varphi}.
\]
Moreover,
\begin{equation}\label{101}
 \rho_{\mathrm e}(C_\varphi)=\sup_{m\ne\delta_\tau}\kappa_\Phi(m).
\end{equation}
\end{theorem}

\begin{proof}
The proof of Lemma~\ref{41} gives
$\kappa_{\widetilde\Phi}\circ\Psi_\psi=\kappa_\Phi$ and
$\Psi_\psi(\delta_\tau)=\delta_{\psi(\tau)}$. Thus the supremum in
\eqref{101} is also invariant under conjugation,
and we may assume $\tau=0$.
For $\varphi\equiv0$, $C_\varphi$ is the rank-one projection onto
the constants, so $\sigma(C_\varphi)=\{0,1\}$ and
$\sigma_{\rm e}(C_\varphi)=\{0\}$. To prove the spectral formulas for the
remaining symbols, suppose that $\varphi$ is nonconstant.
When $\rho_{\mathrm e}(C_\varphi)>0$,
Lemma~\ref{96} gives
\[
 \{\lambda:|\lambda|<\rho_{\mathrm e}(C_\varphi)\}
       \setminus\mathcal P_{d_\varphi}
 \subseteq\sigma_{\mathrm e}(C_\varphi).
\]
Since $\mathcal P_{d_\varphi}$ is countable, the set on the left is dense
in $\rho_{\mathrm e}(C_\varphi)\overline\D$. Closedness of
$\sigma_{\mathrm e}(C_\varphi)$ gives the disk inclusion, and the
definition of the essential spectral radius gives the reverse inclusion.
When $\rho_{\mathrm e}(C_\varphi)=0$, the spectrum in the Calkin
algebra is nonempty and contained in $\{0\}$, so the disk formula
holds in that case as well.
Since $\sigma_{\mathrm e}(C_\varphi)$ is a closed disk, it is simply
connected. Matache's Remark~2 \cite[p.~281, (8)]{matache-spectra} gives
$\sigma(C_\varphi)=\sigma_{\mathrm e}(C_\varphi)\cup\mathcal P_{d_\varphi}$.

For any $\varphi$ fixing $0$, each $m\ne\delta_0$ satisfies $\pi(m)\ne0$,
since $(f-f(0))/z\in H^\infty$ for $f\in H^\infty$. Taking
$0<r<|\pi(m)|$ in \eqref{92} gives
\[
 \kappa_\Phi(m)\le\mathcal A_\Phi(\{|\pi|>r\})
 \le\mathcal A_\Phi(E_r)=\rho_{\mathrm e}(C_\varphi).
\]
Conversely, $E_r$ is compact and omits $\delta_0$, so
\eqref{39} gives
$\rho_{\mathrm e}(C_\varphi)\le\max_{E_r}\kappa_\Phi
 \le\sup_{m\ne\delta_0}\kappa_\Phi$. The proof is complete.
\end{proof}

\begin{prop}\label{102}
Let $\varphi$ be an elliptic nonautomorphism fixing $\tau\in\D$. Then
\[
 \Fix(\Phi)=\{\delta_\tau\},\qquad
 r_\Phi=\rho_{\mathrm e}(C_\varphi).
\]
\end{prop}

\begin{proof}
By Lemma~\ref{41}, we may assume $\tau=0$.

Write $\varphi(z)=zq(z)$, where $q\in\Hol(\D)$ and $|q|<1$ by
Schwarz's lemma. If $m\in\Fix(\Phi)$ and $|\pi(m)|=1$, then
\[
 \varphi-\id=(-z)(1-q),\qquad |\widehat{-\id}(m)|=|\pi(m)|=1,
 \qquad \Re(1-q)>0 .
\]
Lemma~\ref{72} with $I(z)=-z$ gives
$d_{\mathrm{ph}}(z,\varphi(z))\to0$ as $z\to m$. But $|z|\to1$, and
the reverse triangle inequality for $d_{\mathrm h}$ bounds
$d_{\mathrm{ph}}(z,\varphi(z))$ below by $d_{\mathrm{ph}}(|z|,|\varphi(z)|)$.
Since $s\mapsto(|z|-s)/(1-|z|s)$ decreases on $[0,|z|]$,
\eqref{94} gives
\[
 \begin{aligned}
 d_{\mathrm{ph}}(z,\varphi(z))
 &\ge\frac{|z|-|\varphi(z)|}{1-|z|\,|\varphi(z)|}\ge\frac{|z|(1-|d_\varphi|)}{1+(1+|d_\varphi|)|z|+|z|^2}
 \longrightarrow\frac{1-|d_\varphi|}{3+|d_\varphi|}>0 .
 \end{aligned}
\]
Thus every fixed character is an evaluation. Since $|q|<1$ on $\D$,
\[
 \Fix(\Phi)=\{\delta_z:z\in\D,\ zq(z)=z\}=\{\delta_0\}.
\]
By \eqref{4} and \eqref{101} with $\tau=0$,
\[
 r_\Phi=\sup_{\Phi(m)\ne m}\kappa_\Phi(m)
       =\sup_{m\ne\delta_0}\kappa_\Phi(m)
       =\rho_{\mathrm e}(C_\varphi).
\]
\end{proof}

\begin{lemma}\label{103}
Let $\varphi$ be an elliptic nonautomorphism fixing $\tau\in\D$. Then
\[
 \Sigma_\Phi=\mathcal P_{d_\varphi}.
\]
\end{lemma}

\begin{proof}
By Proposition~\ref{102}, $\Fix(\Phi)=\{\delta_\tau\}$.
As shown after \eqref{35}, the quotient
$q=(\psi_\tau\circ\varphi)/\psi_\tau$ extends holomorphically to $\tau$
with $q(\tau)=d_\varphi$ and $\|q\|_\infty\le1$.
Since $|d_\varphi|<1$, for every integer $j\ge1$ we have
\begin{equation}\label{104}
 |q(z)^j-d_\varphi^j|
 \le |q(z)-d_\varphi|\sum_{\ell=0}^{j-1}|q(z)|^{j-1-\ell}|d_\varphi|^\ell
 \le\frac{|q(z)-d_\varphi|}{1-|d_\varphi|}.
\end{equation}
The bound also holds for $j=0$, since both powers equal $1$.

By \eqref{5} and Lemma~\ref{34}, every
$\lambda\in\Sigma_\Phi$ is a limit of $q(z_\alpha)^{j_\alpha}$ with
$z_\alpha\to\tau$, $z_\alpha\ne\tau$ and $j_\alpha\ge0$.
By \eqref{104},
\[
 |q(z_\alpha)^{j_\alpha}-d_\varphi^{j_\alpha}|
 \le\frac{|q(z_\alpha)-d_\varphi|}{1-|d_\varphi|}\longrightarrow0 .
\]
Thus $\lambda\in\overline{\{d_\varphi^j:j\ge0\}}=\mathcal P_{d_\varphi}$.

Conversely, if $\lambda\in\mathcal P_{d_\varphi}$, choose $j_\alpha\ge0$
with $d_\varphi^{j_\alpha}\to\lambda$. For any $z_\alpha\to\tau$ in
$\D\setminus\{\tau\}$ and $I_\alpha=\psi_\tau^{j_\alpha}$, the same
estimate gives
\[
 \frac{I_\alpha(\varphi(z_\alpha))}{I_\alpha(z_\alpha)}
 =q(z_\alpha)^{j_\alpha}\longrightarrow\lambda .
\]
Hence $\lambda\in\Sigma_\Phi$.
\end{proof}

\subsection{The hyperbolic case}\label{105}

\begin{theorem}\label{106}
Let $\varphi$ be a hyperbolic nonautomorphism. Then
$\Fix(\Phi)=\varnothing$, $\Sigma_\Phi=\varnothing$, and
$r_\Phi=d_\varphi^{-1/2}$. The spectra satisfy
\[
 \sigma_{\rm e}(C_\varphi)=\sigma(C_\varphi)=d_\varphi^{-1/2}\overline\D.
\]
\end{theorem}

\begin{proof}
The hyperbolic model of Cowen
\cite[p.~93, before Proposition~4.2]{cowen-spectrum}
gives a map $g\in\Hol(\D,\D)$ with
$\chi_1\circ g\circ\varphi=d_\varphi^{-1}\chi_1\circ g$.
Taking $h=(\log(\chi_1\circ g)+\ii\pi/2)/\log(d_\varphi^{-1})$
gives the strip representation (cf.~\cite[Theorem~D(i)]{contreras-hardy-koenigs})
\begin{equation}\label{107}
 h\circ\varphi=h+1,\qquad
 0<\Im h(z)<\frac{\pi}{\log(d_\varphi^{-1})}\quad(z\in\D).
\end{equation}
By \eqref{107}, $e^{\pm\ii\pi h}\in H^\infty$.
Corollary~\ref{78}(i) with $t=\pi$ gives
$\Fix(\Phi)=\varnothing$, so $\Sigma_\Phi=\varnothing$ by \eqref{5}.
Equations \eqref{4}, \eqref{38} and
\eqref{2} give
\[
 r_\Phi=\max_{m\in\Max}\kappa_\Phi(m)=\rho(C_\varphi)=d_\varphi^{-1/2}.
\]
Applying Lemma~\ref{79} to $h$ with $\varepsilon=1$ yields
\[
 \sigma_{\rm e}(C_\varphi)=\sigma(C_\varphi)
 =\rho(C_\varphi)\overline\D=d_\varphi^{-1/2}\overline\D .
\]
\end{proof}

\section{Parabolic dynamics and local Hardy rates}\label{108}

Throughout Sections~\ref{108}--\ref{389},
let $\varphi$ be a parabolic nonautomorphism. By
Lemma~\ref{41}, we may assume that its Denjoy--Wolff
point is $\tau=1$.

\subsection{Parabolic symbols in half-plane coordinates}\label{109}

Since $d_\varphi=1$, \eqref{2} and
\eqref{3} give
$\rho(C_\varphi)=\rho_{\mathrm e}(C_\varphi)=1$.
Write $\chi=\chi_1$, $F=F_1$ and $S=S_1$ as in \eqref{18},
\eqref{19} and \eqref{22}.
With $U_1$ as in \eqref{21}, we have
\begin{equation}\label{110}
 \begin{gathered}
  F=\chi\circ\varphi\circ\chi^{-1},\qquad
  F_n=\chi\circ\varphi_n\circ\chi^{-1}\quad(n\ge0),\\
  S=U_1 C_\varphi U_1^{-1},\qquad
  (Sg)(w)=\omega_F(w)g(F(w)),\qquad
  \omega_F(w)=\frac{1+F(w)}{1+w}.
 \end{gathered}
\end{equation}
Here $F_n$ is the $n$th iterate of $F$, $g\in H^2(\Hp)$ and $w\in\Hp$.
Set $p=\Delta_\varphi\circ\chi^{-1}$. By \eqref{32},
\begin{equation}\label{111}
 \begin{aligned}
  F(w)&=w+p(w) &&(w\in\Hp),\\
  \Delta_\varphi(z)&=\chi(\varphi(z))-\chi(z)=p(\chi(z)) &&(z\in\D).
 \end{aligned}
\end{equation}
By Lemma~\ref{31},
\begin{equation}\label{112}
 \Re p(w)=\Re\Delta_\varphi(\chi^{-1}(w))>0\qquad(w\in\Hp).
\end{equation}
For $w\in\Hp$, put
\begin{equation}\label{113}
 A(w):=\frac{\Re p(w)}{\Re w},\qquad
 \mathfrak d(w):=\frac{|p(w)|}{\Re w},\qquad
 0<A(w)\le\mathfrak d(w).
\end{equation}

By \eqref{110},
$S^*K_w=\overline{\omega_F(w)}K_{F(w)}$. Since
$\Re F(w)=(1+A(w))\Re w$ and $\|K_w\|^2=1/(2\Re w)$, we obtain
\begin{equation}\label{114}
 S^*e_w=\frac{\overline{\omega_F(w)}}{\sqrt{1+A(w)}}\,e_{F(w)},
 \qquad \|S^*e_w\|=\frac{|\omega_F(w)|}{\sqrt{1+A(w)}} .
\end{equation}

\subsubsection{Slopes and singular inner functions}

For $z\in\D$ and $w=\chi(z)$, we define the \emph{slope of $\varphi$ at $z$} by
\[
 \frac{\Im\Delta_\varphi(z)}{\Re\Delta_\varphi(z)}
 =\frac{\Im p(w)}{\Re p(w)}
 =\tan\vartheta_\varphi(\delta_z).
\]
By \eqref{111} and Lemma~\ref{31},
for any net $(w_\alpha)$ in $\Hp$ and $m\in\Max$,
\begin{equation}\label{115}
 \delta_{\chi^{-1}(w_\alpha)}\to m
 \quad\Longrightarrow\quad
 \arg p(w_\alpha)=\vartheta_\varphi(\delta_{\chi^{-1}(w_\alpha)})
 \longrightarrow\vartheta_\varphi(m).
\end{equation}
With $\arctan(\pm\infty)=\pm\pi/2$, \eqref{7} gives
\begin{equation}\label{116}
 \arctan J_\Phi=\vartheta_\varphi(\Fix(\Phi)),\qquad
 \arctan J_{\Phi,\pm}=\vartheta_\varphi(E_{\Phi,\pm}).
\end{equation}

For $s\ge0$, define the inner function $\omega_s$ and the subspace
$\mathcal E_s$ by
\begin{equation}\label{117}
 \omega_s(z)=e^{-s\chi(z)}\quad(z\in\D),\qquad
 \mathcal E_s=\omega_sH^2.
\end{equation}
By Lemma~\ref{34},
$\mathcal I_1=\{c\omega_s:|c|=1,\ s\ge0\}$. For $|c|=1$,
\eqref{111} and \eqref{112} give
\begin{equation}\label{118}
 \frac{(c\omega_s)\circ\varphi}{c\omega_s}
 =\frac{\omega_s\circ\varphi}{\omega_s}
 =e^{-s\Delta_\varphi}=e^{-s(p\circ\chi)},\qquad
 \|e^{-s\Delta_\varphi}\|_\infty\le1.
\end{equation}
Thus $\Sigma_\Phi\subseteq\overline\D$ by \eqref{5}.
Since $\omega_s$ is inner, $\mathcal E_s$ is closed. Taking $I=\omega_s$
in \eqref{64} gives
\begin{equation}\label{119}
 C_\varphi(\omega_sG)=\omega_s e^{-s(p\circ\chi)}C_\varphi G\in\mathcal E_s
 \qquad(G\in H^2).
\end{equation}
By \eqref{21},
\begin{equation}\label{120}
 U_1(\omega_sG)(w)=e^{-sw}(U_1G)(w),\qquad
 U_1(\mathcal E_s)=e^{-s\,\cdot}H^2(\Hp).
\end{equation}

\begin{lemma}\label{121}
Let $(s_n)_{n\ge0}$ be a sequence of nonnegative real numbers with
$s_n\to+\infty$. Then
\[
 \bigcap_{n\ge0}U_1(\mathcal E_{s_n})=\{0\}.
\]
\end{lemma}

\begin{proof}
Let $f\in\bigcap_{n\ge0}U_1(\mathcal E_{s_n})$.
For each $n$, write $f=U_1(\omega_{s_n}G_n)$ with $G_n\in H^2$.
Since $U_1$ is unitary and $\omega_{s_n}$ is inner,
$\|U_1G_n\|_{H^2(\Hp)}=\|f\|_{H^2(\Hp)}$.
For each fixed $w\in\Hp$, \eqref{120} and
\eqref{24} give
\[
 |f(w)|=e^{-s_n\Re w}|(U_1G_n)(w)|
 \le\frac{e^{-s_n\Re w}}{\sqrt{2\Re w}}\|f\|_{H^2(\Hp)}
 \longrightarrow0\qquad(n\to\infty).
\]
Since $w$ was arbitrary, $f=0$.
\end{proof}

\subsubsection{The Herglotz representation and boundary limits}

\begin{lemma}\label{122}
Let $q\in\Hol(\Hp)$ with $\Re q\ge0$. There exist unique constants
$\alpha\ge0$, $c\in\R$ and a unique positive Borel measure $\nu_q$ on
$\R$ such that
\[
 \alpha=\lim_{x\to+\infty}\frac{q(x)}{x},\qquad
 \int_\R\frac{\dd\nu_q(u)}{1+u^2}<\infty
\]
and, for every $w=x+\ii y\in\Hp$,
\begin{equation}\label{123}
 \begin{aligned}
 q(w)&=\alpha w+\ii c+
 \int_\R\left(\frac{1}{w-\ii u}-\frac{\ii u}{1+u^2}\right)\dd\nu_q(u),\\
 \frac{\Re q(x+\ii y)}{x}
 &=\alpha+\int_\R\frac{\dd\nu_q(u)}{x^2+(y-u)^2}.
 \end{aligned}
\end{equation}
\end{lemma}

\begin{proof}
If $\Re q$ vanishes anywhere, the minimum principle gives $q\equiv\ii c$.
The formula holds with $\alpha=0$ and $\nu_q=0$, necessarily so by
evaluating the real part at $w=1$.
Suppose now that $\Re q>0$.
Then $z\mapsto\ii\overline{q(\ii\bar z)}$ is a holomorphic self-map of
the upper half-plane. By \cite[pp.~513--514, before Theorem~1.3]{step},
\[
 \ii\overline{q(\ii\bar z)}
 =\alpha z+c+\int_\R\frac{1+uz}{u-z}\,\dd\mu(u)
 \qquad(\Im z>0),
\]
where $\alpha\ge0$, $c\in\R$ and $\mu$ is a finite positive Borel
measure on $\R$. The limit formula there at $z=\ii x$ gives
$\overline{q(x)}/x\to\alpha\in\R$ as $x\to+\infty$.
Substituting $z=\ii\bar w$, conjugating and multiplying by $\ii$, we use
\[
 \ii\,\overline{\left(\frac{1+\ii u\bar w}{u-\ii\bar w}\right)}
 =\frac{1-\ii uw}{w-\ii u}
 =(1+u^2)\left(\frac1{w-\ii u}-\frac{\ii u}{1+u^2}\right).
\]
Define $\dd\nu_q(u)=(1+u^2)\,\dd\mu(u)$, so
\begin{equation}\label{124}
 \dd\mu(u)=\frac{\dd\nu_q(u)}{1+u^2},\qquad
 \mu(\R)=\int_\R\frac{\dd\nu_q(u)}{1+u^2}<\infty .
\end{equation}
This proves the first line of \eqref{123}. Taking
real parts and dividing by $x$ gives the second. Uniqueness follows
from \eqref{124} and the upper half-plane representation.
\end{proof}

By \eqref{112}, Lemma~\ref{122} applies to $p$.
Since $F$ is parabolic with Denjoy--Wolff point $\infty$, its linear
coefficient is $1$ \cite[Theorem~1.3, p.~514]{step}. By \eqref{111},
\[
 1=\lim_{x\to+\infty}\frac{F(x)}{x}
  =1+\lim_{x\to+\infty}\frac{p(x)}{x}=1+\alpha .
\]
Thus $\alpha=0$, and \eqref{123} gives
\begin{equation}\label{125}
 p(w)=\ii c+\int_\R\left(\frac{1}{w-\ii t}-\frac{\ii t}{1+t^2}\right)\dd\nu_p(t).
\end{equation}
Since $\Re p>0$, we have $\nu_p\ne0$.

By \eqref{113} and the second line of
\eqref{123}, $A$ has the following integral
representation on $\Hp$. We use the same integral to define $A$ on $\ii\R$.
For $w=x+\ii y\in\Hp$,
\begin{equation}\label{126}
 \begin{aligned}
 A(w)=A(x,y)&=\int_\R\frac{\dd\nu_p(t)}{x^2+(y-t)^2}
             =\int_\R\frac{\dd\nu_p(t)}{|w-\ii t|^2},\\
 A(\ii y)=A(0,y)&:=\int_\R\frac{\dd\nu_p(t)}{(y-t)^2}\in(0,+\infty],\\
 A(x+s,y)&\le A(x,y)\le A(0,y)\qquad(s\ge0).
 \end{aligned}
\end{equation}
Since $\nu_p\ne0$, choose $R>0$ with $\nu_p([-R,R])>0$. Then
\begin{equation}\label{127}
 0<\frac{\nu_p([-R,R])}{(|w|+R)^2}
 \le\int_{[-R,R]}\frac{\dd\nu_p(t)}{|w-\ii t|^2}
 \le\int_\R\frac{\dd\nu_p(t)}{|w-\ii t|^2}
 =A(w)\le\mathfrak d(w).
\end{equation}

\begin{lemma}\label{128}
For $w,v\in\Hp$,
\begin{equation}\label{129}
 \begin{aligned}
  p(w)-p(v)&=(v-w)\int_\R\frac{\dd\nu_p(t)}{(w-\ii t)(v-\ii t)},\\
  |p(w)-p(v)|&\le |w-v|\sqrt{A(w)A(v)} .
 \end{aligned}
\end{equation}
\end{lemma}

\begin{proof}
Subtracting the formulas in \eqref{125} for $w$ and $v$ gives
the identity in \eqref{129}. The inequality follows from
Cauchy--Schwarz and \eqref{126}.
\end{proof}

For $\zeta\in\mathbb C$ and $\ell>0$, define the cone
\begin{equation}\label{130}
 \operatorname{Cone}_\ell(\zeta)
 :=\{w\in\mathbb C:|\Im(w-\zeta)|<\ell\Re(w-\zeta)\}.
\end{equation}
For $y\in\R$, a sequence $w_n\to\ii y$ in $\Hp$ converges
nontangentially if $w_n\in\operatorname{Cone}_\ell(\ii y)$ eventually
for some fixed $\ell>0$. The choice of $\ell$ may depend on the sequence.
A function $f$ on $\Hp$ has nontangential limit $L$ at $\ii y$ if
$f(w_n)\to L$ along every such sequence, or equivalently, if $f(w)\to L$
within every cone $\operatorname{Cone}_\ell(\ii y)$
\cite[Chapter~2, p.~38]{axler-bourdon-ramey}.
For $|w_n|\to\infty$, we use the same convention with
$\operatorname{Cone}_\ell(0)$ \cite[p.~491, before (2.6)]{elliott-jury}.
Thus
\begin{equation}\label{131}
 \begin{aligned}
 \angle\lim_{w\to\ii y}f(w)=L
 &\quad\Longleftrightarrow\quad
 \lim_{\substack{w\to\ii y\\w\in\operatorname{Cone}_\ell(\ii y)}}f(w)=L
 \quad\text{for every }\ell>0,\\
 \angle\lim_{w\to\infty}f(w)=L
 &\quad\Longleftrightarrow\quad
 \lim_{\substack{|w|\to\infty\\w\in\operatorname{Cone}_\ell(0)}}f(w)=L
 \quad\text{for every }\ell>0.
 \end{aligned}
\end{equation}

\begin{lemma}\label{132}
Let $y\in\R$ satisfy $A(0,y)<\infty$. Then the limit
\[
 p(\ii y):=\lim_{x\downarrow0}p(x+\ii y)
\]
exists and belongs to $\ii\R$. Both formulas in \eqref{129}
hold for $w\in\Hp$ and $v=\ii y$. Moreover,
\begin{equation}\label{133}
 \angle\lim_{w\to\ii y}\frac{p(w)-p(\ii y)}{w-\ii y}=A(0,y)>0.
\end{equation}
\end{lemma}

\begin{proof}
Since $A(0,y)<\infty$, we have $\nu_p(\{y\})=0$.
Fix $w\in\Hp$. To extend \eqref{129} to $v=\ii y$, we first
take $v=x+\ii y$ with $x>0$.
By $|v-\ii t|\ge|y-t|$, Cauchy--Schwarz and
\eqref{126}, we obtain
\begin{equation}\label{134}
 \begin{aligned}
 \frac1{|w-\ii t|\,|v-\ii t|}&\le\frac1{|w-\ii t|\,|y-t|}
       \qquad\text{for $\nu_p$-almost every $t$},\\
 \int_\R\frac{\dd\nu_p(t)}{|w-\ii t|\,|y-t|}
 &\le\sqrt{A(w)A(0,y)}<\infty .
 \end{aligned}
\end{equation}
By
\eqref{134}, we apply dominated convergence
to the integral in \eqref{129} to obtain
\begin{equation}\label{135}
 \begin{aligned}
 \lim_{x\downarrow0}\bigl(p(w)-p(x+\ii y)\bigr)
 &=\lim_{x\downarrow0}(v-w)\int_\R\frac{\dd\nu_p(t)}{(w-\ii t)(v-\ii t)}\\
 &=(\ii y-w)\int_\R\frac{\dd\nu_p(t)}{(w-\ii t)(\ii y-\ii t)} .
 \end{aligned}
\end{equation}
Thus $p(\ii y)$ exists. By \eqref{113}
and \eqref{126},
\[
 0<\Re p(x+\ii y)=xA(x,y)\le xA(0,y)\longrightarrow0
 \qquad(x\downarrow0).
\]
Hence $p(\ii y)\in\ii\R$. The left side of
\eqref{135} is now $p(w)-p(\ii y)$,
so the identity in \eqref{129} holds for $v=\ii y$.
By the triangle inequality and \eqref{134},
\[
 |p(w)-p(\ii y)|
 \le |w-\ii y|\int_\R\frac{\dd\nu_p(t)}{|w-\ii t|\,|y-t|}
 \le |w-\ii y|\sqrt{A(w)A(0,y)} .
\]
Since $A(\ii y)=A(0,y)$, this proves the inequality in
\eqref{129} for $v=\ii y$ as well.

By \eqref{131}, it suffices to prove
\eqref{133} as $w\to\ii y$ within
$\operatorname{Cone}_\ell(\ii y)$ for each fixed $\ell>0$.
For such $w$, \eqref{130} gives
\[
 |y-t|\le|\Im w-t|+|\Im w-y|
 <|\Im w-t|+\ell\Re w\le(1+\ell)|w-\ii t|.
\]
Hence
\begin{equation}\label{136}
 \begin{aligned}
 \frac{1}{|w-\ii t|\,|y-t|}
 &\le\frac{1+\ell}{(y-t)^2}\qquad\text{for $\nu_p$-almost every $t$},\\
 \int_\R\frac{1+\ell}{(y-t)^2}\dd\nu_p(t)
 &=(1+\ell)A(0,y)<\infty .
 \end{aligned}
\end{equation}
By \eqref{135}, \eqref{136}
and \eqref{126}, dominated convergence gives
\[
 \frac{p(w)-p(\ii y)}{w-\ii y}
 =-\int_\R\frac{\dd\nu_p(t)}{(w-\ii t)(\ii y-\ii t)}
 \longrightarrow-\int_\R\frac{\dd\nu_p(t)}{(\ii y-\ii t)^2}
 =A(0,y)>0.
\]
\end{proof}

\subsubsection{Estimates for the relative increment}

Since $\Re p(w)>0$ by \eqref{113}, for $w\in\Hp$ we have
\[
 2\Re w<2\Re w+\Re p(w)
 =\Re\bigl(2\Re w+p(w)\bigr)
 \le |2\Re w+p(w)|\le 2\Re w+|p(w)|.
\]
Thus \eqref{28},
\eqref{111} and \eqref{113} give
\begin{equation}\label{137}
 \frac{\mathfrak d(w)}{2+\mathfrak d(w)}
 \le d_{\mathrm{ph}}(w,F(w))=\frac{|p(w)|}{|2\Re w+p(w)|}
 \le\frac{\mathfrak d(w)}2.
\end{equation}

For $w_n=F_n(w_0)$ with $w_0\in\Hp$, \eqref{137}
and Schwarz--Pick give
\begin{equation}\label{138}
 2d_{\mathrm{ph}}(w_n,w_{n+1})\le\mathfrak d(w_n)
 \le\frac{2d_{\mathrm{ph}}(w_n,w_{n+1})}{1-d_{\mathrm{ph}}(w_n,w_{n+1})}
 \le\frac{2d_{\mathrm{ph}}(w_0,w_1)}{1-d_{\mathrm{ph}}(w_0,w_1)}.
\end{equation}
For $z=\chi^{-1}(w_0)$, \eqref{28}
gives $d_{\mathrm{ph}}(w_n,w_{n+1})=
d_{\mathrm{ph}}(\varphi_n(z),\varphi_{n+1}(z))$.
Thus \eqref{138} and the definition in
Section~\ref{26} give, for every $w_0\in\Hp$,
\begin{equation}\label{139}
 \varphi\text{ has zero hyperbolic step}
 \quad\Longleftrightarrow\quad
 \mathfrak d(F_n(w_0))\to0\qquad(n\to\infty).
\end{equation}

For $v,w\in\Hp$, \eqref{30} and Schwarz--Pick
applied to $p:\Hp\to\Hp$ give
\begin{equation}\label{140}
 \big|\log|p(v)|-\log|p(w)|\big|
 \le d_{\mathrm h}(p(v),p(w))\le d_{\mathrm h}(v,w).
\end{equation}
Since $|v+\bar w|^2-|v-w|^2=4\Re v\,\Re w$ and
$|v+\bar w|\le 2\Re v+|v-w|$, \eqref{140}
and \eqref{28} yield
\begin{equation}\label{141}
 \begin{aligned}
 \frac{\mathfrak d(v)}{\mathfrak d(w)}
 &=\frac{|p(v)|}{|p(w)|}\frac{\Re w}{\Re v}
 \le e^{d_{\mathrm h}(v,w)}\frac{\Re w}{\Re v}=\left(\frac{|v+\bar w|+|v-w|}{2\Re v}\right)^2
 \le\left(1+\frac{|v-w|}{\Re v}\right)^2 .
 \end{aligned}
\end{equation}
For $|v-w|\le\sigma\Re w$, we have $\Re v\ge(1-\sigma)\Re w$, so
\eqref{141} gives
\begin{equation}\label{142}
 \sup_{|v-w|\le\sigma\Re w}\mathfrak d(v)\le (1-\sigma)^{-2}\mathfrak d(w)
 \qquad (0<\sigma<1).
\end{equation}
Taking $w=x+\ii y$ and $v=xu+\ii y$ in \eqref{141}
gives, for each nonempty compact $K\subset\Hp$,
\begin{equation}\label{143}
 \sup_{u\in K}\mathfrak d(xu+\ii y)
 \le\left[\sup_{u\in K}\left(1+\frac{|u-1|}{\Re u}\right)^2\right]
    \mathfrak d(x+\ii y).
\end{equation}

\subsubsection{The increment at infinity and sublevel sets}

By \eqref{110}, \eqref{111} and
the angular derivative formula \cite[(2.6)--(2.7), p.~491]{elliott-jury},
\begin{equation}\label{144}
 \angle\lim_{w\to\infty}\frac{p(w)}{w}
 =\angle\lim_{w\to\infty}\left(\frac{F(w)}{w}-1\right)
 =d_\varphi^{-1}-1=0.
\end{equation}

Fix $0<\beta<\pi/2$. For $w\in\Hp$,
\begin{equation}\label{145}
 |\arg w|\le\beta
 \quad\Longleftrightarrow\quad
 \frac{|\Im w|}{\Re w}=\tan|\arg w|\le\tan\beta .
\end{equation}
This sector lies in $\operatorname{Cone}_\ell(0)$ for $\ell>\tan\beta$.
Since $|w|/\Re w\le1/\cos\beta$ there, \eqref{113}
and \eqref{144} give
\begin{equation}\label{146}
 \sup_{\substack{|w|>X\\|\arg w|\le\beta}}\mathfrak d(w)
 \le\frac1{\cos\beta}
     \sup_{\substack{|w|>X\\|\arg w|\le\beta}}
     \left|\frac{p(w)}{w}\right|\longrightarrow0
 \qquad(X\to+\infty).
\end{equation}

For $\epsilon>0$, set
\begin{equation}\label{147}
 W_\epsilon=\{w\in\Hp:\mathfrak d(w)<\epsilon\}.
\end{equation}

\begin{lemma}\label{148}
For every $\epsilon>0$, $W_\epsilon$ is a nonempty simply connected
domain and $W_\epsilon+t\subseteq W_\epsilon$ for all $t\ge0$.
For each $\ell>0$, $\operatorname{Cone}_\ell(X)\subseteq W_\epsilon$
for all sufficiently large $X>0$.
\end{lemma}

\begin{proof}
The set $W_\epsilon$ is open by continuity. Taking $v=w+t$ in
\eqref{141} gives
\[
 \frac{\mathfrak d(w+t)}{\mathfrak d(w)}
 \le\left(\frac{2\Re w+t+t}{2(\Re w+t)}\right)^2=1\qquad(t\ge0),
\]
so $W_\epsilon+t\subseteq W_\epsilon$. For $X>0$, each
$w\in\operatorname{Cone}_\ell(X)$ satisfies $|w|>X$ and
$|\Im w|<\ell\Re w$. Thus \eqref{146}
with $\beta=\arctan\ell$ gives
\[
 \sup_{w\in\operatorname{Cone}_\ell(X)}\mathfrak d(w)
 \le\sup_{\substack{|w|>X\\|\arg w|\le\arctan\ell}}
    \mathfrak d(w)\longrightarrow0\qquad(X\to+\infty).
\]
Fix $X$ with $\operatorname{Cone}_1(X)\subseteq W_\epsilon$.
For any nonempty compact $K\subset W_\epsilon$, take
\[
 x_0>\max_{w\in K}\max\{\Re w,X+|\Im w|\}.
\]
The homotopy $w\mapsto w+t(x_0-\Re w)$, $0\le t\le1$, stays in
$W_\epsilon$ by right translation and sends $K$ into the vertical
segment $\{x_0+\ii y:|y|<x_0-X\}\subset\operatorname{Cone}_1(X)$.
For two points this gives a path by joining their images in the segment.
For the image of a loop, the translated loop contracts linearly there
to $x_0$. Hence $W_\epsilon$ is simply connected.
\end{proof}

\subsection{Hyperbolic step and slopes at fixed characters}\label{149}

\subsubsection{Positive hyperbolic step}\label{150}

\begin{prop}\label{151}
Let $\varphi$ be a parabolic nonautomorphism with positive
hyperbolic step. Then $\sigma_{\rm e}(C_\varphi)=\sigma(C_\varphi)
=\overline\D$ and $r_\Phi=1$.
\end{prop}

\begin{proof}
Cowen's iteration theorem \cite{cowen} and the positive-step
criterion \cite[Proposition~4.9 and its proof, pp.~98--99]{cowen-spectrum}
give $g\in\Hol(\D,\D)$ and a parabolic automorphism $\psi$ with
\[
 g\circ\varphi=\psi\circ g,\qquad
 \psi(z)=\frac{(1-2\ii\varepsilon)z-1}{z-1-2\ii\varepsilon},
 \qquad \varepsilon\in\{-1,1\}.
\]
Set $h=\ii\chi\circ g$. By \eqref{18},
$\chi\circ\psi=\chi-\ii\varepsilon$ and $\chi(\D)=\Hp$. Hence direct computations give
\[
 \begin{aligned}
 h\circ\varphi&=\ii\chi\circ\psi\circ g
 =\ii(\chi\circ g-\ii\varepsilon)=h+\varepsilon,\\
 \Im h&=\Re(\chi\circ g)>0.
 \end{aligned}
\]
By Lemma~\ref{79} and \eqref{2},
\[
 \sigma_{\rm e}(C_\varphi)=\sigma(C_\varphi)
 =\rho(C_\varphi)\overline\D=\overline\D .
\]

For $t=\varepsilon$, we have
\[
 (\varepsilon h)\circ\varphi=\varepsilon h+1,\qquad
 b_t=e^{\ii t(\varepsilon h)}=e^{\ii h},\qquad |b_t|=e^{-\Im h}\le1.
\]
Since $e^{\ii t}\ne1$ and $\rho(C_\varphi)=1$,
Corollary~\ref{78}(ii) applied to $\varepsilon h$
gives $r_\Phi=1$.
\end{proof}

\subsubsection{Fixed characters}

\begin{prop}\label{152}
Let $(z_\alpha)$ be a net in $\D$ with $\delta_{z_\alpha}\to m\in\Max$
and let $w_\alpha=\chi(z_\alpha)$. Then
\begin{equation}\label{153}
 m\in\Fix(\Phi)
 \quad\Longleftrightarrow\quad
 d_{\mathrm{ph}}(z_\alpha,\varphi(z_\alpha))\to0
 \quad\Longleftrightarrow\quad
 \mathfrak d(w_\alpha)\to0 .
\end{equation}
\end{prop}

\begin{proof}
The second equivalence follows from \eqref{28}
and \eqref{137}. For the first, suppose
$d_{\mathrm{ph}}(z_\alpha,\varphi(z_\alpha))\to0$. For every $f\in H^\infty$,
Schwarz--Pick gives
\begin{equation}\label{154}
 |f(\varphi(u))-f(u)|
 \le 2\|f\|_\infty d_{\mathrm{ph}}(u,\varphi(u))\qquad(u\in\D).
\end{equation}
Taking $u=z_\alpha$ in \eqref{154} gives
$f(\varphi(z_\alpha))-f(z_\alpha)\to0$. Hence
$\Phi(m)(f)=m(f\circ\varphi)=m(f)$, so $m\in\Fix(\Phi)$.

Conversely, suppose $m\in\Fix(\Phi)$. By \eqref{18}
and \eqref{111},
\[
 \varphi-\id
 =2(p\circ\chi)\cdot\frac{1}{1+\chi}
 \cdot\frac{1}{1+\chi\circ\varphi}.
\]
All three factors have positive real part by \eqref{112} and
\[
 \Re\frac{1}{1+w}=\frac{1+\Re w}{|1+w|^2}>0\qquad(w\in\Hp).
\]
Lemma~\ref{72} with $I=1$ therefore gives
$d_{\mathrm{ph}}(z_\alpha,\varphi(z_\alpha))\to0$.
\end{proof}

\subsubsection{Angles and quotient limits at fixed characters}\label{155}

\begin{prop}\label{156}
Let $\varphi$ be a parabolic nonautomorphism. Then
\begin{equation}\label{157}
 \arctan J_\Phi
 =\bigcap_{\epsilon>0}\overline{\arg p(W_\epsilon)}
 =[\theta_-,\theta_+],
\end{equation}
where $-\pi/2\le\theta_-\le\theta_+\le\pi/2$ and
$\{\theta_-,\theta_+\}\subseteq\vartheta_\varphi(E_{\Phi,+}\cup E_{\Phi,-})$.
If $J_\Phi$ is bounded, then
\begin{equation}\label{158}
 J_\Phi=[\tan\theta_-,\tan\theta_+]
 =\operatorname{conv}\bigl(J_{\Phi,-}\cup J_{\Phi,+}\bigr).
\end{equation}
\end{prop}

\begin{proof}
For $\epsilon>0$, put
\[
 K_\epsilon=\overline{\{\delta_{\chi^{-1}(w)}:w\in W_\epsilon\}}^{\,\Max}.
\]
For $m\in\Fix(\Phi)$, density of evaluations and \eqref{153}
give a net $\delta_{\chi^{-1}(w_\alpha)}\to m$ with $\mathfrak d(w_\alpha)\to0$.
Thus $w_\alpha\in W_\epsilon$ eventually for each $\epsilon>0$, so $m\in K_\epsilon$.
Conversely, if $m\in\bigcap_{\epsilon>0}K_\epsilon$, continuity of the Gelfand
transform, \eqref{154} and
\eqref{137} give, for $f\in H^\infty$,
\[
 |m(f\circ\varphi-f)|
 \le 2\|f\|_\infty\sup_{w\in W_\epsilon}d_{\mathrm{ph}}(w,F(w))
 \le \epsilon\|f\|_\infty\qquad(\epsilon>0).
\]
Letting $\epsilon\downarrow0$ gives $\Phi(m)=m$. Hence
$\Fix(\Phi)=\bigcap_{\epsilon>0}K_\epsilon$.
By \eqref{115} and compactness of $K_\epsilon$,
$\vartheta_\varphi(K_\epsilon)=\overline{\arg p(W_\epsilon)}$.
Since $\Fix(\Phi)\subseteq K_\epsilon$ for every $\epsilon>0$, we have
\[
 \vartheta_\varphi(\Fix(\Phi))
 \subseteq\bigcap_{\epsilon>0}\vartheta_\varphi(K_\epsilon).
\]
For the reverse inclusion, let
$\theta\in\bigcap_{\epsilon>0}\vartheta_\varphi(K_\epsilon)$.
Then $K_\epsilon\cap\vartheta_\varphi^{-1}(\{\theta\})$ is nonempty
for every $\epsilon>0$. These compact sets decrease as
$\epsilon\downarrow0$, so
\[
 \varnothing\ne
 \bigcap_{\epsilon>0}\bigl(K_\epsilon\cap\vartheta_\varphi^{-1}(\{\theta\})\bigr)
 =\Fix(\Phi)\cap\vartheta_\varphi^{-1}(\{\theta\}).
\]
Thus $\theta\in\vartheta_\varphi(\Fix(\Phi))$. By \eqref{116},
\[
 \arctan J_\Phi=\vartheta_\varphi(\Fix(\Phi))
 =\bigcap_{\epsilon>0}\vartheta_\varphi(K_\epsilon)
 =\bigcap_{\epsilon>0}\overline{\arg p(W_\epsilon)} .
\]
By Lemma~\ref{148}, each $W_\epsilon$ is nonempty
and connected. Hence the intersection is a nonempty compact interval
$[\theta_-,\theta_+]$.

Fix $\theta\in\{\theta_-,\theta_+\}$. Since
$\theta\in\overline{\arg p(W_{1/j})}$ for every $j\ge1$, choose
$w_j=x_j+\ii y_j\in W_{1/j}$ with $|\arg p(w_j)-\theta|<1/j$.
Pass to a subsequence on which $\sigma y_j\ge0$ for a fixed
$\sigma\in\{-1,1\}$. Set
$L_j(u)=x_j u+\ii y_j$. By \eqref{143},
\[
 \sup_{u\in K}\mathfrak d(L_j(u))\lesssim_K\mathfrak d(w_j)\to0
 \qquad\text{for every compact }K\subset\Hp.
\]
Since $L_j(\Hp)=\Hp$ and $\Re p>0$ by \eqref{112},
$\arg(p\circ L_j)=\Im\log(p\circ L_j)$ is harmonic on $\Hp$ and
$|\arg(p\circ L_j)|<\pi/2$.
By \cite[Theorem~2.6, pp.~35--36]{axler-bourdon-ramey}, we can pass
to a subsequence that converges uniformly on every compact subset of $\Hp$.
Its limit is harmonic by \cite[Theorem~1.23, p.~16]{axler-bourdon-ramey}.
For each $u\in\Hp$, $\mathfrak d(L_j(u))\to0$, so $L_j(u)\in W_\epsilon$
eventually for every $\epsilon>0$. Hence
\[
 \lim_j\arg p(L_j(u))\in
 \bigcap_{\epsilon>0}\overline{\arg p(W_\epsilon)}=[\theta_-,\theta_+].
\]
Since $L_j(1)=w_j$ and $\arg p(w_j)\to\theta$, the limit attains
its minimum or maximum at $1$ and is therefore identically $\theta$
by the maximum principle.

Applying both limits at $u=1+\ii\sigma k$ for each fixed $k\ge1$,
we can choose $j_k$ strictly increasing so that
\[
 v_k=L_{j_k}(1+\ii\sigma k),\qquad
 \mathfrak d(v_k)<1/k,\qquad |\arg p(v_k)-\theta|<1/k .
\]
Since $\mathfrak d(v_k)\to0$, \eqref{127}
gives $|v_k|\to\infty$.
Since $\sigma\Im v_k=\sigma y_{j_k}+kx_{j_k}\ge k\Re v_k$, we obtain
\[
 \sigma\Im v_k\ge\frac{|v_k|}{\sqrt{1+k^{-2}}}\to+\infty,\qquad
 \frac{1+\Re v_k}{\sigma\Im v_k}
 \le\frac1{\sigma\Im v_k}+\frac1k\to0 .
\]
By \eqref{153}, every subnet limit $m$ of
$\delta_{\chi^{-1}(v_k)}$ lies in $\Fix(\Phi)$.
Equations \eqref{42} and \eqref{115}
give $m\in E_{\Phi,+}\cup E_{\Phi,-}$ and $\vartheta_\varphi(m)=\theta$.

If $J_\Phi$ is bounded, \eqref{157} gives
$-\pi/2<\theta_-\le\theta_+<\pi/2$. Applying \eqref{116}
to both $\theta_-$ and $\theta_+$ yields
\[
 \{\tan\theta_-,\tan\theta_+\}
 \subseteq J_{\Phi,-}\cup J_{\Phi,+}
 \subseteq J_\Phi=[\tan\theta_-,\tan\theta_+].
\]
Taking convex hulls gives \eqref{158}.
\end{proof}

\begin{prop}\label{159}
Let $\varphi$ be a parabolic nonautomorphism. For $m\in\Fix(\Phi)$, set
\[
 \Sigma_\Phi(m)=\left\{\lim_\alpha e^{-s_\alpha p(w_\alpha)}:
 w_\alpha\in\Hp,\ s_\alpha\ge0,\ \delta_{\chi^{-1}(w_\alpha)}\to m\right\}.
\]
Then
\begin{equation}\label{160}
 \Sigma_\Phi=\bigcup_{m\in\Fix(\Phi)}\Sigma_\Phi(m),\qquad
 \Sigma_\Phi^{\rm e}=\bigcup_{m\in E_{\Phi,+}\cup E_{\Phi,-}}\Sigma_\Phi(m).
\end{equation}
For each $m\in\Fix(\Phi)$,
\[
 \Sigma_\Phi(m)=
 \begin{cases}
  \Gamma_{\tan\vartheta_\varphi(m)}, & |\vartheta_\varphi(m)|<\pi/2,\\
  \overline\D, & |\vartheta_\varphi(m)|=\pi/2.
 \end{cases}
\]
If $J_\Phi$ is bounded, then
\[
 \Sigma_\Phi=\Gamma_{J_\Phi},\qquad
 \Sigma_\Phi^{\rm e}=\Gamma_{J_{\Phi,-}}\cup\Gamma_{J_{\Phi,+}}.
\]
If $J_\Phi$ is unbounded, then $\Sigma_\Phi^{\rm e}=\Sigma_\Phi=\overline\D$.
\end{prop}

\begin{proof}
Substituting \eqref{118} into \eqref{5}
gives the first identity in \eqref{160}. Restricting $m$
to $E_{\Phi,+}\cup E_{\Phi,-}$ gives the second.

Fix $m\in\Fix(\Phi)$. By density of evaluations, we can take a net
$(w_\alpha)$ in $\Hp$ with $\delta_{\chi^{-1}(w_\alpha)}\to m$.
For any such net and $s_\alpha\ge0$, set
\[
 t_\alpha=s_\alpha\Re p(w_\alpha),\qquad
 c_\alpha=\frac{\Im p(w_\alpha)}{\Re p(w_\alpha)}.
\]
By \eqref{118},
\begin{equation}\label{161}
 \frac{\omega_{s_\alpha}(\varphi(\chi^{-1}(w_\alpha)))}
      {\omega_{s_\alpha}(\chi^{-1}(w_\alpha))}
 =e^{-s_\alpha p(w_\alpha)}=e^{-t_\alpha}e^{-\ii t_\alpha c_\alpha}.
\end{equation}
Since $\Re p>0$, we have $\Sigma_\Phi(m)\subseteq\overline\D$ and
can prescribe any $t_\alpha\ge0$ by taking $s_\alpha=t_\alpha/\Re p(w_\alpha)$.
In particular, $t_\alpha=1/\mathfrak d(w_\alpha)\to\infty$ by
\eqref{153}, so $0\in\Sigma_\Phi(m)$.

For $0<|\lambda|\le1$, put $t=-\log|\lambda|$. Separating modulus and
phase in \eqref{161} gives
\[
 e^{-s_\alpha p(w_\alpha)}\longrightarrow\lambda
 \quad\Longleftrightarrow\quad
 t_\alpha\longrightarrow t,\qquad
 e^{-\ii t_\alpha c_\alpha}\longrightarrow\lambda/|\lambda| .
\]
By \eqref{115},
$\arg p(w_\alpha)\to\vartheta_\varphi(m)$, and
$c_\alpha=\tan(\arg p(w_\alpha))$. If $|\vartheta_\varphi(m)|<\pi/2$,
then $c_\alpha\to\tan\vartheta_\varphi(m)$, so every nonzero limit is
$e^{-t(1+\ii\tan\vartheta_\varphi(m))}$. Conversely, for any $t\ge0$,
taking $s_\alpha=t/\Re p(w_\alpha)$ gives $t_\alpha=t$ and hence this limit.
Since $0\in\Sigma_\Phi(m)$, we conclude from \eqref{8} that
\[
 \Sigma_\Phi(m)
 =\{0\}\cup\{e^{-t(1+\ii\tan\vartheta_\varphi(m))}:t\ge0\}
 =\Gamma_{\tan\vartheta_\varphi(m)}.
\]

If $|\vartheta_\varphi(m)|=\pi/2$, then $|c_\alpha|\to\infty$. Eventually
$c_\alpha\ne0$, and $u\mapsto e^{-\ii u c_\alpha}$ maps
$[t,t+2\pi/|c_\alpha|]$ onto $\T$. Choose $t_\alpha$ in this interval
so that $e^{-\ii t_\alpha c_\alpha}=\lambda/|\lambda|$ and set
$s_\alpha=t_\alpha/\Re p(w_\alpha)$. Since
$0\le t_\alpha-t\le 2\pi/|c_\alpha|\to0$, $e^{-s_\alpha p(w_\alpha)}\to\lambda$.
Thus $\Sigma_\Phi(m)=\overline\D$.

If $J_\Phi$ is bounded, \eqref{116} gives
$|\vartheta_\varphi(m)|<\pi/2$ for every $m\in\Fix(\Phi)$.
By \eqref{160}, \eqref{7}
and \eqref{8},
\[
 \begin{aligned}
 \Sigma_\Phi
 &=\bigcup_{m\in\Fix(\Phi)}\Gamma_{\tan\vartheta_\varphi(m)}
   =\bigcup_{c\in J_\Phi}\Gamma_c=\Gamma_{J_\Phi},\\
 \Sigma_\Phi^{\rm e}
 &=\bigcup_{m\in E_{\Phi,+}\cup E_{\Phi,-}}\Gamma_{\tan\vartheta_\varphi(m)}
   =\bigcup_{c\in J_{\Phi,-}\cup J_{\Phi,+}}\Gamma_c
   =\Gamma_{J_{\Phi,-}}\cup\Gamma_{J_{\Phi,+}}.
 \end{aligned}
\]
If $J_\Phi$ is unbounded, Proposition~\ref{156} gives
$m\in E_{\Phi,+}\cup E_{\Phi,-}$ with $|\vartheta_\varphi(m)|=\pi/2$.
For this $m$, $\Sigma_\Phi(m)=\overline\D$, so \eqref{160} gives
\[
 \overline\D\subseteq\Sigma_\Phi^{\rm e}
 \subseteq\Sigma_\Phi\subseteq\overline\D .
\]
\end{proof}

\subsubsection{Bounded slopes and zero hyperbolic step}

\begin{lemma}\label{162}
Let $\varphi$ be a parabolic nonautomorphism with bounded $J_\Phi$.
Then $\varphi$ has zero hyperbolic step. For each $0<\delta<1$,
there exists $a_\delta>0$ such that for every $w\in\Hp$,
\begin{equation}\label{163}
 d_{\mathrm{ph}}(w,F(w))\ge\delta
 \quad\Longrightarrow\quad
 \Re F(w)-\Re w=\Re p(w)\ge a_\delta\Re w.
\end{equation}
\end{lemma}

\begin{proof}
By boundedness of $J_\Phi$ choose $\theta_0<\pi/2$ with
$[\theta_-,\theta_+]\subset(-\theta_0,\theta_0)$. The compact intervals
in \eqref{157} decrease to $[\theta_-,\theta_+]$, so for some
$\epsilon_0>0$ we have $|\arg p|<\theta_0$ on $W_{\epsilon_0}$.

For $\sqrt{A(w)}<\tfrac14\min\{\epsilon_0,\cos\theta_0\}$, take
$v=w+|p(w)|/\sqrt{A(w)}$. By \eqref{126},
$A(v)\le A(w)$. Hence \eqref{129} gives
\[
 \begin{aligned}
 |p(v)-p(w)|&\le |v-w|A(w)=\sqrt{A(w)}\,|p(w)|,\\
 \mathfrak d(v)=\frac{\left|p\left(v\right)\right|}{\Re v}&\le\frac{(1+\sqrt{A(w)})|p(w)|}{\Re w+|p(w)|/\sqrt{A(w)}}
 \le (1+\sqrt{A(w)})\sqrt{A(w)}<\epsilon_0 .
 \end{aligned}
\]
Thus $v\in W_{\epsilon_0}$, so $|\arg p(v)|<\theta_0$. Hence $\Re p(v)\ge\cos\theta_0\,|p(v)|$ and
\[
 \begin{aligned}
 \Re p(w)&\geq\Re p\left(v\right)-\left|p\left(v\right)-p\left(w\right)\right|\ge \cos{\theta}_{0}\,|p(v)|-|p(v)-p(w)|\\
 &\ge(\cos\theta_0-2\sqrt{A(w)})|p(w)|
 \ge\tfrac12\cos\theta_0\,|p(w)|.
 \end{aligned}
\]
Dividing by $\Re w$ gives $A(w)\ge\tfrac12\cos\theta_0\,\mathfrak d(w)$.
For all other $w$, $A(w)\ge\tfrac1{16}\min\{\epsilon_0,\cos\theta_0\}^2$.
Hence
\begin{equation}\label{164}
 A(w)\gtrsim\min\{\mathfrak d(w),1\}\qquad(w\in\Hp).
\end{equation}
If $d_{\mathrm{ph}}(w,F(w))\ge\delta$, then $\mathfrak d(w)\ge2\delta$
by \eqref{137}. Thus
$\Re p(w)=A(w)\Re w\gtrsim\min\{2\delta,1\}\Re w$, proving
\eqref{163}.

Along an orbit $w_n=F_n(w_0)$, \eqref{138} gives
$\sup_n\mathfrak d(w_n)<\infty$. By \eqref{164},
\[
 \frac{\Re p(w_n)}{\Re w_n}=A(w_n)
 \gtrsim\min\{\mathfrak d(w_n),1\}
 \ge\frac{\mathfrak d(w_n)}{1+\sup_j\mathfrak d(w_j)} .
\]
Hence $|p(w_n)|\lesssim_{w_0}\Re p(w_n)$. Summing $w_{k+1}-w_k=p(w_k)$ gives
\[
 |\Im w_{n}-\Im w_{0}|=\left|\sum_{k=0}^{n-1}\Im p\left({w}_{k}\right)\right|\le\sum_{k=0}^{n-1}|p(w_{k})|
 {\lesssim}_{w_{0}}\sum_{k=0}^{n-1}\Re p(w_{k})=\Re w_{n}-\Re w_{0}.
\]
Since $\Re w_n\ge\Re w_0>0$,
\begin{equation}\label{165}
 \frac{|\Im w_n|}{\Re w_n}
 \le\frac{|\Im w_n-\Im w_0|+|\Im w_0|}{\Re w_n}\lesssim_{w_0}1.
\end{equation}
By the Denjoy--Wolff theorem and \eqref{165},
$w_n\to\infty$ nontangentially. Thus \eqref{146}
gives $\mathfrak d(w_n)\to0$, and \eqref{139} gives
zero hyperbolic step.
\end{proof}

\subsection{Inverse fibers and local Hardy rates at zero step}\label{166}

For $w=\chi(u)$, \eqref{28} and
\eqref{110} give
$d_{\mathrm{ph}}(w,F(w))=d_{\mathrm{ph}}(u,\varphi(u))$.
For $0<\delta<1$, we therefore use the same notation for the following
sets in $\D$ and their images under $\chi$.
\begin{equation}\label{167}
 \begin{aligned}
 D_\delta&=\{u\in\D:d_{\mathrm{ph}}(u,\varphi(u))\ge\delta\},\\
 D_\delta^c&=\D\setminus D_\delta
            =\{u\in\D:d_{\mathrm{ph}}(u,\varphi(u))<\delta\},\\[4pt]
 D_\delta&=\{w\in\Hp:d_{\mathrm{ph}}(w,F(w))\ge\delta\},\\
 D_\delta^c&=\Hp\setminus D_\delta
            =\{w\in\Hp:d_{\mathrm{ph}}(w,F(w))<\delta\}.
 \end{aligned}
\end{equation}

\begin{lemma}\label{168}
Let $\varphi\in\Hol(\D,\D)$ with $\varphi\ne\id$. Then
$D_\delta\ne\varnothing$ for every $0<\delta<1$.
\end{lemma}

\begin{proof}
Suppose $D_\delta=\varnothing$ for some $0<\delta<1$. For every $u\in\D$,
\eqref{27}, the triangle inequality
and $|u|<1$ give
\[
 \begin{aligned}
 |\varphi(u)-u|
 &\le\delta|1-\bar u\varphi(u)|=\delta\bigl|1-|u|^2-\bar u(\varphi(u)-u)\bigr|\le\delta(1-|u|^2)+\delta|\varphi(u)-u|.
 \end{aligned}
\]
By the maximum modulus principle,
\[
 \max_{|u|\le r}|\varphi(u)-u|
 =\max_{|u|=r}|\varphi(u)-u|
 \le\frac{\delta(1-r^2)}{1-\delta}\longrightarrow0
 \qquad(r\uparrow1).
\]
Thus $\varphi=\id$, a contradiction.
\end{proof}

For the rest of this subsection, assume that $\varphi$ has zero
hyperbolic step. Since $\alpha_n=\varphi_n(0)$,
\begin{equation}\label{169}
 d_{\mathrm{ph}}(\alpha_n,\alpha_{n+1})\longrightarrow0,
 \qquad\alpha_n\in D_\delta^c\quad\text{for all large }n.
\end{equation}
In the Gelfand topology, set
\[
 E_\delta=\overline{\{\delta_u:u\in D_\delta\}}^{\,\Max}.
\]
Each $m\in E_\delta$ is the limit of a net of evaluations on $D_\delta$,
so $E_\delta\cap\Fix(\Phi)=\varnothing$ by \eqref{153}.

For $n\ge1$, set
\begin{equation}\label{170}
 \mathfrak P_n(\delta,u)=\sum_{\varphi_n(v)=u}\frac{1-|v|^2}{1-|u|^2}
 \quad(u\in D_\delta),\qquad
 \mathfrak P_n(\delta)=\sup_{u\in D_\delta}\mathfrak P_n(\delta,u).
\end{equation}
Preimages are counted with multiplicity, and an empty sum is zero.

\begin{lemma}\label{171}
For every $0<\delta<1$, $\mathfrak P_n(\delta)<\infty$ for each $n\ge1$, and
$\mathfrak P_n(\delta)^{1/n}$ converges as $n\to\infty$. For all sufficiently
large $n$,
\begin{equation}\label{172}
 1-e^{-2N_{\varphi_n}(u)}\asymp_\delta N_{\varphi_n}(u)
 \asymp_\delta(1-|u|^2)\mathfrak P_n(\delta,u)\qquad(u\in D_\delta).
\end{equation}
\end{lemma}
\begin{proof}
For $u,z\in\D$, applying \eqref{29} twice
and then Schwarz--Pick gives
\[
 \begin{aligned}
 d_{\mathrm{ph}}(u,\varphi(u))
 &\le d_{\mathrm{ph}}(u,z)+d_{\mathrm{ph}}(z,\varphi(z))
+d_{\mathrm{ph}}(\varphi(z),\varphi(u))\le 2d_{\mathrm{ph}}(u,z)+d_{\mathrm{ph}}(z,\varphi(z)).
 \end{aligned}
\]
Thus for $u\in D_\delta$ and $z\in D_{\delta/2}^c$,
\eqref{167} gives
\begin{equation}\label{173}
 2d_{\mathrm{ph}}(u,z)\ge
 d_{\mathrm{ph}}(u,\varphi(u))-d_{\mathrm{ph}}(z,\varphi(z))>\delta/2.
\end{equation}
By \eqref{169}, choose $a\in\{\alpha_n:n\ge0\}$
with $\varphi(a)\in D_{\delta/2}^c$. Taking $z=\varphi(a)$ in
\eqref{173} gives $d_{\mathrm{ph}}(u,\varphi(a))\ge\delta/4$.
For $\varphi(v)=u$ we have $v\ne a$, and \eqref{27} gives
\[
 1-|v|^2=\frac{|1-\bar a v|^2}{1-|a|^2}
             \bigl(1-d_{\mathrm{ph}}(a,v)^2\bigr)
 \lesssim_a\log\frac1{d_{\mathrm{ph}}(a,v)} .
\]
Summing over the preimages and using \eqref{45} and
$\log(1/t)\lesssim_\delta1-t^2$ for $\delta/4\le t\le1$, we obtain
\[
 \begin{aligned}
 \mathfrak P_1(\delta,u)
 &\lesssim_a\frac{\log(1/d_{\mathrm{ph}}(\varphi(a),u))}{1-|u|^2}
 \lesssim_{a,\delta}
 \frac{1-d_{\mathrm{ph}}(\varphi(a),u)^2}{1-|u|^2}=\frac{1-|\varphi(a)|^2}{|1-\overline{\varphi(a)}u|^2}
 \le\frac{1+|\varphi(a)|}{1-|\varphi(a)|}.
 \end{aligned}
\]
Hence $\mathfrak P_1(\delta)<\infty$. If $\varphi_{n_1}(v)=u\in D_\delta$,
Schwarz--Pick gives
\[
 \delta\le d_{\mathrm{ph}}(u,\varphi(u))
 =d_{\mathrm{ph}}(\varphi_{n_1}(v),\varphi_{n_1}(\varphi(v)))
 \le d_{\mathrm{ph}}(v,\varphi(v)),
\]
so $v\in D_\delta$.
For $n_1,n_2\ge1$ with $\mathfrak P_{n_1}(\delta),\mathfrak P_{n_2}(\delta)<\infty$,
splitting the fibers of $\varphi_{n_1}\circ\varphi_{n_2}$ and
multiplying the multiplicities gives
\[
 \mathfrak P_{n_1+n_2}(\delta,u)
 =\sum_{\varphi_{n_1}(v)=u}\frac{1-|v|^2}{1-|u|^2}\mathfrak P_{n_2}(\delta,v)
 \le \mathfrak P_{n_1}(\delta,u)\mathfrak P_{n_2}(\delta).
\]
Taking the supremum over $u\in D_\delta$ gives
$\mathfrak P_{n_1+n_2}(\delta)\le \mathfrak P_{n_1}(\delta)\mathfrak P_{n_2}(\delta)$.
Since $\mathfrak P_1(\delta)<\infty$,
induction gives $\mathfrak P_n(\delta)\le \mathfrak P_1(\delta)^n<\infty$ for all $n\ge1$.
If $\mathfrak P_N(\delta)=0$ for some $N$, then $\mathfrak P_n(\delta)=0$ for all $n\ge N$.
Otherwise $\mathfrak P_n(\delta)^{1/n}$ converges by submultiplicativity.

For $u\in D_\delta\setminus\varphi_n(\D)$, the sums in
\eqref{44} and \eqref{170} are empty, so
\[
 1-e^{-2N_{\varphi_n}(u)}=N_{\varphi_n}(u)=(1-|u|^2)\mathfrak P_n(\delta,u)=0.
\]
It remains to prove \eqref{172} for
$u\in D_\delta\cap\varphi_n(\D)$. For large $n$,
$\alpha_n\in D_{\delta/2}^c$ by \eqref{169}.
Taking $z=\alpha_n$ in \eqref{173} gives
$d_{\mathrm{ph}}(u,\alpha_n)\ge\delta/4$, so \eqref{45} at $0$ gives
$N_{\varphi_n}(u)\le\log(1/d_{\mathrm{ph}}(\alpha_n,u))\le\log(4/\delta)$.
Thus $1-e^{-2N_{\varphi_n}(u)}\asymp_\delta N_{\varphi_n}(u)$, and
\[
 \begin{aligned}
  1-e^{-2N_{\varphi_n}(u)}
  &=1-\prod_{\varphi_n(v)=u}|v|^2\le\sum_{\varphi_n(v)=u}(1-|v|^2)=(1-|u|^2)\mathfrak P_n(\delta,u)\le 2N_{\varphi_n}(u).
 \end{aligned}
\]
This proves \eqref{172}.
\end{proof}

For $0<\delta<1$, define
\begin{equation}\label{174}
 Q_\delta=\lim_{n\to\infty}\mathfrak P_n(\delta)^{1/n}.
\end{equation}

For each $0\ne f\in H^\infty$, put
\[
 \beta(f):=\frac{f\circ\varphi-f}{2\|f\|_\infty}.
\]
Dividing \eqref{154} by $2\|f\|_\infty$ gives
\begin{equation}\label{175}
 |\beta(f)(u)|\le d_{\mathrm{ph}}(u,\varphi(u))\qquad(u\in\D).
\end{equation}

\begin{lemma}\label{176}
For every $0\ne f\in H^\infty$ and $0<\delta<1$,
\begin{equation}\label{177}
 \{m\in\Max:|\widehat{\beta(f)}(m)|>\delta\}\subseteq E_\delta.
\end{equation}
Moreover,
\begin{equation}\label{178}
 \Max\setminus\Fix(\Phi)
 =\bigcup_{0\ne f\in H^\infty}\{m\in\Max:|\widehat{\beta(f)}(m)|>0\}.
\end{equation}
\end{lemma}

\begin{proof}
The set $\{|\widehat{\beta(f)}|>\delta\}$ is open, so by density of
evaluations and \eqref{175},
\[
 \{|\widehat{\beta(f)}|>\delta\}
 \subseteq\overline{\{\delta_u:|\beta(f)(u)|>\delta\}}^{\,\Max}
 \subseteq E_\delta .
\]
The cover in \eqref{178} follows from
$2\|f\|_\infty\widehat{\beta(f)}(m)=\Phi(m)(f)-m(f)$.
\end{proof}

For $n\ge0$, $0<\delta<1$ and $0<r<1$, let
$\mathfrak R_{n,\delta,r}^\Phi\colon H^2(\D)\to L^2(\T,\mu_\T)$ be given by
\begin{equation}\label{179}
 (\mathfrak R_{n,\delta,r}^\Phi g)(\xi)
 =\mathbf1_{D_\delta}(\varphi_n(r\xi))\,g(\varphi_n(r\xi)),
 \qquad \xi\in\T .
\end{equation}
Since $0\le\mathbf1_{D_\delta}\le1$, \eqref{179}
and \eqref{1} give
\[
 \|\mathfrak R_{n,\delta,r}^\Phi g\|_{L^2(\T)}^2
 \le\int_\T |(C_\varphi^n g)(r\xi)|^2\,\dd\mu_\T(\xi)
 \le\|C_\varphi^n g\|_2^2\le\|C_\varphi^n\|^2\|g\|_2^2.
\]
Hence $\|\mathfrak R_{n,\delta,r}^\Phi\|\le\|C_\varphi^n\|$.

\begin{lemma}\label{180}
For each $0<\delta<1$, there exist an integer $n_\delta\ge1$,
$\varepsilon_\delta\in(0,1)$ and constants $c_\delta,C_\delta>0$
such that for every $n>n_\delta$,
\begin{equation}\label{181}
 c_\delta \mathfrak P_n(\delta)\le\|\mathfrak L_{n,E_{\delta/8}}^\Phi\|^2
 \le C_\delta \mathfrak P_n(\varepsilon_\delta)
\end{equation}
and
\begin{equation}\label{182}
 \sup_{0<r<1}\|\mathfrak R_{n,\delta,r}^\Phi\|^2
 \le C_\delta \mathfrak P_n(\varepsilon_\delta).
\end{equation}
\end{lemma}

\begin{proof}
By Lemma~\ref{168}, $E_{\delta/8}$ is nonempty.
It is compact and disjoint from $\Fix(\Phi)$, so a finite subcover in
\eqref{178} gives $f_1,\ldots,f_k\in H^\infty\setminus\{0\}$
and $t$ with
\[
 0<t<1,\qquad
 t\le\min_{m\in E_{\delta/8}}\max_{1\le i\le k}|\widehat{\beta(f_i)}(m)|.
\]
Put $\varepsilon_\delta=t/2$ and choose a smooth function
$\eta_t\colon[0,\infty)\to[0,1]$ with $\eta_t(s)=0$ for $s\le t^2/4$
and $\eta_t(s)=1$ for $s\ge t^2$. To estimate
$\|\mathfrak R_{n,\delta,r}^\Phi g\|_{L^2(\T)}^2$ for $g\in H^2(\D)$, define
\[
 \mathfrak U_g(z)=|g(z)|^2\sum_{i=1}^k\eta_t\!\left(|\beta(f_i)(z)|^2\right),
 \qquad z\in\D.
\]
For $z\in D_\delta$, we have $\delta_z\in E_\delta\subseteq E_{\delta/8}$.
Thus $\max_i|\beta(f_i)(z)|\ge t$, and
\begin{equation}\label{183}
 \mathfrak U_g(z)\ge\mathbf1_{D_\delta}(z)|g(z)|^2\qquad(z\in\D).
\end{equation}

Write $\Delta=4\partial_z\partial_{\bar z}$ for the planar Laplacian.
For $z\in D_{t/2}^c$, \eqref{175} gives
$|\beta(f_i)(z)|\le d_{\mathrm{ph}}(z,\varphi(z))<t/2$ for every $i$,
so $\mathfrak U_g(z)=\Delta \mathfrak U_g(z)=0$.

For $\phi\in\Hol(\D)$ and a real-valued $C^2$ function $\mathfrak V$ on a
neighborhood of $\phi(\D)$, the chain rule gives
\begin{equation}\label{184}
 \Delta_z(\mathfrak V\circ\phi)
 =4\partial_z\!\left[((\partial_{\bar u}\mathfrak V)\circ\phi)\,\overline{\phi'}\right]
 =((\Delta \mathfrak V)\circ\phi)|\phi'|^2 .
\end{equation}
For each $i$, take $\phi=\beta(f_i)$ and $\mathfrak V(u)=\eta_t(|u|^2)$.
By \eqref{184} and the product rule,
\[
 \begin{aligned}
 \Delta(\mathfrak V\circ\phi)
 &=4\bigl(\eta_t'(|\phi|^2)+|\phi|^2\eta_t''(|\phi|^2)\bigr)|\phi'|^2,\\
 \Delta\bigl(|g|^2(\mathfrak V\circ\phi)\bigr)
 &=4|g'|^2\eta_t(|\phi|^2)+|g|^2\Delta(\mathfrak V\circ\phi)+8{\eta}_{t}'(|\phi{|}^{2})\Re\bigl(g\overline{g'}\,\bar{\phi}\phi'\bigr).
 \end{aligned}
\]
Since $|\phi|\le1$ and $\eta_t',\eta_t''$ are bounded,
\[
 \begin{aligned}
 \bigl|\Delta\bigl(|g|^2\eta_t(|\phi|^2)\bigr)\bigr|
 &\lesssim_\delta |g'|^2+|g'||g\phi'|+|g\phi'|^2\lesssim |g'|^2+|(\phi g)'|^2,
 \end{aligned}
\]
where $g\phi'=(\phi g)'-\phi g'$.
For normalized area $\dd A$ and $G(u)=\sum_{j\ge0}a_j u^j\in H^2$,
\[
 \int_\D(1-|u|^2)|G'(u)|^2\,\dd A(u)
 =\sum_{j\ge1}\frac{j}{j+1}|a_j|^2\le\|G\|_2^2 .
\]
Taking $G=g$ and $G=\beta(f_i)g$ gives
\begin{equation}\label{185}
 \int_\D (1-|u|^2)|\Delta \mathfrak U_g(u)|\,\dd A(u)
 \lesssim_\delta \|g\|_2^2+\sum_{i=1}^k\|\beta(f_i)g\|_2^2
 \lesssim_\delta\|g\|_2^2 .
\end{equation}

By \eqref{169} and Lemma~\ref{171}, choose
an integer $n_\delta\ge1$ such that for every $n>n_\delta$,
$\alpha_n\in D_{t/2}^c$ and \eqref{172}
holds for both $\delta$ and $t/2$. Fix $n>n_\delta$ and $0<r<1$.
For $u\in D_{t/2}$, \eqref{44} and
\eqref{172} give
\begin{equation}\label{186}
 N_{\varphi_n(r\,\cdot)}(u)
 =\sum_{\substack{\varphi_n(v)=u\\|v|<r}}\log\frac{r}{|v|}
 \le N_{\varphi_n}(u)\lesssim_\delta (1-|u|^2)\mathfrak P_n(t/2).
\end{equation}
Since $\mathfrak U_g\in C^\infty(\D)$ and $r<1$, the function
$z\mapsto\mathfrak U_g(\varphi_n(rz))$ is smooth on
$\{|z|<1/r\}\supset\overline\D$ and has value
$\mathfrak U_g(\varphi_n(0))=\mathfrak U_g(\alpha_n)=0$ at $0$.
Applying \eqref{184} with
$\phi(z)=\varphi_n(rz)$ and $\mathfrak V=\mathfrak U_g$ gives
\[
 \begin{aligned}
 \Delta_z[\mathfrak U_g(\varphi_n(rz))]
 &=(\Delta\mathfrak U_g)(\varphi_n(rz))\,r^2|\varphi_n'(rz)|^2\le |(\Delta\mathfrak U_g)(\varphi_n(rz))|\,r^2|\varphi_n'(rz)|^2 .
 \end{aligned}
\]
Writing $\dd x\dd y/(2\pi)=\tfrac12\dd A(z)$ for $z=x+\ii y$,
we apply Green's formula as in \cite[p.~313]{garnett} and then
Shapiro's change-of-variables formula
\cite[Section~4.3, p.~389]{shapiro-essential}. The factor $2$ on
the right in that formula cancels the $2$ in
$\log(1/|z|^2)=2\log(1/|z|)$. Thus
\begin{equation}\label{187}
 \begin{aligned}
  &\int_\T \mathfrak U_g(\varphi_n(r\xi))\,\dd\mu_\T(\xi)=\tfrac12\int_\D\Delta_z[\mathfrak U_g(\varphi_n(rz))]\log\frac1{|z|}\,\dd A(z)\\
  &\le\tfrac12\int_\D|(\Delta \mathfrak U_g)(\varphi_n(rz))|\,
       r^2|\varphi_n'(rz)|^2\log\frac1{|z|}\,\dd A(z)\\
  &=\tfrac12\int_\D|\Delta \mathfrak U_g(u)|\,N_{\varphi_n(r\,\cdot)}(u)\,\dd A(u)\\
  &\lesssim_\delta \mathfrak P_n(t/2)\int_{D_{t/2}}(1-|u|^2)|\Delta \mathfrak U_g(u)|\,\dd A(u)
   \lesssim_\delta \mathfrak P_n(t/2)\|g\|_2^2 .
 \end{aligned}
\end{equation}
Since $\Delta\mathfrak U_g=0$ off $D_{t/2}$, the last two bounds follow
from \eqref{186} and \eqref{185},
respectively.
By \eqref{183}, the first integral in
\eqref{187} dominates $\|\mathfrak R_{n,\delta,r}^\Phi g\|_{L^2(\T)}^2$,
proving \eqref{182}.

For $g\in H^\infty$, apply \eqref{14} to
$g,\beta(f_1),\ldots,\beta(f_k)$ with
$B(w_0,\ldots,w_k)=|w_0|^2\sum_i\eta_t(|w_i|^2)$.
By Fatou's theorem and dominated convergence
($0\le\mathfrak U_g\le k\|g\|_\infty^2$), \eqref{187} yields
\[
 \begin{aligned}
 \|\mathfrak L_{n,E_{\delta/8}}^\Phi g\|_2^2
 &\le\int_\Max|\widehat g|^2\sum_i\eta_t(|\widehat{\beta(f_i)}|^2)\,\dd\mu_n^\Phi\\
 &=\lim_{r\uparrow1}\int_\T\mathfrak U_g(\varphi_n(r\xi))\,\dd\mu_\T(\xi)
 \le C_\delta\mathfrak P_n(t/2)\|g\|_2^2 .
 \end{aligned}
\]
Taking the supremum over the $H^2$ unit sphere by density of $H^\infty$
gives the upper bound in \eqref{181}.

For the lower bound in \eqref{181}, fix $u\in D_\delta$.
The estimate $\|\mathfrak L_{n,E_{\delta/8}}^\Phi\|^2
\ge c_\delta\mathfrak P_n(\delta,u)$ is immediate if $\mathfrak P_n(\delta,u)=0$.
We may therefore assume $\mathfrak P_n(\delta,u)>0$.
Lemma~\ref{48} and \eqref{172} give
\begin{equation}\label{188}
 \|P_{B_{\varphi_n,u}}1\|_2^2
 =1-e^{-2N_{\varphi_n}(u)}
 \asymp_\delta (1-|u|^2)\mathfrak P_n(\delta,u)>0 .
\end{equation}
Put $f=\beta(\psi_u)e_u$.
Since $\psi_u(u)=0$ and $\|\psi_u\|_\infty=1$, we have
\[
 |\beta(\psi_u)(u)|=\tfrac12|\psi_u(\varphi(u))|
 =\tfrac12 d_{\mathrm{ph}}(u,\varphi(u))\ge\tfrac{\delta}{2}.
\]
By \eqref{49}, $f\circ\varphi_n-f(u)\in B_{\varphi_n,u}H^2$.
Multiplication by $P_{B_{\varphi_n,u}}1$ preserves this subspace since
$\|P_{B_{\varphi_n,u}}1\|_\infty\le2$ by Lemma~\ref{48}.
Orthogonality therefore gives
\[
 f(u)\|P_{B_{\varphi_n,u}}1\|_2^2
 =\int_\T(f\circ\varphi_n)^*\bigl|(P_{B_{\varphi_n,u}}1)^*\bigr|^2\,\dd\mu_\T .
\]
By \eqref{23},
$\|e_u\|_\infty\le\sqrt{1-|u|^2}/(1-|u|)\le2/\sqrt{1-|u|^2}$.
Thus on $\{|(\beta(\psi_u)\circ\varphi_n)^*|\le\delta/8\}$,
\[
 |(f\circ\varphi_n)^*|
 \le\frac{\delta}{8}\|e_u\|_\infty
 \le\frac{\delta}{4\sqrt{1-|u|^2}} .
\]
On the complement, \eqref{14} with
$B(w_1,w_2)=\mathbf1_{\{|w_1|>\delta/8\}}|w_1w_2|^2$ gives
\[
 \begin{aligned}
 &\int_{\{|(\beta(\psi_u)\circ\varphi_n)^*|>\delta/8\}}
       |(f\circ\varphi_n)^*|^2\,\dd\mu_\T\\
 &\quad=\int_{\{|\widehat{\beta(\psi_u)}|>\delta/8\}}
       |\widehat{\beta(\psi_u)}|^2|\widehat e_u|^2\,\dd\mu_n^\Phi
 \le\|\mathfrak L_{n,E_{\delta/8}}^\Phi e_u\|_2^2 ,
 \end{aligned}
\]
where we used \eqref{177} and
$\|\beta(\psi_u)\|_\infty\le1$. By Cauchy--Schwarz, the contribution
of this set to the pairing is at most
\[
 \|\mathfrak L_{n,E_{\delta/8}}^\Phi e_u\|_2
 \|P_{B_{\varphi_n,u}}1\|_\infty\|P_{B_{\varphi_n,u}}1\|_2 .
\]
Combining the two estimates with $|f(u)|\ge\delta/(2\sqrt{1-|u|^2})$ gives
\begin{equation}\label{189}
 \frac{\delta\|P_{B_{\varphi_n,u}}1\|_2^2}{2\sqrt{1-|u|^2}}
 \le\frac{\delta\|P_{B_{\varphi_n,u}}1\|_2^2}{4\sqrt{1-|u|^2}}
       +2\|P_{B_{\varphi_n,u}}1\|_2\|\mathfrak L_{n,E_{\delta/8}}^\Phi e_u\|_2 .
\end{equation}
In \eqref{189}, subtracting the first term
on the right and dividing by
$2\|P_{B_{\varphi_n,u}}1\|_2>0$ gives, by \eqref{188},
\[
 \|\mathfrak L_{n,E_{\delta/8}}^\Phi\|
 \ge\|\mathfrak L_{n,E_{\delta/8}}^\Phi e_u\|_2
 \ge\frac{\delta\|P_{B_{\varphi_n,u}}1\|_2}{8\sqrt{1-|u|^2}}
 \gtrsim_\delta \sqrt{\mathfrak P_n(\delta,u)} .
\]
The constant is independent of $u$ and $n>n_\delta$. Squaring and
taking the supremum over $u\in D_\delta$ proves the lower bound by
\eqref{170}.
\end{proof}

\begin{theorem}\label{190}
For a zero-step parabolic nonautomorphism,
\begin{equation}\label{191}
 r_\Phi=\sup_{0<\delta<1}\mathcal A_\Phi(E_\delta)
       =\sup_{0<\delta<1}\sqrt{Q_\delta}.
\end{equation}
\end{theorem}

\begin{proof}
For $m\notin\Fix(\Phi)$, choose $0\ne f\in H^\infty$ with
$|\widehat{\beta(f)}(m)|>0$ by \eqref{178}.
Take $0<\delta<\min\{1,|\widehat{\beta(f)}(m)|\}$.
By \eqref{177}, $E_\delta$ contains an open
neighborhood of $m$. Thus \eqref{16} gives
$\kappa_\Phi(m)\le\mathcal A_\Phi(E_\delta)$. Conversely, each
nonempty $E_\delta$ is compact and disjoint from $\Fix(\Phi)$, so
\eqref{39} gives
\[
 \mathcal A_\Phi(E_\delta)\le\max_{m\in E_\delta}\kappa_\Phi(m)\le r_\Phi.
\]
Since $\mathcal A_\Phi(\varnothing)=0$, taking suprema proves the first
equality in \eqref{191}.

Taking $2n$th roots and upper limits in \eqref{181}
and using \eqref{174} gives
\[
 \sqrt{Q_\delta}\le\mathcal A_\Phi(E_{\delta/8})
 \le\sqrt{Q_{\varepsilon_\delta}}.
\]
Since $E_\delta\subseteq E_{\delta/8}$, the supremum of
$\mathcal A_\Phi(E_{\delta/8})$ over $0<\delta<1$ equals that of
$\mathcal A_\Phi(E_\delta)$. Taking suprema gives the second equality
in \eqref{191}.
\end{proof}

For $0<\delta<1$ and $q>r_\Phi$, \eqref{191} gives
$\mathfrak P_n(\varepsilon_\delta)^{1/(2n)}\to\sqrt{Q_{\varepsilon_\delta}}\le r_\Phi<q$.
For all sufficiently large $n$, \eqref{182} therefore gives
\[
 \sup_{0<r<1}\|\mathfrak R_{n,\delta,r}^\Phi\|
 \le\sqrt{C_\delta\mathfrak P_n(\varepsilon_\delta)}
 \le\sqrt{C_\delta}\,q^n .
\]
For the remaining finitely many $n$, use
$\|\mathfrak R_{n,\delta,r}^\Phi\|\le\|C_\varphi^n\|$ and enlarge the
constant to dominate $q^{-n}\|C_\varphi^n\|$. This gives
\begin{equation}\label{192}
 \sup_{0<r<1}\|\mathfrak R_{n,\delta,r}^\Phi\|
 \le C_{\delta,q}q^n\qquad(n\ge0).
\end{equation}

\section{The Abel model for bounded slopes}\label{193}

Assume that $J_\Phi$ is bounded. By Lemma~\ref{162},
$\varphi$ has zero hyperbolic step.

\subsection{The local Abel flow}\label{194}

\begin{lemma}\label{195}
The limit
\[
 h(w)=\lim_{n\to\infty}
 \frac{F_n(w)-F_n(1)}{F_{n+1}(1)-F_n(1)},\qquad w\in\Hp,
\]
exists locally uniformly on $\Hp$. The map $h$ satisfies
$h\circ F=h+1$ and is univalent on $D_{1/3}^c$.
\end{lemma}

\begin{proof}
For zero hyperbolic step the convergence and the Abel equation follow
from the Baker--Pommerenke theorem as stated in
\cite[Theorem~B, p.~14 of the preprint]{poggi-semiconjugations}
(see also \cite[Section~3]{contreras-diaz-pommerenke}).
Under $z=\ii w$ with base point $z_0=\ii$, both differences in the
normalized iterates acquire the same factor $\ii$.
For $w\in D_{1/3}^c$, \eqref{167},
\eqref{113} and \eqref{138} give
\[
 A(w)\le\mathfrak d(w)
 \le\frac{2d_{\mathrm{ph}}(w,F(w))}{1-d_{\mathrm{ph}}(w,F(w))}<1 .
\]
Thus for distinct $w,v\in D_{1/3}^c$, \eqref{129} gives
\[
 |F(w)-F(v)|\ge |w-v|-|p(w)-p(v)|
 \ge |w-v|\bigl(1-\sqrt{A(w)A(v)}\bigr)>0 .
\]
Since $d_{\mathrm{ph}}(F(w),F_2(w))\le d_{\mathrm{ph}}(w,F(w))$ by
Schwarz--Pick, $F(D_{1/3}^c)\subseteq D_{1/3}^c$. Hence every $F_n$
is injective there. Fix $v\in D_{1/3}^c$. On any open disk in
$D_{1/3}^c$ omitting $v$, the zero-free functions
\[
 w\longmapsto\frac{F_n(w)-F_n(v)}{F_{n+1}(1)-F_n(1)}
\]
converge locally uniformly to $h(w)-h(v)$. Since $h\circ F=h+1$,
$h$ is nonconstant on $\Hp$. By the identity theorem and Hurwitz's
theorem, $h(w)-h(v)$ has no zero in that disk. Thus $h$ is univalent
on $D_{1/3}^c$.
\end{proof}

Write $[\theta_-,\theta_+]=\arctan J_\Phi$
as in \eqref{157} and define
\[
 I_*=\bigl(-\pi/2-\theta_-,\,\pi/2-\theta_+\bigr).
\]

\begin{lemma}\label{196}
Let $I$ be an open interval with $0\in I$ and $\overline I\subset I_*$.
With $\operatorname{Cone}_\ell$ and $W_\eta$ as in
\eqref{130} and \eqref{147},
there exist $\ell>\ell_1>0$
such that for every sufficiently small $\eta>0$ there are $\eps>0$
and a $1/\ell$-Lipschitz function $b:\R\to(0,\infty)$ with
\[
 \Omega=\{x+\ii y:x>b(y)\},\qquad W_\eps\subseteq\Omega\subseteq W_\eta,
 \qquad \overline\Omega\subsetneq W_{4\eta},
\]
where $\overline\Omega$ is the closure in $\mathbb C$.
The graph function satisfies $b(y)=o(|y|)$ as $|y|\to\infty$.
There is a holomorphic flow $\Theta_z:\Omega\to\Omega$ with
$\Theta_1=F|_\Omega$. For $w\in\Omega$ and $z\ne0$ with $\arg z\in I$,
\begin{equation}\label{197}
 \Theta_z(w)\in\operatorname{Cone}_{\ell_1}(w),\qquad
 |1+\Theta_z(w)|\le |1+w|e^{2\eta |z|}.
\end{equation}
\end{lemma}

\begin{proof}
Let $h$ be the Abel map in Lemma~\ref{195}.
Write $B(w,r)=\{v\in\mathbb C:|v-w|<r\}$. For $0<\eta\le1/6$,
\eqref{142} with $\sigma=1/2$ and
\eqref{137} give
\[
 \begin{aligned}
 \mathfrak d(v)&\le4\mathfrak d(w)<4\eta
     &&(w\in W_\eta,\ v\in B(w,\Re w/2)),\\
 d_{\mathrm{ph}}(v,F(v))&\le\tfrac12\mathfrak d(v)<2\eta\le\tfrac13
     &&(v\in W_{4\eta}).
 \end{aligned}
\]
Since $|F(w)-w|=|p(w)|<\eta\Re w$ on $W_\eta$, we have
\begin{equation}\label{198}
 \{w,F(w)\}\subseteq B(w,\Re w/4)\subseteq B(w,\Re w/2)
 \subseteq W_{4\eta}\subseteq D_{1/3}^c\qquad(w\in W_\eta).
\end{equation}
By Lemma~\ref{195} and \eqref{198},
$h$ is univalent on $B(w,\Re w/2)$. For $|v-w|=\Re w/4$,
Koebe's growth theorem \cite[Section~2.3]{duren} gives
\[
 |h(v)-h(w)|\le
 \frac{|h'(w)|\,|v-w|}{(1-2|v-w|/\Re w)^2}
 =4|h'(w)|\,|v-w|.
\]
On $|v-w|=\Re w/4$ this gives
\[
 \left|\frac{h(v)-h(w)-h'(w)(v-w)}{(v-w)^2}\right|
 \le \frac{5|h'(w)|}{|v-w|}=\frac{20|h'(w)|}{\Re w}.
\]
The singularity at $w$ is removable, so the maximum modulus principle gives
\[
 |h(v)-h(w)-h'(w)(v-w)|
 \le20|h'(w)|\,\frac{|v-w|^2}{\Re w}
 \qquad (|v-w|\le\Re w/4).
\]
Take $v=F(w)$ as permitted by \eqref{198}.
Since $h(F(w))-h(w)=1$ and $F(w)-w=p(w)$, division by $|h'(w)p(w)|$ gives
\begin{equation}\label{199}
 \left|\frac{1}{h'(w)p(w)}-1\right|\le20\mathfrak d(w)
 \qquad(w\in W_\eta).
\end{equation}

The interval $\overline I+[\theta_-,\theta_+]$ is compact in
$(-\pi/2,\pi/2)$, so we can choose $\ell_1,t>0$ such that
\begin{equation}\label{200}
 \overline I+[\theta_--2t,\theta_++2t]
 \subset(-\arctan\ell_1,\arctan\ell_1).
\end{equation}
Take $\ell>\max\{\ell_1,8\}$. The compact sets
$\overline{\arg p(W_\eta)}$ decrease to $[\theta_-,\theta_+]$ by
\eqref{157}. For the chosen $t$, there is therefore
$\eta_t>0$ such that
\begin{equation}\label{201}
 \theta_--t<\arg p(w)<\theta_++t\qquad(w\in W_{\eta_t}).
\end{equation}
Take $0<\eta\le\min\{1/40,\eta_t,t/40\}$. For $w\in W_\eta$,
\eqref{199} gives
\[
 \Re\!\left(\frac{1}{h'(w)p(w)}\right)\ge1-20\eta\ge\tfrac12,
 \qquad \left|\Im\!\left(\frac{1}{h'(w)p(w)}\right)\right|\le20\eta .
\]
Since $\Re p(w)>0$, the principal arguments satisfy
\[
 \begin{gathered}
 \arg p(w),\ \arg\!\left(\frac{1}{h'(w)p(w)}\right)\in(-\pi/2,\pi/2),\\
 \arg(1/h'(w))=\arg p(w)+\arg\!\left(\frac{1}{h'(w)p(w)}\right),\\
 \left|\arg\!\left(\frac{1}{h'(w)p(w)}\right)\right|
 \le\arctan\frac{20\eta}{1-20\eta}\le40\eta\le t.
 \end{gathered}
\]
Then adding $\arg z\in I$ puts $\arg z+\arg(1/h'(w))$ in
$(-\arctan\ell_1,\arctan\ell_1)$ by \eqref{200}.
This and \eqref{199} give
\begin{equation}\label{202}
 \frac{z}{h'(w)}\in\operatorname{Cone}_{\ell_1}(0),\qquad
 \frac{1}{|h'(w)|}\le(1+20\eta)|p(w)|\le2\eta\Re w
 \qquad(w\in W_\eta,\ z\ne0,\ \arg z\in I).
\end{equation}

Set
\[
 \eps=\frac{\eta}{(1+\sqrt{1+\ell^2})^2},\qquad
 \Omega=W_\eps+\operatorname{Cone}_\ell(0).
\]
For $u\in W_\eps$ and $v\in\operatorname{Cone}_\ell(0)$,
\eqref{141} gives
\[
 \frac{|v|}{\Re(u+v)}\le\frac{|v|}{\Re v}\le\sqrt{1+\ell^2},
 \qquad
 \mathfrak d(u+v)\le (1+\sqrt{1+\ell^2})^2\mathfrak d(u)<\eta .
\]
Since $W_\eps$ is open, each $u\in W_\eps$ can be written as
$(u-r)+r$ with $u-r\in W_\eps$ and $r>0$. Thus
\begin{equation}\label{203}
 W_\eps\subseteq\Omega\subseteq W_\eta .
\end{equation}
Since $x+\ii y\in\operatorname{Cone}_\ell(u)$ exactly when
$x>\Re u+|y-\Im u|/\ell$, taking the union over $u\in W_\eps$ gives
\begin{equation}\label{204}
 \Omega=\{x+\ii y:x>b(y)\},\qquad
 b(y)=\inf_{u\in W_\eps}\left(\Re u+\frac{|y-\Im u|}{\ell}\right).
\end{equation}
Since $W_\eps$ is nonempty, $b$ is finite and nonnegative. The
functions in the infimum are all $1/\ell$-Lipschitz, so
$\operatorname{Lip}b\le1/\ell$.

If $b(y)=0$, \eqref{204} gives
$x+\ii y\in\Omega\subseteq W_\eta$ for all $x>0$. By
\eqref{113} and \eqref{126},
\[
 A(0,y)=\lim_{x\downarrow0} A(x,y)\le\eta,\qquad
 |p(x+\ii y)|\le\eta x\longrightarrow0 ,
\]
where the first equality follows by monotone convergence.
Hence the boundary value in Lemma~\ref{132} satisfies
$p(\ii y)=\lim_{x\downarrow0}p(x+\ii y)=0$.
Fix $s\in(\ell_1,\ell)$ and set $w=x+\ii(y+sx)$.
Since $b(y+sx)\le sx/\ell<x$, we have $w\in\Omega$ for $x>0$.
Also $|\Im w-y|=sx<\ell\Re w$, so $w\in\operatorname{Cone}_\ell(\ii y)$.
By \eqref{131} and
\eqref{133},
\[
 \frac{p(w)}{x(1+\ii s)}\longrightarrow A(0,y)>0
 \quad\Longrightarrow\quad
 \arg p(w)\longrightarrow\arctan s>\arctan\ell_1
 \qquad(x\downarrow0).
\]
But \eqref{200} with $0\in I$ and
\eqref{201} give
$|\arg p(w)|<\arctan\ell_1$ on $W_\eta$. This contradiction
shows that $b(y)>0$ for every $y\in\R$.

Since $b>0$, the closure $\overline\Omega$ in $\mathbb C$ lies in $\Hp$.
Taking relative closures in \eqref{203} and using
continuity of $\mathfrak d$ on $\Hp$ gives
\begin{equation}\label{205}
 \overline\Omega=\overline\Omega^{\,\Hp}
 \subseteq\overline{W_\eta}^{\,\Hp}
 \subseteq\{w\in\Hp:\mathfrak d(w)\le\eta\}\subseteq W_{4\eta}.
\end{equation}
Since $W_{4\eta}$ is open, a small shift of $b(y)+\ii y$ to the left
lies in $W_{4\eta}\setminus\overline\Omega$. Thus
$\overline\Omega\subsetneq W_{4\eta}$.

For each $a>0$, $|\arg(a|y|+\ii y)|=\arctan(1/a)<\pi/2$ when $y\ne0$.
By \eqref{146} and \eqref{203},
$a|y|+\ii y\in W_\eps\subseteq\Omega$ for large $|y|$,
so $0<b(y)<a|y|$. As $a>0$ was arbitrary,
\begin{equation}\label{206}
 b(y)=o(|y|)\qquad(|y|\to\infty).
\end{equation}

For $w=x+\ii y\in\Omega$ and $v\in\overline{\operatorname{Cone}_\ell(0)}$,
\[
 \Re(w+v)-b(\Im(w+v))
 \ge x-b(y)+\Re v-\frac{|\Im v|}{\ell}>0 .
\]
This gives
\begin{equation}\label{207}
 \Omega+\overline{\operatorname{Cone}_\ell(0)}\subseteq\Omega .
\end{equation}
For $x+\ii y\in W_{\eps/16}$, \eqref{142}
with $\sigma=3/4$ gives $x/4+\ii y\in W_\eps\subseteq\Omega$. Thus
\begin{equation}\label{208}
 b(y)\le x/4\qquad(x+\ii y\in W_{\eps/16}).
\end{equation}

By \eqref{203} and \eqref{198},
$\Omega\subseteq W_\eta\subseteq D_{1/3}^c$, so $h$ is univalent on
$\Omega$ by Lemma~\ref{195}. Set $\Theta_0=\id_\Omega$. For
$w\in\Omega$ and $z\ne0$ with $\arg z\in I$, define
\begin{equation}\label{209}
 \Theta_z(w)=h^{-1}(h(w)+z).
\end{equation}
Since $h(\Omega)$ is open, the segment $h(w)+sz$ lies in $h(\Omega)$
for $s$ near zero. As long as the segment stays there, put
$u(s)=h^{-1}(h(w)+sz)$. Differentiating $h(u(s))=h(w)+sz$ and using
\eqref{202} gives
\begin{equation}\label{210}
 u'(s)=\frac{z}{h'(u(s))}\in\operatorname{Cone}_{\ell_1}(0),\qquad
 |u'(s)|\le2\eta|z|\Re u(s)\le2\eta|z|\,|1+u(s)|.
\end{equation}
Integrate $|\Im u'|<\ell_1\Re u'$ and
$(\log|1+u|)'\le |u'|/|1+u|$ from $0$ to $s>0$ to get
\begin{equation}\label{211}
 u(s)\in\operatorname{Cone}_{\ell_1}(w),\qquad
 |1+u(s)|\le |1+w|e^{2\eta|z|s}.
\end{equation}
If the segment first leaves $h(\Omega)$ at $s_*\in(0,1]$, then
\eqref{210} and \eqref{211} give
\[
 \sup_{0<s<s_*}|u'(s)|\le2\eta|z|\,|1+w|e^{2\eta|z|}.
\]
Thus $u$ is Lipschitz on $[0,s_*)$ and by \eqref{207},
\[
 \lim_{s\uparrow s_*}u(s)=u_*\in
 w+\overline{\operatorname{Cone}_{\ell_1}(0)}\subseteq\Omega .
\]
This contradicts $h(w)+s_*z=h(u_*)\in h(\Omega)$. Hence
\eqref{209} is well defined and \eqref{211}
at $s=1$ proves \eqref{197}.

Formula \eqref{209} makes $(z,w)\mapsto\Theta_z(w)$
holomorphic and gives
\begin{equation}\label{212}
 \Theta_{z_1}(\Theta_{z_2}(w))=h^{-1}(h(w)+z_1+z_2)=\Theta_{z_1+z_2}(w)
\end{equation}
for times $z_1,z_2,z_1+z_2$ with arguments in $I$.
For $w\in\Omega$, we have $w,\Theta_1(w)\in\Omega\subseteq W_\eta$.
Thus \eqref{198} gives
$F(w),\Theta_1(w)\in D_{1/3}^c$.
Since $h(\Theta_1(w))=h(w)+1=h(F(w))$, Lemma~\ref{195} gives
\begin{equation}\label{213}
 \Theta_1(w)=F(w)\qquad(w\in\Omega).
\end{equation}
\end{proof}

Let $\Omega=\{x+\ii y:x>b(y)\}$ for a Lipschitz function
$b:\R\to\R$. Since $|b'|\le\operatorname{Lip}b$ almost everywhere,
arclength on $\partial\Omega$ in the parametrization $y\mapsto b(y)+\ii y$
satisfies
\begin{equation}\label{214}
 \dd\sigma_\Omega=\sqrt{1+|b'(y)|^2}\,\dd y,\qquad
 \dd y\le\dd\sigma_\Omega\le\sqrt{1+(\operatorname{Lip}b)^2}\,\dd y .
\end{equation}
Fix $\ell_1>0$ with $\ell_1\operatorname{Lip}b<1$.
Then $\operatorname{Cone}_{\ell_1}(b(y)+\ii y)\subseteq\Omega$,
since $b(y+\Im v)\le b(y)+(\operatorname{Lip}b)|\Im v|<b(y)+\Re v$
for $v\in\operatorname{Cone}_{\ell_1}(0)$.
For $g\in\Hol(\Omega)$, set
\begin{equation}\label{215}
 (\mathcal M_\Omega g)(y)=\sup_{w\in\operatorname{Cone}_{\ell_1}(b(y)+\ii y)}|g(w)|,\qquad
 E^2(\Omega)=\{g\in\Hol(\Omega):\mathcal M_\Omega g\in L^2(\R,\dd y)\}.
\end{equation}
The strict superlevel sets of $\mathcal M_\Omega g$ are open, since
for fixed $w$ the condition $|\Im w-y|<\ell_1(\Re w-b(y))$ is open in $y$.

\begin{lemma}\label{216}
Every $g\in E^2(\Omega)$ has a nontangential trace $g^*$ for
$\sigma_\Omega$-almost every point of $\partial\Omega$. The norm
\begin{equation}\label{217}
 \|g\|_{E^2(\Omega)}^2
 =\frac1{2\pi}\int_{\partial\Omega}|g^*(\zeta)|^2\,\dd\sigma_\Omega(\zeta)
\end{equation}
is equivalent to $\|\mathcal M_\Omega g\|_{L^2(\R,\dd y)}$.

Let $\psi:\Hp\to\Omega$ be a conformal map whose boundary extension
fixes $\infty$. Choose a holomorphic square root of $\psi'$. The
operator
\begin{equation}\label{218}
 T:E^2(\Omega)\longrightarrow H^2(\Hp),\qquad
 Tg=(g\circ\psi)\sqrt{\psi'},
\end{equation}
is unitary. Its inverse is $T^{-1}f=(f/\sqrt{\psi'})\circ\psi^{-1}$.
\end{lemma}

\begin{proof}
The boundary $\partial\Omega\cup\{\infty\}$ is a Jordan curve on
the sphere, so the Riemann mapping and Carath\'eodory theorems
give $\psi$ with a homeomorphic boundary extension. Precompose
with a half-plane automorphism to arrange $\psi(\infty)=\infty$.

By \eqref{214}, the boundary arc between
two points has length at most $\sqrt{1+(\operatorname{Lip}b)^2}$
times their distance. Thus $\Omega$ is an unbounded chord-arc domain
\cite[p.~221]{jerison-kenig-chord-arc}.

We compare \eqref{215} directly with the maximal
function of Jerison and Kenig \cite[p.~221]{jerison-kenig-chord-arc},
\[
 \mathcal N_A g(y)=\sup\{|g(w)|:w\in\Omega,\
 |w-b(y)-\ii y|<A\dist(w,\partial\Omega)\}.
\]
For $w=x+\ii t\in\Omega$, put $d=x-b(t)$ and $L=\operatorname{Lip}b$.
The bi-Lipschitz map $x+\ii t\mapsto x-b(t)+\ii t$ gives
$\dist(w,\partial\Omega)\asymp d$. In the cone based at $b(y)+\ii y$,
\[
 |w-b(y)-\ii y|\le\sqrt{1+\ell_1^2}\,(x-b(y)),\qquad
 d\ge(1-\ell_1L)(x-b(y)).
\]
Thus $\mathcal M_\Omega g\le \mathcal N_A g$ for a fixed large $A$.
Conversely, for $w$ in the supremum defining $\mathcal N_A g(y)$, $|t-y|<Ad$.
Choose $c>0$ with $c(1+\ell_1L)<\ell_1$. Then
\[
 |s-t|<cd\ \Longrightarrow\
 |s-t|<\ell_1(d-L|s-t|)\le\ell_1(x-b(s))
 \ \Longrightarrow\ |g(w)|\le\mathcal M_\Omega g(s).
\]
Since $(t-cd,t+cd)\subset(y-(A+c)d,y+(A+c)d)$, the centered
Hardy--Littlewood maximal operator $M_{\rm HL}$ gives
\[
 |g(w)|\le\frac1{2cd}\int_{|s-t|<cd}\mathcal M_\Omega g(s)\,\dd s
 \le(1+A/c)M_{\rm HL}(\mathcal M_\Omega g)(y),
 \qquad |t-y|<Ad .
\]
Taking the supremum over $w$ and using the $L^2$ maximal inequality
with \eqref{214} gives
\begin{equation}\label{219}
 \|\mathcal M_\Omega g\|_{L^2(\R)}
 \asymp\|\mathcal N_A g\|_{L^2(\R)}
 \asymp\left(\int_{\partial\Omega}|\mathcal N_A g(\Im\zeta)|^2
                  \,\dd\sigma_\Omega(\zeta)\right)^{1/2}.
\end{equation}
Thus $E^2(\Omega)$ agrees with the Hardy space of Jerison and Kenig.
Their Hardy space theorem \cite[Theorem~2.11(a), p.~233]{jerison-kenig-chord-arc},
with $p=2$, gives
\begin{equation}\label{220}
 g\in E^2(\Omega)\quad\Longleftrightarrow\quad
 (g\circ\psi)\sqrt{\psi'}\in H^2(\Hp)\qquad(g\in\Hol(\Omega)).
\end{equation}
By Kenig's boundary theorem
\cite[Theorem~1.1(ii), (iv), p.~132]{kenig-weighted-hardy}, after rotation
and affine reparametrization, $y\mapsto\psi(\ii y)$ is locally
absolutely continuous. For almost every $y$ its derivative is
$\ii(\psi')^*(\ii y)$, where $(\psi')^*(\ii y)$ is the finite,
nonzero nontangential limit of $\psi'$. Hence
\begin{equation}\label{221}
 \dd\sigma_\Omega(\psi(\ii y))
 =\left|\frac{\dd}{\dd y}\psi(\ii y)\right|\,\dd y
 =|(\psi')^*(\ii y)|\,\dd y .
\end{equation}

Since $\Omega$ is chord-arc, $\psi$ extends to a quasiconformal
homeomorphism of the plane \cite[p.~222]{jerison-kenig-chord-arc}.
To see how $\psi^{-1}$ acts on nontangential approaches, put
$\xi=\psi(\ii y)$ and $w=\psi(z)$, $z\in\Hp$. If
$|w-\xi|\le A\dist(w,\partial\Omega)$, then
\[
 |w-\xi|\le A|w-\psi(\ii\Im z)|
 \quad\Longrightarrow\quad
 |z-\ii y|\le C_A|z-\ii\Im z|=C_A\Re z
\]
by the distortion theorem for the inverse extension
\cite[Theorem~11.14]{heinonen}. If $\xi=\psi(\ii\Im z)$, then
$y=\Im z$ and the bound holds with $C_A=1$.
Since $Tg\in H^2(\Hp)$ by \eqref{220},
Fatou's theorem ensures that its nontangential boundary limit
$(Tg)^*(\ii y)$ exists for almost every $y\in\R$.
The nonzero limit $(\psi')^*(\ii y)$ gives a nonzero limit of
$\sqrt{\psi'}$ by taking a local square-root branch near that limit,
with the sign fixed along the horizontal ray.
For each $y$ where both limits exist and $(\sqrt{\psi'})^*(\ii y)\ne0$,
the identity $g=(Tg/\sqrt{\psi'})\circ\psi^{-1}$ gives
\begin{equation}\label{222}
 g^*(\psi(\ii y))
 =\angle\lim_{w\to\psi(\ii y)}g(w)
 =\frac{(Tg)^*(\ii y)}{(\sqrt{\psi'})^*(\ii y)} .
\end{equation}
By \eqref{221}, the image of the exceptional
set of $y$ has zero arclength, so $g^*$ exists
$\sigma_\Omega$-almost everywhere on $\partial\Omega$.

Taking boundary limits in $(\sqrt{\psi'})^2=\psi'$ gives
$|(\sqrt{\psi'})^*|^2=|(\psi')^*|$. With the normalization in
\eqref{20}, equations
\eqref{222} and \eqref{221}
give
\begin{equation}\label{223}
\begin{aligned}
 \|Tg\|_{H^2(\Hp)}^2
 &=\frac1{2\pi}\int_\R |(Tg)^*(\ii y)|^2\,\dd y=\frac1{2\pi}\int_\R |g^*(\psi(\ii y))|^2|(\psi')^*(\ii y)|\,\dd y
 =\|g\|_{E^2(\Omega)}^2 .
\end{aligned}
\end{equation}
Jerison--Kenig's norm equivalence
\cite[Theorem~2.11, p.~233]{jerison-kenig-chord-arc}, together with
\eqref{219} and \eqref{223}, gives
\begin{equation}\label{224}
 \|\mathcal M_\Omega g\|_{L^2(\R,\dd y)}
 \asymp \|Tg\|_{H^2(\Hp)}=\|g\|_{E^2(\Omega)}
 \qquad(g\in E^2(\Omega)).
\end{equation}
For $f\in H^2(\Hp)$, \eqref{220} gives
$g=(f/\sqrt{\psi'})\circ\psi^{-1}\in E^2(\Omega)$ and $Tg=f$.
\end{proof}

By \eqref{218}, $E^2(\Omega)$ is a Hilbert
space and hence reflexive. The formula for $T^{-1}$ transfers the
continuity of point evaluations from $H^2(\Hp)$ to $E^2(\Omega)$.

For $g\in E^2(\Omega)$ and $\zeta=b(y)+\ii y$, the ray
$\{\zeta+r:r>0\}$ lies in $\operatorname{Cone}_{\ell_1}(\zeta)$.
Thus Lemma~\ref{216} gives, for
$\sigma_\Omega$-almost every $\zeta$,
\begin{equation}\label{225}
 \lim_{r\downarrow0} g(\zeta+r)=g^*(\zeta),\qquad
 |g(\zeta+r)|,\,|g^*(\zeta)|\le(\mathcal M_\Omega g)(y)
 \quad(r>0).
\end{equation}
By \eqref{214}, the majorant
$4|(\mathcal M_\Omega g)(y)|^2$ for $|g(\zeta+r)-g^*(\zeta)|^2$
is integrable on $\partial\Omega$. Dominated convergence in
\eqref{225} gives
\begin{equation}\label{226}
 \lim_{r\downarrow0}\|g(\cdot+r)-g^*\|_{L^2(\partial\Omega,\dd\sigma_\Omega)}
 =0 .
\end{equation}

Orient $\partial\Omega$ by decreasing $y$ in the parametrization
$\zeta=b(y)+\ii y$. By \eqref{214}, a function
$f\in L^2(\R,\dd y)$ represents boundary data with value $f(y)$ at
$b(y)+\ii y$. For such $f$, define
\begin{equation}\label{227}
 (\mathcal C_\Omega f)(w)
 =\frac{1}{2\pi\ii}\int_{\partial\Omega}\frac{f(\Im\zeta)}{\zeta-w}\,\dd\zeta
 =\frac{1}{2\pi\ii}\int_\R
       \frac{f(y)(b'(y)+\ii)}{w-b(y)-\ii y}\,\dd y
 \qquad(w\in\Omega).
\end{equation}
Since $b'\in L^\infty(\R)$ and
$|w-b(y)-\ii y|\ge\max\{\dist(w,\partial\Omega),|\Im w-y|\}$,
the kernel is square integrable in $y$, locally uniformly in $w$.
Thus the integral converges absolutely and defines a holomorphic function.

\begin{lemma}\label{228}
For $g\in E^2(\Omega)$ with nontangential trace $g^*$, we have
\begin{equation}\label{229}
 \mathcal C_\Omega\bigl(g^*(b(\cdot)+\ii\,\cdot)\bigr)=g.
\end{equation}
\end{lemma}

\begin{proof}
Fix $w\in\Omega$, put $d=\Re w-b(\Im w)$ and take
$0<r<\dist(w,\partial\Omega)/2$. For $R>\max\{d,|\Im w|\}$ the domain
\[
 \{x+\ii y:|y|<R,\ b(y)+r<x<b(y)+R\}
\]
contains $w$ and has rectifiable Jordan boundary in $\Omega$.
With $\partial\Omega$ oriented by decreasing $y$, Cauchy's formula gives
\begin{equation}\label{230}
 \begin{aligned}
 2\pi\ii\,g(w)
 &=\int_{\substack{\zeta\in\partial\Omega\\|\Im\zeta|\le R}}
    \left(\frac{g(\zeta+r)}{\zeta+r-w}
         -\frac{g(\zeta+R)}{\zeta+R-w}\right)\,\dd\zeta\\
 &\quad+\int_r^R\left(
   \frac{g(b(-R)+s-\ii R)}{b(-R)+s-\ii R-w}
  -\frac{g(b(R)+s+\ii R)}{b(R)+s+\ii R-w}\right)\,\dd s .
 \end{aligned}
\end{equation}
Since $\mathcal M_\Omega g\in L^2(\R)$, choose $R\to\infty$ along
a sequence with $(\mathcal M_\Omega g)(R)+(\mathcal M_\Omega g)(-R)\to0$.
For $y=\pm R$ the horizontal integrals satisfy
\[
 \left|\int_r^R\frac{g(b(y)+s+\ii y)}{b(y)+s+\ii y-w}\,\dd s\right|
 \le\frac{R-r}{R-|\Im w|}(\mathcal M_\Omega g)(y)\longrightarrow0 .
\]
For $\zeta=b(y)+\ii y$, the Lipschitz bound gives
\[
 R-d\le |R+b(y)-\Re w|+(\operatorname{Lip}b)|y-\Im w|
 \lesssim_b|\zeta+R-w|.
\]
By \eqref{214},
\begin{equation}\label{231}
 \int_{\partial\Omega\cap\{|\Im\zeta|\le R\}}
     \frac{\dd\sigma_\Omega(\zeta)}{|\zeta+R-w|^2}
 \lesssim_b\frac{R}{(R-d)^2}\longrightarrow0 .
\end{equation}
Thus the integral with $g(\zeta+R)$ tends to zero by Cauchy--Schwarz,
\eqref{225} and \eqref{231}.
For the remaining integral,
\[
 \left|\frac{g(\zeta+r)}{\zeta+r-w}\right|
 \le\frac{2(\mathcal M_\Omega g)(\Im\zeta)}{|\zeta-w|}
 \in L^1(\partial\Omega,\dd\sigma_\Omega),
\]
since both factors are square integrable as in \eqref{227}.
By dominated convergence in \eqref{230}, first as
$R\to\infty$ along this sequence and then as $r\downarrow0$, we obtain
\[
 2\pi\ii\,g(w)=\int_{\partial\Omega}\frac{g(\zeta+r)}{\zeta+r-w}\,\dd\zeta
 =\int_{\partial\Omega}\frac{g^*(\zeta)}{\zeta-w}\,\dd\zeta .
\]
This is \eqref{229}.
\end{proof}

\begin{lemma}\label{232}
Let $\Omega$ and $\Theta_z$ be as in Lemma~\ref{196}. For
$f\in H^2(\D)$, put $Rf=(U_1f)|_\Omega$, with $U_1$ as in
\eqref{21}.
For $s\ge0$, $g\in E^2(\Omega)$, $w\in\Omega$, and $z=0$ or $z\ne0$
with $\arg z\in I$, define
\begin{equation}\label{233}
 (S_s(z)g)(w)=e^{-s(\Theta_z(w)-w)}
   \frac{1+\Theta_z(w)}{1+w}\,g(\Theta_z(w)).
\end{equation}
In Sections~\ref{193} and~\ref{305},
$S(z)$ denotes $S_0(z)$ on $E^2(\Omega)$. At time one it acts by
the formula in \eqref{110} restricted to $\Omega$.

Then $R:H^2(\D)\to E^2(\Omega)$ is bounded. For each $s\ge0$,
$S_s$ is a semigroup on $E^2(\Omega)$, holomorphic in operator norm
on $\{z\ne0:\arg z\in I\}$ and strongly continuous at zero. There is
a constant $C\ge1$ independent of $s$ and $z$ such that
\begin{equation}\label{234}
 \|S_s(z)\|_{E^2(\Omega)\to E^2(\Omega)}\le C e^{2\eta|z|}.
\end{equation}
At time one,
\begin{equation}\label{235}
 S(1)R=RC_\varphi .
\end{equation}
\end{lemma}

\begin{proof}
Since $b(y)\ge0$, we have
\begin{equation}\label{236}
 \operatorname{Cone}_{\ell_1}(b(y)+\ii y)
 \subseteq\operatorname{Cone}_{\ell_1}(\ii y)\qquad(y\in\R).
\end{equation}
Applying Lemma~\ref{216} to the graph $b\equiv0$
with $\psi=\id_{\Hp}$ gives $E^2(\Hp)=H^2(\Hp)$ and
\begin{equation}\label{237}
 \left\|y\longmapsto
 \sup_{w\in\operatorname{Cone}_{\ell_1}(\ii y)}|g(w)|
 \right\|_{L^2(\R,\dd y)}
 \lesssim_{\ell_1}\|g\|_{H^2(\Hp)}
 \qquad(g\in H^2(\Hp)).
\end{equation}
By \eqref{215} and the cone inclusion
\eqref{236},
\begin{equation}\label{238}
 (\mathcal M_\Omega(Rf))(y)
 =\sup_{w\in\operatorname{Cone}_{\ell_1}(b(y)+\ii y)}|(U_1f)(w)|
 \le\sup_{w\in\operatorname{Cone}_{\ell_1}(\ii y)}|(U_1f)(w)|
 \qquad(y\in\R).
\end{equation}
Applying \eqref{237} to $U_1f$ in
\eqref{238} gives $Rf\in E^2(\Omega)$ and,
by \eqref{224},
\begin{equation}\label{239}
 \|Rf\|_{E^2(\Omega)}\lesssim \|\mathcal M_\Omega(Rf)\|_{L^2(\R,\dd y)}
 \lesssim_{\ell_1}\|U_1f\|_{H^2(\Hp)}=\|f\|_2 .
\end{equation}

Since $\Theta_0=\id_\Omega$, we have $S_s(0)=\id_{E^2(\Omega)}$.
For $z\ne0$ with $\arg z\in I$, \eqref{197} gives
\[
\begin{gathered}
 w\in\operatorname{Cone}_{\ell_1}(b(y)+\ii y)
 \quad\Longrightarrow\quad
 \Theta_z(w)\in w+\operatorname{Cone}_{\ell_1}(0)
 \subseteq\operatorname{Cone}_{\ell_1}(b(y)+\ii y),\\
 |e^{-s(\Theta_z(w)-w)}|=e^{-s\Re(\Theta_z(w)-w)}\le1,
 \qquad \frac{|1+\Theta_z(w)|}{|1+w|}\le e^{2\eta|z|}.
\end{gathered}
\]
By \eqref{233},
\begin{equation}\label{240}
\begin{aligned}
 (\mathcal M_\Omega(S_s(z)g))(y)
 &=\sup_{w\in\operatorname{Cone}_{\ell_1}(b(y)+\ii y)}
      |(S_s(z)g)(w)|\\
 &\le e^{2\eta|z|}
    \sup_{w\in\operatorname{Cone}_{\ell_1}(b(y)+\ii y)}
      |g(\Theta_z(w))|\le e^{2\eta|z|}(\mathcal M_\Omega g)(y).
\end{aligned}
\end{equation}
Taking $L^2$ norms in \eqref{240} gives
$S_s(z)g\in E^2(\Omega)$ and \eqref{234} by
\eqref{224}.

The weights in \eqref{233} multiply under composition,
so \eqref{212} gives $S_s(z_1)S_s(z_2)=S_s(z_1+z_2)$
whenever all three times belong to the sector or are zero.

Fix $s\ge0$ and a closed disk $\overline{B(z_0,r)}$ in the time
sector. For fixed $g\in E^2(\Omega)$ and $w\in\Omega$, the function
$z\mapsto(S_s(z)g)(w)$ is holomorphic by \eqref{209}.
Its Taylor coefficients
\[
 (A_jg)(w)=\frac1{2\pi\ii}\int_{|\zeta-z_0|=r}
            \frac{(S_s(\zeta)g)(w)}{(\zeta-z_0)^{j+1}}\,\dd\zeta
\]
are holomorphic in $w$. Cauchy's estimate, \eqref{240}
and \eqref{224} give
\[
 \mathcal M_\Omega(A_jg)\le r^{-j}e^{2\eta(|z_0|+r)}\mathcal M_\Omega g,
 \qquad \|A_j\|\lesssim r^{-j}e^{2\eta(|z_0|+r)} .
\]
Thus $\sum_{j\ge0}A_j(z-z_0)^j$ converges in operator norm for
$|z-z_0|<r$. Evaluation at each $w$ recovers the scalar Taylor series,
so its sum is $S_s(z)$.

As $z\to0$ in the sector, $\Theta_z(w)\to w$ by \eqref{209}.
Hence \eqref{233} gives
\begin{equation}\label{241}
 (S_s(z)g)(w)\longrightarrow g(w)\qquad(w\in\Omega).
\end{equation}
The evaluation vectors span a dense subspace, so the local bound
\eqref{234} and \eqref{241}
give $S_s(z)g\rightharpoonup g$. In particular, the ranges of $S_s(t)$,
$t>0$, span a dense subspace. On each such range, norm continuity
away from zero gives
\[
 S_s(z)S_s(t)g=S_s(z+t)g\longrightarrow S_s(t)g .
\]
By \eqref{234} and density, strong continuity at
zero holds on all of $E^2(\Omega)$.
Equations \eqref{213}, \eqref{233} and
\eqref{110} give
\[
 S(1)(g|_\Omega)=(Sg)|_\Omega\qquad(g\in H^2(\Hp)).
\]
For $f\in H^2(\D)$, substitute $Rf=(U_1f)|_\Omega$ and use
$SU_1=U_1C_\varphi$ to obtain
\[
\begin{aligned}
 S(1)Rf
 &=S(1)((U_1f)|_\Omega)=(SU_1f)|_\Omega=(U_1C_\varphi f)|_\Omega=RC_\varphi f .
\end{aligned}
\]
This proves \eqref{235}.
\end{proof}

\subsection{The Abel graph and its two ends}

\begin{lemma}\label{242}
Let $\Omega$ be the domain in Lemma~\ref{196} and $h$ the Abel map
in Lemma~\ref{195}. There is a Lipschitz function
$b_{\mathrm A}:\R\to\R$ such that
\[
 \Lambda=h(\Omega)=\{u+\ii v:u>b_{\mathrm A}(v)\}.
\]
For $n\ge1$,
\[
 \sup_{w\in\Omega}\mathfrak d(F_n(w))\lesssim n^{-1}.
\]
Let $\R_\pm=\{v\in\R:\pm v>0\}$. The following limits exist for
both signs and define the compact intervals
\begin{equation}\label{243}
 J_{\Lambda,\pm}:=
 \left[
 \lim_{\ell\to\infty}\inf_{[v,v+\ell]\subset\R_\pm}
       \frac{b_{\mathrm A}(v+\ell)-b_{\mathrm A}(v)}{\ell},
 \lim_{\ell\to\infty}\sup_{[v,v+\ell]\subset\R_\pm}
       \frac{b_{\mathrm A}(v+\ell)-b_{\mathrm A}(v)}{\ell}
 \right].
\end{equation}
\end{lemma}

\begin{proof}
Since $I$ is open and $0\in I$, the limit $\arctan(1/c)\to0$ as
$c\to+\infty$ gives a $c>0$ with $(-\arctan(1/c),\arctan(1/c))\subseteq I$.
For $r>c|t|$,
\[
 |\arg(r+\ii t)|=\arctan\frac{|t|}{r}<\arctan(1/c)
 \quad\Longrightarrow\quad \arg(r+\ii t)\in I.
\]
By \eqref{209},
\begin{equation}\label{244}
 h(w)+r+\ii t=h(\Theta_{r+\ii t}(w))\in\Lambda
 \qquad(w\in\Omega,\ r>c|t|).
\end{equation}
The nonconstant function $\chi^{-1}\circ h^{-1}$ takes values in $\D$,
so Liouville's theorem gives $\Lambda\ne\mathbb C$.
Fix $u_0+\ii v_0\in\Lambda$ and $u_1+\ii v_1\notin\Lambda$.
By \eqref{244},
\[
 (u_0+c|v-v_0|,\infty)\subseteq\{u:u+\ii v\in\Lambda\}
 \subseteq[u_1-c|v-v_1|,\infty).
\]
For the second inclusion, $u<u_1-c|v-v_1|$ would allow a translation
from $u+\ii v$ to $u_1+\ii v_1$. Each section is open and invariant
under all positive real translations. It is therefore the open ray
starting at its infimum, so
\[
 b_{\mathrm A}(v):=\inf\{u:u+\ii v\in\Lambda\}\in\R,\qquad
 \Lambda=\{u+\ii v:u>b_{\mathrm A}(v)\}.
\]
For $u>b_{\mathrm A}(v)$ and $r>c|v'-v|$,
\eqref{244} gives $u+r+\ii v'\in\Lambda$. Hence
\[
 b_{\mathrm A}(v')\le\inf_{u>b_{\mathrm A}(v),\ r>c|v'-v|}(u+r)
 =b_{\mathrm A}(v)+c|v'-v|,
\]
which gives $\operatorname{Lip}b_{\mathrm A}\le c$ by symmetry.

Both graph boundaries are Jordan curves on the sphere, so
Carath\'eodory's theorem extends $h$ homeomorphically to the
spherical closures.
For $w\in\Omega$, the limit $F_n(w)\to\infty$ gives
\[
 h(\infty)=\lim_{n\to\infty}h(F_n(w))
           =\lim_{n\to\infty}(h(w)+n)=\infty .
\]

Let $w=x+\ii y\in\Omega$ and $h(w)=u+\ii v$. The bi-Lipschitz maps
\begin{equation}\label{245}
 L_\Omega(x+\ii y)=x-b(y)+\ii y,\qquad
 L_\Lambda(u+\ii v)=u-b_{\mathrm A}(v)+\ii v
\end{equation}
send $\Omega$ and $\Lambda$ onto $\Hp$, respectively, and both
boundaries onto $\ii\R$. Thus
\begin{equation}\label{246}
\begin{aligned}
 \operatorname{dist}(w,\partial\Omega)
 &\asymp\operatorname{dist}(x-b(y)+\ii y,\ii\R)=x-b(y),\\
 \operatorname{dist}(h(w),\partial\Lambda)
 &\asymp\operatorname{dist}(u-b_{\mathrm A}(v)+\ii v,\ii\R)=u-b_{\mathrm A}(v).
\end{aligned}
\end{equation}
Koebe's quarter theorem \cite[Chapter~2]{duren} gives
$B(h(w),|h'(w)|\dist(w,\partial\Omega)/4)\subseteq\Lambda$.
Applying the same inclusion to $h^{-1}$ and using
$|(h^{-1})'(h(w))|=1/|h'(w)|$ gives the other bound in
\begin{equation}\label{247}
 \frac{|h'(w)|}{4}\operatorname{dist}(w,\partial\Omega)
 \le\operatorname{dist}(h(w),\partial\Lambda)
 \le4|h'(w)|\,\operatorname{dist}(w,\partial\Omega).
\end{equation}
Equations \eqref{246} and \eqref{247} give
\begin{equation}\label{248}
 u-b_{\mathrm A}(v)
 \asymp\operatorname{dist}(h(w),\partial\Lambda)
 \asymp |h'(w)|\operatorname{dist}(w,\partial\Omega)
 \asymp |h'(w)|(x-b(y)).
\end{equation}
Since $w\in\Omega\subseteq W_\eta$ and $\eta\le1/40$ in the
construction of the flow, the triangle inequality in
\eqref{199} gives
\[
 \frac12\le 1-20\mathfrak d(w)
 \le\left|\frac{1}{h'(w)p(w)}\right|
 \le 1+20\mathfrak d(w)\le\frac32 .
\]
Taking reciprocals and dividing by $|p(w)|$ gives
\[
 \frac{2}{3|p(w)|}\le |h'(w)|\le \frac{2}{|p(w)|}.
\]
Substituting this estimate into \eqref{248} gives
\begin{equation}\label{249}
 u-b_{\mathrm A}(v)\asymp |h'(w)|(x-b(y))
 \asymp \frac{x-b(y)}{|p(w)|}
 =\frac{1-b(y)/x}{\mathfrak d(w)}.
\end{equation}
For $w\in\Omega$, \eqref{249} gives
\begin{equation}\label{250}
 0\le b(y)<x
 \quad\Longrightarrow\quad 0<1-\frac{b(y)}{x}\le1
 \quad\Longrightarrow\quad
 u-b_{\mathrm A}(v)\lesssim\frac{1}{\mathfrak d(w)}.
\end{equation}
Lemma~\ref{196} gives $F(\Omega)=\Theta_1(\Omega)\subseteq\Omega$,
so $F_n(w)\in\Omega$ for $w\in\Omega$ and $n\ge1$. Iterating the
Abel equation gives
\[
\begin{aligned}
 h(F_n(w))&=h(w)+n=u+n+\ii v,\\
 \Re h(F_n(w))-b_{\mathrm A}(\Im h(F_n(w)))
 &=u+n-b_{\mathrm A}(v).
\end{aligned}
\]
Applying \eqref{250} at $F_n(w)$ now gives
\[
 u-b_{\mathrm A}(v)+n\lesssim\frac1{\mathfrak d(F_n(w))}
 \quad\Longrightarrow\quad
 \mathfrak d(F_n(w))\lesssim\frac1{u-b_{\mathrm A}(v)+n}
 \le\frac1n.
\]

Fix either half-line $\R_\pm$ and put
\[
 q(\ell)=\sup_{[v,v+\ell]\subset\R_\pm}
      \bigl(b_{\mathrm A}(v+\ell)-b_{\mathrm A}(v)\bigr)
 \qquad(\ell>0).
\]
Splitting at $v+\ell_1$ gives $q(\ell_1+\ell_2)\le q(\ell_1)+q(\ell_2)$,
and $|q(\ell)|\le\ell\operatorname{Lip}b_{\mathrm A}$.
For $s>0$, write $\ell=ns+r$ with $0\le r<s$ and set $q(0)=0$.
Then
\[
 \frac{q(\ell)}{\ell}\le\frac{nq(s)+s\operatorname{Lip} b_{\mathrm A}}{\ell}
 \quad\Longrightarrow\quad
 \limsup_{\ell\to\infty}\frac{q(\ell)}{\ell}\le\frac{q(s)}s .
\]
Taking the infimum over $s>0$ gives the continuous version of
Fekete's lemma (cf.~\cite{matkowski-subadditive}).
\[
 \lim_{\ell\to\infty}\frac{q(\ell)}{\ell}
 =\inf_{\ell>0}\frac{q(\ell)}{\ell}\in\R .
\]
Applying the same argument to $-b_{\mathrm A}$ and changing sign
gives the lower endpoint in \eqref{243}.
\end{proof}

Let $(w_\alpha)$ be a net in $\Omega$ and write
$w_\alpha=x_\alpha+\ii y_\alpha$ and $h(w_\alpha)=u_\alpha+\ii v_\alpha$.
If $\mathfrak d(w_\alpha)\to0$, then $w_\alpha\in W_{\eps/16}$ eventually.
Equations \eqref{208} and \eqref{249} give
\begin{equation}\label{251}
 b(y_\alpha)\le\frac{x_\alpha}{4}
 \quad\Longrightarrow\quad 1-\frac{b(y_\alpha)}{x_\alpha}\ge\frac34
 \quad\Longrightarrow\quad
 u_\alpha-b_{\mathrm A}(v_\alpha)\gtrsim\frac{1}{\mathfrak d(w_\alpha)}.
\end{equation}
The lower bound \eqref{251} gives
$u_\alpha-b_{\mathrm A}(v_\alpha)\to+\infty$. Conversely,
\eqref{250} gives $\mathfrak d(w_\alpha)\to0$
when $u_\alpha-b_{\mathrm A}(v_\alpha)\to+\infty$. Thus
\begin{equation}\label{252}
 \mathfrak d(w_\alpha)\to0
 \quad\Longleftrightarrow\quad
 \Re h(w_\alpha)-b_{\mathrm A}(\Im h(w_\alpha))\to+\infty .
\end{equation}

Let $\Omega,\Lambda,h$ be as in Lemma~\ref{242}.
For \(v\in \mathbb{R}\) and \(s>0\), put $A_{v,s}=b_{\mathrm A}(v)+\ii v$.
The rescaling of $\Lambda$ about $A_{v,s}$ is
\[
 \widetilde\Lambda_{v,s}=\frac{\Lambda-A_{v,s}}{s}
 =\{u+\ii t:u>\widetilde b_{\mathrm A,v,s}(t)\},\qquad
 \widetilde b_{\mathrm A,v,s}(t)=\frac{b_{\mathrm A}(v+st)-b_{\mathrm A}(v)}{s}.
\]
Since $A_{v,s}+s\in\Lambda$, put $w_{v,s}^0=h^{-1}(A_{v,s}+s)$ and
$L_{v,s}(\zeta)=(\Re w_{v,s}^0)\zeta+\ii\Im w_{v,s}^0$. Set
\[
 \widetilde\Omega_{v,s}=L_{v,s}^{-1}(\Omega),\qquad
 f_{v,s}(\zeta)=L_{v,s}^{-1}\bigl(h^{-1}(A_{v,s}+s\zeta)\bigr)
 \quad(\zeta\in\widetilde\Lambda_{v,s}).
\]
Then $f_{v,s}$ takes $\widetilde\Lambda_{v,s}$ conformally onto
$\widetilde\Omega_{v,s}$ and $f_{v,s}(1)=L_{v,s}^{-1}(w_{v,s}^0)=1$.

For parameters $(v_j,s_j)$ abbreviate $A_{v_j,s_j},w_{v_j,s_j}^0,
L_{v_j,s_j},f_{v_j,s_j}$ to $A_j,w_j^0,L_j,f_j$, respectively.
Write $\Lambda_j,\Omega_j,b_{\mathrm A,j}$ for the corresponding
domains and graph function.

\begin{lemma}\label{253}
For $v_j\in\R$ and $s_j>0$ with $s_j\to+\infty$, there is a subsequence on which
$b_{\mathrm A,j}\to b_{\mathrm A,*}$ locally uniformly on $\R$ and
\[
 \begin{aligned}
 f_j&\longrightarrow f_* &&\text{locally uniformly on }
       \Lambda_*=\{u+\ii v:u>b_{\mathrm A,*}(v)\},\\
 f_j^{-1}&\longrightarrow f_*^{-1} &&\text{locally uniformly on }\Hp .
 \end{aligned}
\]
Here $b_{\mathrm A,*}$ is Lipschitz and $f_*:\Lambda_*\to\Hp$ is a
conformal bijection with $f_*(1)=1$ and $f_*(\infty)=\infty$ in its
boundary extension. For $\zeta\in\Lambda_*$ we have $\Re f_*'(\zeta)>0$ and
\begin{equation}\label{254}
 \arg p\bigl(h^{-1}(A_j+s_j\zeta)\bigr)\longrightarrow\arg f_*'(\zeta).
\end{equation}
\end{lemma}

\begin{proof}
Since $b_{\mathrm A,j}(0)=0$ and
$\operatorname{Lip}b_{\mathrm A,j}\le\operatorname{Lip}b_{\mathrm A}$,
Arzel\`a--Ascoli on $[-k,k]$, $k\ge1$, gives a subsequence converging
locally uniformly to a Lipschitz function $b_{\mathrm A,*}$. For every
nonempty compact $K\subset\Lambda_*$,
\begin{equation}\label{255}
 \min_{\zeta\in K}\bigl(\Re\zeta-b_{\mathrm A,j}(\Im\zeta)\bigr)
 \longrightarrow
 \min_{\zeta\in K}\bigl(\Re\zeta-b_{\mathrm A,*}(\Im\zeta)\bigr)>0 .
\end{equation}
Thus $K\subset\Lambda_j$ eventually, whereas every point outside
$\overline{\Lambda_*}$ eventually lies outside $\Lambda_j$. These two
statements hold for every subsequence. The kernel of each subsequence
at $1$ therefore contains $\Lambda_*$ and, being open, lies in
$\operatorname{int}\overline{\Lambda_*}=\Lambda_*$. This proves
Carath\'eodory convergence to $\Lambda_*$ at $1$.

Next, $\Re h(w_j^0)-b_{\mathrm A}(\Im h(w_j^0))=s_j\to\infty$ gives
$\mathfrak d(w_j^0)\to0$ by \eqref{252}. For each compact
$K\subset\Hp$, \eqref{143} gives
\[
 \sup_{u\in K}\mathfrak d(L_j(u))
 \lesssim_K\mathfrak d(w_j^0)\longrightarrow0 .
\]
Thus $L_j(K)\subset W_\eps\subset\Omega$ eventually. Since
$K\subset\Omega_j\subseteq\Hp$ for these $j$, the domains $\Omega_j$
converge to $\Hp$ with the same base point.

Let $g_j^\Lambda:\D\to\Lambda_j$ and $g_j^\Omega:\D\to\Omega_j$
be Riemann maps taking $0$ to $1$ with positive derivative at $0$.
Carath\'eodory's kernel theorem gives locally uniform convergence to
the corresponding maps $g_*^\Lambda:\D\to\Lambda_*$ and
$g_*^\Omega:\D\to\Hp$, and of the inverses on the respective limit
domains. Since $f_j(1)=1$, the disk automorphism
$(g_j^\Omega)^{-1}\circ f_j\circ g_j^\Lambda$ fixes $0$. Passing to a
subsequence with rotation factors $\xi_j\to\xi_*\in\T$ gives
\[
 f_j=g_j^\Omega\circ(\xi_j\id_{\D})\circ(g_j^\Lambda)^{-1}
 \longrightarrow
 g_*^\Omega\circ(\xi_*\id_{\D})\circ(g_*^\Lambda)^{-1}=:f_* .
\]
Likewise,
\[
 f_j^{-1}=g_j^\Lambda\circ(\bar\xi_j\id_{\D})\circ(g_j^\Omega)^{-1}
 \longrightarrow g_*^\Lambda\circ(\bar\xi_*\id_{\D})\circ(g_*^\Omega)^{-1}=f_*^{-1}.
\]
In both compositions, the inverse Riemann maps send each fixed compact
subset of the limit domain into a common closed disk of radius less
than one about $0$ for all large $j$. Thus both limits are locally uniform.

Fix $\zeta\in\Lambda_*$. For $w_j=h^{-1}(A_j+s_j\zeta)$,
\eqref{255} gives
\[
 \Re h(w_j)-b_{\mathrm A}(\Im h(w_j))
 =s_j\bigl(\Re\zeta-b_{\mathrm A,j}(\Im\zeta)\bigr)\longrightarrow+\infty .
\]
Hence $\mathfrak d(w_j)\to0$ by \eqref{252}.
By \eqref{202} with $z=1$ and \eqref{199},
\begin{equation}\label{256}
 f_j'(\zeta)=\frac{s_j}{(\Re w_j^0)h'(w_j)}
       \in\operatorname{Cone}_{\ell_1}(0),\qquad
 \frac{\Re w_j^0}{s_j}\frac{f_j'(\zeta)}{p(w_j)}
       =\frac1{h'(w_j)p(w_j)}\longrightarrow1 .
\end{equation}
Local uniform convergence gives $f_j'(\zeta)\to f_*'(\zeta)$. By
\eqref{256} and conformality of $f_*$,
\[
 \Re f_*'(\zeta)=\lim_j\Re f_j'(\zeta)
 \ge\lim_j\frac{|f_j'(\zeta)|}{\sqrt{1+\ell_1^2}}
 =\frac{|f_*'(\zeta)|}{\sqrt{1+\ell_1^2}}>0 .
\]
Both $f_j'(\zeta)$ and $p(w_j)$ lie in $\Hp$, so
\[
 \arg f_j'(\zeta)-\arg p(w_j)
 =\arg\frac1{h'(w_j)p(w_j)}\longrightarrow0 .
\]
This proves \eqref{254}.

Both domains have Jordan boundaries on the sphere, so $f_*$ extends
homeomorphically to their spherical closures. Since
$\Re f_*'>0$, we have $\Re f_*(1+t)\ge\Re f_*(1)=1$ for $t\ge0$.
Thus $f_*(\infty)\notin\ii\R$, proving $f_*(\infty)=\infty$.
\end{proof}

\begin{lemma}\label{257}
The Abel map $h:\Omega\to\Lambda$ from Lemma~\ref{242}
extends to a quasiconformal homeomorphism $h_{\rm ext}$ of $\mathbb C$
with $h_{\rm ext}=h$ on $\overline\Omega$. There is an increasing homeomorphism
$\omega:[0,\infty)\to[0,\infty)$, depending only on
$\operatorname{Lip}b$ and $\operatorname{Lip}b_{\mathrm A}$, such that
for pairwise distinct $w,w_1,w_2\in\mathbb C$,
\begin{equation}\label{258}
 \frac{|h_{\rm ext}(w)-h_{\rm ext}(w_1)|}{|h_{\rm ext}(w)-h_{\rm ext}(w_2)|}
 \le\omega\!\left(\frac{|w-w_1|}{|w-w_2|}\right).
\end{equation}
The inequality also holds for $h_{\rm ext}^{-1}$ with the same $\omega$.
\end{lemma}

\begin{proof}
The maps in \eqref{245} and their inverses are
bi-Lipschitz on $\mathbb C$. Their derivatives have determinant $1$
and the following bound almost everywhere, with
$b_0=b$ or $b_{\mathrm A}$,
\[
 \left\|\begin{pmatrix}1&\pm b_0'\\0&1\end{pmatrix}\right\|^2
 \le 2+(\operatorname{Lip}b_0)^2 .
\]
Thus $L_\Lambda\circ h\circ L_\Omega^{-1}$ is a quasiconformal
self-map of $\Hp$ fixing $\infty$ by Lemma~\ref{242}.
Reflecting across $\ii\R$ gives the homeomorphism
\begin{equation}\label{259}
 \mathcal G(w)=
 \begin{cases}
  (L_\Lambda\circ h\circ L_\Omega^{-1})(w), & \Re w\ge0,\\
  -\overline{(L_\Lambda\circ h\circ L_\Omega^{-1})(-\overline w)},
      & \Re w<0.
 \end{cases}
\end{equation}
Since $\ii\R$ has locally finite length, the removability theorem
\cite[Theorem~35.1]{vaisala-qc} gives the same dilatation
bound for $\mathcal G$ on $\mathbb C$ as on the two open half-planes.
Thus $h_{\rm ext}:=L_\Lambda^{-1}\circ\mathcal G\circ L_\Omega$ agrees
with $h$ on $\overline\Omega$. By submultiplicativity of maximal
dilatation under composition \cite[Section~13]{vaisala-qc}, its
maximal dilatation is at most
\[
 \bigl[(2+(\operatorname{Lip}b)^2)(2+(\operatorname{Lip}b_{\mathrm A})^2)\bigr]^2 .
\]
Interchanging the graphs gives the same bound for the inverse.
Thus \cite[Theorem~11.14]{heinonen} gives
\eqref{258} in both directions.
\end{proof}

\begin{lemma}\label{260}
Let $\Omega,\Lambda,h$ be as in Lemma~\ref{242}.
For a net $w_\alpha=x_\alpha+\ii y_\alpha$ in $\Omega$, write
$h(w_\alpha)=u_\alpha+\ii v_\alpha$. For each choice of sign,
\[
 \frac{\pm y_\alpha}{1+x_\alpha}\longrightarrow+\infty
 \quad\Longleftrightarrow\quad
 \begin{cases}
  \pm v_\alpha\longrightarrow+\infty,\\[2pt]
  \displaystyle\frac{u_\alpha-b_{\mathrm A}(v_\alpha)}{|v_\alpha|}
     \longrightarrow0 .
 \end{cases}
\]
\end{lemma}
\begin{proof}
For $y\in\R$, write $\eta_y=b(y)+\ii y$ and $v_y=\Im h(\eta_y)$.
The boundary extension of $h$ makes $y\mapsto v_y$ a homeomorphism
of $\R$ onto itself. On both graphs, moving in the direction of
increasing imaginary part keeps the domain on the right.
Since $h$ preserves boundary orientation,
\begin{equation}\label{261}
 y_1<y_2\quad\Longrightarrow\quad v_{y_1}<v_{y_2},
 \qquad
 \lim_{y\to\pm\infty}v_y=\pm\infty .
\end{equation}
We use a criterion valid for either graph. Let $b_0$ denote either $b$ or
$b_{\mathrm A}$, let $q$ be a fixed point on its graph, and take
$z_\alpha=X_\alpha+\ii Y_\alpha$ with $X_\alpha>b_0(Y_\alpha)$.
Then
\begin{equation}\label{262}
 \begin{gathered}
 \pm Y_\alpha\to+\infty,\qquad X_\alpha-b_0(Y_\alpha)=o(|Y_\alpha|)\\
 \Longleftrightarrow\\
 \exists\,q_\alpha=b_0(t_\alpha)+\ii t_\alpha,\quad
 \pm t_\alpha\to+\infty,\qquad
 \frac{|z_\alpha-q_\alpha|}{|q_\alpha-q|}\to0 .
 \end{gathered}
\end{equation}
Writing $q=b_0(t_0)+\ii t_0$, we have
\[
 |t_\alpha-t_0|\le |q_\alpha-q|
 \le \sqrt{1+(\operatorname{Lip}b_0)^2}\,|t_\alpha-t_0| .
\]
For the forward implication take $t_\alpha=Y_\alpha$. Conversely,
\[
 \frac{|z_\alpha-q_\alpha|}{|t_\alpha|}
 =\frac{|z_\alpha-q_\alpha|}{|q_\alpha-q|}
   \frac{|q_\alpha-q|}{|t_\alpha|}\longrightarrow0 .
\]
Taking imaginary parts and using the Lipschitz bound, we get
\[
 |Y_\alpha-t_\alpha|\le |z_\alpha-q_\alpha|=o(|t_\alpha|),\qquad
 0<X_\alpha-b_0(Y_\alpha)
 \le(1+\operatorname{Lip}b_0)|z_\alpha-q_\alpha| .
\]
Thus $Y_\alpha/t_\alpha\to1$, which proves the reverse implication.

Take $q_\alpha=\eta_{t_\alpha}$ and $q=\eta_0$. By
\eqref{261}, $\pm t_\alpha\to+\infty$ if and only if
$\pm\Im h(q_\alpha)\to+\infty$. Applying \eqref{258} to
$h_{\rm ext}$ and its inverse, with centers $q_\alpha$ and $h(q_\alpha)$,
respectively, gives
\[
 \frac{|w_\alpha-q_\alpha|}{|q_\alpha-q|}\to0
 \quad\Longleftrightarrow\quad
 \frac{|h(w_\alpha)-h(q_\alpha)|}{|h(q_\alpha)-h(q)|}\to0
\]
since $\omega(0)=0$. Thus \eqref{262} applies
in both directions. Finally, $0<b(y_\alpha)<x_\alpha$ and
\eqref{206} give
\[
 \frac{\pm y_\alpha}{1+x_\alpha}\to+\infty
 \quad\Longleftrightarrow\quad
 \pm y_\alpha\to+\infty,\quad x_\alpha-b(y_\alpha)=o(|y_\alpha|),
\]
as required.
\end{proof}

\begin{lemma}\label{263}
Let $\varphi$ be a parabolic nonautomorphism with bounded $J_\Phi$,
and let $\Omega,\Lambda,h$ be as in Lemma~\ref{242}.
Let $(w_\alpha)$ be a net in $\Hp$ with
$\delta_{\chi^{-1}(w_\alpha)}\to m\in\Max$. For $w_\alpha\in\Omega$,
write $h(w_\alpha)=u_\alpha+\ii v_\alpha$. Then
\begin{equation}\label{264}
 m\in\Fix(\Phi)
 \quad\Longleftrightarrow\quad
 \begin{cases}
  w_\alpha\in\Omega\ \text{eventually},\\
  u_\alpha-b_{\mathrm A}(v_\alpha)\longrightarrow+\infty .
 \end{cases}
\end{equation}
For each sign, $m\in E_{\Phi,\pm}$ if and only if $w_\alpha\in\Omega$
eventually and
\begin{equation}\label{265}
 \pm v_\alpha\to+\infty,\qquad
 u_\alpha-b_{\mathrm A}(v_\alpha)\to+\infty,\qquad
 \frac{u_\alpha-b_{\mathrm A}(v_\alpha)}{|v_\alpha|}\to0 .
\end{equation}
\end{lemma}

\begin{proof}
By \eqref{153},
$m\in\Fix(\Phi)$ if and only if $\mathfrak d(w_\alpha)\to0$.
If $\mathfrak d(w_\alpha)\to0$, then $w_\alpha\in W_\eps\subseteq\Omega$
eventually by \eqref{203}. For a net eventually
in $\Omega$, \eqref{252} makes $\mathfrak d(w_\alpha)\to0$
equivalent to $u_\alpha-b_{\mathrm A}(v_\alpha)\to+\infty$. This proves
\eqref{264}.

For $m\in\Fix(\Phi)$ the net is therefore eventually in $\Omega$.
By \eqref{42}, membership in $E_{\Phi,\pm}$ imposes
the additional condition $\pm\Im w_\alpha/(1+\Re w_\alpha)\to+\infty$.
Lemma~\ref{260} identifies this condition with
the first and third limits in \eqref{265}, while
\eqref{264} gives the second.
\end{proof}

\begin{lemma}\label{266}
For $h(w)=u+\ii v$ and integers $j\ge1$, put
\begin{equation}\label{267}
 V_{j,\pm}=\{w\in\Omega:\ \pm v>j,\ j<u-b_{\mathrm A}(v)<|v|/j\}.
\end{equation}
For each sign, $\vartheta_\varphi(E_{\Phi,\pm})$ is a nonempty compact
interval and
\begin{equation}\label{268}
 \vartheta_\varphi(E_{\Phi,\pm})
 =\bigcap_{j\ge1}\overline{\arg p(V_{j,\pm})}.
\end{equation}
\end{lemma}

\begin{proof}
Under $w\mapsto(u-b_{\mathrm A}(v),\pm v)$, $V_{j,\pm}$ is homeomorphic
to the nonempty convex set $\{(s,t):t>j,\ j<s<t/j\}$. Thus the
closures on the right are decreasing nonempty compact intervals.

For $m\in E_{\Phi,\pm}$ take $\delta_{\chi^{-1}(w_\alpha)}\to m$
by \cite{carleson}. For each $j$, the three limits in
\eqref{265} give the inequalities in
\eqref{267} eventually. Hence
$\vartheta_\varphi(m)\in\overline{\arg p(V_{j,\pm})}$ by
\eqref{115}.

Conversely, given $\theta$ in the intersection, choose $w_j\in V_{j,\pm}$
with $|\arg p(w_j)-\theta|<1/j$. By compactness of $\Max$ there is a subnet
$\delta_{\chi^{-1}(w_{j_\alpha})}\to m$. Since $j_\alpha\to\infty$,
the three bounds in \eqref{267} imply all three limits
in \eqref{265} along this subnet. Hence $m\in E_{\Phi,\pm}$ and
\[
 \vartheta_\varphi(m)=\lim_\alpha\arg p(w_{j_\alpha})=\theta
\]
by \eqref{115}.
\end{proof}

\begin{lemma}\label{269}
Let $b_0:\R\to\R$ be Lipschitz, $\Lambda_0=\{u+\ii v:u>b_0(v)\}$,
and $f:\Lambda_0\to\Hp$ a conformal bijection with $\Re f'>0$ and
$f(\infty)=\infty$. For every compact interval
$\Theta\subset(-\pi/2,\pi/2)$,
\begin{equation}\label{270}
 \arg f'(\Lambda_0)\subseteq\Theta
 \quad\Longleftrightarrow\quad
 \arctan\frac{b_0(v')-b_0(v)}{v'-v}\in\Theta
 \quad\text{for all }v<v'.
\end{equation}
\end{lemma}
\begin{proof}
Put $\psi=f^{-1}$. For $z\in\Hp$,
\[
 \psi'(z)=\frac{1}{f'(\psi(z))},\qquad
 \Re\psi'(z)=\frac{\Re f'(\psi(z))}{|f'(\psi(z))|^2}>0,\qquad
 -\arg\psi'(z)=\arg f'(\psi(z)).
\]
For $\ell>0$, set
\begin{equation}\label{271}
 (\mathcal Q_\ell\psi)(z)
 =\frac{\psi(z+\ii\ell)-\psi(z)}{\ii\ell}
 =\frac1\ell\int_0^\ell\psi'(z+\ii t)\,\dd t\in\Hp
 \qquad(z\in\Hp).
\end{equation}
By Carath\'eodory's theorem $\psi$ maps $\ii\R$ homeomorphically
onto $\partial\Lambda_0$. If $t<t'$ and
$v=\Im\psi(\ii t)$, $v'=\Im\psi(\ii t')$, then
\[
 (\mathcal Q_{t'-t}\psi)(\ii t)
 =\frac{v'-v}{t'-t}-\ii\,\frac{b_0(v')-b_0(v)}{t'-t}.
\]
The real part is nonnegative by continuity. Equality would give
$v'=v$ and hence $\psi(\ii t')=\psi(\ii t)$, so $v'>v$.
Thus $t\mapsto\Im\psi(\ii t)$ is strictly increasing and maps $\R$
onto $\R$. Every $v<v'$ therefore corresponds to a pair $t<t'$, and
\begin{equation}\label{272}
 -\arg((\mathcal Q_{t'-t}\psi)(\ii t))
 =\arctan\frac{b_0(v')-b_0(v)}{v'-v}.
\end{equation}

If $\arg f'(\Lambda_0)\subseteq\Theta$, the closed convex sector
$\{re^{-\ii\theta}:r\ge0,\ \theta\in\Theta\}$ contains $\psi'(\Hp)$,
the averages in \eqref{271} and their
boundary limits. Equation \eqref{272}
gives the forward implication.

Conversely, fix $\ell>0$. By \eqref{271},
$\mathcal Q_\ell\psi$ is holomorphic with positive real part in $\Hp$,
and its continuous boundary values also have positive real part.
Thus $-\Im\log(\mathcal Q_\ell\psi)$ is bounded and harmonic, with the
principal logarithm. By \eqref{272} its
boundary values lie in $\Theta$. Applying the maximum principle
\cite[Theorem~2.9, p.~38]{axler-bourdon-ramey} to both signs gives
\[
 \min\Theta\le -\arg((\mathcal Q_\ell\psi)(z))\le\max\Theta
 \qquad(z\in\Hp).
\]
Letting $\ell\downarrow0$ gives $\min\Theta\le-\arg\psi'(z)\le\max\Theta$.
Taking $z=f(\zeta)$ and using $\psi'(f(\zeta))f'(\zeta)=1$, we obtain
$\arg f'(\zeta)=-\arg\psi'(f(\zeta))\in\Theta$.
\end{proof}

\begin{lemma}\label{273}
Let $\varphi$ be a parabolic nonautomorphism with bounded
$J_\Phi$, and let $\Lambda=h(\Omega)$ be as in Lemma~\ref{242}.
The intervals in \eqref{243} and
\eqref{7} satisfy
\[
 J_{\Lambda,\pm}=J_{\Phi,\pm}.
\]
\end{lemma}
\begin{proof}
By \eqref{116},
\[
 \Theta_\pm:=\vartheta_\varphi(E_{\Phi,\pm})=\arctan J_{\Phi,\pm}.
\]
By Lemma~\ref{266},
both $\Theta_+$ and $\Theta_-$ are nonempty compact intervals.
Consider $v_j,s_j>0$ with $s_j\to\infty$ and $v_j/s_j\to\infty$.
Pass to any subsequence in Lemma~\ref{253} with
limits $f_*$ and $b_{\mathrm A,*}$. For $t_1<t_2$, we have
$v_j+s_jt_1=s_j(v_j/s_j+t_1)>0$ eventually. Thus the interval
$[v_j+s_jt_1,v_j+s_jt_2]$ of length $\ell_j=s_j(t_2-t_1)$ gives
\begin{equation}\label{274}
 \begin{aligned}
 \inf_{[v,v+\ell_j]\subset\R_+}\frac{b_{\mathrm A}(v+\ell_j)-b_{\mathrm A}(v)}{\ell_j}
 &\le \frac{b_{\mathrm A}(v_j+s_jt_2)-b_{\mathrm A}(v_j+s_jt_1)}{\ell_j}\\
 &\le \sup_{[v,v+\ell_j]\subset\R_+}\frac{b_{\mathrm A}(v+\ell_j)-b_{\mathrm A}(v)}{\ell_j}.
 \end{aligned}
\end{equation}
Since $\ell_j\to+\infty$, the two bounds converge to $\min J_{\Lambda,+}$ and
$\max J_{\Lambda,+}$ by \eqref{243}. The middle quotient is
$(b_{\mathrm A,j}(t_2)-b_{\mathrm A,j}(t_1))/(t_2-t_1)$.
Taking the limit in \eqref{274} using the graph
convergence gives
\begin{equation}\label{275}
 \min J_{\Lambda,+}\le
 \frac{b_{\mathrm A,*}(t_2)-b_{\mathrm A,*}(t_1)}{t_2-t_1}
 \le\max J_{\Lambda,+} .
\end{equation}
Apply Lemma~\ref{269} to $f_*$ with
$\Theta=\arctan J_{\Lambda,+}$. By \eqref{275},
the reverse implication in \eqref{270} gives
\begin{equation}\label{276}
 \arg f_*'(\Lambda_*)\subseteq\arctan J_{\Lambda,+}.
\end{equation}

Fix $\zeta\in\Lambda_*$. By \eqref{255},
$\zeta\in\Lambda_j$ eventually. For these $j$, put
\[
 \begin{aligned}
 u_j+\ii v_j'&=A_j+s_j\zeta
 =b_{\mathrm A}(v_j)+s_j\Re\zeta+\ii(v_j+s_j\Im\zeta)\in\Lambda,\\
 w_j&=h^{-1}(A_j+s_j\zeta).
 \end{aligned}
\]
By the definition of $b_{\mathrm A,j}$,
\[
 \begin{aligned}
 \frac{v_j'}{s_j}
 &=\frac{v_j}{s_j}+\Im\zeta\longrightarrow+\infty,\\
 \frac{u_j-b_{\mathrm A}(v_j')}{s_j}
 &=\Re\zeta-\frac{b_{\mathrm A}(v_j+s_j\Im\zeta)-b_{\mathrm A}(v_j)}{s_j}=\Re\zeta-b_{\mathrm A,j}(\Im\zeta)
 \longrightarrow\Re\zeta-b_{\mathrm A,*}(\Im\zeta)>0 .
 \end{aligned}
\]
Since $s_j\to\infty$, these limits give $u_j-b_{\mathrm A}(v_j')\to\infty$
and $(u_j-b_{\mathrm A}(v_j'))/v_j'\to0$. Thus $w_j\in V_{k,+}$
eventually for each $k\ge1$ by \eqref{267}. Hence
\eqref{254} and \eqref{268} give
\[
 \arg f_*'(\zeta)=\lim_j\arg p(w_j)
 \in\bigcap_{k\ge1}\overline{\arg p(V_{k,+})}=\Theta_+ .
\]
The forward implication in \eqref{270} with
$\Theta=\Theta_+$ now gives
\begin{equation}\label{277}
 \arctan\frac{b_{\mathrm A,*}(t_2)-b_{\mathrm A,*}(t_1)}{t_2-t_1}
 \in\Theta_+\qquad(t_1<t_2).
\end{equation}

For $\theta\in\Theta_+$, \eqref{268} gives
$w_j\in V_{j,+}$ with $|\arg p(w_j)-\theta|<1/j$.
Write $h(w_j)=u_j+\ii v_j$. By \eqref{267},
\[
 s_j:=u_j-b_{\mathrm A}(v_j)>j,\qquad v_j/s_j>j,\qquad
 A_j+s_j=h(w_j).
\]
Take a subsequential limit $f_{*,\theta}$ by Lemma~\ref{253}.
Since $b_{\mathrm A,*}(0)=0$, the limit domain contains $1$.
Now \eqref{254} and \eqref{276}
give
\[
 \theta=\lim_j\arg p(w_j)=\arg f_{*,\theta}'(1)\in\arctan J_{\Lambda,+}.
\]
Thus $\Theta_+\subseteq\arctan J_{\Lambda,+}$.

Conversely, fix $c\in J_{\Lambda,+}$. For $j\ge1$ put
$q_j(v)=(b_{\mathrm A}(v+j)-b_{\mathrm A}(v))/j$.
For $k\ge1$ and $v>0$, translate the interval $[v,v+kj]$ by $j^2$
and subdivide it into $k$ intervals of length $j$. The Lipschitz
bound gives
\[
 \left|\frac{b_{\mathrm A}(v+kj)-b_{\mathrm A}(v)}{kj}
 -\frac1k\sum_{m=0}^{k-1}q_j(v+j^2+mj)\right|
 \le\frac{2j}{k}\operatorname{Lip}b_{\mathrm A}.
\]
The average lies between $\inf_{u>j^2}q_j(u)$ and $\sup_{u>j^2}q_j(u)$.
Taking infima and suprema over $v>0$ and then letting $k\to\infty$
with $j$ fixed, we obtain from \eqref{243} with $\ell=kj$
\[
 \inf_{v>j^2}q_j(v)\le\min J_{\Lambda,+}\le c
 \le\max J_{\Lambda,+}\le\sup_{v>j^2}q_j(v).
\]
By continuity the range of $q_j$ on $(j^2,\infty)$ is an interval,
so we may choose $v_j$ with
\begin{equation}\label{278}
 s_j=j,\qquad v_j/s_j>j,\qquad |q_j(v_j)-c|<1/j .
\end{equation}
Apply Lemma~\ref{253} to
\eqref{278}, writing $b_{\mathrm A,*,c}$
for the subsequential limit of the graph functions. Then
\[
 b_{\mathrm A,*,c}(1)-b_{\mathrm A,*,c}(0)
 =\lim_j\bigl(b_{\mathrm A,j}(1)-b_{\mathrm A,j}(0)\bigr)
 =\lim_j\frac{b_{\mathrm A}(v_j+j)-b_{\mathrm A}(v_j)}j=c .
\]
Since $v_j/s_j\to\infty$, \eqref{277} applies
to this limit with $t_1=0$, $t_2=1$, giving $\arctan c\in\Theta_+$.
Thus $\Theta_+=\arctan J_{\Lambda,+}$.

On $\R_-$ take $v_j/s_j\to-\infty$, so $v_j+s_jt_2<0$ eventually.
For the reverse inclusion, translate $[v,v+kj]$ with $v+kj<0$ by
$-j^2$. The same error bound applies, and
\[
 v-j^2+mj<-j^2-j\qquad(0\le m<k).
\]
Thus for $c\in J_{\Lambda,-}$ we can take $s_j=j$ and $v_j<-j^2-j$
with $|q_j(v_j)-c|<1/j$. The same argument gives
$\Theta_-=\arctan J_{\Lambda,-}$.
Hence $J_{\Lambda,\pm}=\tan\Theta_\pm=J_{\Phi,\pm}$
for every choice of $\Omega$ in Lemma~\ref{242}.
\end{proof}

\subsection{Restriction and extension on the Abel graph}

Let $\varphi$ be a parabolic nonautomorphism with bounded $J_\Phi$
as in \eqref{7}, and let $r_\Phi$ be as in
\eqref{4}. Take $\Omega=\{x+\ii y:x>b(y)\}$ and
$\eta,\eps,\ell_1$ from Lemma~\ref{196}, so $W_\eps\subseteq\Omega$.
On the Smirnov space \eqref{215} we use the operators
of Lemma~\ref{232},
\[
 R:H^2\to E^2(\Omega),\qquad Rf=(U_1f)|_\Omega,\qquad S(1)=S_0(1),
\]
where $U_1$ is the Cayley unitary in \eqref{21} and
$R$ is bounded by \eqref{239}.

We use the same half-plane kernel for the estimates on $W_{\eps/16}$
and for the extension operators below. For a nonnegative Lipschitz
function $b$, define
\[
 \mathcal R_b:H^2(\Hp)\longrightarrow L^2(\R,\dd y/(2\pi)),\qquad
 (\mathcal R_b H)(y)=
 \begin{cases}
 H(b(y)+\ii y),& b(y)>0,\\
 H^*(\ii y),& b(y)=0 .
 \end{cases}
\]
Since $(\mathcal R_b H)(y)=\lim_{r\downarrow0} H(b(y)+r+\ii y)$ a.e.,
\eqref{237} gives $\|\mathcal R_b\|\lesssim1$
uniformly in $b$. For $a\in L^2(\R,\dd y/(2\pi))$, testing the adjoint
against $K_w$ from \eqref{23} gives
\begin{equation}\label{279}
 (\mathcal R_b^*a)(w)
 =\langle a,\mathcal R_bK_w\rangle_{L^2(\R,\dd y/(2\pi))}
 =\frac1{2\pi}\int_\R\frac{a(y)}{w+b(y)-\ii y}\,\dd y
 \qquad(w\in\Hp).
\end{equation}

\begin{prop}\label{280}
Let $\lambda\in\mathbb C$ satisfy $|\lambda|>r_\Phi$. If $f\in H^2$
and $g\in E^2(\Omega)$ satisfy
\[
 (\lambda\id_{E^2(\Omega)}-S(1))g=Rf,
\]
then there exists $G\in H^2$ such that
\[
 RG=g,\qquad (\lambda\id_{H^2}-C_\varphi)G=f.
\]
\end{prop}

\begin{proof}
Choose $c>0$ with $c(1+\ell_1\operatorname{Lip}b)<3\ell_1/4$.
For $w=x+\ii y\in W_{\eps/16}$, \eqref{208} gives
$b(y)\le x/4$. If $t\in[y-cx,y+cx]$, then
\[
 \begin{aligned}
 x-b(t)&\ge x-b(y)-(\operatorname{Lip}b)|t-y|
         \ge (3/4-c\operatorname{Lip}b)x,\\
 |t-y|&\le cx
       <\ell_1\bigl(3/4-c\operatorname{Lip}b\bigr)x
       \le\ell_1(x-b(t)).
 \end{aligned}
\]
By the cone definition and \eqref{215},
\begin{equation}\label{281}
 |t-y|\le cx
 \quad\Longrightarrow\quad w\in\operatorname{Cone}_{\ell_1}(b(t)+\ii t)
 \quad\Longrightarrow\quad (\mathcal M_\Omega g)(t)\ge |g(w)|.
\end{equation}
Using \eqref{279} with $b\equiv0$ and the
unitarity of $U_1$, define $H_g\in H^2$ by
\[
 (U_1H_g)(w)=\frac{\pi}{\arctan c}
         \bigl(\mathcal R_0^*(\mathcal M_\Omega g)\bigr)(w)
 =\frac1{2\arctan c}\int_\R\frac{(\mathcal M_\Omega g)(t)}{w-\ii t}\,\dd t .
\]
By boundedness of $\mathcal R_0^*$ and \eqref{224},
$\|H_g\|_2\lesssim_c\|\mathcal M_\Omega g\|_{L^2(\R)}
\lesssim_c\|g\|_{E^2(\Omega)}$.
Taking real parts at $w=x+\ii y$ gives
\begin{equation}\label{282}
 \Re(U_1H_g)(w)=\frac{\pi}{2\arctan(c)}
 \int_\R(\mathcal M_\Omega g)(t)\frac{x}{\pi(x^2+(t-y)^2)}\,\dd t .
\end{equation}
For $w\in W_{\eps/16}$, restrict the nonnegative integral in
\eqref{282} to $|t-y|\le cx$. By
\eqref{281} and $t=y+xs$,
\[
 \Re(U_1H_g)(w)\ge\frac{|g(w)|}{2\arctan c}
 \int_{y-cx}^{y+cx}\frac{x\,\dd t}{x^2+(t-y)^2}
 =\frac{|g(w)|}{2\arctan c}\int_{-c}^c\frac{\dd s}{1+s^2}
 =|g(w)|.
\]
Thus
\begin{equation}\label{283}
 |g(w)|\le |(U_1H_g)(w)|\quad(w\in W_{\eps/16}),\qquad
 \|H_g\|_2\le C\|g\|_{E^2(\Omega)} .
\end{equation}

On $\chi^{-1}(\Omega)$, set $G(z)=(1+\chi(z))g(\chi(z))/\sqrt2$.
By \eqref{233}, \eqref{213} and
\eqref{21}, the equation $\lambda g-S(1)g=Rf$ reads
\[
 \lambda g(w)-\frac{1+F(w)}{1+w}\,g(F(w))
 =\frac{\sqrt2}{1+w}\,f(\chi^{-1}(w)),
 \qquad w\in\Omega.
\]
Take $w=\chi(z)$. Since $F(w)=\chi(\varphi(z))\in\Omega$, multiplication
by $(1+w)/\sqrt2$ gives
\begin{equation}\label{284}
 \begin{aligned}
 \lambda G(z)-G(\varphi(z))
 &=\lambda\frac{1+\chi(z)}{\sqrt2}\,g(\chi(z))
   -\frac{1+\chi(\varphi(z))}{\sqrt2}\,g(\chi(\varphi(z)))=f(z).
 \end{aligned}
\end{equation}
Iterating $G=(f+G\circ\varphi)/\lambda$ gives the following
extension formula. For $N\ge0$, define
\begin{equation}\label{285}
 G_N(z)=\sum_{j=0}^{N-1}\lambda^{-j-1}f(\varphi_j(z))
              +\lambda^{-N}G(\varphi_N(z)),
 \qquad z\in\varphi_N^{-1}(\chi^{-1}(\Omega)).
\end{equation}
Here $G_0=G$. The domains increase with $N$ since $F(\Omega)\subseteq\Omega$
by \eqref{213}. On the domain of $G_N$,
\begin{equation}\label{286}
 \begin{aligned}
 G_{N+1}(z)-G_N(z)
 &=\lambda^{-N-1}
   \bigl(f(\varphi_N(z))+G(\varphi_{N+1}(z))-\lambda G(\varphi_N(z))\bigr)=0,
 \end{aligned}
\end{equation}
where the last equality is \eqref{284} at
$\varphi_N(z)\in\chi^{-1}(\Omega)$.

By Lemma~\ref{162} and \eqref{139},
$\mathfrak d(F_N(\chi(z)))\to0$ for each $z\in\D$. Thus
\[
 n(z)=\min\{j\ge0:F_j(\chi(z))\in W_{\eps/16}\}<\infty .
\]
Since $W_{\eps/16}\subseteq\Omega$, each $z$ belongs to the domain
of $G_{n(z)}$. By \eqref{286}, the $G_N$
agree on overlaps and define a holomorphic extension $G$ to $\D$.
The identity theorem extends \eqref{284} to $\D$.

Using \eqref{285} with $N=n(z)$ and the
definition of $G$ on $\chi^{-1}(\Omega)$ gives
\begin{equation}\label{287}
 G(z)=\sum_{j=0}^{n(z)-1}\lambda^{-j-1}f(\varphi_j(z))
      +\lambda^{-n(z)}\frac{1+F_{n(z)}(\chi(z))}{\sqrt2}\,g(F_{n(z)}(\chi(z))).
\end{equation}
For $0\le j<n(z)$, $F_j(\chi(z))\notin W_{\eps/16}$, so
\eqref{137} gives
\begin{equation}\label{288}
 d_{\mathrm{ph}}(\varphi_j(z),\varphi_{j+1}(z))
 \ge \frac{\eps/16}{2+\eps/16}=\frac{\eps}{32+\eps}=:d
 \qquad(0\le j<n(z)).
\end{equation}
With $w=F_{n(z)}(\chi(z))\in W_{\eps/16}$, \eqref{283}
and \eqref{21} bound the last term of \eqref{287} by
\begin{equation}\label{289}
 \begin{aligned}
 \left|\lambda^{-n(z)}\frac{1+w}{\sqrt2}\,g(w)\right|
 &\le |\lambda|^{-n(z)}\frac{|1+w|}{\sqrt2}\,|(U_1H_g)(w)|=|\lambda|^{-n(z)}|H_g(\varphi_{n(z)}(z))|.
 \end{aligned}
\end{equation}
For $n(z)=0$, we get $|G(z)|\le|H_g(z)|$. Otherwise the bound in
\eqref{289} is
$|\lambda|^{-n(z)}|(C_\varphi H_g)(\varphi_{n(z)-1}(z))|$.
Combine this with the $j=n(z)-1$ term of \eqref{287}
after taking absolute values. By \eqref{288},
$\mathbf1_{D_d}(\varphi_j(z))=1$ for $j<n(z)$. Extending the sum
by nonnegative terms gives, in both cases,
\begin{equation}\label{290}
 |G(z)|\le |H_g(z)|+
 \sum_{j\ge0}|\lambda|^{-j-1}\mathbf1_{D_d}(\varphi_j(z))
 \bigl(|f|+|C_\varphi H_g|\bigr)(\varphi_j(z)).
\end{equation}
Choose $r_\Phi<q<|\lambda|$ and $0<r<1$. By
\eqref{179}, the partial sums of the series
in \eqref{290} on $r\T$ are
\[
 s_{\ell,r}=\sum_{j=0}^{\ell}|\lambda|^{-j-1}
 \bigl(|\mathfrak R_{j,d,r}^\Phi f|+|\mathfrak R_{j,d,r}^\Phi(C_\varphi H_g)|\bigr).
\]
By \eqref{192},
\begin{equation}\label{291}
 \|\mathfrak R_{j,d,r}^\Phi f\|_{L^2(\T)}
 +\|\mathfrak R_{j,d,r}^\Phi(C_\varphi H_g)\|_{L^2(\T)}
 \le C_{d,q}q^j(\|f\|_2+\|C_\varphi H_g\|_2).
\end{equation}
Summing \eqref{291} with weights $|\lambda|^{-j-1}$ gives
\begin{equation}\label{292}
 \|s_{\ell,r}\|_{L^2(\T)}
 \le C_{d,q}\bigl(\|f\|_2+\|C_\varphi H_g\|_2\bigr)
        \sum_{j=0}^{\ell}|\lambda|^{-j-1}q^j .
\end{equation}
Since $s_{\ell,r}\uparrow s_r$ pointwise, monotone convergence applied
to $s_{\ell,r}^2$ gives $\|s_r\|_{L^2(\T)}=\lim_\ell\|s_{\ell,r}\|_{L^2(\T)}$.
By \eqref{290}, \eqref{292}
and $\sum_{j\ge0}|\lambda|^{-j-1}q^j=(|\lambda|-q)^{-1}$,
\[
 \|G(r\,\cdot)\|_{L^2(\T)}
 \le\|H_g\|_2+\|s_r\|_{L^2(\T)}
 \le\|H_g\|_2+
 \frac{C_{d,q}(\|f\|_2+\|C_\varphi H_g\|_2)}{|\lambda|-q}.
\]
The bound is uniform in $r$, so $G\in H^2$.
For $w\in\Omega$, the definition of $G$ gives
\[
 (RG)(w)=\frac{\sqrt2\,G(\chi^{-1}(w))}{1+w}=g(w).
\]
\end{proof}

\begin{lemma}\label{293}
Let $b:\R\to[0,\infty)$ be Lipschitz and
$\Omega=\{x+\ii y:x>b(y)\}$. For $g\in E^2(\Omega)$ put
\[
 a_g(y)=g^*(b(y)+\ii y)(b'(y)+\ii)\qquad\text{for a.e. }y\in\R .
\]
Write $D(w,y)=w+b(y)-\ii y$ for $w\in\Hp$ and $y\in\R$.
For each integer $N\ge0$, set
\begin{equation}\label{294}
 K_N(w,y)=\frac1{D(w,y)}\sum_{j=0}^N
       \left(\frac{2b(y)}{D(w,y)}\right)^j .
\end{equation}
Then
\begin{equation}\label{295}
 (U_1E_Ng)(w)=\frac1{2\pi\ii}\int_\R K_N(w,y)a_g(y)\,\dd y
 \qquad(w\in\Hp)
\end{equation}
defines a bounded operator $E_N:E^2(\Omega)\to H^2(\D)$ with
$\|E_N\|\lesssim_b 2^N$.
\end{lemma}
\begin{proof}
By \eqref{214} and \eqref{217},
\begin{equation}\label{296}
 \int_\R |a_g(y)|^2\,\frac{\dd y}{2\pi}
 =\int_{\partial\Omega}|g^*(\zeta)|^2|b'(\Im\zeta)+\ii|\,
              \frac{\dd\sigma_\Omega(\zeta)}{2\pi}
 \le\sqrt{1+(\operatorname{Lip}b)^2}\,\|g\|_{E^2(\Omega)}^2 .
\end{equation}
Since $|D(w,y)|\ge\max\{b(y),\Re w,|\Im w-y|\}$,
$|K_N(w,y)|\lesssim_{K,N}(1+|y|)^{-1}$ for $w$ in any compact
$K\subset\Hp$. Thus the integral in \eqref{295}
is absolutely convergent and holomorphic in $w$.

The $j=0$ term is $\ii^{-1}\mathcal R_b^*a_g$ by \eqref{279}.
For $j\ge1$,
\begin{equation}\label{297}
 \frac{(2b(y))^j}{|D(w,y)|^{j+1}}
 \le 2^j\frac{b(y)}{|D(w,y)|^2}
 \le 2^j\Re\frac1{D(w,y)} .
\end{equation}
Consequently, by \eqref{279},
\[
 |(U_1E_Ng)(w)|
 \le |(\mathcal R_b^*a_g)(w)|
   +\left(\sum_{j=1}^N2^j\right)\Re\bigl(\mathcal R_b^*|a_g|\bigr)(w).
\]
Taking the $H^2(\Hp)$ norm as in \eqref{20}
and using \eqref{296} gives
\[
 \|U_1E_Ng\|_{H^2(\Hp)}
 \le (2^{N+1}-1)\|\mathcal R_b^*\|\,\|a_g\|_{L^2(\R,\dd y/(2\pi))}
 \lesssim_b 2^N\|g\|_{E^2(\Omega)} .
\]
The conclusion follows from the unitarity of $U_1$.
\end{proof}

\begin{lemma}\label{298}
Assume $\operatorname{Lip}b\le1/8$. For every $\lambda\in\mathbb C\setminus\{0\}$,
\[
 \operatorname{Ran}\bigl(\lambda\id_{E^2(\Omega)}-S(1)\bigr)+RH^2
 =E^2(\Omega).
\]
\end{lemma}
\begin{proof}
Put $A=\lambda\id_{E^2(\Omega)}-S(1)$.
Use $a_g,D,K_N,E_N$ from Lemma~\ref{293}.
By Lemma~\ref{242}, fix $n\ge1$ with $F_n(\Omega)\subset W_{\eps/16}$.
For $w=x+\ii t\in F_n(\Omega)$, we have $b(t)\le x/4$ by
\eqref{208}. Since $0\le b(y)\le b(t)+|t-y|/8$,
Cauchy--Schwarz gives
\[
 \frac{2b(y)}{|D(w,y)|}
 \le\frac{x/2+|t-y|/4}{\sqrt{x^2+(t-y)^2}}
 \le\frac{\sqrt5}{4}<1 \qquad(y\in\R).
\]
The geometric series in \eqref{294} and
\eqref{297} give
\begin{equation}\label{299}
 \begin{aligned}
 \left|\frac1{w-b(y)-\ii y}-K_N(w,y)\right|
 &=\left|\frac{2b(y)}{D(w,y)}\right|^N
   \frac{2b(y)}{|D(w,y)|^2|1-2b(y)/D(w,y)|}\\
 &\lesssim\left(\frac{\sqrt5}{4}\right)^N\Re\frac1{D(w,y)} .
 \end{aligned}
\end{equation}
Subtract \eqref{295} from the Cauchy formula
\eqref{229}. By \eqref{299}
and \eqref{279}, for $w\in F_n(\Omega)$ we obtain
\[
 |g(w)-(U_1E_Ng)(w)|
 \lesssim\left(\frac{\sqrt5}{4}\right)^N
       \Re\bigl(\mathcal R_b^*|a_g|\bigr)(w).
\]
For $u\in\Omega$ put $w=F_n(u)$. By \eqref{233}
and \eqref{235},
\begin{equation}\label{300}
 \begin{aligned}
 |[(S(1)^n-RC_\varphi^nE_N)g](u)|
 &=\frac{|1+w|}{|1+u|}\,|g(w)-(U_1E_Ng)(w)|\\
 &\lesssim\left(\frac{\sqrt5}{4}\right)^N
   \bigl|[S(1)^n R U_1^{-1}(\mathcal R_b^*|a_g|)](u)\bigr|.
 \end{aligned}
\end{equation}
Take cone suprema and then $L^2$ norms in \eqref{300}.
By \eqref{224}, \eqref{234},
\eqref{239} and \eqref{296},
\[
 \begin{aligned}
 \|(S(1)^n-RC_\varphi^nE_N)g\|_{E^2(\Omega)}
 &\lesssim\left(\frac{\sqrt5}{4}\right)^N
     \|S(n)R\|\,\|\mathcal R_b^*|a_g|\|_{H^2(\Hp)}\lesssim e^{2\eta n}\left(\frac{\sqrt5}{4}\right)^N
     \|g\|_{E^2(\Omega)} .
 \end{aligned}
\]
Thus, with $n$ fixed,
\[
 \|\lambda^{-n}(S(1)^n-RC_\varphi^n E_N)\|
 \lesssim|\lambda|^{-n} e^{2\eta n}\left(\frac{\sqrt5}{4}\right)^N
 \longrightarrow0\qquad(N\to\infty).
\]
Choose $N$ making this norm less than one. The Neumann series gives
invertibility of $\lambda^n\id_{E^2(\Omega)}-S(1)^n+RC_\varphi^n E_N$.
For $g\in E^2(\Omega)$, factoring the difference of powers gives
\[
 \begin{aligned}
 &(\lambda^n\id_{E^2(\Omega)}-S(1)^n+RC_\varphi^n E_N)g=A\left(\sum_{k=0}^{n-1}{\lambda}^{n-1-k}S(1{)}^{k}g\right)
       +R({C}_{\varphi}^{n} {E}_{N}g)\in\operatorname{Ran}A+R{H}^{2} .
 \end{aligned}
\]
The operator on the left is onto, so $\operatorname{Ran}A+RH^2=E^2(\Omega)$.
\end{proof}

The following lemma applies both to restriction to $\Omega$ and
to the trace map on $\Lambda$.

\begin{lemma}\label{301}
Let $A:X\to X$ and $B:Y\to Y$ be bounded operators on Banach spaces.
Suppose a bounded linear injection $R:X\to Y$ satisfies
\[
 BR=RA,\qquad \operatorname{Ran}B+RX=Y .
\]
\begin{enumerate}
\item[(i)] If $\operatorname{Ran}A$ is closed and has finite codimension,
then so does $\operatorname{Ran}B$.
\item[(ii)] If $By\in RX$ implies $y\in RX$, then $R$ maps $\ker A$
bijectively onto $\ker B$. The ranges are closed simultaneously and
have equal codimensions.
\end{enumerate}
\end{lemma}

\begin{proof}
By $\operatorname{Ran}B+RX=Y$ and the open mapping theorem,
$\mathcal V:Y\oplus X\to Y$, $\mathcal V(y,x)=By+Rx$, is an open
surjection. Since
\[
 \mathcal V^{-1}(\operatorname{Ran}B)=Y\times R^{-1}\operatorname{Ran}B,
\]
the quotient map property of $\mathcal V$ gives
\begin{equation}\label{302}
 \operatorname{Ran}B\text{ is closed in }Y
 \quad\Longleftrightarrow\quad
 R^{-1}\operatorname{Ran}B\text{ is closed in }X .
\end{equation}
Since $\operatorname{Ran}B+RX=Y$, the map
$x\mapsto Rx+\operatorname{Ran}B$ is onto $Y/\operatorname{Ran}B$
and has kernel $R^{-1}\operatorname{Ran}B$. Thus it induces the
algebraic isomorphism
\begin{equation}\label{303}
 X/(R^{-1}\operatorname{Ran}B)\longrightarrow Y/\operatorname{Ran}B,
 \qquad [x]\longmapsto[Rx].
\end{equation}
Since $RA=BR$, we have $\operatorname{Ran}A\subseteq R^{-1}\operatorname{Ran}B$.
Under the hypothesis of (i), every subspace containing $\operatorname{Ran}A$ is closed
and of finite codimension, being the inverse image of a subspace of
the finite-dimensional quotient $X/\operatorname{Ran}A$.
Now \eqref{302} and \eqref{303}
give (i).

Under the hypothesis in (ii),
\[
 By=Rx\ \Longrightarrow\ y=Rz\ \text{for some }z\in X
 \ \Longrightarrow\ RAz=Rx\ \Longrightarrow\ Az=x .
\]
Taking $x=0$ gives $\ker B=R\ker A$, and varying $x$ gives
$R^{-1}\operatorname{Ran}B=\operatorname{Ran}A$. Now
\eqref{302} and \eqref{303}
give (ii).
\end{proof}

\begin{lemma}\label{304}
Assume $\operatorname{Lip}b\le1/8$.
\begin{enumerate}
\item[(i)] For $\lambda\ne0$, if $\lambda\id_{H^2}-C_\varphi$ has closed
range of finite codimension, so does $\lambda\id_{E^2(\Omega)}-S(1)$.
\item[(ii)] For $|\lambda|>r_\Phi$, the two operators are invertible
simultaneously and Fredholm simultaneously.
\end{enumerate}
\end{lemma}

\begin{proof}
Set $A=\lambda\id_{H^2}-C_\varphi$ and $B=\lambda\id_{E^2(\Omega)}-S(1)$.
The bounded restriction $Rf=(U_1f)|_\Omega$ is injective by the
identity theorem. For $\lambda\ne0$, \eqref{235}
and Lemma~\ref{298} give
\[
 BR=RA,\qquad \operatorname{Ran}B+RH^2=E^2(\Omega).
\]
This proves (i) by Lemma~\ref{301}(i).
For $|\lambda|>r_\Phi$, Proposition~\ref{280} gives
\[
 Bg=Rf\quad\Longrightarrow\quad
 g=RG,\quad AG=f\quad\text{for some }G\in H^2 .
\]
Lemma~\ref{301}(ii) now gives (ii).
\end{proof}

\section{Parabolic nonautomorphisms with bounded slopes}\label{305}

Assume that $J_\Phi$ is bounded and retain the notation of
Section~\ref{193}. If $\operatorname{Lip}b\le1/8$,
Lemma~\ref{304}(ii) identifies the spectrum and essential
spectrum of $C_\varphi$ outside $r_\Phi\overline\D$ with those of $S(1)$.

We use the following lemma to bound the dimensions of the eigenspaces
of $S(1)$ in Lemma~\ref{360} and of the quotient operators
on $H^2/\omega_sH^2$ in Lemma~\ref{377}.

\begin{lemma}\label{306}
Fix $\lambda\ne0$, $a>0$ and $B>0$. The space of holomorphic
functions $u$ on $\operatorname{Cone}_a(0)$ satisfying
\[
 u(z+1)=\lambda u(z),\qquad |u(z)|\le C_u e^{B|z|}
\]
is finite dimensional.
\end{lemma}

\begin{proof}
Choose $\nu$ with $e^\nu=\lambda$. For $z\in\mathbb C$, choose an integer
$n\ge0$ with $z+n\in\operatorname{Cone}_a(0)$ and set
$P(z)=e^{-\nu(z+n)}u(z+n)$. Increasing $n$ by one preserves cone
membership and leaves this value unchanged since $e^{-\nu}\lambda=1$.
The same $n$ works near $z$, so $P$ is entire and $1$-periodic.
For $z=x+\ii y$ with $0\le x\le1$, take $n=1+\lceil |y|/a\rceil$. Then
\[
 z+n\in\operatorname{Cone}_a(0),\qquad
 |P(z)|=|e^{-\nu(z+n)}u(z+n)|
 \le C_u e^{(B+|\nu|)(3+(1+1/a)|y|)} .
\]
Write $P(z)=\sum_{k\in\mathbb Z}p_k e^{2\pi\ii kz}$ by Laurent
expansion in $e^{2\pi\ii z}$. For every $y\in\R$,
\[
 p_k=\int_0^1P(x+\ii y)e^{-2\pi\ii k(x+\ii y)}\,\dd x,\qquad
 |p_k|\le e^{2\pi k y}\sup_{0\le x\le1}|P(x+\ii y)|.
\]
Letting $y\to-\infty$ for $k>0$ and $y\to+\infty$ for $k<0$
gives $p_k=0$ whenever $2\pi|k|>(B+|\nu|)(1+1/a)$.
Only finitely many modes remain, independently of $u$.
\end{proof}

\subsection{Weighted translations on the Abel graph}\label{307}

Write $\Lambda=h(\Omega)=\{u+\ii v:u>b_{\mathrm A}(v)\}$ as in
Lemma~\ref{242}. Fix $\ell_\Lambda>0$ with
$\ell_\Lambda\operatorname{Lip}b_{\mathrm A}<1$. Use
\eqref{215} on $\Lambda$ with this aperture to define
$\mathcal M_\Lambda$ and $E^2(\Lambda)$. By Lemma~\ref{216},
each $g\in E^2(\Lambda)$ has a nontangential trace $g^*$ almost everywhere
with respect to arclength $\sigma_\Lambda$, and
\begin{equation}\label{308}
 \|g\|_{E^2(\Lambda)}^2
 =\frac{1}{2\pi}\int_{\partial\Lambda}|g^*(\zeta)|^2\,\dd\sigma_\Lambda(\zeta)
 \asymp \|\mathcal M_\Lambda g\|_{L^2(\R,\dd v)}^2 .
\end{equation}

Fix $\psi:\Hp\to\Omega$ as in Lemma~\ref{216}
and set $\psi_\Lambda=h\circ\psi:\Hp\to\Lambda$.
Since $h(\infty)=\infty$ by Lemma~\ref{242}, both maps fix
$\infty$. The unitaries in \eqref{218} give
\[
 \mathcal J_h:=T_{\psi_\Lambda}^{-1}T_\psi
 \colon E^2(\Omega)\longrightarrow E^2(\Lambda).
\]
Since $h^{-1}\circ\psi_\Lambda=\psi$, the chain rule gives
$\sqrt{(h^{-1})'}\circ\psi_\Lambda=\sqrt{\psi'}/\sqrt{\psi_\Lambda'}$
for a fixed choice of the square root on $\Lambda$. Thus
\[
 f(z):=(\mathcal J_h g)(z)=\sqrt{(h^{-1})'(z)}\,g(h^{-1}(z))
 \qquad(g\in E^2(\Omega),\ z\in\Lambda).
\]
For $t=0$ or $t\ne0$ with $\arg t\in I$, put
\begin{equation}\label{309}
 W(t)=\mathcal J_h S(t)\mathcal J_h^{-1},\qquad
 W(t)f=\mathcal J_h S(t)g\quad(f=\mathcal J_h g).
\end{equation}
By \eqref{209} and $\Theta_0=\id_\Omega$, we have
$\Theta_t(h^{-1}(z))=h^{-1}(z+t)$. Set
$k(z)=\sqrt{(h^{-1})'(z)}/(1+h^{-1}(z))$, using the same square root.
Taking $s=0$ in \eqref{233} gives
\begin{equation}\label{310}
 \begin{aligned}
 (W(t)f)(z)
 &=\sqrt{(h^{-1})'(z)}
   \,\frac{1+h^{-1}(z+t)}{1+h^{-1}(z)}\,g(h^{-1}(z+t))\\
 &=\frac{k(z)}{k(z+t)}f(z+t).
 \end{aligned}
\end{equation}
Define $\widetilde W(t)$ by
$(\widetilde W(t)f)(z)=k(z+t)f(z+t)/k(z)$.
The reciprocal weight gives the operator needed in the boundary
pairing in Lemma~\ref{348}.

\begin{lemma}\label{311}
The weight $k$ has a zero-free holomorphic extension to a neighborhood
of $\overline\Lambda$, and $(k'/k)'\in H^\infty(\Lambda)$. We have
\begin{align}
 \left|\frac{k'(z)}{k(z)}\right|&\lesssim(1+\dist(z,\partial\Lambda))^{-1}
     &&(z\in\Lambda), \label{312}\\
 \left|\log\frac{|k(z')|}{|k(z)|}\right|&\lesssim\log(1+|z'-z|)
     &&(z,z'\in\overline\Lambda). \label{313}
\end{align}
\end{lemma}

\begin{proof}
Let $h$ be the Abel map in Lemma~\ref{195}
and take $\eta$ as in Lemma~\ref{196}.
By \eqref{205} and the boundary extension in the
proof of Lemma~\ref{242}, $h(\overline\Omega)=\overline\Lambda$.
By Lemma~\ref{148}, $W_{4\eta}$ is simply connected.
Since $W_{4\eta}\subseteq D_{1/3}^c$ by \eqref{198},
Lemma~\ref{195} gives univalence of $h$ on $W_{4\eta}$. Hence
$h(W_{4\eta})$ is a simply connected neighborhood of $\overline\Lambda$.
On $h(W_{4\eta})$, choose the holomorphic square root of the nonvanishing
$(h^{-1})'$ that agrees with the branch on $\Lambda$. The formula for
$k$ then gives its zero-free holomorphic extension to $h(W_{4\eta})$.

Set $c_\eta=[8\eta(1+20\eta)]^{-1}$. For $w\in\Omega$ and $z=h(w)$,
\eqref{202}, \eqref{198}, and Koebe's
quarter theorem give
\begin{equation}\label{314}
 B(z,c_\eta)\subseteq B\!\left(z,\frac{\Re w\,|h'(w)|}{8}\right)
 \subseteq h\bigl(B(w,\Re w/2)\bigr)\subseteq h(W_{4\eta}).
\end{equation}
Combining \eqref{314} with
$B(z,\dist(z,\partial\Lambda))\subseteq\Lambda$ gives
\begin{equation}\label{315}
 B(z,r)\subseteq h(W_{4\eta}),\qquad
 r=\max\{c_\eta,\dist(z,\partial\Lambda)\}
   \asymp_\eta 1+\dist(z,\partial\Lambda)\qquad(z\in\Lambda).
\end{equation}
By the chain rule and \eqref{310},
\begin{equation}\label{316}
 (\chi^{-1}\circ h^{-1})'
 =\frac{2(h^{-1})'}{(1+h^{-1})^2}=2k^2,\qquad
 \frac{(\chi^{-1}\circ h^{-1})''}{(\chi^{-1}\circ h^{-1})'}=2\frac{k'}k .
\end{equation}
For $g$ univalent on $B(z,r)$, the normalized function
$(g(z+r\zeta)-g(z))/(r g'(z))$ has second coefficient
$r g''(z)/(2g'(z))$. Thus $|a_2|\le2$ \cite[Chapter~2]{duren} gives
\begin{equation}\label{317}
 \left|\frac{g''(z)}{g'(z)}\right|\le\frac{4}{r}.
\end{equation}
Apply \eqref{317} to $\chi^{-1}\circ h^{-1}$
on the disk in \eqref{315}. By
\eqref{316}, we obtain
\[
 \left|\frac{k'(z)}{k(z)}\right|
 \le\frac{2}{r}\lesssim_\eta\frac{1}{1+\dist(z,\partial\Lambda)} .
\]
This is \eqref{312}.
For the radius $r$ in \eqref{315}, if $|z'-z|\le r/2$,
then $B(z',r/2)\subseteq B(z,r)$. Equations
\eqref{316} and \eqref{317}
give $|(k'/k)(z')|\le4/r$ there. Cauchy's estimate on $B(z,r/2)$ gives
\[
 \left|\left(\frac{k'}{k}\right)'(z)\right|
 \le \frac{2}{r}\sup_{|z'-z|=r/2}\left|\frac{k'(z')}{k(z')}\right|
 \le \frac{8}{r^2}\le\frac{8}{c_\eta^2}.
\]
Thus $(k'/k)'\in H^\infty(\Lambda)$.
For distinct $z,z'\in\overline\Lambda$, put $L=|z-z'|$,
$s=(2+\operatorname{Lip}b_{\mathrm A})L$, and
$w_t=(1-t)z+t z'+s$ for $0\le t\le1$. For $\zeta\in\{z,z'\}$ and
$0<x\le s$,
\[
 \Re(\zeta+x)-b_{\mathrm A}(\Im(\zeta+x))
 =\Re\zeta-b_{\mathrm A}(\Im\zeta)+x\ge x .
\]
For the segment joining $z+s$ and $z'+s$,
\[
 \begin{aligned}
 \Re w_t-b_{\mathrm A}(\Im w_t)
 &=\Re z+s+t\Re(z'-z)-b_{\mathrm A}\bigl(\Im z+t\Im(z'-z)\bigr)\\
 &\ge \Re z-b_{\mathrm A}(\Im z)+s-t(1+\operatorname{Lip}b_{\mathrm A})L
 \ge L.
 \end{aligned}
\]
By \eqref{246},
\[
 \dist(\zeta+x,\partial\Lambda)\gtrsim x,\qquad
 \dist(w_t,\partial\Lambda)\gtrsim L .
\]
Integrating $\dd\log|k|=\Re((k'/k)\,\dd w)$ along
$z\to z+s\to z'+s\to z'$ and using \eqref{312}
gives
\[
 \begin{aligned}
 \left|\log\frac{|k(z')|}{|k(z)|}\right|
 &\le \int_0^s
 \left(\left|\frac{k'}{k}(z+x)\right|+\left|\frac{k'}{k}(z'+x)\right|\right)\dd x
 +L\int_0^1\left|\frac{k'}{k}(w_t)\right|\dd t\\
 &\lesssim \int_0^s\frac{\dd x}{1+x}+\frac{L}{1+L}
 =\log(1+s)+\frac{L}{1+L}.
 \end{aligned}
\]
Now $\log(1+s)\le(s/L)\log(1+L)$ by concavity since $s/L\ge1$,
and $L/(1+L)\le\log(1+L)$. This proves \eqref{313}.
\end{proof}

\begin{lemma}\label{318}
For each $d\ne0$ with $\arg d\in I$, there is $C>0$ such that
\begin{equation}\label{319}
 \sup_{s\ge0}\|S_s(td)\|=\|W(td)\|,\qquad
 \|W(td)\|+\|\widetilde W(td)\|\lesssim_d(1+t)^C\qquad(t>0).
\end{equation}
\end{lemma}

\begin{proof}
By \eqref{209}, $\Lambda+td\subseteq\Lambda$.
Taking closures gives $b_{\mathrm A}(v)+t\Re d\ge b_{\mathrm A}(v+t\Im d)$.
Thus translating the cone at $b_{\mathrm A}(v)+\ii v$ by $td$ puts it
inside the cone at $b_{\mathrm A}(v+t\Im d)+\ii(v+t\Im d)$, and
\[
 \mathcal M_\Lambda(f(\cdot+td))(v)\le(\mathcal M_\Lambda f)(v+t\Im d).
\]
Translation invariance and \eqref{308} give
\begin{equation}\label{320}
 \|f(\cdot+td)\|_{E^2(\Lambda)}
 \lesssim\|(\mathcal M_\Lambda f)(\cdot+t\Im d)\|_{L^2}
 =\|\mathcal M_\Lambda f\|_{L^2}\lesssim\|f\|_{E^2(\Lambda)} .
\end{equation}
Exponentiating \eqref{313} at $z'=z+td$ gives
\[
 \max\left\{\left|\frac{k(z+td)}{k(z)}\right|,
             \left|\frac{k(z)}{k(z+td)}\right|\right\}
 \le (1+t|d|)^C\lesssim_d(1+t)^C .
\]
Multiplying the unweighted estimate \eqref{320}
by this bound proves the polynomial growth of both semigroups.
For $s\ge0$ and
$g\in E^2(\Omega)$, \eqref{233} and \eqref{197} give
\[
 |(S_s(td)g)(w)|
 =e^{-s\Re(\Theta_{td}(w)-w)}|(S(td)g)(w)|
 \le |(S(td)g)(w)|\qquad(w\in\Omega).
\]
Passing to nontangential traces and using \eqref{217}
and the unitary conjugacy \eqref{309}, we obtain
\[
 \|S_s(td)\|\le\|S(td)\|=\|W(td)\|.
\]
Equality holds for $s=0$, proving \eqref{319}.
\end{proof}

\begin{lemma}\label{321}
The families $(W(t))_{t\ge0}$ and $(\widetilde W(t))_{t\ge0}$
are strongly continuous semigroups on $E^2(\Lambda)$ with generators
\begin{equation}\label{322}
 -D_0:=\partial-\frac{k'}{k},\qquad \partial+\frac{k'}{k},
\end{equation}
respectively. Here $k'/k$ acts by multiplication and $\partial f=f'$ on
the common domain $\{f\in E^2(\Lambda):f'\in E^2(\Lambda)\}$.
\end{lemma}

\begin{proof}
For $\epsilon=\pm1$, write $\mathcal W_{-1}=W$ and
$\mathcal W_1=\widetilde W$, so that
\[
 (\mathcal W_\epsilon(t)f)(z)=
 \left(\frac{k(z+t)}{k(z)}\right)^\epsilon f(z+t).
\]
The weight ratios multiply along successive translations, giving
$\mathcal W_\epsilon(s)\mathcal W_\epsilon(t)=\mathcal W_\epsilon(s+t)$
and $\mathcal W_\epsilon(0)=\id_{E^2(\Lambda)}$.

By \eqref{309} and Lemma~\ref{232},
$W$ is strongly continuous. Since $k'/k$ is bounded by
Lemma~\ref{311}, uniformly for $z\in\Lambda$ we have
\begin{equation}\label{323}
 \frac{k(z+t)}{k(z)}
 =\exp\!\left(\int_0^t\frac{k'(z+s)}{k(z+s)}\,\dd s\right)
 =1+O(t)\qquad(t\downarrow0).
\end{equation}
As $\widetilde W(t)f=(k(\cdot+t)/k)^2 W(t)f$,
\eqref{323} and \eqref{308} give
\[
 \|\widetilde W(t)f-f\|\le Ct\|W(t)f\|+\|W(t)f-f\|\longrightarrow0\qquad(t\downarrow0).
\]
The semigroup law and local boundedness in
\eqref{319} give strong continuity for $t>0$.

For fixed $z\in\Lambda$, differentiation gives
\[
 \frac{\dd}{\dd t}(\mathcal W_\epsilon(t)f)(z)
 =\left(\frac{k(z+t)}{k(z)}\right)^\epsilon
 \left(f'+\epsilon\frac{k'}k f\right)(z+t).
\]
If the difference quotient at zero has a norm limit, continuity of
point evaluations identifies it with $f'+\epsilon(k'/k)f$. Thus
$f'\in E^2(\Lambda)$. Conversely, if $f'\in E^2(\Lambda)$, put
$g=f'+\epsilon(k'/k)f$. Integrating the pointwise derivative and using
strong continuity of $\mathcal W_\epsilon$ gives the identity in $E^2(\Lambda)$
\[
 \mathcal W_\epsilon(t)f-f=\int_0^t\mathcal W_\epsilon(s)g\,\dd s.
\]
Consequently,
\[
 \left\|\frac{\mathcal W_\epsilon(t)f-f}{t}-g\right\|
 \le\sup_{0\le s\le t}\|\mathcal W_\epsilon(s)g-g\|
 \longrightarrow0\qquad(t\downarrow0).
\]
This proves \eqref{322} for both signs.
\end{proof}

\subsection{Traces and the boundary operator}\label{324}

Parametrize $\partial\Lambda$ by
$\gamma(v)=b_{\mathrm A}(v)+\ii v$, with real parameter $v\in\R$.
For functions $v\mapsto u(v)$, write
\[
 W^{1,2}(\R)=\{u\in L^2(\R,\dd v):\partial_v u\in L^2(\R,\dd v)\},
\]
where $\partial_v u$ is the distributional derivative.

Define
\begin{equation}\label{325}
 \operatorname{Tr}g:=g^*\circ\gamma\quad(g\in E^2(\Lambda)),\qquad
 H_+:=\operatorname{Ran}\operatorname{Tr}\subseteq L^2(\R,\dd v) .
\end{equation}
Since $1\le|\gamma'|\le\|\gamma'\|_\infty$ almost everywhere,
\eqref{308} gives
\begin{equation}\label{326}
 \|\operatorname{Tr}g\|_{L^2(\R)}^2
 \le 2\pi\|g\|_{E^2(\Lambda)}^2
 =\int_\R|\operatorname{Tr}g|^2|\gamma'|\,\dd v
 \le\|\gamma'\|_\infty\|\operatorname{Tr}g\|_{L^2(\R)}^2 .
\end{equation}
Thus $H_+$ is closed and $\operatorname{Tr}:E^2(\Lambda)\to H_+$
is an isomorphism. We use the bilinear pairing
\begin{equation}\label{327}
 \langle f,g\rangle_\gamma:=\int_\R f(v)g(v)\gamma'(v)\,\dd v
 \qquad(f,g\in L^2(\R)).
\end{equation}

\begin{lemma}\label{328}
For the pairing \eqref{327},
\begin{equation}\label{329}
 \{g\in L^2(\R):\langle f,g\rangle_\gamma=0\text{ for all } f\in H_+\}=H_+ .
\end{equation}
For $g,g'\in E^2(\Lambda)$,
\begin{equation}\label{330}
 \operatorname{Tr}g\in W^{1,2}(\R),\qquad
 (\operatorname{Tr}g)'=\gamma'\,\operatorname{Tr}(g').
\end{equation}
\end{lemma}

\begin{proof}
Identify half-plane Hardy spaces with their traces on $\ii\R$.
After rotation, \cite[p.~128, $p=2$]{camara-malheiro-partington}
gives $L^2(\ii\R)=H^2(\Hp)\oplus H^2(-\Hp)$.
Reflection $F(w)\mapsto\overline{F(-\bar w)}$ identifies the traces
on the left with the conjugates of those on the right.
For $u,v\in\Hp$, closing the contour in the right half-plane gives
\[
 \int_\R K_u(\ii t)K_v(\ii t)\,\dd t
 =\int_\R\frac{\dd t}{(\ii t+\bar u)(\ii t+\bar v)}=0,
\]
since the integrand has no poles there and decays quadratically.
The kernels span a dense subspace of $H^2(\Hp)$, so the sum is
orthogonal (cf.~\cite[Theorem~3.3, p.~359]{qian-ryan}). Thus
\begin{equation}\label{331}
 H^2(\Hp)^\perp=H^2(-\Hp)=\{\overline{F^*}:F\in H^2(\Hp)\}.
\end{equation}

For $\psi_\Lambda=h\circ\psi:\Hp\to\Lambda$, let
$T:E^2(\Lambda)\to H^2(\Hp)$ be the unitary in
Lemma~\ref{216}.
Write $\zeta=\psi_\Lambda(\ii y)=\gamma(v(y))$. Since $\ii\R$ and
$\partial\Lambda$ are both positively oriented by decreasing imaginary
part, $y\mapsto v(y)$ is an increasing homeomorphism of $\R$.
By Kenig's boundary theorem
\cite[Theorem~1.1(ii), (iv)--(v), p.~132]{kenig-weighted-hardy}
and \eqref{221} on $\Lambda$,
\begin{equation}\label{332}
 \begin{aligned}
 |\gamma'(v)|\,\dd v&=\dd\sigma_\Lambda(\zeta)=|(\psi_\Lambda')^*(\ii y)|\,\dd y,\\
 \gamma'(v)\,\dd v&=\dd\zeta=\ii(\psi_\Lambda')^*(\ii y)\,\dd y
 \end{aligned}
 \qquad(v=v(y)).
\end{equation}
Since $\gamma$ is bi-Lipschitz, part~(v) of Kenig's theorem shows
that $v$ and $v^{-1}$ preserve null sets.

Using the square root in \eqref{218}, extend
the boundary action of $T$ to $L^2(\R)$ by
\[
 (\mathcal U f)(\ii y):=f(v(y))(\sqrt{\psi_\Lambda'})^*(\ii y),
 \qquad f\in L^2(\R) .
\]
Since $\bigl((\sqrt{\psi_\Lambda'})^*\bigr)^2=(\psi_\Lambda')^*$ almost everywhere,
\eqref{332} gives
\begin{equation}\label{333}
 \begin{aligned}
 \|\mathcal U f\|_{L^2(\ii\R,\dd y)}^2
 &=\int_\R |f(v)|^2|\gamma'(v)|\,\dd v\asymp\|f\|_{L^2(\R)}^2,\\
 \langle f,g\rangle_\gamma
 &=\ii\int_\R(\mathcal U f)(\ii y)(\mathcal U g)(\ii y)\,\dd y
 =\ii\langle\mathcal U f,\overline{\mathcal U g}\rangle_{L^2(\ii\R,\dd y)} .
 \end{aligned}
\end{equation}
By \eqref{222} and the surjectivity of $T$,
\[
 \mathcal U(\operatorname{Tr}G)=(TG)^*\quad(G\in E^2(\Lambda)),
 \qquad \mathcal U H_+=H^2(\Hp).
\]
By \eqref{333}, $\mathcal U$ is injective.
For $g\in L^2(\R)$, \eqref{331} gives
\[
 \begin{aligned}
 \langle f,g\rangle_\gamma=0\ \ (\forall f\in H_+)
 &\ \Longleftrightarrow\
   \overline{\mathcal U g}\in H^2(\Hp)^\perp=H^2(-\Hp)\\
 &\ \Longleftrightarrow\
   \mathcal U g\in H^2(\Hp)=\mathcal U H_+
 \ \Longleftrightarrow\ g\in H_+ .
 \end{aligned}
\]

For $g,g'\in E^2(\Lambda)$, \eqref{226} and
$1\le|\gamma'|\lesssim1$ give, in $L^2(\R)$ as $r\downarrow0$,
\[
 g(\gamma(\cdot)+r)\to\operatorname{Tr}g,\qquad
 \gamma'\,g'(\gamma(\cdot)+r)\to\gamma'\,\operatorname{Tr}(g').
\]
For $r>0$, $v\mapsto g(\gamma(v)+r)$ is locally absolutely continuous.
Integrating by parts against $\xi\in C_c^\infty(\R)$ and passing to
the limit gives
\[
 \int_\R(\operatorname{Tr}g)\xi'\,\dd v
 =-\lim_{r\downarrow0}\int_\R\gamma'(v)g'(\gamma(v)+r)\xi(v)\,\dd v
 =-\int_\R\gamma'\,\operatorname{Tr}(g')\,\xi\,\dd v .
\]
This proves \eqref{330}.
\end{proof}

By Lemma~\ref{311}, the weight $k$ in
\eqref{310} extends holomorphically
without zeros across $\partial\Lambda$, and $k'/k$ is bounded on
$\overline\Lambda$. Choose a continuous logarithm of $k\circ\gamma$.
For $\Re\zeta>0$, put
\[
 a_\zeta=\zeta\gamma-\log(k\circ\gamma),\qquad
 A_\zeta=\Re a_\zeta=\Re(\zeta\gamma)-\log|k\circ\gamma|.
\]
The chain rule on bounded intervals gives
$a_\zeta'=\gamma'\bigl(\zeta-(k'/k)\circ\gamma\bigr)\in L^\infty(\R)$,
so $a_\zeta$ and $A_\zeta$ are Lipschitz. Define
\begin{equation}\label{334}
 \mathcal B_\zeta f
 :=\frac{f'+a_\zeta'f}{\gamma'}
 =\frac{f'}{\gamma'}+\bigl(\zeta-(k'/k)\circ\gamma\bigr)f,
 \qquad f\in W^{1,2}(\R).
\end{equation}
For $f\in W^{1,2}(\R)$, the product rule gives
\begin{equation}\label{335}
 (\partial_v+A_\zeta')\bigl(e^{\ii\Im a_\zeta}f\bigr)
 =\gamma'e^{\ii\Im a_\zeta}\mathcal B_\zeta f .
\end{equation}
Multiplication by $e^{\ii\Im a_\zeta}$ is invertible on $W^{1,2}(\R)$
since $e^{\pm\ii\Im a_\zeta}$ and their weak derivatives are bounded.
Multiplication by $\gamma'e^{\ii\Im a_\zeta}$ is invertible on $L^2(\R)$
since $1\le|\gamma'|\lesssim1$.

\begin{lemma}\label{336}
Let $\mu=1+\ii T$ with $T\in\R$ and $\alpha:=T-\|A_1'\|_\infty>0$.
Then $\mathcal B_\mu:W^{1,2}(\R)\to L^2(\R)$ is an isomorphism.
For $u\in L^2(\R)$,
\begin{equation}\label{337}
 (\mathcal B_\mu^{-1}u)(v)
 =-\int_v^\infty e^{a_\mu(t)-a_\mu(v)}\gamma'(t)u(t)\,\dd t .
\end{equation}
\end{lemma}

\begin{proof}
Since $\Im\gamma(v)=v$, $A_\mu(v)=A_1(v)-Tv$. Hence for $t\ge v$,
\[
 |e^{a_\mu(t)-a_\mu(v)}|
 =e^{A_1(t)-A_1(v)-T(t-v)}\le e^{-\alpha(t-v)} .
\]
For $u\in L^2(\R)$ define $f$ by the right side of
\eqref{337}.
With $t=v+s$, Cauchy--Schwarz gives
\[
 \begin{aligned}
 \int_v^\infty|e^{a_\mu(t)-a_\mu(v)}\gamma'(t)u(t)|\,\dd t
 &\le\|\gamma'\|_\infty\int_0^\infty e^{-\alpha s}|u(v+s)|\,\dd s\le\frac{\|\gamma'\|_\infty}{\sqrt{2\alpha}}\|u\|_{L^2(\R)} .
 \end{aligned}
\]
Since $|f(v)|$ is bounded by the first integral, Minkowski's inequality
in $L^2(\R,\dd v)$ and translation invariance give
\begin{equation}\label{338}
 \|f\|_{L^2(\R)}
 \le\|\gamma'\|_\infty\int_0^\infty
     e^{-\alpha s}\|u(\cdot+s)\|_{L^2(\R)}\,\dd s
 =\frac{\|\gamma'\|_\infty}{\alpha}\|u\|_{L^2(\R)} .
\end{equation}
The identity
\[
 e^{a_\mu(v)}f(v)=-\int_v^\infty e^{a_\mu(t)}\gamma'(t)u(t)\,\dd t
\]
has a locally absolutely continuous right side since
$e^{a_\mu}\gamma'u$ is locally integrable. Differentiation gives
\[
 (e^{a_\mu}f)'=e^{a_\mu}\gamma'u,\qquad
 f'=\gamma'u-a_\mu'f\quad\text{a.e.}
\]
Thus $\mathcal B_\mu f=u$ by \eqref{334}, and
\eqref{338} gives
\[
 \|f'\|_{L^2(\R)}\le
 \|\gamma'\|_\infty
 \left(1+\frac{\|a_\mu'\|_\infty}{\alpha}\right)\|u\|_{L^2(\R)} .
\]
To prove injectivity, suppose $\mathcal B_\mu f=0$. Then
$(e^{a_\mu}f)'=e^{a_\mu}\gamma'\mathcal B_\mu f=0$ almost everywhere.
Thus $f=C e^{-a_\mu}$ by local absolute continuity. For $v\ge0$,
\[
 A_\mu(v)-A_\mu(0)\le(\|A_1'\|_\infty-T)v=-\alpha v,\qquad
 |e^{-a_\mu(v)}|\ge e^{-A_\mu(0)+\alpha v},
\]
so $f\in L^2(\R)$ forces $C=0$.
\end{proof}

\subsection{Spectral mapping and reduction to a scalar equation}\label{339}

To apply $\mathcal B_\mu^{-1}$ to traces, we need $\mu-D_0$ to be
invertible. We first locate $\sigma(D_0)$ using the characters of
a commutative Banach algebra containing the semigroup operators.
We take $\sigma_{\rm e}(D_0)$ to be the set of $\mu$ for which
$\mu-D_0:\operatorname{Dom}D_0\to E^2(\Lambda)$ fails to be Fredholm,
with the graph norm on $\operatorname{Dom}D_0$.

\begin{lemma}\label{340}
Let $-D_0$ be the generator of $W$ in Lemma~\ref{321}
and write $I=(\beta_-,\beta_+)$ in Lemma~\ref{196}. Then
\begin{align}
 \sigma(D_0)&\subseteq
 \{a(1+\ii c):a\ge0,\ \cot\beta_-\le c\le\cot\beta_+\},
 \label{341}\\
 \sigma(S_s(1))&\subseteq\Gamma_{[\cot\beta_-,\cot\beta_+]}
 \qquad(s\ge0). \label{342}
\end{align}
Moreover,
\begin{equation}\label{343}
 \begin{aligned}
 \sigma(S(1))\setminus\{0\}
 &=\sigma(W(1))\setminus\{0\}=\exp(-\sigma(D_0)),\\
 \sigma_{\rm e}(S(1))\setminus\{0\}
 &=\sigma_{\rm e}(W(1))\setminus\{0\}=\exp(-\sigma_{\rm e}(D_0)).
 \end{aligned}
\end{equation}
\end{lemma}

\begin{proof}
Take $V=W$ or $V=S_s$ for fixed $s\ge0$. Since $I\subset I_*$ has
length at most $\pi$, the sector $\{z\ne0:\arg z\in I\}$ is closed
under addition. Thus $V(z)V(w)=V(z+w)=V(w)V(z)$ on this sector.
Let $\Pi$ be the identity on the bounded operators or the Calkin
quotient map. For each choice of $\Pi$, choose a maximal commutative
unital subalgebra $\mathcal A$ of $\operatorname{Ran}\Pi$ containing
all $\Pi(V(z))$.
Its closure is commutative, and any inverse in $\operatorname{Ran}\Pi$
of an element of $\mathcal A$ commutes with all of $\mathcal A$.
By maximality both the closure and these inverses lie in $\mathcal A$.
Thus Gelfand's theorem gives
\begin{equation}\label{344}
 \sigma(B)=\{m(B):m\in\mathfrak M(\mathcal A)\}\qquad(B\in\mathcal A),
\end{equation}
with the spectrum taken in $\operatorname{Ran}\Pi$.

For each character $m$, $v_m(z)=m(\Pi(V(z)))$ is holomorphic on
the sector by Lemma~\ref{232} and \eqref{309}.
Differentiating $v_m(z+w)=v_m(z)v_m(w)$ in $z$ and in $w$ gives
$v_m'(z)v_m(w)=v_m(z)v_m'(w)$. Thus either $v_m\equiv0$ or,
fixing $w$ with $v_m(w)\ne0$,
\[
 \zeta_m:=-v_m'(w)/v_m(w),\qquad
 v_m'=-\zeta_m v_m\quad\Longrightarrow\quad v_m(z)=C_m e^{-\zeta_m z}.
\]
Since $v_m(2w)=v_m(w)^2$, we have $C_m=C_m^2\ne0$, hence $C_m=1$.
For $\beta\in I$, \eqref{319} gives
\[
 e^{-t\Re(\zeta_m e^{\ii\beta})}\le\|V(te^{\ii\beta})\|
 \lesssim_\beta(1+t)^C
 \quad\Longrightarrow\quad \Re(\zeta_m e^{\ii\beta})\ge0 .
\]
Since $\Re(\zeta_m e^{\ii\beta})=(\Re\zeta_m)\cos\beta-(\Im\zeta_m)\sin\beta$,
taking $\beta=0$ and letting $\beta\to\beta_\pm$ within $I$ gives
\[
 a:=\Re\zeta_m\ge0,\qquad
 a\cot\beta_-\le\Im\zeta_m\le a\cot\beta_+
 \qquad(\sin\beta_-<0<\sin\beta_+).
\]
In particular, $a=0$ forces $\zeta_m=0$. For $V=S_s$ and $\Pi=\id$,
\eqref{344} at $B=S_s(1)$ gives
\eqref{342} since $v_m(1)$ is $0$ or $e^{-\zeta_m}$.

For $V=W$, the Laplace formula
\cite[Chapter~II, Theorem~1.10(i), p.~55]{engel-nagel-semigroups} gives
$(1+D_0)^{-1}=\int_0^\infty e^{-t}W(t)\,\dd t$.
By norm continuity for $t>0$, the integral over $[\epsilon,R]$ is
a norm limit of Riemann sums. By \eqref{319},
$e^{-t}\|W(t)\|\lesssim e^{-t}(1+t)^C$ is integrable, so
$\Pi((1+D_0)^{-1})\in\mathcal A$ by norm closure. Using
$(\mu-D_0)(1+D_0)^{-1}=(1+\mu)(1+D_0)^{-1}-\id$, we obtain
\[
 \begin{aligned}
 m\bigl(\Pi((\mu-D_0)(1+D_0)^{-1})\bigr)
 &=(1+\mu)\int_0^\infty e^{-t}v_m(t)\,\dd t-1\\
 &=\begin{cases}
 -1,&v_m\equiv0,\\
 (\mu-\zeta_m)/(1+\zeta_m),&v_m\not\equiv0 .
 \end{cases}
 \end{aligned}
\]
By \eqref{344}, $\Pi((\mu-D_0)(1+D_0)^{-1})$
is noninvertible exactly when $\mu=\zeta_m$ for some $v_m\not\equiv0$.
The map $(1+D_0)^{-1}$ is an isomorphism from $E^2(\Lambda)$ onto
$\operatorname{Dom}D_0$ with its graph norm. In particular,
\[
 \begin{aligned}
 \ker\bigl((\mu-D_0)(1+D_0)^{-1}\bigr)&=(1+D_0)\ker(\mu-D_0),\\
 \operatorname{Ran}\bigl((\mu-D_0)(1+D_0)^{-1}\bigr)&=\operatorname{Ran}(\mu-D_0).
 \end{aligned}
\]
Thus the bounded product and $\mu-D_0$ are invertible simultaneously
and Fredholm simultaneously. By Atkinson's theorem for the Calkin
quotient, the two choices of $\Pi$ give
\[
 \{\zeta_m:m\in\mathfrak M(\mathcal A),\ v_m\not\equiv0\}=
 \begin{cases}
 \sigma(D_0),&\Pi=\id,\\
 \sigma_{\rm e}(D_0),&\Pi\text{ the Calkin quotient map}.
 \end{cases}
\]
This proves \eqref{341}. Applying
\eqref{344} to $\Pi(W(1))$ gives
\[
 \sigma(\Pi(W(1)))\setminus\{0\}
 =\{e^{-\zeta_m}:m\in\mathfrak M(\mathcal A),\ v_m\not\equiv0\}.
\]
By \eqref{309},
\[
 \lambda\id-W(1)=\mathcal J_h(\lambda\id-S(1))\mathcal J_h^{-1}.
\]
The unitary $\mathcal J_h$ maps the kernel and range of $\lambda\id-S(1)$
onto those of $\lambda\id-W(1)$. Thus both invertibility and Fredholmness
are preserved, proving \eqref{343}.
\end{proof}

For $\Re\zeta>0$ and $g\in\operatorname{Dom}D_0$, we have
$g,g'\in E^2(\Lambda)$ by \eqref{322}.
By \eqref{330}, $\operatorname{Tr}g\in W^{1,2}(\R)$.
Since $k'/k$ extends continuously to $\partial\Lambda$,
\eqref{334} gives
\begin{equation}\label{345}
 \begin{aligned}
 \mathcal B_\zeta\operatorname{Tr}g
 &=\frac{(\operatorname{Tr}g)'}{\gamma'}
    +\bigl(\zeta-(k'/k)\circ\gamma\bigr)\operatorname{Tr}g\\
 &=\operatorname{Tr}(g')+\zeta\operatorname{Tr}g
    -\operatorname{Tr}\bigl((k'/k)g\bigr)=\operatorname{Tr}\bigl((\zeta-D_0)g\bigr) .
 \end{aligned}
\end{equation}

For $f\in W^{1,2}(\R)$, take the locally absolutely continuous
representatives of $f$ and $\operatorname{Tr}g$ \cite[Theorem~8.2]{brezis}.
The product rule and Cauchy--Schwarz give
\[
 f\,\operatorname{Tr}g\in L^1(\R),\qquad
 (f\,\operatorname{Tr}g)'=f'\operatorname{Tr}g+f(\operatorname{Tr}g)'\in L^1(\R).
\]
Since the derivative is integrable, $f\,\operatorname{Tr}g$ has finite
limits at $\pm\infty$. Both are zero since $f\,\operatorname{Tr}g\in L^1(\R)$.
By \eqref{334} and
\eqref{327},
\begin{equation}\label{346}
 \begin{aligned}
 \langle\mathcal B_\zeta f,\operatorname{Tr}g\rangle_\gamma
 &=\int_\R (f'+a_\zeta'f)\operatorname{Tr}g\,\dd v\\
 &=\underbrace{\bigl[f\,\operatorname{Tr}g\bigr]_{-\infty}^{+\infty}}_{=0}
   +\int_\R f\bigl(a_\zeta'\operatorname{Tr}g-(\operatorname{Tr}g)'\bigr)\,\dd v\\
 &=\int_\R f\gamma'\bigl[
    \bigl(\zeta-(k'/k)\circ\gamma\bigr)\operatorname{Tr}g
    -\operatorname{Tr}(g')\bigr]\,\dd v\\
 &=\bigl\langle f,\operatorname{Tr}\bigl((\zeta-\partial-k'/k)g\bigr)
        \bigr\rangle_\gamma .
 \end{aligned}
\end{equation}

By \eqref{322}, the generator of
$\widetilde W$ is $\partial+k'/k$ on $\operatorname{Dom}D_0$.
For $\Re\zeta>0$, \eqref{319} with $d=1$
gives
\[
 \int_0^\infty e^{-t\Re\zeta}\|\widetilde W(t)\|\,\dd t
 \lesssim\int_0^\infty e^{-t\Re\zeta}(1+t)^C\,\dd t<\infty .
\]
The Laplace resolvent formula
\cite[Chapter~II, Theorem~1.10(i), p.~55]{engel-nagel-semigroups} gives
\begin{equation}\label{347}
 (\zeta-\partial-k'/k)^{-1}g
 =\int_0^\infty e^{-t\zeta}\widetilde W(t)g\,\dd t
 \qquad(g\in E^2(\Lambda),\ \Re\zeta>0).
\end{equation}

\begin{lemma}\label{348}
For $\Re\zeta>0$, the two operators
\[
 \zeta-D_0:\operatorname{Dom}D_0\to E^2(\Lambda),\qquad
 \partial_v+A_\zeta':W^{1,2}(\R)\to L^2(\R)
\]
are invertible simultaneously and Fredholm simultaneously.
\end{lemma}

\begin{proof}
With $\beta_+$ as in Lemma~\ref{340}, take
$\mu=1+\ii T$ with $T>\max\{\|A_1'\|_\infty,\cot\beta_+\}$.
Lemma~\ref{336} gives invertibility of
$\mathcal B_\mu$, and \eqref{341} gives
\[
 \Im\mu=T>(\Re\mu)\cot\beta_+
 \quad\Longrightarrow\quad \mu\notin\sigma(D_0).
\]
The inverses are bounded into their respective domains with the graph
norms. Hence we may form the bounded operators
\[
 \begin{aligned}
 Q_\zeta&=\mathcal B_\zeta\mathcal B_\mu^{-1}
       =\id+(\zeta-\mu)\mathcal B_\mu^{-1} &&\text{on }L^2(\R),\\
 A&=(\zeta-D_0)(\mu-D_0)^{-1}
       =\id+(\zeta-\mu)(\mu-D_0)^{-1} &&\text{on }E^2(\Lambda).
 \end{aligned}
\]
Apply \eqref{345} at $\mu$ and $\zeta$ to
$(\mu-D_0)^{-1}g$, where $g\in E^2(\Lambda)$. This gives
\[
 \begin{aligned}
 \mathcal B_\mu^{-1}\operatorname{Tr}g
 &=\operatorname{Tr}((\mu-D_0)^{-1}g),\\
 Q_\zeta\operatorname{Tr}g
 &=\mathcal B_\zeta\operatorname{Tr}((\mu-D_0)^{-1}g)
 =\operatorname{Tr}(Ag).
 \end{aligned}
\]

Define $J:L^2(\R)\to E^2(\Lambda)^*$ by
$(Jf)(g)=\langle f,\operatorname{Tr}g\rangle_\gamma$.
This map is bounded by \eqref{326} and
Cauchy--Schwarz. Since $\operatorname{Ran}\operatorname{Tr}=H_+$ by
\eqref{325}, symmetry of the pairing and
\eqref{329} give $\ker J=H_+$.
For $\ell\in E^2(\Lambda)^*$, \eqref{326}
makes $\ell\circ\operatorname{Tr}^{-1}$ a bounded functional on $H_+$.
By the Riesz representation theorem there is $u\in H_+$ such that
\[
 \ell(g)=\int_\R (\operatorname{Tr}g)\overline u\,\dd v
        =\bigl(J(\overline u/\gamma')\bigr)(g)\qquad(g\in E^2(\Lambda)).
\]
Since $|\gamma'|\ge1$ almost everywhere, $\overline u/\gamma'\in L^2(\R)$,
so $J$ is onto.

For $g\in E^2(\Lambda)$ put $G=(\mu-\partial-k'/k)^{-1}g\in\operatorname{Dom}D_0$
by \eqref{347}. For $f\in L^2(\R)$,
apply \eqref{346} at $\mu$ to $\mathcal B_\mu^{-1}f$ and $G$.
This gives
\[
 \langle\mathcal B_\mu^{-1}f,\operatorname{Tr}g\rangle_\gamma
 =\langle\mathcal B_\mu\mathcal B_\mu^{-1}f,\operatorname{Tr}G\rangle_\gamma
 =(Jf)(G).
\]
Consequently,
\[
 \begin{aligned}
 (JQ_\zeta f)(g)&=(Jf)(g)+(\zeta-\mu)(Jf)(G)
                 =(Jf)(\mathcal T_{\zeta,\mu}g),\\
 \mathcal T_{\zeta,\mu}g&:=g+(\zeta-\mu)G
       =(\zeta-\partial-k'/k)(\mu-\partial-k'/k)^{-1}g .
 \end{aligned}
\]
By \eqref{347}, $\mathcal T_{\zeta,\mu}$ is
a bounded isomorphism with inverse $\mathcal T_{\mu,\zeta}$. Since
$JQ_\zeta f=(Jf)\circ\mathcal T_{\zeta,\mu}$, we have
$\ker(JQ_\zeta)=\ker J=H_+$. Given $u\in L^2(\R)$, surjectivity of $J$
allows us to choose $f\in L^2(\R)$ with
\[
 Jf=(Ju)\circ\mathcal T_{\mu,\zeta}
 \quad\Longrightarrow\quad JQ_\zeta f=Ju
 \quad\Longrightarrow\quad u-Q_\zeta f\in H_+ .
\]
Thus
\[
 Q_\zeta f\in H_+\iff f\in H_+,\qquad
 \operatorname{Ran}Q_\zeta+H_+=L^2(\R).
\]
Apply Lemma~\ref{301}(ii) with $R=\operatorname{Tr}$,
$X=E^2(\Lambda)$, $Y=L^2(\R)$ and $B=Q_\zeta$. It identifies the kernels
of $A$ and $Q_\zeta$ and gives simultaneous closedness and equal
codimensions of their ranges. Finally,
\[
 \zeta-D_0=A(\mu-D_0),\qquad \mathcal B_\zeta=Q_\zeta\mathcal B_\mu .
\]
The right factors are isomorphisms from the respective domains.
By \eqref{335}, the same comparison holds
with $\mathcal B_\zeta$ replaced by $\partial_v+A_\zeta'$.
\end{proof}

\subsection{Spectral criteria for the time-one operator}\label{349}

\begin{lemma}\label{350}
We have $\sigma(S(1))\cap\T=\{1\}$.
\end{lemma}

\begin{proof}
By \eqref{342} with $s=0$,
\[
 \sigma(S(1))\cap\T\subseteq\Gamma_{[\cot\beta_-,\cot\beta_+]}\cap\T=\{1\}.
\]
Conversely, \eqref{235} and
\eqref{21} give
\[
 S(1)R1=RC_\varphi1=R1,\qquad (R1)(w)=\frac{\sqrt2}{1+w}\ne0 .
\]
\end{proof}

For $\Re\zeta>0$, the integrating factor for the real coefficient
$A_\zeta'$ gives
\[
 (\partial_v+A_\zeta')u=e^{-A_\zeta}(e^{A_\zeta}u)' .
\]
Fredholmness depends on uniform exponential decay in one direction on
each half-line. Invertibility also depends on how these directions
fit together at $0$.

\begin{lemma}\label{351}
Let $\zeta=a(1+\ii c)$ with $a>0$ and $c\in\R$. Then
\begin{equation}\label{352}
 \zeta-D_0\text{ is Fredholm}
 \quad\Longleftrightarrow\quad c\notin J_{\Phi,-}\cup J_{\Phi,+} .
\end{equation}
\end{lemma}

\begin{proof}
By Lemma~\ref{348}, it suffices to consider
$\partial_v+A_\zeta'\colon W^{1,2}(\R)\to L^2(\R)$.
By the one-dimensional Sobolev theorem \cite[Theorem~8.2]{brezis},
the domain consists of $L^2$ functions with a locally absolutely
continuous representative whose derivative is in $L^2$. Since
$A_\zeta'\in L^\infty(\R)$, the graph norm satisfies
\[
 \|u\|_{L^2(\R)}+\|u'+A_\zeta'u\|_{L^2(\R)}
 \asymp\|u\|_{L^2(\R)}+\|u'\|_{L^2(\R)} .
\]
For $\sigma\in\{-1,1\}$, parametrizing the half-line by $v=\sigma t$
in $u'+A_\zeta'u=0$ gives
\[
 \begin{aligned}
  \frac{\dd}{\dd t}u(\sigma t)&=-\sigma A_\zeta'(\sigma t)u(\sigma t)
                      &&\text{for a.e. }t>0,\\
  u(\sigma t)&=e^{A_\zeta(\sigma s)-A_\zeta(\sigma t)}u(\sigma s)
                      &&(0\le s\le t).
 \end{aligned}
\]
The two choices of $\sigma$ give the two half-line problems in
Ben-Artzi and Gohberg
\cite[Theorem~1.2, p.~92, (1.2)--(1.3) and (1.8)--(1.9)]{ben-artzi-gohberg}
with scalar coefficient $-A_\zeta'$.
The only scalar projections are $1$ and $0$. Thus Fredholmness is
equivalent to the following alternative on each half-line separately.
For some $\alpha>0$ and $M\ge1$, either
\begin{equation}\label{353}
 e^{A_\zeta(\sigma s)-A_\zeta(\sigma t)}
 \le M e^{-\alpha(t-s)}\qquad(0\le s<t)
\end{equation}
or the same bound holds for the reciprocal.

For $v\in\R$, $A_\zeta(v)=a b_{\mathrm A}(v)-acv-\log|k(\gamma(v))|$.
By \eqref{313}, for every $v\in\R$ and $\ell>0$,
\[
 \left|\log\frac{|k(\gamma(v+\ell))|}{|k(\gamma(v))|}\right|
 \lesssim\log\bigl(1+|\gamma(v+\ell)-\gamma(v)|\bigr)
 \le\log(1+\ell\operatorname{Lip}\gamma).
\]
Thus uniformly in $v$
\begin{equation}\label{354}
 \frac{A_\zeta(v+\ell)-A_\zeta(v)}{\ell}
 =a\left(\frac{b_{\mathrm A}(v+\ell)-b_{\mathrm A}(v)}{\ell}-c\right)
   +O\left(\frac{\log(1+\ell)}{\ell}\right).
\end{equation}
By continuity of $A_\zeta$, the infimum and supremum at fixed length
$\ell>0$ are unchanged when $\R_\pm$ is replaced by $\overline{\R_\pm}$.
Taking infima and suprema in \eqref{354} and using
\eqref{243} and Lemma~\ref{273} gives
\begin{equation}\label{355}
 \begin{aligned}
 \lim_{\ell\to\infty}\inf_{[v,v+\ell]\subset\overline{\R_\pm}}
 \frac{A_\zeta(v+\ell)-A_\zeta(v)}{\ell}&=a(\min J_{\Phi,\pm}-c),\\
 \lim_{\ell\to\infty}\sup_{[v,v+\ell]\subset\overline{\R_\pm}}
 \frac{A_\zeta(v+\ell)-A_\zeta(v)}{\ell}&=a(\max J_{\Phi,\pm}-c).
 \end{aligned}
\end{equation}
Taking logarithms in \eqref{353} with $t=s+\ell$ gives
\[
 \frac{A_\zeta(\sigma(s+\ell))-A_\zeta(\sigma s)}{\ell}
 \ge\alpha-\frac{\log M}{\ell}\qquad(s\ge0,\ \ell>0).
\]
Thus \eqref{353} implies, on taking the infimum
and passing to the limit,
\begin{equation}\label{356}
 \lim_{\ell\to\infty}\inf_{s\ge0}
 \frac{A_\zeta(\sigma(s+\ell))-A_\zeta(\sigma s)}{\ell}>0 .
\end{equation}
Conversely, take $\alpha$ strictly between zero and the limit
in \eqref{356}. For some $\ell_0>0$ the quotients
are at least $\alpha$ for all $\ell\ge\ell_0$. For shorter intervals
they are at least $-\|A_\zeta'\|_\infty$, so
$\log M=(\alpha+\|A_\zeta'\|_\infty)\ell_0$ gives
\eqref{353} for all lengths.
Replacing $A_\zeta$ by $-A_\zeta$ gives the reciprocal bound exactly when
\[
 \lim_{\ell\to\infty}\sup_{s\ge0}
 \frac{A_\zeta(\sigma(s+\ell))-A_\zeta(\sigma s)}{\ell}<0 .
\]
For $\sigma=-1$, putting $v=-s-\ell$ gives
\[
 \frac{A_\zeta(-s-\ell)-A_\zeta(-s)}{\ell}
 =-\frac{A_\zeta(v+\ell)-A_\zeta(v)}{\ell},\qquad v\le-\ell .
\]
Thus the infimum becomes the negative supremum and conversely.
For $\sigma=1$ put $v=s$. Equation~\eqref{355}
now gives
\begin{equation}\label{357}
 \begin{array}{c|cc}
   &\eqref{353}&\text{bound for the reciprocal}\\ \hline
 \sigma=1  & c<\min J_{\Phi,+} & c>\max J_{\Phi,+}\\
 \sigma=-1 & c>\max J_{\Phi,-} & c<\min J_{\Phi,-}
 \end{array}
\end{equation}
Each row admits one of the two estimates exactly when $c$ lies
outside the corresponding interval. This proves
\eqref{352}.
\end{proof}

\begin{cor}\label{358}
Let $\zeta=a(1+\ii c)$ with $a>0$ and $c\in\R$. Then
\[
 \zeta-D_0\text{ is invertible}
 \quad\Longleftrightarrow\quad c\notin J_\Phi .
\]
\end{cor}

\begin{proof}
For $c\in J_{\Phi,-}\cup J_{\Phi,+}$, $\zeta-D_0$ is not Fredholm by
\eqref{352}, hence is not invertible.

Suppose $c\notin J_{\Phi,-}\cup J_{\Phi,+}$. The scalar operator
$\partial_v+A_\zeta'$ has closed range by
Lemma~\ref{348} and
\eqref{352}. For $u\in L^2(\R)$, density of
$C_c^\infty(\R)$ in $W^{1,2}(\R)$ and the reality of $A_\zeta'$ give
\[
 \begin{aligned}
 u\perp\operatorname{Ran}(\partial_v+A_\zeta')
 &\iff \int_\R f'\overline u\,\dd v
       =-\int_\R f\,\overline{A_\zeta'u}\,\dd v
       \quad(f\in C_c^\infty(\R))\\
 &\iff u'=A_\zeta'u\quad\text{weakly}.
 \end{aligned}
\]
Since $A_\zeta'$ is bounded, either weak equation $u'=\pm A_\zeta'u$
implies $u\in W^{1,2}(\R)$ and $(e^{\mp A_\zeta}u)'=0$ locally.
Conversely, every square-integrable multiple of $e^{\pm A_\zeta}$ solves
the corresponding equation. Hence
\[
 \begin{aligned}
 \ker(\partial_v+A_\zeta')&=\mathbb C e^{-A_\zeta}\cap L^2(\R),\\
 \bigl(\operatorname{Ran}(\partial_v+A_\zeta')\bigr)^\perp
 &=\mathbb C e^{A_\zeta}\cap L^2(\R).
 \end{aligned}
\]

Taking $s=0$ in \eqref{353} or in the reciprocal bound
gives, respectively, for $t\ge0$,
\[
 \begin{array}{ll}
 e^{-A_\zeta(\sigma t)}\le M e^{-A_\zeta(0)}e^{-\alpha t},
 &e^{ A_\zeta(\sigma t)}\ge M^{-1}e^{ A_\zeta(0)}e^{\alpha t},\\
 e^{ A_\zeta(\sigma t)}\le M e^{ A_\zeta(0)}e^{-\alpha t},
 &e^{-A_\zeta(\sigma t)}\ge M^{-1}e^{-A_\zeta(0)}e^{\alpha t}.
 \end{array}
\]
Thus $e^{-A_\zeta}$ is square integrable exactly when the first row
holds for both signs, and $e^{A_\zeta}$ exactly when the second row
holds for both signs. By \eqref{357},
\[
 \begin{aligned}
 e^{-A_\zeta}\in L^2(\R)&\iff \max J_{\Phi,-}<c<\min J_{\Phi,+},\\
 e^{ A_\zeta}\in L^2(\R)&\iff \max J_{\Phi,+}<c<\min J_{\Phi,-}.
 \end{aligned}
\]
By \eqref{158}, the union of these two open intervals is
\[
 J_\Phi\setminus(J_{\Phi,-}\cup J_{\Phi,+}),
\]
where an interval with reversed bounds is empty. Hence the kernel and
the orthogonal complement of the range are both trivial exactly when
$c\notin J_\Phi$. The range is closed, so a trivial orthogonal complement
implies surjectivity. The bounded inverse theorem and
Lemma~\ref{348} now give the assertion.
\end{proof}

In spectral notation, Lemma~\ref{351} and
Corollary~\ref{358} give,
for $\zeta=a(1+\ii c)$ with $a>0$ and $c\in\R$,
\begin{equation}\label{359}
 \begin{aligned}
 \zeta\in\sigma_{\rm e}(D_0)&\quad\Longleftrightarrow\quad c\in J_{\Phi,-}\cup J_{\Phi,+},\\
 \zeta\in\sigma(D_0)&\quad\Longleftrightarrow\quad c\in J_\Phi .
 \end{aligned}
\end{equation}

\begin{lemma}\label{360}
For $0<|\lambda|<1$, we have
$\dim\ker(\lambda\id_{E^2(\Omega)}-S(1))<\infty$ and
\[
 \begin{aligned}
 \lambda\in\sigma_{\rm e}(S(1))
 &\quad\Longleftrightarrow\quad \lambda\in\Gamma_{J_{\Phi,-}}\cup\Gamma_{J_{\Phi,+}},\\
 \lambda\in\sigma(S(1))
 &\quad\Longleftrightarrow\quad \lambda\in\Gamma_{J_\Phi}.
 \end{aligned}
\]
\end{lemma}

\begin{proof}
Since $0<|e^{-\zeta}|<1$ exactly when $\Re\zeta>0$,
\eqref{343} and
\eqref{359} give
\[
 \begin{aligned}
 \sigma_{\rm e}(S(1))\cap(\D\setminus\{0\})
 &=\{e^{-a(1+\ii c)}:a>0,\ c\in J_{\Phi,-}\cup J_{\Phi,+}\},\\
 \sigma(S(1))\cap(\D\setminus\{0\})
 &=\{e^{-a(1+\ii c)}:a>0,\ c\in J_\Phi\}.
 \end{aligned}
\]
The spectral assertions follow from \eqref{8}.

Fix $0<|\lambda|<1$, $w_0\in\Omega$ and $a_0>0$ with
$[-\arctan a_0,\arctan a_0]\subset I$. For $S(1)g=\lambda g$, put
$u(z)=(S(z)g)(w_0)$ on $\operatorname{Cone}_{a_0}(0)$. By the semigroup
law, continuity of point evaluation and \eqref{234},
\[
 u(z+1)=\lambda u(z),\qquad |u(z)|\lesssim_{w_0}e^{2\eta|z|}\|g\|_{E^2(\Omega)} .
\]
By \eqref{233}, $u=0$ forces $g(\Theta_z(w_0))=0$
throughout the time cone. Since $h(\Theta_z(w_0))=h(w_0)+z$,
these points fill an open set. Thus $g\mapsto u$ is injective, and
Lemma~\ref{306} gives finite dimensionality.
\end{proof}

\subsection{The radial disk and Fredholmness}\label{361}

\begin{lemma}\label{362}
As $w\to\infty$ nontangentially,
\[
 |p(w)|\to+\infty\quad\text{if }\max J_{\Phi,-}<\min J_{\Phi,+},
 \qquad
 |p(w)|\to0\quad\text{if }\max J_{\Phi,+}<\min J_{\Phi,-}.
\]
\end{lemma}

\begin{proof}
Suppose first that $\max J_{\Phi,-}<\min J_{\Phi,+}$.
By \eqref{116},
\[
 d_0:=\min_{E_{\Phi,+}}\vartheta_\varphi-\max_{E_{\Phi,-}}\vartheta_\varphi
 =\arctan(\min J_{\Phi,+})-\arctan(\max J_{\Phi,-})>0 .
\]
We claim that there are $\beta\in(0,\pi/2)$ and $x_0>0$ such that
\begin{equation}\label{363}
 \arg p(e^{x+\ii\beta})-\arg p(e^{x-\ii\beta})
 \ge d_0/2\qquad(x\ge x_0).
\end{equation}
Otherwise take $\beta_j\uparrow\pi/2$ in $(0,\pi/2)$. For each fixed $j$,
\eqref{146} with $\beta=\beta_j$ gives
$\mathfrak d(e^{x\pm\ii\beta_j})\to0$ as $x\to+\infty$.
Since \eqref{363} fails for arbitrarily large $x$ at
$\beta=\beta_j$, choose $x_j\ge j$ such that $w_j^\pm=e^{x_j\pm\ii\beta_j}$
satisfy
\[
 \mathfrak d(w_j^\pm)<1/j,\qquad
 \arg p(w_j^+)-\arg p(w_j^-)<d_0/2 .
\]
By compactness of $\Max\times\Max$, choose a subnet
\[
 \bigl(\delta_{\chi^{-1}(w_{j_\alpha}^+)},
       \delta_{\chi^{-1}(w_{j_\alpha}^-)}\bigr)\longrightarrow(m_+,m_-).
\]
By \eqref{153}, $m_\pm\in\Fix(\Phi)$. Moreover,
\[
 \frac{\pm\Im w_j^\pm}{1+\Re w_j^\pm}
 =\frac{\sin\beta_j}{e^{-x_j}+\cos\beta_j}\to+\infty
 \quad\Longrightarrow\quad m_\pm\in E_{\Phi,\pm}
\]
by \eqref{42}. Along this subnet,
\eqref{115} and the choice of $x_j$ give
\[
 d_0\le\vartheta_\varphi(m_+)-\vartheta_\varphi(m_-)
 =\lim_\alpha\bigl(\arg p(w_{j_\alpha}^+)-\arg p(w_{j_\alpha}^-)\bigr)
 \le d_0/2 ,
\]
a contradiction.

The principal logarithm $\log p(e^z)$ is holomorphic for $|\Im z|<\pi/2$.
Since $\partial_x\log|p(e^{x+\ii y})|=\partial_y\arg p(e^{x+\ii y})$,
integration and \eqref{363} give, for $x\ge x_0$,
\begin{equation}\label{364}
 \begin{aligned}
 \frac{\dd}{\dd x}\left(\frac{1}{2\beta}
       \int_{-\beta}^{\beta}\log|p(e^{x+\ii y})|\,\dd y\right)
 &=\frac{1}{2\beta}\int_{-\beta}^{\beta}
       \partial_y\arg p(e^{x+\ii y})\,\dd y\\
 &=\frac{\arg p(e^{x+\ii\beta})-\arg p(e^{x-\ii\beta})}{2\beta}
 \ge\frac{d_0}{4\beta}.
 \end{aligned}
\end{equation}
For $w=e^{x+\ii t}$ with $|t|\le\beta_0<\pi/2$ and $|y|\le\beta$,
\eqref{140} and invariance under positive
dilations give
\begin{equation}\label{365}
 \begin{aligned}
 \big|\log|p(w)|-\log|p(e^{x+\ii y})|\big|
 &\le d_{\mathrm h}(e^x e^{\ii t},e^x e^{\ii y})
 =d_{\mathrm h}(e^{\ii t},e^{\ii y})\\
 &\le\max_{\substack{|a|\le\beta_0\\|b|\le\beta}}
       d_{\mathrm h}(e^{\ii a},e^{\ii b})=:C_{\beta,\beta_0}<\infty .
 \end{aligned}
\end{equation}
Averaging \eqref{365} in $y$ and integrating
\eqref{364} from $x_0$ to $x$ gives
\begin{equation}\label{366}
 \log|p(w)|\ge
 \frac1{2\beta}\int_{-\beta}^{\beta}\log|p(e^{x_0+\ii y})|\,\dd y
 -C_{\beta,\beta_0}+\frac{d_0}{4\beta}(x-x_0)
 \longrightarrow+\infty .
\end{equation}
The bound \eqref{366} is uniform for $|t|\le\beta_0$ as $x=\log|w|\to\infty$,
which gives the nontangential limit by
\eqref{145}.

If $\max J_{\Phi,+}<\min J_{\Phi,-}$, then
$\min_{E_{\Phi,+}}(-\vartheta_\varphi)>\max_{E_{\Phi,-}}(-\vartheta_\varphi)$.
The same proof with $-\log p(e^z)$ gives $-\log|p(w)|\to+\infty$,
so $|p(w)|\to0$.
\end{proof}

For a function $G$ on $\D$, write $\widetilde G=G\circ\chi^{-1}$.

\begin{lemma}\label{367}
Let $G\in H^2(\D)$ and $s,m\ge0$. Then
\begin{equation}\label{368}
 e^{sx}\widetilde G(x)=O\bigl((1+x)^m\bigr)\quad(x\to+\infty)
 \qquad\Longrightarrow\qquad G\in\omega_sH^2 .
\end{equation}
\end{lemma}

\begin{proof}
The assertion is immediate for $s=0$. For $s>0$ we use the
Paley--Wiener theorem \cite[Theorem~1.1]{liang-partington}.
Dividing the half-plane norm there by $\sqrt{2\pi}$ as in
\eqref{20} gives the isometry from
$L^2(0,\infty)$ onto $H^2(\Hp)$ given by
\begin{equation}\label{369}
 H(w)=\int_0^\infty e^{-wt}g(t)\,\dd t\quad(w\in\Hp),\qquad
 \|H\|_{H^2(\Hp)}=\|g\|_{L^2(0,\infty)} .
\end{equation}
Apply \eqref{369} to
$H=U_1G/\sqrt2=\widetilde G/(1+\cdot)$. By Cauchy--Schwarz and
the hypothesis in \eqref{368},
\[
 \left|\int_0^s e^{-xt}g(t)\,\dd t\right|
 \le |H(x)|+\frac{e^{-sx}}{\sqrt{2x}}\|g\|_{L^2(0,\infty)}
 \lesssim(1+x)^m e^{-sx}\qquad(x\ge1).
\]
Multiplying by $e^{(1-\epsilon)sx}$ gives a limit of zero for each
$\epsilon>0$. Since $g\in L^1(0,s)$, Simon's lemma
\cite[p.~1031 and Lemma~A.2.1, pp.~1055--1056]{simon-laplace}
with $a=s$ gives $g=0$ a.e. on $(0,s)$. Thus
\[
 e^{sw}H(w)=\int_s^\infty e^{-w(t-s)}g(t)\,\dd t
 =\int_0^\infty e^{-wt}g(t+s)\,\dd t .
\]
Since $g(\cdot+s)\in L^2(0,\infty)$, \eqref{369}
and \eqref{120} give $G\in\omega_sH^2$.
\end{proof}

Let $s>0$ and $\lambda\in\mathbb C$. Suppose $G,f\in H^2$ satisfy
\begin{equation}\label{370}
 \lambda G-C_\varphi G=\omega_s f .
\end{equation}
With $\widetilde f=f\circ\chi^{-1}$, evaluating
\eqref{370} and \eqref{117}
at $\chi^{-1}(F_j(w))$ gives
\[
 \lambda\widetilde G(F_j(w))-\widetilde G(F_{j+1}(w))
 =e^{-sF_j(w)}\widetilde f(F_j(w))\qquad(w\in\Hp,\ j\ge0).
\]
Multiply by $\lambda^{N-1-j}$ and sum from $j=0$ to $N-1$
(the last coefficient is $1$ also for $\lambda=0$) to get
\begin{equation}\label{371}
 \widetilde G(F_N(w))=\lambda^N \widetilde G(w)
   -\sum_{j=0}^{N-1}\lambda^{N-1-j}e^{-sF_j(w)}\widetilde f(F_j(w)).
\end{equation}

\begin{lemma}\label{372}
Let $\varphi$ be a parabolic nonautomorphism and suppose that
$p(w)\to0$ as $w\to\infty$ nontangentially.
Then for $G\in H^2$, $|\lambda|<1$ and $s>0$,
\[
 \lambda G-C_\varphi G\in\omega_sH^2
 \quad\Longrightarrow\quad G\in\omega_sH^2 .
\]
\end{lemma}

\begin{proof}
Write $\lambda G-C_\varphi G=\omega_s f$ with $f\in H^2$. Choose
\[
 |\lambda|<q<1,\quad C>s/\log(1/q),\quad
 0<\epsilon<\frac1{4(C+1)},\quad |\lambda|e^{s\epsilon}<q .
\]
For $x\ge1$ put $N_x=\lceil Cx\rceil$. Since
$v\in B(x,x/2)$ implies $|\Im v|<x/2<\Re v$, there is $x_0\ge1$
such that for $x\ge x_0$,
\[
 \sup_{v\in B(x,x/2)}|p(v)|\le\epsilon,\qquad
 N_x\epsilon\le(C+1)x\epsilon<x/4 .
\]
Induction using $F_{j+1}=F_j+p\circ F_j$ gives
\[
 |F_j(w)-w|\le j\epsilon<x/4\qquad(|w-x|\le x/4,\ 0\le j\le N_x),
\]
since each preceding iterate lies in $B(x,x/2)$. On $|w-x|=x/4$,
$|F_{N_x}(w)-w|<|w-x|$, so Rouch\'e's theorem gives
$w_x\in B(x,x/4)$ with $F_{N_x}(w_x)=x$. By \eqref{112},
$0\le\Re p(F_\ell(w_x))\le\epsilon$ for $\ell<N_x$.
Consequently, for $0\le j<N_x$,
\[
 0\le x-\Re F_j(w_x)=\sum_{\ell=j}^{N_x-1}\Re p(F_\ell(w_x))
 \le(N_x-j)\epsilon .
\]
Since $|\lambda|e^{s\epsilon}<q$,
\begin{equation}\label{373}
 |\lambda|^{N_x-1-j}e^{s(x-\Re F_j(w_x))}
 \le e^{s\epsilon}(|\lambda|e^{s\epsilon})^{N_x-1-j}
 \le e^{s\epsilon}q^{N_x-1-j},
\end{equation}
with the zeroth power interpreted as $1$ as in \eqref{371}.
For $v\in B(x,x/2)$, $|1+v|\le5x/2$ and $\Re v>x/2$, so
\eqref{25} gives
\begin{equation}\label{374}
 |\widetilde G(v)|+|\widetilde f(v)|
 \le\frac{|1+v|}{2\sqrt{\Re v}}\bigl(\|G\|_2+\|f\|_2\bigr)
 \lesssim\sqrt x\,\bigl(\|G\|_2+\|f\|_2\bigr).
\end{equation}
Apply \eqref{371} at $w_x$ with $N=N_x$ and multiply
by $e^{sx}$. Since $F_{N_x}(w_x)=x$, \eqref{373}
and \eqref{374} give
\begin{equation}\label{375}
 e^{sx}|\widetilde G(x)|\lesssim_{G,f}\sqrt x
 \left(e^{sx}|\lambda|^{N_x}
       +e^{s\epsilon}\sum_{j=0}^{N_x-1}q^{N_x-1-j}\right).
\end{equation}
Since $e^{sx}|\lambda|^{N_x}\le e^{-(C\log(1/q)-s)x}\le1$ and the
geometric sum is at most $(1-q)^{-1}$, \eqref{375}
gives $e^{sx}|\widetilde G(x)|=O(\sqrt x)$.
Lemma~\ref{367} yields $G\in\omega_sH^2$.
\end{proof}

\begin{lemma}\label{376}
Under the hypotheses of Lemma~\ref{196}, suppose
$|p(x)|\to+\infty$ as $x\to+\infty$. For every $M>0$ there exists
$X\ge1$ such that $\operatorname{Cone}_\ell(X)\subseteq\Omega$,
$\Re p\ge M$ on this cone and $\Theta_z$ preserves it whenever
$z\ne0$ and $\arg z\in I$.
\end{lemma}

\begin{proof}
By Lemma~\ref{148} and \eqref{203},
$\operatorname{Cone}_\ell(X)\subseteq W_\eps\subseteq\Omega$ for all
sufficiently large $X$. For $w\in\operatorname{Cone}_\ell(X)$ and
$z\ne0$ with $\arg z\in I$, \eqref{197} gives
\[
 \Theta_z(w)-X\in\operatorname{Cone}_\ell(0)
                    +\operatorname{Cone}_{\ell_1}(0)
 \subseteq\operatorname{Cone}_\ell(0).
\]
For $w=x+\ii y\in\operatorname{Cone}_\ell(X)$, $|y|/x<\ell$, so
\eqref{140} gives
\[
 \big|\log|p(w)|-\log|p(x)|\big|
 \le d_{\mathrm h}(w,x)=d_{\mathrm h}(1+\ii y/x,1)
 \le\max_{|t|\le\ell}d_{\mathrm h}(1+\ii t,1).
\]
Since $p(w)=\Theta_1(w)-w\in\operatorname{Cone}_{\ell_1}(0)$,
\[
 \Re p(w)\ge\frac{|p(w)|}{\sqrt{1+\ell_1^2}}
 \gtrsim_\ell |p(x)|\longrightarrow+\infty\qquad(x\to+\infty).
\]
Increasing $X$ gives the required bound.
\end{proof}

\begin{lemma}\label{377}
Let $\varphi$ be a parabolic nonautomorphism with bounded $J_\Phi$.
Suppose that $|p(x)|\to+\infty$ as $x\to+\infty$ along the positive real axis.
Then for each $\lambda$ with $0<|\lambda|<1$,
\[
 \sup_{s>0}\dim\bigl\{G\in(\omega_sH^2)^\perp:
     \lambda G-C_\varphi G\in\omega_sH^2\bigr\}<\infty .
\]
\end{lemma}

\begin{proof}
Fix the flow in Lemma~\ref{196} and $a_0>0$ with
$[-\arctan a_0,\arctan a_0]\subset I$. For each $s>0$, choose
$M>0$ with $q=e^{2\eta-sM}/|\lambda|<1$ and take $X$ from
Lemma~\ref{376}. For $w\in\operatorname{Cone}_\ell(X)$,
\eqref{213}, \eqref{212} and cone invariance give
\[
 F_0(w)=w,\qquad
 F_j(w)=\Theta_j(w)\ \Longrightarrow\
 F_{j+1}(w)=\Theta_1(\Theta_j(w))=\Theta_{j+1}(w)\in\operatorname{Cone}_\ell(X).
\]
Thus $\Re p(F_k(w))\ge M$ for all $k\ge0$, and by \eqref{197},
\[
 \Re(F_j(w)-w)=\sum_{k=0}^{j-1}\Re p(F_k(w))\ge jM,\qquad
 |1+F_j(w)|\le e^{2\eta j}|1+w|.
\]
Let $G\in(\omega_sH^2)^\perp$ and $\lambda G-C_\varphi G=\omega_s f$.
Since $\Re F_j(w)>X\ge1$, \eqref{25} gives
\[
 \left|\lambda^{-j-1}e^{-s(F_j(w)-w)}\widetilde f(F_j(w))\right|
 \le\frac{\|f\|_2}{2|\lambda|}|1+w|\,q^j .
\]
Since $q<1$, the series below converges uniformly on compact subsets of
the cone. Multiplying \eqref{371} by $\lambda^{-N}$ and
letting $N\to\infty$ defines a holomorphic function
\[
 \begin{aligned}
 g(w)&:=\lim_{N\to\infty}\lambda^{-N}\widetilde G(F_N(w))=\widetilde G(w)-e^{-sw}\sum_{j\ge0}
       \lambda^{-j-1}e^{-s(F_j(w)-w)}\widetilde f(F_j(w)).
 \end{aligned}
\]
Since $F$ preserves the cone, shifting the index gives
\[
 g(F(w))=\lim_{N\to\infty}\lambda^{-N}\widetilde G(F_{N+1}(w))=\lambda g(w).
\]
Summing the geometric majorant and using \eqref{25},
we obtain
\[
 |g(w)-\widetilde G(w)|
 \le e^{-s\Re w}\frac{\|f\|_2\,|1+w|}{2|\lambda|(1-q)},
 \qquad |g(w)|\lesssim_{G,f,s,\lambda}|1+w| .
\]
If $g=0$, taking $w=x>X$ gives $e^{sx}|\widetilde G(x)|=O(1+x)$.
Lemma~\ref{367} implies
$G\in\omega_sH^2\cap(\omega_sH^2)^\perp=\{0\}$.

Fix $w_0=X+1$. The map
\[
 G\longmapsto g\longmapsto u(z)=g(\Theta_z(w_0)),
 \qquad z\in\operatorname{Cone}_{a_0}(0),
\]
is linear. The first map is injective by the preceding argument.
For the second, $h(\Theta_z(w_0))=h(w_0)+z$ shows that the points
$\Theta_z(w_0)$ fill an open subset of $\operatorname{Cone}_\ell(X)$.
Thus $u=0$ implies $g=0$ by the identity theorem. By
\eqref{212}, \eqref{213} and \eqref{197},
\[
 u(z+1)=g(F(\Theta_z(w_0)))=\lambda u(z),\qquad
 |u(z)|\le C_u e^{2\eta|z|}.
\]
Fix $\nu$ with $e^\nu=\lambda$. By the injectivity just proved and
the Fourier coefficient estimate in the proof of
Lemma~\ref{306} with $a=a_0$ and $B=2\eta$,
\[
 \begin{aligned}
 &\dim\bigl\{G\in(\omega_sH^2)^\perp:
\lambda G-C_\varphi G\in\omega_sH^2\bigr\}\le\#\bigl\{k\in\mathbb Z:
2\pi|k|\le(2\eta+|\nu|)(1+1/{a}_{0})\bigr\}.
 \end{aligned}
\]
Although $X$ depends on $s$, the right side is independent of $s$.
\end{proof}

\begin{lemma}\label{378}
Let $\varphi$ be a parabolic nonautomorphism with bounded $J_\Phi$.
Suppose that $0<|\lambda|<1$ and
$\lambda\notin\Gamma_{J_{\Phi,-}}\cup\Gamma_{J_{\Phi,+}}$.
Set $A=\lambda\id_{H^2}-C_\varphi$. For $s>0$, let $\mathcal E_s$ be as in
\eqref{117} and let $\widetilde{A}_{\mathcal E_s}$
be the operator induced by $A$ on $H^2/\mathcal E_s$.
Then
\begin{equation}\label{379}
 \sup_{s>0}\dim\ker\widetilde{A}_{\mathcal E_s}
 =\sup_{s>0}\dim\bigl\{G\in \mathcal E_s^\perp:AG\in \mathcal E_s\bigr\}<\infty .
\end{equation}
\end{lemma}

\begin{proof}
By \eqref{119}, $A\mathcal E_s\subseteq \mathcal E_s$. Since
$\omega_s$ is inner, $H^2=\mathcal E_s^\perp\oplus \mathcal E_s$. For $G=G_0+\omega_s G_1$
with $G_0\in \mathcal E_s^\perp$, we have
\[
 AG\in \mathcal E_s\iff AG_0\in \mathcal E_s,\qquad
 \ker\widetilde{A}_{\mathcal E_s}\longrightarrow\{G_0\in \mathcal E_s^\perp:AG_0\in \mathcal E_s\},
 \quad[G]\longmapsto G_0 .
\]
This map is bijective by uniqueness of the orthogonal representative.

Suppose first that $\lambda\notin\Gamma_{J_\Phi}$. Write
$J_\Phi=[c_-,c_+]$. By \eqref{8}, $\Gamma_{J_\Phi}$
is the image of $[0,1]\times J_\Phi$ under the continuous map
$(r,c)\mapsto r e^{\ii c\log r}$ extended by $0$ at $r=0$.
It is therefore compact, so we can take $0<\delta<\dist(\lambda,\Gamma_{J_\Phi})$.
For $a\ge0$ and $c,c'\in\R$,
\[
 |e^{-a(1+\ii c)}-e^{-a(1+\ii c')}|
 \le ae^{-a}|c-c'|\le |c-c'|.
\]
Thus $\lambda\notin\Gamma_{[c_--\delta,c_++\delta]}$, since every
$c$ in the enlarged interval lies within $\delta$ of some $c'\in J_\Phi$.
Choose the domain $\Omega$ in Lemma~\ref{196} with
\[
 I=(\beta_-,\beta_+)
 =\bigl(-\pi/2-\arctan(c_--\delta),\,\pi/2-\arctan(c_++\delta)\bigr).
\]
Then $0\in I$, $\overline I\subset I_*$ and $\cot\beta_\pm=c_\pm\pm\delta$.
For this choice of $\Omega$, \eqref{342} gives
\begin{equation}\label{380}
 \sigma(S_s(1))\subseteq\Gamma_{[c_--\delta,c_++\delta]}
 \quad\Longrightarrow\quad
 \lambda\notin\sigma(S_s(1))\qquad(s\ge0).
\end{equation}

For $s>0$ and $G\in(\omega_sH^2)^\perp$ satisfying
$\lambda G-C_\varphi G=\omega_s f$ with $f\in H^2$, let
$g_s=(\lambda\id_{E^2(\Omega)}-S_s(1))^{-1}Rf$.
Since $\Omega\subseteq\Hp$, $|e^{-sw}|\le1$ on $\Omega$, so
$e^{-s\,\cdot}g_s\in E^2(\Omega)$ by \eqref{215}.
By \eqref{233}, $S(1)(e^{-s\,\cdot}g_s)
=e^{-s\,\cdot}S_s(1)g_s$. Hence \eqref{235}
and \eqref{120} give
\[
 \begin{aligned}
 (\lambda\id_{E^2(\Omega)}-S(1))RG
 &=R(\omega_s f)=e^{-s\,\cdot}Rf\\
 &=e^{-s\,\cdot}(\lambda\id_{E^2(\Omega)}-S_s(1))g_s
 =(\lambda\id_{E^2(\Omega)}-S(1))(e^{-s\,\cdot}g_s).
 \end{aligned}
\]
By \eqref{380} at $s=0$, we obtain
$RG=e^{-s\,\cdot}g_s$. For large $x>0$, \eqref{146}
gives $x\in W_{\eps/16}$. With $c>0$ as in \eqref{281},
that estimate at $w=x$ and \eqref{224} yield
\[
 2cx|g_s(x)|^2\le\int_{-cx}^{cx}|(\mathcal M_\Omega g_s)(t)|^2\,\dd t
 \lesssim\|g_s\|_{E^2(\Omega)}^2 .
\]
Thus \eqref{21} gives
$e^{sx}|\widetilde G(x)|=(1+x)|g_s(x)|/\sqrt2=O(\sqrt x)$.
Lemma~\ref{367} with $m=1/2$ gives
$G\in\omega_sH^2\cap(\omega_sH^2)^\perp=\{0\}$.

Now suppose $\lambda\in\Gamma_{J_\Phi}$. If the intervals $J_{\Phi,-}$
and $J_{\Phi,+}$ intersect, their union is convex, so
\eqref{158} gives $J_{\Phi,-}\cup J_{\Phi,+}=J_\Phi$.
This contradicts $\lambda\notin\Gamma_{J_{\Phi,-}}\cup\Gamma_{J_{\Phi,+}}$.
Hence the two intervals are disjoint.
If $\max J_{\Phi,+}<\min J_{\Phi,-}$, Lemma~\ref{362}
gives $p(w)\to0$ nontangentially. Lemma~\ref{372}
then gives $\ker\widetilde{A}_{\mathcal E_s}=\{0\}$ for every $s>0$.
In the opposite order, Lemma~\ref{362} gives
$|p(x)|\to+\infty$ on the positive real axis and Lemma~\ref{377}
gives the required uniform bound.
\end{proof}

\begin{lemma}\label{381}
For a parabolic nonautomorphism with bounded $J_\Phi$,
\[
 \{\lambda:0<|\lambda|<r_\Phi\}\subseteq\sigma_{\mathrm e}(C_\varphi).
\]
\end{lemma}
\begin{proof}
Fix $0<|\lambda|<r_\Phi$. By Lemma~\ref{37} and
\eqref{2}, $r_\Phi\le\rho(C_\varphi)=1$.
Suppose that $A=\lambda\id_{H^2}-C_\varphi$ is Fredholm.
Take $\ell\ge8$ in the construction of Lemma~\ref{196}, so
$\operatorname{Lip}b\le1/8$. Lemma~\ref{304}(i)
gives closed range of finite codimension for $\lambda\id-S(1)$.
Its kernel is finite dimensional by Lemma~\ref{360},
so it is Fredholm. The same lemma gives
$\lambda\notin\Gamma_{J_{\Phi,-}}\cup\Gamma_{J_{\Phi,+}}$.
By \eqref{379}, Lemma~\ref{59}
therefore applies to $\mathfrak E=\{\mathcal E_s:s>0\}$ with $k$ and $C_A$ independent of $s$.

By Lemma~\ref{162} the step is zero. Choose
$0<\delta<1$ with $\sqrt{Q_\delta}>|\lambda|$ by \eqref{191}.
For $u\in D_\delta$ let $U=\{z:d_{\mathrm{ph}}(z,u)<h\}$ and
$x(z)=\Re\chi(z)$. For $z\in\overline U$, Schwarz--Pick gives
\[
 d_{\mathrm h}(z,\varphi(z))
 \ge d_{\mathrm h}(u,\varphi(u))-2d_{\mathrm h}(z,u)
 \ge\log\frac{1+\delta}{1-\delta}-2\log\frac{1+h}{1-h}.
\]
Choose $0<h<1/4$ so that the last expression is at least
$\log((1+\delta/2)/(1-\delta/2))$. Then $\overline U\subset D_{\delta/2}$.
Decreasing $h$ further, use $a_{\delta/2}$ from \eqref{163}
and Harnack's inequality to obtain
\[
 \frac12<\frac{1-h}{1+h}\le\frac{x(z)}{x(u)}
 \le\frac{1+h}{1-h}<2,\qquad
 1+c_1:=(1+a_{\delta/2})\left(\frac{1-h}{1+h}\right)^2>1.
\]
It follows that
\begin{equation}\label{382}
 (1+a_{\delta/2})\inf_U x\ge (1+c_1)\sup_U x .
\end{equation}

By \eqref{169} and
\eqref{172}, choose $n_1$ such that for
$n\ge n_1$ the latter estimate holds throughout $D_\delta$ and
$\varphi_n(0)\in D_{\delta/2}^c$, hence $\varphi_n(0)\notin\overline U$.
Thus $h<d_{\mathrm{ph}}(u,\varphi_n(0))$. By
Lemma~\ref{51} with $\phi=\varphi_n$, choose
$u_1,\ldots,u_k\in U$ satisfying \eqref{52}
and \eqref{53}.

For each pair $(i,a)$ in \eqref{66}, set
$w_j=\chi(\varphi_j(u_i))$, $v=\chi(u_a)$,
$x_j=\Re w_j$, $X=\Re v$, and $q_j=d_{\mathrm{ph}}(w_j,v)$. By
\eqref{163}, $\Re p\ge0$,
\eqref{382} and
\eqref{28}, for $j\ge1$,
\[
 \begin{aligned}
 x_j&\ge x_1=x(u_i)+\Re p(\chi(u_i))
       \ge (1+a_{\delta/2})\inf_U x\ge(1+c_1)X,\\
 q_j^2&=\frac{(x_j-X)^2+(\Im(w_j-v))^2}{(x_j+X)^2+(\Im(w_j-v))^2}
 \ge\left(\frac{x_j-X}{x_j+X}\right)^2
 \ge\left(\frac{c_1}{2+c_1}\right)^2 .
 \end{aligned}
\]
Since $\chi^{-1}(v)=u_a\in U\subset D_{\delta/2}$, Harnack's inequality
and \eqref{163} give
\[
 x_{j+1}-x_j=\Re p(w_j)\ge\frac{1-q_j}{1+q_j}\Re p(v)
 \ge\frac{a_{\delta/2}}{2}X(1-q_j).
\]
Put $a_j=1-q_j$. Summing the last bound for $1\le\ell<j$ and
using $a_j\le1$ and $q_j\ge(x_j-X)/(x_j+X)$ gives
\[
 \sum_{\ell=1}^j a_\ell\le\frac{2(x_j-x_1)}{a_{\delta/2}X}+1
 \lesssim_\delta x_j/X,\qquad a_j\le 2X/x_j .
\]
Consequently,
\[
 \left(\sum_{j=1}^n a_j\right)^2
 \le 2\sum_{j=1}^n a_j\sum_{\ell=1}^j a_\ell\lesssim_\delta n .
\]
Since $q_j\ge c_1/(2+c_1)$,
\[
 -\log q_j=\int_{q_j}^1\frac{\dd t}{t}
 \le\frac{2+c_1}{c_1}a_j,\qquad
 \prod_{j=1}^n q_j
 \ge\exp\!\left(-\frac{2+c_1}{c_1}\sum_{j=1}^na_j\right)
 \ge e^{-C\sqrt n}.
\]
Multiplying over $1\le a\le k$ and applying
\eqref{52} to the $k-1$ other points gives
\begin{equation}\label{383}
 \prod_{a\ne i}d_{\mathrm{ph}}(u_i,u_a)
 \prod_{j=1}^n\prod_{a=1}^k d_{\mathrm{ph}}(\varphi_j(u_i),u_a)
 \ge c e^{-C_1\sqrt n},
\end{equation}
where $c=(h/((k+1)(1+h^2)))^{k-1}$ and $C_1=kC$.
Take $K_0$ with $K_0a_{\delta/2}/2>C_1$ and set
$s=K_0\sqrt n/x(u)$. Since $x(u_i)/x(u)\in[1/2,2]$,
\eqref{117} and \eqref{163} give
\begin{equation}\label{384}
 \begin{aligned}
 |\omega_s(u_i)|&=e^{-sx(u_i)}\ge e^{-2K_0\sqrt n},\\
 \frac{|\omega_s(\varphi(u_i))|}{|\omega_s(u_i)|}
 &=e^{-s\Re p(\chi(u_i))}\le e^{-sa_{\delta/2}x(u_i)}
 \le e^{-(K_0a_{\delta/2}/2)\sqrt n}.
 \end{aligned}
\end{equation}
With $\mathcal E=\mathcal E_s=\omega_sH^2$, substitute \eqref{383}
and \eqref{384} into
\eqref{66} and \eqref{67} to get
\begin{equation}\label{385}
 \begin{aligned}
 \|P_{Z_{n,i}^{\mathcal E}}e_{u_i}\|_2&\ge c|\omega_s(u_i)|e^{-C_1\sqrt n},\\
 kC_A\|P_{\omega_sH^2}C_\varphi^*e_{u_i}\|_2
 &\le kC_A\|C_\varphi\|\,|\omega_s(u_i)|e^{-(K_0a_{\delta/2}/2)\sqrt n}.
 \end{aligned}
\end{equation}
Since $K_0a_{\delta/2}/2>C_1$, choose $n_0\ge n_1$ with
$kC_A\|C_\varphi\|e^{-(K_0a_{\delta/2}/2-C_1)\sqrt{n_0}}\le c/2$.
Subtracting in \eqref{385} and using
\eqref{384} in \eqref{58}
gives, for $n\ge n_0$,
\[
 b_{n,i}^{\mathcal E}(kC_A)\ge(c/2)e^{-(C_1+2K_0)\sqrt n}\|P_{B_{\varphi_n,u_i}}C_\varphi^n\| .
\]
Taking the minimum over $i$ and applying \eqref{60} gives
\[
 \frac c2 e^{-(C_1+2K_0)\sqrt n}
 \min_{1\le i\le k}\|P_{B_{\varphi_n,u_i}}C_\varphi^n\|
 \le\min_{1\le i\le k}b_{n,i}^{\mathcal E}(kC_A)
 \le kC_A|\lambda|^{n+1}.
\]
Combining this with \eqref{172} and
\eqref{53} gives
\[
 \begin{aligned}
 \mathfrak P_n(\delta,u)
 &\lesssim_\delta\frac{1-e^{-2N_{\varphi_n}(u)}}{1-|u|^2}\lesssim_\delta\min_{1\le i\le k}\|P_{B_{\varphi_n,u_i}}C_\varphi^n\|^2
 \lesssim_\delta e^{2(C_1+2K_0)\sqrt n}|\lambda|^{2n+2}.
 \end{aligned}
\]
The constants are independent of $u\in D_\delta$. Taking the supremum
in \eqref{170} and then $2n$th roots yields the contradiction
\[
 |\lambda|<\sqrt{Q_\delta}
 =\lim_{n\to\infty}\mathfrak P_n(\delta)^{1/(2n)}
 \le\lim_{n\to\infty}e^{(C_1+2K_0)/\sqrt n}|\lambda|^{1+1/n}
 =|\lambda|.
\]
\end{proof}

\begin{theorem}\label{386}
Suppose $\varphi$ is a parabolic nonautomorphism with bounded
slope interval $J_\Phi$. Then
\begin{align}
 \sigma(C_\varphi)&=r_\Phi\overline\D\cup\Gamma_{J_\Phi},
       \label{387}\\
 \sigma_{\rm e}(C_\varphi)&=r_\Phi\overline\D
          \cup\Gamma_{J_{\Phi,-}}\cup\Gamma_{J_{\Phi,+}}.
       \label{388}
\end{align}
\end{theorem}

\begin{proof}
Lemma~\ref{381} and the closedness of
$\sigma_{\rm e}(C_\varphi)$ give
$r_\Phi\overline\D\subseteq\sigma_{\rm e}(C_\varphi)$ when $r_\Phi>0$.
If $r_\Phi=1$, then $\rho(C_\varphi)=1$ gives
$\sigma(C_\varphi)=\sigma_{\rm e}(C_\varphi)=\overline\D$.
Assume $r_\Phi<1$ and take $\operatorname{Lip}b\le1/8$ as in the
proof of Lemma~\ref{381}. By Lemmas~\ref{304}(ii)
and~\ref{360}, for $r_\Phi<|\lambda|<1$,
\[
 \begin{aligned}
 \lambda\in\sigma(C_\varphi)
 &\ \Longleftrightarrow\ \lambda\in\sigma(S(1))
 \ \Longleftrightarrow\ \lambda\in\Gamma_{J_\Phi},\\
 \lambda\in\sigma_{\rm e}(C_\varphi)
 &\ \Longleftrightarrow\ \lambda\in\sigma_{\rm e}(S(1))\\
 &\ \Longleftrightarrow\
 \lambda\in\Gamma_{J_{\Phi,-}}\cup\Gamma_{J_{\Phi,+}}.
 \end{aligned}
\]
Lemmas~\ref{304}(ii) and~\ref{350} give
$\T\cap\sigma(C_\varphi)=\T\cap\sigma(S(1))=\{1\}$.
For $c\in J_{\Phi,-}\cup J_{\Phi,+}$, the points
$e^{-t(1+\ii c)}$ with $r_\Phi<e^{-t}<1$ lie in
$\sigma_{\rm e}(C_\varphi)$. Taking $t\downarrow0$ gives
$1\in\sigma_{\rm e}(C_\varphi)$. If $r_\Phi=0$, taking $t\to+\infty$
gives $0\in\sigma_{\rm e}(C_\varphi)$. This proves
\eqref{387} and \eqref{388}.
\end{proof}

\section{Zero-step parabolic nonautomorphisms with unbounded slopes}\label{389}

By Lemma~\ref{162}, $J_\Phi$ is unbounded whenever
$\varphi$ has positive hyperbolic step. Proposition~\ref{151}
already settles that case. Throughout this section we assume that
$J_\Phi$ is unbounded and that $\varphi$ has zero hyperbolic step.

\subsection{Spectral models}\label{390}

\begin{lemma}\label{391}
There exist $X_j>0$, $Y_j\in\R$ and $\sigma_0\in\{-1,1\}$ with
$|Y_j|\to\infty$ and $X_j=o(|Y_j|)$ such that, for
$L_j(u)=X_j u+\ii Y_j$,
\begin{equation}\label{392}
 (L_j^{-1}\circ F\circ L_j)(u)
 =u+\frac{p(L_j(u))}{X_j}\longrightarrow u+\sigma_0\ii
 \qquad\text{locally uniformly on }\Hp .
\end{equation}
With $Q_\delta$ as in \eqref{174}, we have
$Q_\delta=r_\Phi=1$ for every $0<\delta<1$.
\end{lemma}

\begin{proof}
By Proposition~\ref{156}, choose $m\in E_{\Phi,+}\cup E_{\Phi,-}$
with $\vartheta_\varphi(m)=\sigma_0\pi/2$ for some $\sigma_0\in\{-1,1\}$.
By density of evaluations, take a net $(w_\alpha)$ in $\Hp$ with
$\delta_{\chi^{-1}(w_\alpha)}\to m$.
By \eqref{115}, \eqref{153}
and \eqref{42}, for each $j\ge1$ we can choose
$w_j=w_{\alpha_j}=x_j+\ii y_j$ satisfying
\[
 \mathfrak d(w_j)<1/j,\qquad
 |\arg p(w_j)-\sigma_0\pi/2|<1/j,\qquad
 \frac{|y_j|}{1+x_j}>j .
\]
Then $\sigma_0\arg p(w_j)>0$. Set $X_j=\sigma_0\Im p(w_j)=|\Im p(w_j)|>0$
and $H_j=p-\sigma_0\ii X_j$. Since $H_j(w_j)=\Re p(w_j)>0$, we have
\begin{gather}
 0<\frac{X_j}{x_j}\le\frac{|p(w_j)|}{x_j}
   =\mathfrak d(w_j)<\frac1j\le1,\notag\\
 \frac{H_j(w_j)}{X_j}=\frac{\Re p(w_j)}{|\Im p(w_j)|}
   =\cot|\arg p(w_j)|\to0 .\label{393}
\end{gather}
In particular $x_j>X_j$. For harmonic measure
$\eta=\eta_{w_j}^{\{\Re w>X_j\}}$, \eqref{70} gives
\[
 \eta\bigl(X_j+\ii[y_j-x_j,y_j+x_j]\bigr)
 =\frac2\pi\int_0^{x_j/(x_j-X_j)}\frac{\dd s}{1+s^2}
 =\frac2\pi\arctan\frac{x_j}{x_j-X_j}\ge\frac12 .
\]
Since $\Re H_j>0$ and $H_j$ is holomorphic across $X_j+\ii\R$,
\eqref{71} gives
$\eta\{|H_j|\ge8H_j(w_j)\}\le1/4$. Hence
\[
 \eta\bigl((X_j+\ii[y_j-x_j,y_j+x_j])
        \cap\{|H_j|<8H_j(w_j)\}\bigr)\ge\tfrac12-\tfrac14>0 .
\]
We can therefore choose $Y_j$ with
\[
 |Y_j-y_j|\le x_j,\qquad |H_j(X_j+\ii Y_j)|<8H_j(w_j)=o(X_j)
\]
by \eqref{393}. Since $X_j<x_j=o(|y_j|)$,
we have $|Y_j|\sim|y_j|\to\infty$ and $X_j=o(|Y_j|)$.

Apply Schwarz--Pick and \eqref{30} to $H_j\circ L_j$.
For every compact $K\subset\Hp$,
\[
 \sup_{u\in K}\left|\frac{p(L_j(u))}{X_j}-\sigma_0\ii\right|
 \le e^{\max_{u\in K}d_{\mathrm h}(u,1)}
       \frac{|H_j(X_j+\ii Y_j)|}{X_j}\longrightarrow0 ,
\]
which proves \eqref{392}.

Fix $0<\delta<1$, $n\ge1$ and $x>0$ with $(1+4x^2)^{-1/2}>\delta$.
We prove by induction on $k$ that
\begin{equation}\label{394}
 w_{j,k}:=(L_j^{-1}\circ F_k\circ L_j)(x)\longrightarrow x+k\sigma_0\ii
 \qquad(0\le k\le n+1).
\end{equation}
We have $w_{j,0}=x$. If $w_{j,k}\to x+k\sigma_0\ii\in\Hp$, then
\eqref{392} holds uniformly near this limit. Thus
$w_{j,k+1}=(L_j^{-1}\circ F\circ L_j)(w_{j,k})
=w_{j,k}+\sigma_0\ii+o(1)$, proving the induction step.

Put $v_j=\chi^{-1}(L_j(x))$ and $u_j=\varphi_n(v_j)$.
Since $\chi(u_j)=L_j(w_{j,n})$ and $\chi(\varphi(u_j))=L_j(w_{j,n+1})$,
invariance and \eqref{394} give
\[
 d_{\mathrm{ph}}(u_j,\varphi(u_j))
 =d_{\mathrm{ph}}(w_{j,n},w_{j,n+1})
 \longrightarrow\left|\frac{-\sigma_0\ii}{2x-\sigma_0\ii}\right|
 =\frac1{\sqrt{1+4x^2}}>\delta .
\]
Thus $u_j\in D_\delta$ eventually. Since $v_j$ is one of its preimages,
\eqref{170} and \eqref{18} yield
\[
 \mathfrak P_n(\delta)\ge\mathfrak P_n(\delta,u_j)
 \ge\frac{1-|v_j|^2}{1-|u_j|^2}
 =\frac{x}{\Re w_{j,n}}
   \left|\frac{1+L_j(w_{j,n})}{1+L_j(x)}\right|^2\longrightarrow1 .
\]
Here $\Re w_{j,n}\to x$ and the quotient tends to one since
$|L_j(w_{j,n})-L_j(x)|=O_n(X_j)=o(|Y_j|)$ and $|1+L_j(x)|\ge|Y_j|$.
Thus $\mathfrak P_n(\delta)\ge1$ for every $n$. By
\eqref{174}, \eqref{191},
Lemma~\ref{37} and \eqref{2},
\[
 1\le\lim_{n\to\infty}\mathfrak P_n(\delta)^{1/(2n)}
 =\sqrt{Q_\delta}\le r_\Phi\le\rho(C_\varphi)=1 .
\]
\end{proof}

Let $\mathcal H$ and $\mathcal K$ be complex Hilbert spaces and let
$T$ be a bounded operator on $\mathcal H$.
If $A=T-\lambda\id_{\mathcal H}$ has closed range of finite codimension
for some $\lambda\in\mathbb C$, then the orthogonal projection $P$ onto
$\ker A^*=(\operatorname{Ran}A)^\perp$ has finite rank.
Applying Pauly's closed range estimate
\cite[p.~39, (4.1) and Lemma~4.1, (ii)$\Rightarrow$(i$^*$)]{pauly-div-curl}
to $y=(\id_{\mathcal H}-P)u\in(\ker A^*)^\perp$ and using $A^*y=A^*u$,
we obtain, for some $c_T>0$,
\begin{equation}\label{395}
 \|(T^*-\bar\lambda\id_{\mathcal H})u\|
 \ge c_T\|(\id_{\mathcal H}-P)u\|\qquad(u\in\mathcal H).
\end{equation}

Let $U_{j,k}:\mathcal K\to\mathcal H$ be linear isometries for $j\ge1$,
$k\le0$, and let $V_k$ be bounded operators on $\mathcal K$ for $k<0$.
Consider the following limits as $j\to\infty$
for all $f,g\in\mathcal K$.
\begin{equation}\label{396}
 U_{j,k}f\rightharpoonup0\quad(k\le0),\qquad
 \langle U_{j,k}f,U_{j,l}g\rangle\to0\quad(k,l\le0,\ k\ne l).
\end{equation}
\begin{equation}\label{397}
 \|T^*U_{j,k}f-U_{j,k+1}V_k^*f\|\to0\qquad(k<0).
\end{equation}
Since the $U_{j,k}$ are isometries, \eqref{397} implies
\[
 \|V_k^*f\|=\lim_{j\to\infty}\|T^*U_{j,k}f\|
 \le\|T\|\|f\|\qquad(k<0).
\]
Thus $\sup_{k<0}\|V_k\|\le\|T\|$. More generally, for any uniformly
bounded family $(V_k)_{k<0}$ and $\mu\in\mathbb C$, define
\begin{equation}\label{398}
 \mathcal D_\mu:\ell^2(\mathbb Z_{\le0},\mathcal K)\to
                \ell^2(\mathbb Z_{<0},\mathcal K),\qquad
 (\mathcal D_\mu a)_k=V_k a_{k+1}-\mu a_k .
\end{equation}
By the triangle inequality,
\[
 \|\mathcal D_\mu a\|\le
 \left(\sum_{k<0}\|V_k a_{k+1}\|^2\right)^{1/2}+|\mu|\|a\|
 \le\left(\sup_{k<0}\|V_k\|+|\mu|\right)\|a\|.
\]

\begin{lemma}\label{399}
Fix $\lambda\in\mathbb C$ and $c_T>0$, and let $P$ be a finite-rank orthogonal
projection on $\mathcal H$. Assume that \eqref{395},
\eqref{396} and \eqref{397} hold.
\begin{enumerate}
\item[(i)] The operator $\mathcal D_\lambda$ is onto.
\item[(ii)] Suppose $\ker\mathcal D_\lambda=\{0\}$. For any unit vector
$f\in\mathcal K$, put $u_j=U_{j,0}f$. Then every bounded sequence
$(b_j)$ in $\mathcal H$ with $\langle b_j,u_j\rangle\to0$ satisfies
\begin{equation}\label{400}
 \liminf_j\|T^*u_j-(T^*-\bar\lambda\id_{\mathcal H})b_j\|\ge c_T .
\end{equation}
\end{enumerate}
\end{lemma}

\begin{proof}
(i) For $a=(a_k)_{k\le0}\in\ell^2(\mathbb Z_{\le0},\mathcal K)$, write
$\operatorname{supp}a=\{k\le0:a_k\ne0\}$. If this set is finite,
we call $a$ \emph{finitely supported} and define
\[
 Z_ja=\sum_{k\in\operatorname{supp}a}U_{j,k}a_k .
\]
By \eqref{396}, $Z_ja\rightharpoonup0$ and
\[
 \|Z_ja\|^2=\|a\|^2+
 \sum_{\substack{k,l\in\operatorname{supp}a\\ k\ne l}}
      \langle U_{j,k}a_k,U_{j,l}a_l\rangle=\|a\|^2+o(1).
\]
Since $P$ has finite rank, we obtain
\begin{equation}\label{401}
 \|Z_ja\|\longrightarrow\|a\|,\qquad
 \|PZ_ja\|\longrightarrow0\qquad(j\to\infty).
\end{equation}

Extend $\xi\in\ell^2(\mathbb Z_{<0},\mathcal K)$ by $\xi_0=0$.
Testing \eqref{398} on $a$ supported at $k\le0$
gives
\[
 \langle\mathcal D_\lambda a,\xi\rangle
 =\langle V_{k-1}a_k,\xi_{k-1}\rangle-\lambda\langle a_k,\xi_k\rangle,
\]
where the second term vanishes for $k=0$. Hence
\begin{equation}\label{402}
 (\mathcal D_\lambda^*\xi)_k=V_{k-1}^*\xi_{k-1}-\bar\lambda\xi_k
 \quad(k\le0),\qquad
 (\mathcal D_\lambda^*\xi)_0=V_{-1}^*\xi_{-1}.
\end{equation}

For finitely supported $\xi$, shifting the index in
\eqref{402} gives
\[
 Z_j\mathcal D_\lambda^*\xi
 =\sum_{k\in\operatorname{supp}\xi}U_{j,k+1}V_k^*\xi_k-\bar\lambda Z_j\xi .
\]
Subtracting this expression from $(T^*-\bar\lambda\id_{\mathcal H})Z_j\xi$
cancels the terms $-\bar\lambda Z_j\xi$. By \eqref{397}
on the fixed finite set $\operatorname{supp}\xi$,
\[
 \begin{aligned}
 &\|(T^*-\bar\lambda\id_{\mathcal H})Z_j\xi-Z_j\mathcal D_\lambda^*\xi\|\le\sum_{k\in\operatorname{supp}\xi}
 \|{T}^{*}{U}_{j,k}{\xi}_{k}-{U}_{j,k+1}{V}_{k}^{*}{\xi}_{k}\|\longrightarrow0 .
 \end{aligned}
\]
Thus
\begin{equation}\label{403}
 (T^*-\bar\lambda\id_{\mathcal H})Z_j\xi
 =Z_j\mathcal D_\lambda^*\xi+o(1)
 \qquad(j\to\infty)
\end{equation}
for each such $\xi$. By \eqref{395},
\[
 c_T(\|Z_j\xi\|-\|PZ_j\xi\|)
 \le\|(T^*-\bar\lambda\id_{\mathcal H})Z_j\xi\|
 =\|Z_j\mathcal D_\lambda^*\xi\|+o(1).
\]
Both $\xi$ and $\mathcal D_\lambda^*\xi$ have finite support, so
\eqref{401} yields $\|\mathcal D_\lambda^*\xi\|
\ge c_T\|\xi\|$. By density this holds for every $\xi$. Thus
$\mathcal D_\lambda^*$ is injective with closed range, and the
closed range theorem gives
\begin{equation}\label{404}
 \begin{aligned}
 \operatorname{Ran}\mathcal D_\lambda^*
   &=(\ker\mathcal D_\lambda)^\perp,\\
 \operatorname{Ran}\mathcal D_\lambda
   &=(\ker\mathcal D_\lambda^*)^\perp
    =\ell^2(\mathbb Z_{<0},\mathcal K).
 \end{aligned}
\end{equation}
The second line of \eqref{404} proves (i).

(ii) Write $\iota_0 f$ for the sequence supported at $0$ with value $f$.
For a finitely supported $\xi=(\xi_k)_{k<0}$, put $x_j=u_j-b_j+Z_j\xi$.
By \eqref{401}, $(x_j)$ is bounded and $Pu_j\to0$.
Since $\xi_0=0$, \eqref{396} gives
\[
 \langle(\id_{\mathcal H}-P)x_j,u_j\rangle
 =1-\langle b_j,u_j\rangle+\langle Z_j\xi,u_j\rangle
   -\langle x_j,Pu_j\rangle\longrightarrow1 .
\]
Thus $\liminf_j\|(\id_{\mathcal H}-P)x_j\|\ge1$ since $\|u_j\|=1$.
Apply \eqref{403} to $Z_j\xi$ alone.
For the coordinate at $0$, use $u_j=Z_j(\iota_0f)$ to write
$-\bar\lambda u_j=Z_j(-\bar\lambda\iota_0f)$. Thus
\[
 \begin{aligned}
 (T^*-\bar\lambda\id_{\mathcal H})x_j
 &=T^*u_j-(T^*-\bar\lambda\id_{\mathcal H})b_j+{Z}_{j}({\mathcal D}_{\lambda}^{*}\xi-\bar{\lambda}{\iota}_{0}f)+o(1).
 \end{aligned}
\]
The triangle inequality, \eqref{395} and
\eqref{401} therefore give
\begin{equation}\label{405}
 c_T\le\liminf_{j\to\infty}\|T^*u_j-(T^*-\bar\lambda\id_{\mathcal H})b_j\|
       +\|\mathcal D_\lambda^*\xi-\bar\lambda\iota_0 f\|.
\end{equation}
Only the last norm in \eqref{405} depends on $\xi$.
Boundedness of $\mathcal D_\lambda^*$ and density of the finitely supported
sequences extend the estimate to all $\xi\in\ell^2(\mathbb Z_{<0},\mathcal K)$.
Since $\ker\mathcal D_\lambda=\{0\}$, the first line of
\eqref{404} lets us choose $\xi$ with
$\mathcal D_\lambda^*\xi=\bar\lambda\iota_0f$, proving \eqref{400}.
\end{proof}

For the rest of this section, we take $\mathcal H=H^2(\Hp)$ and,
unless otherwise stated, $\mathcal K=\mathcal H$.

Let $Q=\id+q$ with $q\in\Hol(\Hp)$ and $\Re q\ge0$.
Since $\Re Q(w)=\Re w+\Re q(w)\ge\Re w>0$ for $w\in\Hp$,
it follows from \cite[(2.6) and Proposition~2.2, p.~491]{elliott-jury}
that $Q$ fixes $\infty$ nontangentially and
\[
 0<Q'(\infty):=\angle\lim_{w\to\infty}\frac{w}{Q(w)}
   =\sup_{w\in\Hp}\frac{\Re w}{\Re Q(w)}\le1 .
\]
By Elliott and Jury \cite[Theorem~3.1, p.~492]{elliott-jury},
the composition operator $C_Q f=f\circ Q$ is bounded on $\mathcal H$ and satisfies
\begin{equation}\label{406}
 \|C_Q\|^2=Q'(\infty)\le1 .
\end{equation}

\begin{lemma}\label{407}
In \eqref{398} take $V_k=C_{Q_k}$ for $k<0$,
where $Q_k=\id+q_k$ and $q_k$ is holomorphic with
\begin{equation}\label{408}
 \Re q_k\ge0\ \text{on }\Hp,\qquad
 \Re q_k(w)\le M\quad(\Re w\ge1,\ k<0)
\end{equation}
for some $M>0$. If $0<|\lambda|<1$ and $\mathcal D_\lambda$ is onto,
then $\ker\mathcal D_\lambda=\{0\}$.
\end{lemma}
\begin{proof}
Put $r=|\lambda|$, $\mathfrak Q_0=\id$ and
$\mathfrak Q_n=Q_{-1}\circ\cdots\circ Q_{-n}$ for $n\ge1$.
By \eqref{408} and
\eqref{406}, $\|C_{Q_k}\|\le1$ for $k<0$.
For $0<|\mu|<1$, the recursion in \eqref{398}
determines all coordinates of $a\in\ker\mathcal D_\mu$ from $a_0=f$ by
\[
 a_{-n}=\mu^{-1}C_{Q_{-n}}a_{1-n}
 =\mu^{-n}C_{Q_{-n}}\cdots C_{Q_{-1}}f
 =\mu^{-n}f\circ\mathfrak Q_n\qquad(n\ge1).
\]
Conversely, these terms satisfy the recursion and define a kernel
vector exactly when they are square summable. Hence
\begin{equation}\label{409}
 \mathcal N_{|\mu|}:=\{a_0:a\in\ker\mathcal D_\mu\}
 =\left\{f\in\mathcal H:\sum_{n\ge0}|\mu|^{-2n}\|C_{\mathfrak Q_n}f\|^2<\infty\right\}.
\end{equation}
It therefore suffices to show $\mathcal N_r=\{0\}$, since $a_0=0$
forces every $a_{-n}=0$.
Put $G_n=\mathfrak Q_n-\id$. Since
$\mathfrak Q_{n+1}=\mathfrak Q_n\circ Q_{-n-1}$,
\[
 G_0=0,\qquad G_{n+1}(v)=q_{-n-1}(v)+G_n(Q_{-n-1}(v)).
\]
By \eqref{408}, $\Re Q_k(v)\ge\Re v$
on $\Hp$ and $\Re q_k(v)\le M$ for $\Re v\ge1$. Induction gives
\[
 \Re G_n\ge0\quad\text{on }\Hp,\qquad
 \Re G_n(v)\le nM\quad(\Re v\ge1).
\]
For $x>4$ set $n=\lfloor x/(4M)\rfloor$. On $\{\Re v\ge x/2\}$,
the bound $\Re G_n(v)\le nM$ and Schwarz--Pick give
\[
 \Re(x-G_n(v))\ge x-nM\ge3x/4,\qquad
 |G_n'(v)|\le\frac{\Re G_n(v)}{\Re v}\le\frac12 ,
\]
where the derivative bound is automatic if $G_n$ is constant.
Integration along line segments gives $|G_n(u)-G_n(v)|\le|u-v|/2$
on this closed half-plane. Thus $v\mapsto x-G_n(v)$ has a fixed
point $v_x$ there, with $\mathfrak Q_n(v_x)=x$.

For $f\in\mathcal N_r$, \eqref{409} gives
$\|C_{\mathfrak Q_n}f\|\lesssim_f r^n$. By \eqref{24},
\[
 |f(x)|=|(C_{\mathfrak Q_n}f)(v_x)|
 \le\frac{\|C_{\mathfrak Q_n}f\|}{\sqrt{2\Re v_x}}
 \lesssim_f r^n\le r^{-1}e^{-s_0x},\qquad
 s_0=\frac{\log(1/r)}{4M}>0 .
\]
For $G=U_1^{-1}f$, \eqref{21} gives
$e^{s_0x}|G(\chi^{-1}(x))|=(1+x)e^{s_0x}|f(x)|/\sqrt2=O(1+x)$.
Lemma~\ref{367} with $m=1$ and
\eqref{120} therefore yield
\begin{equation}\label{410}
 \mathcal N_r\subseteq U_1(\mathcal E_{s_0})=e^{-s_0\,\cdot}\mathcal H.
\end{equation}

Let $\Pi a=(a_k)_{k<0}$ be the norm-one map deleting the coordinate
at zero. Since $\mathcal D_\lambda$ is onto, its restriction to
$(\ker\mathcal D_\lambda)^\perp$ is a bounded bijection. By the
bounded inverse theorem,
\[
 V:=\bigl(\mathcal D_\lambda|_{(\ker\mathcal D_\lambda)^\perp}\bigr)^{-1}
 \colon\ell^2(\mathbb Z_{<0},\mathcal H)\longrightarrow
       (\ker\mathcal D_\lambda)^\perp
\]
is bounded and satisfies
$\mathcal D_\lambda V=\id_{\ell^2(\mathbb Z_{<0},\mathcal H)}$.
Choose a disk $B$ centered at $\lambda$ in
$\{0<|\mu|<1\}$ of radius less than $1/\|V\|$.
For $\mu\in B$, $\|(\mu-\lambda)V\Pi\|\le|\mu-\lambda|\|V\|<1$,
so the Neumann series gives, in operator norm,
\begin{equation}\label{411}
 \bigl(\id-(\mu-\lambda)V\Pi\bigr)^{-1}
 =\sum_{j\ge0}(\mu-\lambda)^j(V\Pi)^j .
\end{equation}
Since $\mathcal D_\lambda V=\id$, we have
\[
 \mathcal D_\mu=\mathcal D_\lambda-(\mu-\lambda)\Pi
 =\mathcal D_\lambda\bigl(\id-(\mu-\lambda)V\Pi\bigr).
\]
Consequently,
\begin{equation}\label{412}
 \ker\mathcal D_\mu
 =\bigl(\id-(\mu-\lambda)V\Pi\bigr)^{-1}\ker\mathcal D_\lambda
 \qquad(\mu\in B).
\end{equation}
Suppose $\mathcal N_r\subseteq U_1(\mathcal E_s)$. Fix $a\in\ker\mathcal D_\lambda$
and $g\perp U_1(\mathcal E_s)$, and write $[b]_0=b_0$.
By \eqref{411}, the pairing below is holomorphic
in $\mu$ on $B$, since $b\mapsto\langle[b]_0,g\rangle$ is bounded
and linear. By \eqref{412}, the zeroth coordinate
belongs to $\mathcal N_{|\mu|}$. For $|\mu|<r$ we have
$r^{-2n}\le|\mu|^{-2n}$, so \eqref{409} gives
$\mathcal N_{|\mu|}\subseteq\mathcal N_r\subseteq U_1(\mathcal E_s)$.
The pairing thus vanishes on a nonempty open subset of $B$, so
the identity theorem gives
\begin{equation}\label{413}
 \left\langle\left[\bigl(\id-(\mu-\lambda)V\Pi\bigr)^{-1}a\right]_0,g\right\rangle
 =0\qquad(\mu\in B).
\end{equation}
As $a$ varies, the zeroth coordinates in \eqref{413}
exhaust $\mathcal N_{|\mu|}$ by \eqref{412}.
Since $g\perp U_1(\mathcal E_s)$ was arbitrary and $U_1(\mathcal E_s)$
is closed, these coordinates lie in
$U_1(\mathcal E_s)^{\perp\perp}=U_1(\mathcal E_s)$. We have proved
\begin{equation}\label{414}
 \mathcal N_r\subseteq U_1(\mathcal E_s)
 \quad\Longrightarrow\quad \mathcal N_{|\mu|}\subseteq U_1(\mathcal E_s)
 \qquad(\mu\in B).
\end{equation}

Fix $\mu=(1+t)\lambda\in B$ for small $t>0$. Since $r<|\mu|$,
choose $0<\theta<1$ sufficiently small that $r^{1-\theta}<|\mu|$.
Suppose $\mathcal N_r\subseteq U_1(\mathcal E_s)$ for some $s\ge0$.
For $f\in\mathcal N_r$, use \eqref{120} to write
$f=e^{-s\,\cdot}g$ with $g\in\mathcal H$ and put
$f_\theta=e^{\theta s\,\cdot}f=e^{-(1-\theta)s\,\cdot}g\in\mathcal H$.
For $n\ge0$ and $w\in\Hp$,
\[
 \begin{aligned}
 |(C_{\mathfrak Q_n}f_\theta)(w)|
 &=e^{-(1-\theta)s\Re\mathfrak Q_n(w)}|(C_{\mathfrak Q_n}g)(w)|=|(C_{\mathfrak Q_n}f)(w)|^{1-\theta}|(C_{\mathfrak Q_n}g)(w)|^\theta .
 \end{aligned}
\]
Applying H\"older's inequality with exponents $1/(1-\theta)$ and
$1/\theta$ on each vertical line, then taking the supremum in
\eqref{20}, gives
\[
 \|C_{\mathfrak Q_n}f_\theta\|
 \le\|C_{\mathfrak Q_n}f\|^{1-\theta}\|C_{\mathfrak Q_n}g\|^\theta
 \lesssim_{f,g} r^{n(1-\theta)}
\]
by \eqref{409} and contractivity. Hence
\[
 \sum_{n\ge0}|\mu|^{-2n}\|C_{\mathfrak Q_n}f_\theta\|^2
 \lesssim_{f,g}\sum_{n\ge0}(r^{1-\theta}/|\mu|)^{2n}<\infty .
\]
By \eqref{414},
$f_\theta\in\mathcal N_{|\mu|}\subseteq U_1(\mathcal E_s)$.
Writing $f_\theta=e^{-s\,\cdot}g_\theta$ with $g_\theta\in\mathcal H$
gives $f=e^{-\theta s\,\cdot}f_\theta=e^{-(1+\theta)s\,\cdot}g_\theta$.
Thus for each $s\ge0$,
\begin{equation}\label{415}
 \mathcal N_r\subseteq U_1(\mathcal E_s)
 \quad\Longrightarrow\quad
 \mathcal N_r\subseteq e^{-(1+\theta)s\,\cdot}\mathcal H
 =U_1(\mathcal E_{(1+\theta)s}).
\end{equation}
Starting from \eqref{410}, iteration of
\eqref{415} with the same $\theta$ gives
\[
 \mathcal N_r\subseteq\bigcap_{n\ge0}U_1(\mathcal E_{(1+\theta)^ns_0})
 =\{0\}
\]
by Lemma~\ref{121}, since $(1+\theta)^ns_0\to\infty$.
This proves injectivity.
\end{proof}

\begin{lemma}\label{416}
Let $L(u)=su+\ii y$ with $s>0$ and $y\in\R$. For $f\in\mathcal H$, define
\[
 (U_Lf)(w)=s^{-1/2}f(L^{-1}(w)),\qquad
 L^{-1}(w)=\frac{w-\ii y}{s}\qquad(w\in\Hp).
\]
Then $U_L$ is unitary on $\mathcal H$ and $U_L^*=U_L^{-1}=U_{L^{-1}}$.
For every $u\in\Hp$,
\[
 U_LK_u=\sqrt{s}\,K_{L(u)},\qquad U_Le_u=e_{L(u)} .
\]
\end{lemma}

\begin{proof}
In \eqref{20}, the substitution $v=(t-y)/s$ gives
\[
 \int_\R |(U_L f)(x+\ii t)|^2\,\dd t
 =\int_\R |f(x/s+\ii v)|^2\,\dd v .
\]
Taking the supremum over $x>0$ proves isometry, and
$U_LU_{L^{-1}}=U_{L^{-1}}U_L=\id$ by substitution. By
\eqref{23},
\[
 (U_L K_u)(w)=\frac{s^{-1/2}}{(w-\ii y)/s+\bar u}
 =\frac{\sqrt{s}}{w+\overline{L(u)}} .
\]
Normalizing and using unitarity gives $U_Le_u=e_{L(u)}$.
\end{proof}

\begin{lemma}\label{417}
Let $Q\in\Hol(\Hp,\Hp)$ and $\omega\in\Hol(\Hp)$. Suppose the weighted
composition operator $Tf=\omega(f\circ Q)$ is bounded on $\mathcal H$.
Then for every $w\in\Hp$,
\begin{equation}\label{418}
 \begin{aligned}
 T^*K_w&=\overline{\omega(w)}K_{Q(w)},\\
 T^*e_w&=\overline{\omega(w)}\sqrt{\frac{\Re w}{\Re Q(w)}}\,e_{Q(w)} .
 \end{aligned}
\end{equation}
\end{lemma}

\begin{proof}
For $f\in\mathcal H$, the reproducing property gives
\[
 \langle f,T^*K_w\rangle=(Tf)(w)
 =\omega(w)f(Q(w))
 =\langle f,\overline{\omega(w)}K_{Q(w)}\rangle .
\]
This proves the first identity. The second follows on dividing by
$\|K_w\|=(2\Re w)^{-1/2}$ and using
$\|K_{Q(w)}\|/\|K_w\|=\sqrt{\Re w/\Re Q(w)}$.
\end{proof}

\begin{lemma}\label{419}
Let $L_j(u)=s_j u+\ii y_j$ and $L'_j(u)=s_j u+\ii y'_j$, where
$s_j>0$ and $y_j,y'_j\in\R$.
\begin{enumerate}
\item[(i)] Let $T$, $Q$ and $\omega$ be as in Lemma~\ref{417}.
Suppose $Q_*\in\Hol(\Hp,\Hp)$ and $C_{Q_*}$ is bounded on $\mathcal H$. If
\[
 \omega\circ L_j\longrightarrow1,\qquad
 (L'_j)^{-1}\circ Q\circ L_j\longrightarrow Q_*
 \qquad\text{pointwise on }\Hp ,
\]
then
\begin{equation}\label{420}
 \lim_{j\to\infty}\|U_{L'_j}^*T^*U_{L_j}f-C_{Q_*}^*f\|=0
 \qquad(f\in\mathcal H).
\end{equation}
\item[(ii)] For all $f,g\in\mathcal H$,
\begin{equation}\label{421}
 \begin{aligned}
 s_j=o(1+|y_j|)
 &\quad\Longrightarrow\quad \langle U_{L_j}f,g\rangle\longrightarrow0,\\
 |y_j-y'_j|/s_j\to\infty
 &\quad\Longrightarrow\quad \langle U_{L_j}f,U_{L'_j}g\rangle\longrightarrow0 .
 \end{aligned}
\end{equation}
\end{enumerate}
\end{lemma}

\begin{proof}
(i) By Lemma~\ref{416} and \eqref{418},
the factors $\sqrt{s_j}$ and $1/\sqrt{s_j}$ cancel, giving
\begin{equation}\label{422}
 \begin{aligned}
 U_{L'_j}^*T^*U_{L_j}K_u
 &=\sqrt{s_j}\,\overline{\omega(L_j(u))}\,U_{L'_j}^*K_{Q(L_j(u))}=\overline{\omega(L_j(u))}\,K_{(L'_j)^{-1}(Q(L_j(u)))} .
 \end{aligned}
\end{equation}
By \eqref{23},
\[
 \|K_w-K_v\|^2=\frac1{2\Re w}+\frac1{2\Re v}
   -2\Re\frac1{v+\bar w}\longrightarrow0\qquad(w\to v).
\]
Thus \eqref{422} converges in norm to
$K_{Q_*(u)}=C_{Q_*}^*K_u$. Since the kernels span a dense subspace
and $\|U_{L'_j}^*T^*U_{L_j}\|=\|T\|$, this proves
\eqref{420}.

(ii) Normalizing $\langle K_w,K_v\rangle=K_w(v)$ gives
\begin{equation}\label{423}
 \begin{aligned}
 \langle e_w,e_v\rangle
 &=\frac{\langle K_w,K_v\rangle}{\|K_w\|\,\|K_v\|}=\frac{1}{v+\bar w}\,\sqrt{2\Re w}\,\sqrt{2\Re v}
  =\frac{2\sqrt{\Re w\,\Re v}}{v+\bar w}.
 \end{aligned}
\end{equation}
For fixed $u,v\in\Hp$, substitute $w=L_j(u)$ and use
Lemma~\ref{416}. If $s_j=o(1+|y_j|)$, then
\[
 |v+\overline{L_j(u)}|\ge|v-\ii y_j|-s_j|u|\gtrsim_v 1+|y_j|,
\]
since $1+|y_j|\le 1+|v|+|v-\ii y_j|$ and $|v-\ii y_j|\ge\Re v$.
If $|y_j-y'_j|/s_j\to\infty$, then
\[
 |L'_j(v)+\overline{L_j(u)}|
 \ge|y'_j-y_j|-s_j|v+\bar u|\ge\tfrac12|y'_j-y_j|
\]
eventually. Hence
\begin{equation}\label{424}
 \begin{aligned}
 |\langle U_{L_j}e_u,e_v\rangle|
 &\lesssim_{u,v}\frac{\sqrt{s_j}}{1+|y_j|}\to0
 &&\bigl(s_j=o(1+|y_j|)\bigr),\\
 |\langle U_{L_j}e_u,U_{L'_j}e_v\rangle|
 &\lesssim_{u,v}\frac{s_j}{|y_j-y'_j|}\to0
 &&\bigl(|y_j-y'_j|/s_j\to\infty\bigr).
 \end{aligned}
\end{equation}
By linearity, \eqref{424} gives the limits
for finite linear combinations of normalized kernels.
For $U=\id$ or $U_{L'_j}$, unitarity gives
\[
 |\langle U_{L_j}f,Ug\rangle-\langle U_{L_j}f_0,Ug_0\rangle|
 \le\|f-f_0\|\|g\|+\|f_0\|\|g-g_0\|.
\]
Approximating $f,g$ by such combinations proves \eqref{421}.
\end{proof}

\subsection{A gap in the Herglotz support}

\begin{lemma}\label{425}
Let $q$ and $\nu_q$ be as in Lemma~\ref{122}.
If $J\subset\R$ is a compact interval of positive length and $\nu_q(J)>0$,
then there exists $y_0\in J$ such that
\[
 \lim_{x\downarrow0}\frac{\Re q(x+\ii y_0)}{x}=+\infty .
\]
\end{lemma}

\begin{proof}
Starting with $J_0=J$, choose a closed half $J_{n+1}$ of $J_n$ with
$\nu_q(J_{n+1})\ge\nu_q(J_n)/2$. Take $y_0\in\bigcap_n J_n$.
Given $M>0$, choose $n$ so large that $\nu_q(J)/(2|J|\,|J_n|)>M$,
which is possible since $|J_n|=2^{-n}|J|\to0$.
For every $0<x\le |J_n|$ and $u\in J_n$, we have $x^2+(y_0-u)^2\le2|J_n|^2$.
By the second line of \eqref{123}, $\alpha\ge0$ and
$\nu_q(J_n)\ge2^{-n}\nu_q(J)$, we obtain
\[
 \frac{\Re q(x+\ii y_0)}{x}
 \ge\int_{J_n}\frac{\dd\nu_q(u)}{x^2+(y_0-u)^2}
 \ge\frac{\nu_q(J_n)}{2|J_n|^2}
 \ge\frac{\nu_q(J)}{2|J|\,|J_n|}>M .
\]
Thus $\Re q(x+\ii y_0)/x\to+\infty$ as $x\downarrow0$.
\end{proof}

\begin{lemma}\label{426}
Let $q\in\Hol(\Hp)$ with $\Re q>0$, let $\nu_q$ be its Herglotz measure
as in Lemma~\ref{122}, and put $Q=\id+q$.
Suppose that for some $a_0\in\R$,
\[
 \nu_q((-\infty,a_0))=0,\qquad
 \Im q(\ii t)\ge0\quad(t<a_0).
\]
Fix $0<|\lambda|<1$ and $c_0>0$. For each finite-rank orthogonal
projection $P$ on $\mathcal H$, the following hold.
\begin{enumerate}
\item[(i)] There exists $u_P\in\mathcal H$ such that
\[
 \|(C_Q^*-\bar\lambda\id_{\mathcal H})u_P\|
 <c_0\|(\id_{\mathcal H}-P)u_P\|.
\]
\item[(ii)] If $Q=F$, let $S$ be the weighted composition operator
in \eqref{110}. Then there exists $v_P\in\mathcal H$
such that
\[
 \|(S^*-\bar\lambda\id_{\mathcal H})v_P\|
 <c_0\|(\id_{\mathcal H}-P)v_P\|.
\]
\end{enumerate}
The choices of $u_P$ and $v_P$ may also depend on $\lambda$ and $c_0$.
\end{lemma}

\begin{proof}
Suppose (i) or (ii) fails for some $\lambda,c_0,P$. In case (i) put
$T=C_Q$, $\omega=1$, and in case (ii) put $T=S$, $\omega=\omega_F$,
$Q=F$. In either case $Tf=\omega(f\circ Q)$ is bounded by
\eqref{406} or \eqref{110},
and the negated conclusion is \eqref{395} with $c_T=c_0$.

Since $\nu_q((-\infty,a_0))=0$, we have
\[
 \operatorname{supp}\nu_q\subseteq[a_0,\infty),\qquad
 a:=\inf\operatorname{supp}\nu_q\ge a_0,
\]
where $\inf\varnothing=+\infty$.
Fix $t<a$ and choose $0<r_t\le1$ with $t+2r_t<a$.
For $w\in B(\ii t,r_t)$ and $u\in\operatorname{supp}\nu_q$,
$|w-\ii u|\ge r_t$ and $1+|u|\le|w-\ii u|+2+|t|\lesssim_t|w-\ii u|$.
Consequently,
\begin{equation}\label{427}
 \begin{aligned}
 \left|\frac{1}{w-\ii u}-\frac{\ii u}{1+u^2}\right|
 &=\frac{|1-\ii uw|}{(1+u^2)|w-\ii u|}
 \le\frac{1+(1+|t|)|u|}{(1+u^2)|w-\ii u|}
 \lesssim_t\frac{1}{1+u^2},\\
 \left|\partial_w\left(\frac{1}{w-\ii u}-\frac{\ii u}{1+u^2}\right)\right|
 &=\frac{1}{|w-\ii u|^2}
 \lesssim_t\frac{1}{(1+|u|)^2}\le\frac{1}{1+u^2}.
 \end{aligned}
\end{equation}
Since $\int_\R(1+u^2)^{-1}\,\dd\nu_q(u)<\infty$ by
Lemma~\ref{122}, the first line of
\eqref{123} extends $q$ holomorphically to
$B(\ii t,r_t)$. Evaluating at $\ii t$ and differentiating under
the integral sign give
\begin{equation}\label{428}
 \begin{aligned}
 q(\ii t)&=\ii\beta(t),\qquad
 \beta(t)=\alpha t+c+\int_\R
        \left(\frac1{u-t}-\frac{u}{1+u^2}\right)\dd\nu_q(u),\\
 q'(\ii t)&=\beta'(t)=\alpha+\int_\R\frac{\dd\nu_q(u)}{(u-t)^2}.
 \end{aligned}
\end{equation}
Fix $t_0<a_0$. For $t<t_0$, \eqref{428} gives
\[
 0\le\beta(t)\le\beta(t_0)-\alpha(t_0-t).
\]
Letting $t\to-\infty$ forces $\alpha=0$. Since $\Re q(1)>0$,
\eqref{123} now gives $\nu_q\ne0$. Thus
$a=\min\operatorname{supp}\nu_q$ is finite and $\beta'(t)>0$ for $t<a$.
For $s<\min\{t,a_0\}$, we have $\beta(t)>\beta(s)\ge0$.
Moreover, for $t\le t_0$ and $u\ge a$,
\[
 (u-t)^{-2}\le(u-t_0)^{-2},\qquad
 \int_{[a,\infty)}(u-t_0)^{-2}\,\dd\nu_q(u)=\beta'(t_0)<\infty .
\]
Dominated convergence therefore gives $\beta'(t)\to0$ as $t\to-\infty$.

By monotonicity, $\beta(a^-)\in(0,\infty]$. Choose $0<\eps<\beta(a^-)$.
Since $a$ is the minimum of the support, $\nu_q([a,a+\eps])>0$.
Lemma~\ref{425} gives $y_0\in[a,a+\eps]$ with
$\Re q(x+\ii y_0)/x\to\infty$ as $x\downarrow0$.
The map $t\mapsto t+\beta(t)$ increases continuously from $-\infty$
to $a+\beta(a^-)$ on $(-\infty,a)$, since $0<\beta(t)\le\beta(t_0)$
for $t\le t_0$. Starting at $y_0<a+\beta(a^-)$, solve successively
\[
 y_k+\beta(y_k)=y_{k+1},\qquad y_k<a\qquad(k=-1,-2,\ldots).
\]
We have $y_k<y_{k+1}$ and $y_k\to-\infty$ as $k\to-\infty$,
since any finite limit would be a zero of $\beta$ below $a$.
Put
\[
 d_0=1,\qquad d_k=\frac{d_{k+1}}{1+\beta'(y_k)}\quad(k<0),\qquad
 w_{x,k}=x d_k+\ii y_k\quad(x>0,\ k\le0).
\]
For each fixed $k<0$, Taylor expansion at $\ii y_k$ and
\eqref{428} give
\[
 Q(w_{x,k})=\ii(y_k+\beta(y_k))+xd_k(1+\beta'(y_k))+O_k(x^2)
 =w_{x,k+1}+O_k(x^2).
\]
Since $\Re w_{x,k+1}=xd_{k+1}$, \eqref{423} gives
\[
 \langle e_{Q(w_{x,k})},e_{w_{x,k+1}}\rangle
 =\frac{2\sqrt{(xd_{k+1}+O_k(x^2))xd_{k+1}}}{2xd_{k+1}+O_k(x^2)}
 \longrightarrow1 .
\]
Thus the normalized kernels differ by $o(1)$ in norm. Moreover,
\[
 \frac{\Re w_{x,k}}{\Re Q(w_{x,k})}\to\frac{d_k}{d_{k+1}}
 =\frac1{1+\beta'(y_k)},\qquad
 \omega(w_{x,k})\to\omega(\ii y_k),
\]
where $\omega(\ii y_k)$ is $1$ in (i) and
$(1+\ii y_{k+1})/(1+\ii y_k)$ in (ii). Hence
\eqref{418} yields
\[
 T^*e_{w_{x,k}}=\overline{a_k}\,e_{w_{x,k+1}}+o(1),\qquad
 a_k=\frac{\omega(\ii y_k)}{\sqrt{1+\beta'(y_k)}}\ne0 .
\]
As $k\to-\infty$, $y_k\to-\infty$ and $\beta'(y_k)\to0$.
In case (ii), $y_{k+1}-y_k=\beta(y_k)$ gives
\[
 |\omega_F(\ii y_k)-1|
 =\frac{\beta(y_k)}{|1+\ii y_k|}
 \le\frac{\beta(y_{-1})}{|1+\ii y_k|}\longrightarrow0.
\]
Hence $a_k\to1$ in both cases.

Take $\mathcal K=\mathbb C$ and set
\[
 U_{j,k}z=z e_{w_{1/j,k}},\qquad V_kz=a_k z .
\]
Since $V_k^*z=\overline{a_k}z$, the expansion of $T^*e_{w_{x,k}}$
at $x=1/j$ gives \eqref{397}. For fixed $v\in\Hp$ and $k\ne l$,
\eqref{423} gives
\[
 |\langle e_{w_{x,k}},e_v\rangle|\le 2\sqrt{xd_k/\Re v}\to0,\qquad
 |\langle e_{w_{x,k}},e_{w_{x,l}}\rangle|
 \le\frac{2x\sqrt{d_kd_l}}{|y_k-y_l|}\to0 .
\]
Density of the kernel span and the unit norms give
\eqref{396}.

If $\alpha\in\ker\mathcal D_\lambda$, then $a_k\alpha_{k+1}=\lambda\alpha_k$
for $k<0$. Choose $|\lambda|<r<1$ and $N$ such that
$|\lambda/a_k|\le r$ for $k<-N$, possible since $a_k\to1$. Thus
\[
 |\alpha_0|=|\alpha_{-n}|\prod_{k=-n}^{-1}|\lambda/a_k|
 \le\|\alpha\|_{\ell^2}r^{n-N}\prod_{k=-N}^{-1}|\lambda/a_k|
 \longrightarrow0 .
\]
Since $\lambda\ne0$, the recursion gives $\alpha_{-n}=0$ for all $n$,
so $\ker\mathcal D_\lambda=\{0\}$.

Write $x=1/j$, $w_x=x+\ii y_0$ and $u_x=U_{j,0}1=e_{w_x}$.
Lemma~\ref{399}(ii) with $f=1$ and $b_j=0$ gives
$\liminf_j\|T^*u_x\|\ge c_T>0$. In case (i),
\eqref{418} and the choice of $y_0$ give
\[
 \|C_Q^*u_x\|=\left(1+\frac{\Re q(w_x)}x\right)^{-1/2}\longrightarrow0,
\]
a contradiction.

In case (ii) set $v_d=F(d+\ii y_0)$ for $d>0$. By
\eqref{114}, the lower bound just proved and boundedness
of $S$ give, for all large $j$,
\[
 \frac{c_T^2}{4}\le\frac{x|1+v_x|^2}{\Re v_x}
 =|1+w_x|^2\|S^*u_x\|^2\lesssim1 .
\]
Since $\Re v_x/x=1+\Re p(w_x)/x\to\infty$, this forces $|v_x|\to\infty$.
For fixed $d>0$, \eqref{28}
and Schwarz--Pick give
\[
 \frac{|v_x-v_d|^2}{\Re v_x\,\Re v_d}
 =\frac{4d_{\mathrm{ph}}(v_x,v_d)^2}{1-d_{\mathrm{ph}}(v_x,v_d)^2}
 \le\frac{(x-d)^2}{xd}.
\]
Since $v_d$ is fixed and $|v_x|\to\infty$, we have
$|v_x-v_d|/|1+v_x|\to1$. Thus
\[
 \frac{c_T^2}{4}\le\liminf_j\frac{x|v_x-v_d|^2}{\Re v_x}
 \le\lim_{j\to\infty}\frac{(x-d)^2}{d}\Re v_d=d\Re v_d .
\]
Hence $\inf_{d>0}d\Re v_d\ge c_T^2/4$, so $x\Re v_x\ge c_T^2/4$ and
$|1+v_x|^2\lesssim\Re v_x/x\lesssim(\Re v_x)^2$.
Thus $v_x\to\infty$ nontangentially. By \eqref{146},
$p(v_x)=o(\Re v_x)$. Since $F(v_x)=v_x+p(v_x)$, we obtain
\[
 \omega_F(v_x)\to1,\qquad\frac{\Re F(v_x)}{\Re v_x}\to1,\qquad
 \langle e_{F(v_x)},e_{v_x}\rangle
 =\frac{2\sqrt{\Re F(v_x)/\Re v_x}}{2+\overline{p(v_x)}/\Re v_x}\to1 .
\]
The last limit implies $\|e_{F(v_x)}-e_{v_x}\|\to0$. Consequently,
\eqref{418} and \eqref{423} give
\[
 \|S^*e_{v_x}-e_{v_x}\|\to0,\qquad
 |\langle u_x,e_{v_x}\rangle|\le2\sqrt{x/\Re v_x}\to0 .
\]
Set $b_j=(1-\bar\lambda)^{-1}S^*u_x$. By \eqref{418},
$b_j$ is a multiple of $e_{v_x}$. Hence
\begin{equation}\label{429}
 \|b_j\|=\frac{\|S^*u_x\|}{|1-\bar\lambda|}
 \le\frac{\|S\|}{|1-\bar\lambda|}.
\end{equation}
\begin{equation}\label{430}
 |\langle b_j,u_x\rangle|=\|b_j\|\,|\langle e_{v_x},u_x\rangle|\to0 .
\end{equation}
Since $S^*u_x-(S^*-\bar\lambda\id_{\mathcal H})b_j=(\id_{\mathcal H}-S^*)b_j$,
\begin{equation}\label{431}
 \|S^*u_x-(S^*-\bar\lambda\id_{\mathcal H})b_j\|
 \le\frac{\|S\|}{|1-\bar\lambda|}\,\|S^*e_{v_x}-e_{v_x}\|
 \longrightarrow0.
\end{equation}
But \eqref{429} and \eqref{430} allow us to
apply \eqref{400}, which bounds the lower limit in
\eqref{431} below by $c_T>0$. This contradiction proves (ii).
\end{proof}

\subsection{Selecting the horizontal scale}\label{432}

\begin{lemma}\label{433}
For $F$ and $S$ as in \eqref{110}, put
\[
 \widetilde F(w)=\overline{F(\bar w)},\qquad
 (\widetilde S f)(w)=\frac{1+\widetilde F(w)}{1+w}\,f(\widetilde F(w))
 \qquad(f\in\mathcal H,\ w\in\Hp).
\]
Then $\widetilde F$ has zero hyperbolic step and
\[
 \sigma(\widetilde S)=\{\bar\lambda:\lambda\in\sigma(S)\},\qquad
 \sigma_{\mathrm e}(\widetilde S)
 =\{\bar\lambda:\lambda\in\sigma_{\mathrm e}(S)\}.
\]
\end{lemma}

\begin{proof}
For $w\in\Hp$, induction gives $\widetilde F_n(w)=\overline{F_n(\bar w)}$
for all $n\ge0$. By \eqref{28},
\[
 d_{\mathrm{ph}}\bigl(\widetilde F_n(w),\widetilde F_{n+1}(w)\bigr)
 =d_{\mathrm{ph}}\bigl(F_n(\bar w),F_{n+1}(\bar w)\bigr)
 \longrightarrow0\qquad(n\to\infty).
\]

Let $J$ be the standard conjugation on $\mathcal H$,
$(Jf)(w)=\overline{f(\bar w)}$. By \eqref{110},
\[
 (JSJf)(w)=\overline{(SJf)(\bar w)}
 =\frac{1+\widetilde F(w)}{1+w}\,f(\widetilde F(w))
 =(\widetilde S f)(w).
\]
Both spectral identities follow from
\cite[Theorem~4.4, p.~299]{benhida-cho-ko-lee}.
\end{proof}

With $L_j$ as in Lemma~\ref{391}, put
$w_j=L_j(1)=X_j+\ii Y_j$. Taking $u=1$ in \eqref{392} gives
\[
 \frac{p(w_j)}{X_j}=(L_j^{-1}\circ F\circ L_j)(1)-1
 \longrightarrow\sigma_0\ii,\qquad \sigma_0\in\{-1,1\}.
\]
To prove Proposition~\ref{477}, it suffices to
consider the case $\sigma_0=1$. If $\sigma_0=-1$, then
$\widetilde p(w):=\widetilde F(w)-w=\overline{p(\bar w)}$ gives
\[
 \frac{\widetilde p(X_j-\ii Y_j)}{X_j}
 =\overline{\frac{p(w_j)}{X_j}}\longrightarrow\overline{-\ii}=\ii.
\]
Since $\chi(\bar z)=\overline{\chi(z)}$, the reflected map is
$\widetilde F=\chi\circ\widetilde\varphi\circ\chi^{-1}$ with
$\widetilde\varphi(z)=\overline{\varphi(\bar z)}$. The reflected symbol is again parabolic,
since $\widetilde F_n(w)=\overline{F_n(\bar w)}\to\infty$ and
$\widetilde F(x)/x=\overline{F(x)/x}\to1$ as $x\to+\infty$.
Moreover,
\[
 \frac{|\widetilde p(\bar w)|}{\Re\bar w}=\mathfrak d(w),\qquad
 \arg\widetilde p(\bar w)=-\arg p(w),
\]
so the interval in \eqref{157} becomes $[-\theta_+,-\theta_-]$.
By Lemma~\ref{433}, $\widetilde F$ has zero step and
the two spectra of $\widetilde S$ are the complex conjugates of those
of $S$. Since $\overline\D$ is invariant under conjugation, we may
replace $(F,Y_j)$ by $(\widetilde F,-Y_j)$.
Dropping the tildes, we obtain
\begin{equation}\label{434}
 \frac{p(w_j)}{X_j}\longrightarrow\ii,\qquad
 A(w_j)=\frac{\Re p(w_j)}{X_j}\longrightarrow0,\qquad
 \frac{\Im p(w_j)}{X_j}\longrightarrow1.
\end{equation}

\begin{lemma}\label{435}
For $X>0$ and $Y\in\R$,
\begin{equation}\label{436}
 \Im p(X+\ii Y)\le\frac{\nu_p([Y,\infty))}{2X}.
\end{equation}
\end{lemma}
\begin{proof}
We may assume $\nu_p([Y,\infty))<\infty$. The isometry $z=\ii\bar w$
conjugates $F$ to a zero-step parabolic map of the upper half-plane
with Denjoy--Wolff point $\infty$. With $\mu$ given by
\eqref{124} for $q=p$, \eqref{111}
and \eqref{125} give
\[
 \ii\overline{F(\ii\bar z)}
 =z+c+\int_\R\frac{1+tz}{t-z}\,\dd\mu(t).
\]
Since $\nu_p([Y,\infty))<\infty$ and $(0,\infty)\setminus[Y,\infty)$
is bounded, local finiteness of $\nu_p$ gives
\begin{equation}\label{437}
 \int_{(0,\infty)}t^2\,\dd\mu(t)\le\nu_p((0,\infty))<\infty .
\end{equation}
By Cauchy--Schwarz and \eqref{124},
\begin{equation}\label{438}
 \begin{aligned}
 \int_{(0,\infty)}t\,\dd\mu(t)
 &\le \left(\int_{(0,\infty)}t^2\,\dd\mu(t)\right)^{1/2}
       \mu((0,\infty))^{1/2}\le \nu_p((0,\infty))^{1/2}\,\mu(\R)^{1/2}<\infty .
 \end{aligned}
\end{equation}
If $\int_{(-\infty,0)}|t|\,\dd\mu(t)=\infty$, then
\eqref{437} and \cite[Theorem~1.6, p.~515]{step}
would give positive step. Thus $t\in L^1(\mu)$ by
\eqref{438}. If $c>\int_\R t\,\dd\mu(t)$,
the same second moment bound would again give positive step by
\cite[Theorem~1.4(b), p.~514]{step} with $\beta=c$. Hence
$c\le\int_\R t\,\dd\mu(t)$.

The two imaginary parts in \eqref{125} are separately integrable,
since $t\in L^1(\mu)$ and
\[
 \frac{|t-Y|}{X^2+(t-Y)^2}\le C_{X,Y}\frac{1+|t|}{1+t^2},
 \qquad \dd\nu_p(t)=(1+t^2)\,\dd\mu(t).
\]
Using \eqref{124}, we get
\[
 \begin{aligned}
 \Im p(X+\ii Y)
 &=c-\int_\R t\,\dd\mu(t)+\int_\R
     \frac{t-Y}{X^2+(t-Y)^2}\,\dd\nu_p(t)\\
 &\le\int_{[Y,\infty)}\frac{t-Y}{X^2+(t-Y)^2}\,\dd\nu_p(t)
 \le\frac{\nu_p([Y,\infty))}{2X}.
 \end{aligned}
\]
The kernel is negative for $t<Y$ and bounded above by $1/(2X)$
for $t\ge Y$ since $X^2+(t-Y)^2\ge2X(t-Y)$.
\end{proof}

\begin{lemma}\label{439}
Fix $M>0$ and let $w_j=X_j+\ii Y_j$ be as in \eqref{434}.
For all sufficiently large $j$, we can choose points $r_j+\ii Z_j\in\Hp$
with $Z_j>Y_j$ so that the following hold.
\begin{enumerate}
\item[(i)] The numbers $B_j:=\Im p(r_j+\ii Z_j)$ are positive, and
\begin{equation}\label{440}
 A(r_j,Z_j)=M,\qquad
 \frac{r_j}{B_j}\longrightarrow0,\qquad
 \frac{B_j}{Z_j-Y_j}\longrightarrow0 .
\end{equation}
\item[(ii)] Define
\[
 \xi_j=\frac{r_j}{B_j},\qquad
 q_j(u)=\frac{p(B_j u+\ii Z_j)}{B_j}\qquad(u\in\Hp).
\]
Then $q_j(\xi_j)=M\xi_j+\ii$. For each fixed $R>0$, the estimates
\begin{equation}\label{441}
 \begin{aligned}
 0\le\frac{\Re q_j(x+\ii t)}{x}&\le M+o(1)
    &&(x\ge\xi_j,\ -R\le t\le0),\\
 \Im q_j(\xi_j+\ii t)&\ge-o(1)
    &&(-R\le t\le0)
 \end{aligned}
\end{equation}
hold uniformly in the indicated ranges as $j\to\infty$.
\end{enumerate}
\end{lemma}

\begin{proof}
(i) By \eqref{434},
$\eta_j:=A(X_j,Y_j)^{1/4}\to0$. Put
\[
 a_j=\eta_j X_j,\qquad H_j(y)=a_j\left(1+\frac{y-Y_j}{X_j}\right)^{-2},
 \qquad y\ge Y_j .
\]
Fix $R>0$. For $Y_j\le y\le Y_j+RX_j$ we have
$H_j(y)\ge\eta_jX_j/(1+R)^2$, so for large $j$,
\[
 X_j^2+(Y_j-t)^2\le(1+2R^2)X_j^2+2(y-t)^2
 \lesssim_R\eta_j^{-2}\bigl(H_j(y)^2+(y-t)^2\bigr).
\]
Taking reciprocals and integrating against $\nu_p$ in
\eqref{126} yields
\begin{equation}\label{442}
 \sup_{Y_j\le y\le Y_j+RX_j} A(H_j(y),y)
 \lesssim_R\eta_j^{-2}A(X_j,Y_j)=\eta_j^2 .
\end{equation}

Let $I_j=[Y_j,v_j]$ with $|I_j|\ge a_j$ and suppose that
$A(H_j(y),y)\le M$ on $I_j$. For large $j$, $|H_j'|\le2\eta_j\le1/2$.
For $t\in I_j$ and $y\in I_j\cap[t-H_j(t),t+H_j(t)]$, we have
\[
 \tfrac12 H_j(t)\le H_j(y)\le2H_j(t),\qquad
 \frac{H_j(y)}{H_j(y)^2+(y-t)^2}
 \ge\frac{H_j(t)/2}{4H_j(t)^2+H_j(t)^2}=\frac1{10H_j(t)} .
\]
Since $t\in I_j$ and $H_j(t)\le a_j\le |I_j|$,
\[
 \int_{I_j}\frac{H_j(y)}{H_j(y)^2+(y-t)^2}\,\dd y
 \ge\frac{|I_j\cap[t-H_j(t),t+H_j(t)]|}{10H_j(t)}
 \ge\frac1{10}.
\]
Integrating this lower bound over $t\in I_j$ and applying Tonelli's
theorem and \eqref{126}, we obtain
\[
 \frac{\nu_p(I_j)}{10}
 \le\int_{I_j}\int_\R\frac{H_j(y)}{H_j(y)^2+(y-t)^2}\,\dd\nu_p(t)\,\dd y
 =\int_{I_j}H_j(y)A(H_j(y),y)\,\dd y .
\]
Since $\int_{Y_j}^\infty H_j(y)\,\dd y
=\eta_jX_j^2\int_0^\infty(1+u)^{-2}\,\dd u=\eta_jX_j^2$, we have
\begin{equation}\label{443}
 \begin{aligned}
 \nu_p(I_j)&\le10\int_{I_j} H_j(y)A(H_j(y),y)\,\dd y\le10M\int_{Y_j}^\infty H_j(y)\,\dd y=10M\eta_j X_j^2 .
 \end{aligned}
\end{equation}

By \eqref{436} and \eqref{434},
\[
 \frac{\nu_p([Y_j,\infty))}{X_j^2}\ge\frac{2\Im p(w_j)}{X_j}
 >1>10M\eta_j
\]
for large $j$, since the middle quotient tends to $2$ and $\eta_j\to0$.
By continuity from below, choose $v_j>Y_j+a_j$ with
$\nu_p([Y_j,v_j])>10M\eta_j X_j^2$. By \eqref{443},
$A(H_j(y),y)>M$ somewhere on $[Y_j,v_j]$. This continuous function
starts below $M$ by \eqref{442}, so we can take
\[
 Z_j=\min\{y\in[Y_j,v_j]: A(H_j(y),y)=M\}.
\]
For every fixed $R>0$, \eqref{442} gives
$Z_j>Y_j+RX_j$ eventually. Thus $(Z_j-Y_j)/X_j\to\infty$.
Since $Z_j-Y_j\ge a_j$ eventually and $A(H_j(y),y)\le M$ up to $Z_j$,
\eqref{443} gives
\[
 \nu_p([Y_j,Z_j])\le10M\eta_j X_j^2 .
\]

For $Y_j\le y\le Z_j$ put $w=x+\ii y$ with $x=H_j(y)\le X_j$.
To compare imaginary parts, put the two kernels over a common denominator.
\[
 \begin{aligned}
 &|w_j-\ii t|^2|w-\ii t|^2
   \Im\left(\frac1{w_j-\ii t}-\frac1{w-\ii t}\right)\\
 &\quad=(t-Y_j)|w-\ii t|^2+(y-t)|w_j-\ii t|^2\\
 &\quad=(t-Y_j)x^2+(y-t)X_j^2+(y-Y_j)(t-Y_j)(y-t).
 \end{aligned}
\]
For $t<Y_j$ only the second term can be positive, and for $t>y$ only
the first. The respective upper bounds $(y-t)X_j^2$ and $(t-Y_j)x^2$
are both at most $X_j|w_j-\ii t|\,|w-\ii t|$ since $x\le X_j$. Thus
\begin{equation}\label{444}
 \Im\left(\frac1{w_j-\ii t}-\frac1{w-\ii t}\right)
 \le\frac{X_j}{|w_j-\ii t|\,|w-\ii t|}
 \qquad(t\notin[Y_j,y]).
\end{equation}
Subtract \eqref{125} at $w$ from its value at $w_j$. Use the triangle
inequality on $[Y_j,y]$ and \eqref{444} off this interval.
Cauchy--Schwarz and \eqref{126} then give
\[
 \begin{aligned}
 \Im p(w_j)-\Im p(w)
 &=\int_\R\Im\left(\frac1{w_j-\ii t}-\frac1{w-\ii t}\right)\dd\nu_p(t)\\
 &\le\int_{[Y_j,y]}\left(\frac1{|w_j-\ii t|}+\frac1{|w-\ii t|}\right)\dd\nu_p(t)\\
 &\quad+X_j\int_{\R\setminus[Y_j,y]}
          \frac{\dd\nu_p(t)}{|w_j-\ii t|\,|w-\ii t|}\\
 &\le\sqrt{\nu_p([Y_j,Z_j])}\bigl(\sqrt{A(w_j)}+\sqrt{A(w)}\bigr)
       +X_j\sqrt{A(w_j)A(w)}\\
 &\le X_j\bigl(\sqrt{10M\eta_j}\,(\eta_j^2+\sqrt M)
                 +\eta_j^2\sqrt M\bigr)=o(X_j).
 \end{aligned}
\]
The estimate is uniform for $Y_j\le y\le Z_j$ since $A(w)\le M$ there.
As $\Im p(w_j)/X_j\to1$ by \eqref{434}, we obtain
\begin{equation}\label{445}
 \Im p(H_j(y)+\ii y)\ge X_j/2\qquad(Y_j\le y\le Z_j).
\end{equation}
Set $r_j=H_j(Z_j)$ and $B_j=\Im p(r_j+\ii Z_j)$.
By \eqref{445},
$B_j\ge X_j/2>0$, so $r_j/B_j\le2\eta_j\to0$.
Since $|r_j+\ii Z_j-w_j|\le X_j+Z_j-Y_j$, \eqref{129} gives
\[
 B_j\le|\Im p(w_j)|+\sqrt M\,\eta_j^2(X_j+Z_j-Y_j).
\]
Dividing by $Z_j-Y_j$ and using $X_j/(Z_j-Y_j)\to0$ and
\eqref{434} proves \eqref{440}.

(ii) Since $A(r_j,Z_j)=M$ and $B_j\xi_j=r_j$,
\[
 q_j(\xi_j)=\frac{p(r_j+\ii Z_j)}{B_j}
 =\frac{Mr_j+\ii B_j}{B_j}=M\xi_j+\ii .
\]
Fix $R>0$ and put $y_j=Z_j+B_jt$ for $-R\le t\le0$.
By \eqref{440}, $RB_j=o(Z_j-Y_j)$, so $Y_j\le y_j\le Z_j$
eventually and
\[
 \frac{H_j(y_j)}{r_j}
 =\left(1+\frac{B_jt}{X_j+Z_j-Y_j}\right)^{-2}=1+o(1)
\]
uniformly in $t$. For $x\ge\xi_j$, both $B_jx$ and $H_j(y_j)$ are
at least $r_j$. Thus
\[
 \frac1{(B_jx)^2+(y_j-s)^2}
 \le\frac{H_j(y_j)^2}{r_j^2}\frac1{H_j(y_j)^2+(y_j-s)^2}.
\]
Integrating against $\nu_p$ in \eqref{126} gives
\[
 \frac{\Re q_j(x+\ii t)}{x}=A(B_jx,y_j)
 \le\frac{H_j(y_j)^2}{r_j^2}A(H_j(y_j),y_j)\le M+o(1).
\]
In particular $A(r_j,y_j)\le M+o(1)$ at $x=\xi_j$. By \eqref{129},
\[
 |p(r_j+\ii y_j)-p(H_j(y_j)+\ii y_j)|
 \le |H_j(y_j)-r_j|\sqrt{(M+o(1))M}=o(r_j).
\]
Taking imaginary parts and using \eqref{445}
gives, uniformly for $-R\le t\le0$,
\[
 \Im q_j(\xi_j+\ii t)\ge\frac{X_j}{2B_j}-\frac{o(r_j)}{B_j}
 \ge-o(1)
\]
since $r_j/B_j\to0$.
\end{proof}

\subsection{Limits of the rescaled increments}

Fix $M>0$ and take $r_j,Z_j,B_j,\xi_j$ and $q_j$ as in
Lemma~\ref{439}, reindexing by $j\ge1$.

\begin{lemma}\label{446}
Every subsequence of $(q_j)$ has a further subsequence converging
locally uniformly on $\Hp$. Each such limit $q$ is holomorphic on
$\Hp$ with $\Re q\ge0$ and $|q(x)-\ii|\le Mx$ for $x>0$.
The function $q$ extends holomorphically across $\ii(-\infty,0)$,
and its Herglotz measure $\nu_q$ and boundary values satisfy
\[
 \nu_q((-\infty,0))=0,\qquad \Im q(\ii t)\ge0\quad(t<0).
\]
\end{lemma}

\begin{proof}
Since $A(B_j u+\ii Z_j)=\Re q_j(u)/\Re u$, dividing the estimate
in \eqref{129} at $B_j u+\ii Z_j$ and $B_j v+\ii Z_j$
by $B_j$ gives
\begin{equation}\label{447}
 |q_j(u)-q_j(v)|
 \le |u-v|\sqrt{\frac{\Re q_j(u)}{\Re u}\,\frac{\Re q_j(v)}{\Re v}}
 \qquad(u,v\in\Hp).
\end{equation}
For fixed $R>0$, \eqref{441} therefore gives
\begin{equation}\label{448}
 |q_j(x+\ii t)-q_j(\xi_j+\ii t)|\le (M+o(1))(x-\xi_j)
\end{equation}
uniformly for $x\ge\xi_j$ and $-R\le t\le0$.
Since $\xi_j\to0$ and $q_j(\xi_j)=M\xi_j+\ii$ by Lemma~\ref{439},
\[
 |q_j(1)|\le(M+o(1))(1-\xi_j)+M\xi_j+1=O(1).
\]
Each $q_j$ maps $\Hp$ into $\Hp$. Schwarz--Pick and
\eqref{30} give
$|q_j(u)|\le e^{d_{\mathrm h}(u,1)}|q_j(1)|$, a uniform bound on
each compact subset of $\Hp$. By Montel's theorem, every subsequence
has a further subsequence converging locally uniformly to a holomorphic
function $q$ with $\Re q\ge0$.

Fix $x>0$ and $t\le0$ and work along such a subsequence. Eventually $x\ge\xi_j$,
so \eqref{441} and \eqref{448}
with $R>|t|$ give
\[
 \begin{aligned}
 \Re q_j(x+\ii t)&\le(M+o(1))x,\\
 \Im q_j(x+\ii t)&\ge-o(1)-(M+o(1))(x-\xi_j),\\
 |q_j(x)-\ii|&\le(M+o(1))(x-\xi_j)+M\xi_j .
 \end{aligned}
\]
Letting $j\to\infty$, we obtain
\begin{equation}\label{449}
 0\le\Re q(x+\ii t)\le Mx,\qquad
 \Im q(x+\ii t)\ge-Mx,\qquad |q(x)-\ii|\le Mx .
\end{equation}
If a compact interval $J\subset(-\infty,0)$ of positive length had
$\nu_q(J)>0$, Lemma~\ref{425} would give $y_0\in J$
with $\Re q(x+\ii y_0)/x\to+\infty$ as $x\downarrow0$, contradicting
\eqref{449}. Hence
\begin{equation}\label{450}
 \nu_q((-\infty,0))=\lim_{n\to\infty}\nu_q([-n,-1/n])=0
 \quad\Longrightarrow\quad
 \operatorname{supp}\nu_q\subseteq[0,\infty).
\end{equation}
For $t<0$, choose $0<r_t\le1$ with $t+2r_t<0$.
By \eqref{450}, the estimates in
\eqref{427} apply on $B(\ii t,r_t)$.
As $(1+u^2)^{-1}\in L^1(\nu_q)$ by Lemma~\ref{122},
the first line of \eqref{123} extends $q$
holomorphically across $\ii(-\infty,0)$.
By continuity at $\ii t$ and the bound $\Im q(x+\ii t)\ge-Mx$,
\begin{equation}\label{451}
 \Im q(\ii t)=\lim_{x\downarrow0}\Im q(x+\ii t)
 \ge\lim_{x\downarrow0}(-Mx)=0\qquad(t<0).
\end{equation}
\end{proof}

\begin{lemma}\label{452}
Fix $0<|\lambda|<1$. Suppose \eqref{395} holds
for $T=S$ with $c_S>0$ and a finite-rank orthogonal projection $P$.
Then the sequences in Lemma~\ref{439} satisfy
\begin{equation}\label{453}
 B_j=o(1+|Z_j|).
\end{equation}
\end{lemma}

\begin{proof}
Suppose that $B_j\ge\epsilon(1+|Z_j|)$ along a subsequence for
some $\epsilon>0$. Put $v_j=1+|Z_j|+\ii Z_j$. Since
$B_j=\Im p(r_j+\ii Z_j)$ and $A(r_j,Z_j)=M$, \eqref{129} gives
\begin{equation}\label{454}
 B_j\le |p(r_j+\ii Z_j)|
 \le |p(v_j)|+(1+|Z_j|+r_j)\sqrt{M A(v_j)} .
\end{equation}
If $(Z_j)$ were unbounded, we could pass to a further subsequence
with $|Z_j|\to\infty$. Then $v_j\to\infty$ nontangentially since
$|\Im v_j|<\Re v_j$, and $|v_j|\le\sqrt2\,\Re v_j=O(B_j)$.
By \eqref{144},
\[
 |p(v_j)|=o(B_j),\qquad
 A(v_j)\le\sqrt2\,|p(v_j)/v_j|\longrightarrow0 .
\]
As $r_j=o(B_j)$ by \eqref{440}, the right side of
\eqref{454} would be $o(B_j)$, a contradiction.

Thus $(Z_j)$ is bounded and the $v_j$ lie in a compact subset of $\Hp$.
Now $|p(v_j)|$ and $A(v_j)$ are bounded, so
\eqref{454} gives $B_j\le O(1)+o(B_j)$.
Passing to a subsequence, we have $Z_j\to Z$ and $B_j\to B\ge\epsilon$.
By Lemma~\ref{446}, we can further arrange
that $q_j\to q$ locally uniformly on $\Hp$. Since $Bu+\ii Z\in\Hp$
for $u\in\Hp$, continuity of $p$ gives
\begin{equation}\label{455}
 q(u)=\lim_{j\to\infty}q_j(u)
 =\lim_{j\to\infty}\frac{p(B_j u+\ii Z_j)}{B_j}
 =\frac{p(Bu+\ii Z)}{B}.
\end{equation}
Set $\widetilde\nu(E)=B^{-2}\nu_p(Z+BE)$ for Borel sets $E$.
With $s=(t-Z)/B$, \eqref{126} gives
\[
 \frac{\Re q(u)}{\Re u}
 =\int_\R\frac{\dd\nu_p(t)}{|Bu+\ii Z-\ii t|^2}
 =\int_\R\frac{\dd\widetilde\nu(s)}{|u-\ii s|^2}.
\]
At $u=1$ this gives $\int_\R(1+s^2)^{-1}\dd\widetilde\nu(s)=\Re q(1)<\infty$.
The first line of \eqref{123} with
$\alpha=0$, $c=\Im q(1)$ and measure $\widetilde\nu$ defines a
holomorphic function with real part $\Re q$ and value $q(1)$ at $1$.
It therefore equals $q$. Uniqueness in Lemma~\ref{122} gives
\begin{equation}\label{456}
 \nu_q(E)=\widetilde\nu(E)=B^{-2}\nu_p(Z+BE)
 \qquad(E\subseteq\R\text{ Borel}).
\end{equation}
By \eqref{450} and \eqref{456},
$\nu_p((-\infty,Z))=B^2\nu_q((-\infty,0))=0$.
Equation~\eqref{455} extends $p$ holomorphically
across $\ii(-\infty,Z)$, with
\[
 \Im p(\ii t)=B\Im q\bigl(\ii(t-Z)/B\bigr)\ge0\qquad(t<Z)
\]
by \eqref{451}. Thus Lemma~\ref{426}(ii)
with $q=p$, $a_0=Z$, $c_0=c_S$ and the given $P$ yields $v_P$ with
\[
 \|(S^*-\bar\lambda\id_{\mathcal H})v_P\|
 <c_S\|(\id_{\mathcal H}-P)v_P\|,
\]
contrary to \eqref{395}.
\end{proof}

\begin{lemma}\label{457}
Under the hypotheses of Lemma~\ref{452},
\begin{equation}\label{458}
 q_j\longrightarrow\ii\qquad\text{locally uniformly on }\Hp .
\end{equation}
\end{lemma}

\begin{proof}
Suppose that \eqref{458} fails. Then for
some nonempty compact set $K_0\subset\Hp$ and some $\epsilon>0$,
$\sup_{u\in K_0}|q_j(u)-\ii|\ge\epsilon$ for infinitely many $j$.
Applying Lemma~\ref{446} to the corresponding subsequence,
we obtain $j_1<j_2<\cdots$ and $q\in\Hol(\Hp)$ with $\Re q\ge0$ such that
\begin{equation}\label{459}
 \begin{aligned}
 \sup_{u\in K_0}|q_{j_n}(u)-\ii|&\ge\epsilon\qquad(n\ge1),\\
 q_{j_n}&\longrightarrow q\quad\text{locally uniformly on }\Hp .
 \end{aligned}
\end{equation}
In the following estimates $j$ runs through $j_1,j_2,\ldots$.
Put $L_j(u)=B_j u+\ii Z_j$. Then
\[
 L_j^{-1}\circ F\circ L_j=\id+q_j\longrightarrow\id+q
 \qquad\text{locally uniformly on }\Hp .
\]
For any nonempty compact $K\subset\Hp$, \eqref{453} gives
\[
 \inf_{u\in K}|1+L_j(u)|\ge\sqrt{1+Z_j^2}-B_j\sup_{u\in K}|u|
 \gtrsim 1+|Z_j|.
\]
By \eqref{110},
\[
 \sup_{u\in K}|\omega_F(L_j(u))-1|
 =\sup_{u\in K}\frac{B_j|q_j(u)|}{|1+L_j(u)|}
 \lesssim_K\frac{B_j}{1+|Z_j|}\longrightarrow0 .
\]
Since $\Re q\ge0$, \eqref{406} gives
$\|C_{\id+q}\|\le1$. Applying Lemma~\ref{419}(i)
with $T=S$ and $L'_j=L_j$, we obtain
\begin{equation}\label{460}
 \lim_{j\to\infty}
 \|U_{L_j}^*S^*U_{L_j}f-C_{\id+q}^*f\|=0
 \qquad(f\in\mathcal H).
\end{equation}

As $B_j/(1+|Z_j|)\to0$, Lemma~\ref{419}(ii) gives
$U_{L_j}f\rightharpoonup0$ for each $f\in\mathcal H$. Since $P$ has
finite rank, $\|PU_{L_j}f\|\to0$. By orthogonality and unitarity,
\begin{equation}\label{461}
 \|(\id_{\mathcal H}-P)U_{L_j}f\|^2
 =\|f\|^2-\|PU_{L_j}f\|^2\longrightarrow\|f\|^2.
\end{equation}
Combining \eqref{460} and
\eqref{461} with \eqref{395}
gives
\begin{equation}\label{462}
 \begin{aligned}
 \|(C_{\id+q}^*-\bar\lambda\id_{\mathcal H})f\|
 &=\lim_j\|U_{L_j}^*(S^*-\bar\lambda\id_{\mathcal H})U_{L_j}f\|\\
 &=\lim_j\|(S^*-\bar\lambda\id_{\mathcal H})U_{L_j}f\|\ge c_S\lim_j\|(\id_{\mathcal H}-P)U_{L_j}f\|=c_S\|f\|.
 \end{aligned}
\end{equation}
If $\Re q>0$ on $\Hp$, then by \eqref{450}
and \eqref{451}, Lemma~\ref{426}(i)
with $a_0=0$, $c_0=c_S$ and $P=0$ gives $u_0\in\mathcal H$ with
\[
 \|(C_{\id+q}^*-\bar\lambda\id_{\mathcal H})u_0\|<c_S\|u_0\|,
\]
contradicting \eqref{462}. Thus $\Re q\ge0$ vanishes
somewhere in $\Hp$. The minimum principle gives $\Re q\equiv0$,
so $q$ is constant. Letting $x\downarrow0$ in $|q(x)-\ii|\le Mx$
gives $q\equiv\ii$.
The two lines of \eqref{459} now give
\[
 0<\epsilon\le\sup_{u\in K_0}|q_{j_n}(u)-\ii|
 =\sup_{u\in K_0}|q_{j_n}(u)-q(u)|\longrightarrow0 .
\]
This contradiction proves \eqref{458}
for the full sequence.
\end{proof}

\subsection{The second rescaling and the spectrum}

We now use the smaller scale $r_j=B_j\xi_j$, where $\xi_j\to0$ by
\eqref{440}. For real numbers $t_{j,k}$ with $j\ge1$ and
$k\in\mathbb Z_{\le0}$, put
\begin{equation}\label{463}
 y_{j,k}=Z_j+B_jt_{j,k},\qquad L_{j,k}(u)=r_j u+\ii y_{j,k},
 \qquad U_{j,k}=U_{L_{j,k}} .
\end{equation}
Each $U_{j,k}$ is unitary by Lemma~\ref{416}.
For $k<0$ and $u\in\Hp$, define
\begin{equation}\label{464}
 q_{j,k}(u)=
 \frac{q_j(\xi_j u+\ii t_{j,k})-\ii\Im q_j(\xi_j+\ii t_{j,k})}{\xi_j}.
\end{equation}

\begin{lemma}\label{465}
Suppose \eqref{458} holds. There are
real numbers $t_{j,k}$ with
\[
 t_{j,0}=0,\qquad t_{j,k}\to k\quad(k\le0)
\]
such that for each fixed $k<0$ and all sufficiently large $j$,
\begin{equation}\label{466}
 L_{j,k+1}^{-1}\circ F\circ L_{j,k}=\id+q_{j,k}.
\end{equation}
There are indices $j_1<j_2<\cdots$ such that \eqref{466}
holds at $j=j_n$ for $-n\le k<0$ and, for each fixed $k<0$,
\[
 q_{j_n,k}\longrightarrow q_k\quad\text{locally uniformly on }\Hp,
 \qquad q_k\in\Hol(\Hp),\quad \Re q_k\ge0 .
\]
\end{lemma}

\begin{proof}
Fix $R>0$. Since $\xi_j\to0$, eventually $|\xi_j+\ii t-1|\le1+R$
for $-R\le t\le0$. By \eqref{458},
$q_j(1)\to\ii$. Thus \eqref{447} with $v=1$
and \eqref{441} with $x=\xi_j$ give
\begin{equation}\label{467}
 \begin{aligned}
 \sup_{-R\le t\le0}|q_j(\xi_j+\ii t)-q_j(1)|
 &\le(1+R)\sqrt{\Re q_j(1)\sup_{-R\le t\le0}
                   \frac{\Re q_j(\xi_j+\ii t)}{\xi_j}}\\
 &\le(1+R)\sqrt{(M+o(1))\Re q_j(1)}\longrightarrow0 .
 \end{aligned}
\end{equation}
For each integer $k<0$, take $R=\tfrac12-k$ in \eqref{467}.
Since $q_j(1)\to\ii$, we have
\begin{equation}\label{468}
 t+\Im q_j(\xi_j+\ii t)=t+1+o(1)
 \qquad\text{uniformly for }|t-k|\le\tfrac12 .
\end{equation}

Set $t_{j,0}=0$. Proceeding inductively for $k=-1,-2,\ldots$,
suppose $t_{j,k+1}\to k+1$. At $t=k\pm\tfrac12$,
\[
 t+\Im q_j(\xi_j+\ii t)-t_{j,k+1}\longrightarrow\pm\tfrac12 .
\]
For all sufficiently large $j$, the intermediate value theorem gives
\begin{equation}\label{469}
 t_{j,k}\in[k-\tfrac12,k+\tfrac12],\qquad
 t_{j,k}+\Im q_j(\xi_j+\ii t_{j,k})=t_{j,k+1}.
\end{equation}
By \eqref{468}, $t_{j,k}=t_{j,k+1}-1+o(1)\to k$.
For the finitely many remaining $j$ at this step set $t_{j,k}=k$.

For fixed $k<0$, \eqref{463} and
\eqref{469} give, for all sufficiently large $j$,
\[
 p(L_{j,k}(u))=B_j q_j(\xi_j u+\ii t_{j,k}),\qquad
 y_{j,k+1}-y_{j,k}=B_j\Im q_j(\xi_j+\ii t_{j,k}).
\]
Since $r_j=B_j\xi_j$, \eqref{464} yields
\[
 (L_{j,k+1}^{-1}\circ F\circ L_{j,k})(u)
 =u+\frac{p(L_{j,k}(u))-\ii(y_{j,k+1}-y_{j,k})}{r_j}
 =u+q_{j,k}(u),
\]
as asserted in \eqref{466}. Taking real parts in
\eqref{464} gives
\begin{equation}\label{470}
 \Re q_{j,k}(u)
 =\frac{\Re q_j(\xi_j u+\ii t_{j,k})}{\xi_j}
 =\frac{\Re p(L_{j,k}(u))}{r_j}>0
 \qquad(u\in\Hp).
\end{equation}
At $u=1$ the imaginary part cancels. Since $|t_{j,k}-k|\le\tfrac12$,
\eqref{441} with $R=\tfrac12-k$ gives
\begin{equation}\label{471}
 0<q_{j,k}(1)=\frac{\Re q_j(\xi_j+\ii t_{j,k})}{\xi_j}\le M+o(1).
\end{equation}
For each fixed $k<0$, Schwarz--Pick and \eqref{30}
give $|q_{j,k}(u)|\le e^{d_{\mathrm h}(u,1)}q_{j,k}(1)$.
Thus \eqref{471} gives local uniform boundedness.

Start with $\mathcal J_0=\{1,2,\ldots\}$. At step $n\ge1$, discard from
$\mathcal J_{n-1}$ the finitely many indices where \eqref{466}
fails for $k=-n$. By Montel's theorem, choose an infinite subset
$\mathcal J_n$ of the remaining indices along which $q_{j,-n}$ converges
locally uniformly to a holomorphic function $q_{-n}$. Choose $j_n\in\mathcal J_n$
strictly increasing. Then
\[
 -n\le k<0\quad\Longrightarrow\quad j_n\in\mathcal J_n\subseteq\mathcal J_{-k}.
\]
Hence \eqref{466} holds simultaneously for these $k$ at
$j=j_n$. For each fixed $k<0$, $q_{j_n,k}\to q_k$ locally uniformly,
and $\Re q_k\ge0$ by \eqref{470}.
\end{proof}

In the next two lemmas, we restrict all sequences indexed by $j$
to the same indices $j_n$ from Lemma~\ref{465}
and write $j$ for $j_n$.

\begin{lemma}\label{472}
Suppose \eqref{458} holds. The limits
$q_k$ in Lemma~\ref{465} satisfy
\begin{equation}\label{473}
 0\le\Re q_k(u)\le M\qquad(\Re u\ge1,\ k<0).
\end{equation}
\end{lemma}

\begin{proof}
For $x>0$, put $P_x(t)=x/(\pi(x^2+t^2))$. By Lemma~\ref{439}(ii)
and the real part of \eqref{125}, for $y\in\R$ we have
\begin{equation}\label{474}
 \begin{aligned}
 \Re q_j(x+\ii y)
 &=\frac1{B_j}\Re p\bigl(B_jx+\ii(Z_j+B_jy)\bigr)=\int_\R\frac{x}{B_j^2x^2+(Z_j+B_jy-s)^2}\,\dd\nu_p(s)\\
 &=\frac{\pi}{B_j^2}\int_\R
      P_x\!\left(\frac{s-Z_j}{B_j}-y\right)\dd\nu_p(s).
 \end{aligned}
\end{equation}
For $v\in\R$, the function $z\mapsto\pi^{-1}\Re(\xi_j+z-\ii v)^{-1}$
is bounded and harmonic on $\Hp$ since $\xi_j>0$. Its boundary value at
$\ii t$ is $P_{\xi_j}(v-t)$. The Poisson formula at $a>0$ with
\eqref{70} gives
\[
 \int_\R P_a(t)P_{\xi_j}(v-t)\,\dd t
 =\frac1\pi\Re\frac1{a+\xi_j-\ii v}=P_{a+\xi_j}(v).
\]
By \eqref{474}, Tonelli's theorem for the
nonnegative kernels and this convolution identity,
\begin{equation}\label{475}
 \begin{aligned}
 &\int_\R P_a(t)\Re q_j(\xi_j+\ii(y+t))\,\dd t\\
 &\quad=\frac{\pi}{B_j^2}\int_\R
 (P_a*P_{\xi_j})\!\left(\frac{s-Z_j}{B_j}-y\right)\dd\nu_p(s)
 =\Re q_j(\xi_j+a+\ii y).
 \end{aligned}
\end{equation}

Fix $k<0$ and $u\in\Hp$ with $\Re u>1$. Set
$a=\xi_j(\Re u-1)>0$ and $y=t_{j,k}+\xi_j\Im u\to k$.
Then $\xi_j u+\ii t_{j,k}=\xi_j+a+\ii y$, so
\eqref{470} and \eqref{475} give
\[
 \Re q_{j,k}(u)=\frac{\Re q_j(\xi_j+a+\ii y)}{\xi_j}
 =\frac1{\xi_j}\int_\R P_a(t)\Re q_j(\xi_j+\ii(y+t))\,\dd t .
\]
For large $j$, $|y-k|\le1/4$. Thus for $|t|\le1/4$,
$y+t\in[k-\tfrac12,k+\tfrac12]\subset(-\infty,0)$, so
\eqref{441} gives
$\Re q_j(\xi_j+\ii(y+t))\le(M+o(1))\xi_j$ uniformly there.
For $|t|>1/4$ we have
\[
 \frac{P_a(t)}{P_1(t)}=\frac{a(1+t^2)}{a^2+t^2}
 \le a(1+t^{-2})\le17a .
\]
Splitting the integral accordingly and using \eqref{475}
with $a$ replaced by $1$, we obtain
\[
 \begin{aligned}
 \Re q_{j,k}(u)
 &\le(M+o(1))\int_{|t|\le1/4}P_a(t)\,\dd t
 +\frac{17a}{\xi_j}\int_{|t|>1/4}P_1(t)\Re q_j(\xi_j+\ii(y+t))\,\dd t\\
 &\le M+o(1)+17(\Re u-1)\Re q_j(1+\xi_j+\ii y).
 \end{aligned}
\]
Since $1+\xi_j+\ii y\to1+\ii k$, local uniform convergence in
\eqref{458} makes the last term tend to zero.
Taking $j\to\infty$ for this fixed pair $(k,u)$ gives
$0\le\Re q_k(u)\le M$ by Lemma~\ref{465}.
The error terms may depend on $k,u$, but the bound $M$ is the same
for every $k<0$ and $\Re u>1$.
For $\Re u=1$, apply the bound at $u+x$ and let $x\downarrow0$
to obtain \eqref{473}.
\end{proof}

\begin{lemma}\label{476}
Assume \eqref{453} and
\eqref{458}. For $t_{j,k}$ and $q_k$ as in
Lemma~\ref{465}, let $U_{j,k}$ be as in
\eqref{463} and put $V_k=C_{\id+q_k}$ for $k<0$.
\begin{enumerate}
\item[(i)] For $T=S$ and $\mathcal K=\mathcal H$, the operators
$U_{j,k}$ and $V_k$ satisfy \eqref{396} and
\eqref{397}.
\item[(ii)] For the normalized kernel $e_1$,
\[
 \lim_{j\to\infty}\|S^*U_{j,0}e_1\|=\frac1{\sqrt{1+M}} .
\]
\end{enumerate}
\end{lemma}

\begin{proof}
(i) By \eqref{463} and \eqref{453},
for each fixed $k\le0$,
\[
 \left|\frac{1+|y_{j,k}|}{1+|Z_j|}-1\right|
 \le\frac{B_j|t_{j,k}|}{1+|Z_j|}\longrightarrow0
 \qquad(t_{j,k}\to k).
\]
Since $r_j/B_j=\xi_j\to0$ by \eqref{440}, we have
\[
 \frac{r_j}{1+|y_{j,k}|}\longrightarrow0,\qquad
 \frac{|y_{j,k}-y_{j,l}|}{r_j}
 =\frac{|t_{j,k}-t_{j,l}|}{\xi_j}\longrightarrow+\infty
 \quad(k\ne l).
\]
The two lines of \eqref{421} now give
\eqref{396}.

Fix $k<0$ and $u\in\Hp$. By \eqref{466},
\[
 (L_{j,k+1}^{-1}\circ F\circ L_{j,k})(u)
 =u+q_{j,k}(u)\longrightarrow u+q_k(u).
\]
Also $|1+L_{j,k}(u)|\ge\sqrt{1+y_{j,k}^2}-r_j|u|\gtrsim1+|Z_j|$.
Thus \eqref{110} gives
\[
 \omega_F(L_{j,k}(u))-1
 =\frac{r_j q_{j,k}(u)+\ii B_j(t_{j,k+1}-t_{j,k})}{1+L_{j,k}(u)}
 =O_{k,u}\!\left(\frac{B_j}{1+|Z_j|}\right)\longrightarrow0 .
\]
Since $\Re q_k\ge0$, $\|V_k\|\le1$ by \eqref{406}.
Applying \eqref{420} in Lemma~\ref{419}(i)
with $L_j=L_{j,k}$ and $L'_j=L_{j,k+1}$, we obtain
\[
 \|S^*U_{j,k}f-U_{j,k+1}V_k^*f\|
 =\|U_{j,k+1}^*S^*U_{j,k}f-V_k^*f\|\longrightarrow0
\]
by unitarity. This proves \eqref{397}.

(ii) Since $t_{j,0}=0$, Lemma~\ref{416} gives
$U_{j,0}e_1=e_{L_{j,0}(1)}=e_{r_j+\ii Z_j}$. By \eqref{440}
and the definition of $B_j$, $p(r_j+\ii Z_j)=Mr_j+\ii B_j$.
Hence \eqref{114} gives
\[
 \|S^*U_{j,0}e_1\|
 =\frac1{\sqrt{1+M}}\left|1+\frac{Mr_j+\ii B_j}{1+r_j+\ii Z_j}\right|
 \longrightarrow\frac1{\sqrt{1+M}},
\]
since $|1+r_j+\ii Z_j|\ge(1+|Z_j|)/\sqrt2$ and
$r_j=o(B_j)$, $B_j=o(1+|Z_j|)$ by \eqref{440}
and \eqref{453}.
\end{proof}

\begin{prop}\label{477}
The operator $S$ in \eqref{110} satisfies
$\sigma_{\mathrm e}(S)=\sigma(S)=\overline\D$.
\end{prop}

\begin{proof}
By the reduction following Lemma~\ref{433},
it suffices to consider \eqref{434}.
Fix $0<|\lambda|<1$ and suppose, for a contradiction, that
$S-\lambda\id_{\mathcal H}$ is Fredholm. Then
\eqref{395} holds for $T=S$ with $c_S>0$
and a finite-rank orthogonal projection $P$.
Choose $M>0$ with $(1+M)^{-1/2}<c_S$ and
take $r_j,Z_j,B_j,\xi_j,q_j$ from Lemma~\ref{439}.
By Lemmas~\ref{452} and
\ref{457},
\[
 B_j=o(1+|Z_j|),\qquad q_j\longrightarrow\ii
 \quad\text{locally uniformly on }\Hp .
\]
These limits hold along the full sequence. Now take the common
subsequence $j_n$ from Lemma~\ref{465}. For each
finitely supported $\xi\in\ell^2(\mathbb Z_{<0},\mathcal H)$, choose
$N$ with $\operatorname{supp}\xi\subseteq\{-N,\ldots,-1\}$. For $n\ge N$,
\eqref{466} holds at $j=j_n$ for every
$k\in\operatorname{supp}\xi$, precisely the indices in the finite
sum used to prove \eqref{403}.

Write $j$ for $j_n$ and take $\mathcal K=\mathcal H$, $U_{j,k}$ as in
\eqref{463} and $V_k=C_{\id+q_k}$ for $k<0$.
Lemma~\ref{476}(i) gives
\eqref{396} and \eqref{397}.
Together with \eqref{395}, these allow us to apply
Lemma~\ref{399}(i), so $\mathcal D_\lambda$ is onto.
Since $\Re q_k\ge0$ and Lemma~\ref{472} gives
\eqref{473} with the same $M$ for every $k<0$,
\eqref{408} holds.
Lemma~\ref{407} therefore gives
$\ker\mathcal D_\lambda=\{0\}$.

Taking $f=e_1$ and $b_j=0$ in Lemma~\ref{399}(ii),
we obtain from \eqref{400} and
Lemma~\ref{476}(ii)
\[
 c_S\le\liminf_j\|S^*U_{j,0}e_1\|
 =\frac1{\sqrt{1+M}}<c_S .
\]
Thus $\lambda\id_{\mathcal H}-S$ is not Fredholm for any
$0<|\lambda|<1$. By \eqref{110} and
\eqref{2}, $S$ is unitarily equivalent
to $C_\varphi$ and $\rho(S)=\rho(C_\varphi)=d_\varphi^{-1/2}=1$.
Since the essential spectrum is closed,
\[
 \overline{\D\setminus\{0\}}\subseteq\sigma_{\mathrm e}(S)
 \subseteq\sigma(S)\subseteq\overline\D ,
\]
which proves the assertion.
\end{proof}

\section{Proof of the spectral formulas}\label{478}

\begin{proof}[Proofs of Theorem~\ref{6} and Corollary~\ref{9}]
In the elliptic case, Proposition~\ref{102} gives
$\Fix(\Phi)=\{\delta_\tau\}$ and $r_\Phi=\rho_{\rm e}(C_\varphi)$.
Lemma~\ref{103} gives $\Sigma_\Phi=\mathcal P_{d_\varphi}$. Since
$|\widehat g_\tau(\delta_\tau)|=|(1-|\tau|^2)^{\ii}|=1$,
both $E_{\Phi,\pm}$ are empty. Thus $\Sigma_\Phi^{\rm e}=\varnothing$
and Theorem~\ref{100} gives the asserted formulas.
In the hyperbolic case, Theorem~\ref{106} gives
$r_\Phi=d_\varphi^{-1/2}>1$ and both spectra equal to $r_\Phi\overline\D$.
Since $\Fix(\Phi)=\varnothing$, \eqref{5} gives
$\Sigma_\Phi^{\rm e}=\Sigma_\Phi=\varnothing$.

For a parabolic symbol, we may assume $\tau=1$ by
Lemma~\ref{41}. Lemma~\ref{37} and
\eqref{2} give $0\le r_\Phi\le\rho(C_\varphi)=1$.
By \eqref{118},
$\Sigma_\Phi^{\rm e}\subseteq\Sigma_\Phi\subseteq\overline\D$. At positive step,
Proposition~\ref{151} gives $r_\Phi=1$ and both spectra
equal $\overline\D$. At zero step with unbounded $J_\Phi$,
Lemma~\ref{391} gives $r_\Phi=1$.
By the unitary equivalence in \eqref{110}
and Proposition~\ref{477},
\[
 \sigma_{\rm e}(C_\varphi)=\sigma_{\rm e}(S)=\overline\D,\qquad
 \sigma(C_\varphi)=\sigma(S)=\overline\D .
\]

For bounded $J_\Phi$, Theorem~\ref{386} gives
\eqref{387} and \eqref{388}.
If $r_\Phi=1$, both spectra again equal $\overline\D$.
If $r_\Phi<1$, the preceding cases show that $\varphi$ has zero step
and $J_\Phi$ is bounded. By \eqref{158}, $J_\Phi$ is a
nonempty compact real interval and \eqref{10} holds.
Lemma~\ref{266} and \eqref{116} show
that $J_{\Phi,-}$ and $J_{\Phi,+}$ are nonempty compact real intervals.
Proposition~\ref{159} gives \eqref{11}.
Substitution into \eqref{387} and
\eqref{388} proves Theorem~\ref{6}.

In all three cases, $\Sigma_\Phi^{\rm e}\subseteq\Sigma_\Phi\subseteq\overline\D$.
Thus for $r_\Phi\ge1$, Theorem~\ref{6} gives
$\sigma_{\rm e}(C_\varphi)=\sigma(C_\varphi)=r_\Phi\overline\D$.
If $r_\Phi<1$, the hyperbolic case is excluded. By Theorem~\ref{6}
and \eqref{11},
\[
 \sigma(C_\varphi)\cap\T=\Sigma_\Phi\cap\T
 =\begin{cases}
   \mathcal P_{d_\varphi}\cap\T & (\varphi\text{ elliptic})\\
   \Gamma_{J_\Phi}\cap\T & (\varphi\text{ parabolic})
  \end{cases}
 =\{1\}.
\]
The last equality follows from $|d_\varphi|<1$ in the elliptic case
and \eqref{8} in the parabolic case.
Since $\sigma_{\rm e}(C_\varphi)\subseteq\sigma(C_\varphi)$, this proves
the disk criterion in Corollary~\ref{9}.

Finally, suppose $\varphi$ is parabolic and $r_\Phi<1$.
Choose $t>0$ with $e^{-t}>r_\Phi$ and $t(\max J_\Phi-\min J_\Phi)<2\pi$.
For $c,c'\in J_\Phi$,
\[
 e^{-t(1+\ii c)}=e^{-t(1+\ii c')}
 \ \Longrightarrow\ t(c-c')\in2\pi\mathbb Z,\quad |t(c-c')|<2\pi
 \ \Longrightarrow\ c=c'.
\]
Also, $|e^{-a(1+\ii c)}|=e^{-a}$, so for any subinterval $J$ of $J_\Phi$,
\[
 \Gamma_J\cap e^{-t}\T=\{e^{-t(1+\ii c)}:c\in J\},\qquad
 r_\Phi\overline\D\cap e^{-t}\T=\varnothing .
\]
If either $\sigma(C_\varphi)=\sigma_{\rm e}(C_\varphi)$ or
$\Sigma_\Phi=\Sigma_\Phi^{\rm e}$, intersecting with $e^{-t}\T$ and using
Theorem~\ref{6} and \eqref{11} gives
\[
 \{e^{-t(1+\ii c)}:c\in J_\Phi\}
 =\{e^{-t(1+\ii c)}:c\in J_{\Phi,-}\cup J_{\Phi,+}\}.
\]
Hence $J_{\Phi,-}\cup J_{\Phi,+}=J_\Phi$, equivalent by
\eqref{158} to $J_{\Phi,-}\cap J_{\Phi,+}\ne\varnothing$.
Conversely, this union equality implies both set equalities by
\eqref{11} and Theorem~\ref{6}.
\end{proof}

\end{document}